\documentclass{article}

\usepackage[margin=1in]{geometry}
\usepackage{times}
\usepackage{amsmath,amsfonts,amsthm,bm}

 \usepackage[colorlinks,citecolor=blue,linkcolor=blue,bookmarks=true]{hyperref}
\usepackage[nameinlink]{cleveref}

\AddToHook{cmd/appendix/before}{\crefalias{section}{appendix}}
\crefname{fact}{fact}{facts}
\Crefname{fact}{Fact}{Facts}

\IfFileExists{dsfont.sty}{\usepackage{dsfont}}{}

\usepackage{mathtools}
\usepackage{cite}

\newcommand{\relint}{\mathrm{rel\,int}}
\newcommand{\nnz}{\mathrm{nnz}}

\usepackage{graphicx,animate}

\newcommand{\pendulumwidth}{0.9\textwidth}

\newcommand{\new}[1]{{#1}}

\usepackage{graphicx}
\usepackage{subcaption}

 \usepackage{thm-restate}

\numberwithin{equation}{section}
\newtheorem{theorem}{Theorem}[section]
\numberwithin{theorem}{section}
\newtheorem{corollary}[theorem]{Corollary}

\newtheorem{lemma}[theorem]{Lemma}
\newtheorem{proposition}[theorem]{Proposition}
\newtheorem{claim}[theorem]{Claim}
\newtheorem{fact}[theorem]{Fact}
\newtheorem{definition}[theorem]{Definition}
\theoremstyle{definition}
\theoremstyle{plain}

\numberwithin{question}{section}

\theoremstyle{definition}
\newtheorem{remarkinner}[theorem]{Remark}

\newenvironment{remark}
  {\begin{remarkinner}}
  {\hfill$\spadesuit$\end{remarkinner}}

\crefname{remarkinner}{remark}{remarks}
\Crefname{remarkinner}{Remark}{Remarks}
\crefname{claim}{claim}{claims}
\Crefname{claim}{Claim}{Claims}

\def\1{\bm{1}}

\def\vzero{{\bm{0}}}

\def\vlambda{{\bm{\lambda}}}
\def\va{{\bm{a}}}

\def\ve{{\bm{e}}}

\def\vg{{\bm{g}}}

\def\vp{{\bm{p}}}
\def\vq{{\bm{q}}}

\def\vu{{\bm{u}}}
\def\vuh{\widehat{\bm{u}}}
\def\vv{{\bm{v}}}
\def\vw{{\bm{w}}}
\def\vx{{\bm{x}}}

\def\vy{{\bm{y}}}
\def\vz{{\bm{z}}}

\def\mA{{\bm{A}}}
\def\mB{{\bm{B}}}

\def\mI{{\bm{I}}}

\def\mJ{{\bm{J}}}

\def\mP{{\bm{P}}}
\def\mQ{{\bm{Q}}}

\newcommand\norm[1]{\|{#1}\|}

\def\sR{{\mathbb{R}}}
\def\sS{{\mathbb{S}}}

\def\sZ{{\mathbb{Z}}}

\newcommand{\E}{\mathbb{E}}

\newcommand{\R}{\mathbb{R}}

\DeclareMathOperator*{\argmax}{arg\,max}

\DeclareMathOperator{\sign}{sign}

\usepackage[colorinlistoftodos]{todonotes}

\usepackage{booktabs,tabularx,array}
\usepackage{tikz}
\usetikzlibrary{arrows.meta,calc,patterns}
\usepackage[most]{tcolorbox}
\usepackage{algorithm}
\usepackage[noend]{algpseudocode}

\newcommand{\diff}{\mathrm{d}}

\newcommand{\kl}{\mathrm{KL}}

 \algrenewcommand{\algorithmiccomment}[1]{\unskip\hspace{.5em}\hspace*{\fill}\mbox{\(\triangleright\)\enspace\parbox[t]{.38\linewidth}{\raggedright #1\par}}}
\DeclareMathOperator{\ngrad}{\nabla^{\mathrm{nat}}}
\newcommand{\RRGD}{\mathrm{RRGD}}
\newcommand{\LRRGD}{\mathrm{LRRGD}}
\newcommand{\proj}{\mathrm{proj}}
\newcommand{\wh}{\widehat}
\newcommand{\eqdef}{\coloneqq}

\title{Parameter-Free Riemannian Gradient Methods\\ for Computing Both Extremal Eigenvectors}
\author{Qiushi Lu\\
UW-Madison\\
{\small \texttt{qiushi.lu@wisc.edu}}
\and
Jelena Diakonikolas\\
UW-Madison\\
{\small \texttt{jelena@cs.wisc.edu}}
\and
Puqian Wang\\
UW-Madison\\
{\small \texttt{pwang333@wisc.edu}}
}
\date{}

\begin{document}

\maketitle

\begin{abstract}

 Computing extremal eigenvectors of a real symmetric matrix $\mA \in \sR^{d \times d}$ is a fundamental problem in numerical computation, with applications across optimization, scientific computing, and data science. It amounts to minimizing or maximizing the quadratic form $\vx^\top\mA\vx$ over the unit sphere, a problem that is not geodesically convex or concave outside small neighborhoods of its solutions. While its benign landscape is well documented, a convexity-based explanation of its tractability, and an understanding of gradient methods beyond the small-stepsize regime, have not been established. We propose a family of parameter-free Riemannian gradient descent (RGD) methods with adaptive stepsizes that require no knowledge of the spectrum and recover \emph{both} extremal eigenvectors simultaneously. These stepsizes fall well outside the stable regime in which RGD has previously been analyzed: the iterates do not converge but settle into pendulum-like motion in the span of the extremal eigenvectors, from which both extremal eigenvectors can be recovered using consecutive iterates. We establish local convergence rates and provide evidence that global rates are unattainable for these updates. We then introduce a lifted, lazy variant that \new{combines} two orthogonal vectors on the sphere and recovers a unit vector in each extremal eigenspace to $\ell_2$ error $\varepsilon > 0$ with the same complexity as (two runs of) shifted power iteration, but without knowing the shifts. Our analysis rests on mapping RGD to natural gradient descent \new{under the Fisher metric} on an implicitly defined convex problem over the probability simplex, which provides a new explanation for why eigenvalue problems are tractable on the sphere and may be of broader interest.
\end{abstract}
\thispagestyle{empty}
\newpage 
\thispagestyle{empty}
\tableofcontents
\newpage

\setcounter{page}{1}
\section{Introduction}
\label{sec:intro}

Computing extremal eigenpairs of a symmetric matrix $\mA\in\sR^{d\times d}$ 
is one of the most basic problems in numerical computation~\cite{saad2011numerical,GolubVanLoan2013}, arising in a broad spectrum of applications spanning  principal component analysis~\cite{Hotelling1933a,Jolliffe2002}, spectral clustering~\cite{ShiMalik2000,NgJordanWeiss2001},  spectral initialization for nonconvex estimation~\cite{KeshavanMontanariOh2010,CandesLiSoltanolkotabi2015,ChenChiFanMa2021}, spectral partitioning~\cite{Fiedler1973,SpielmanTeng2007}, PageRank~\cite{PageBrinMotwaniWinograd1999}, and the computation of ground states in physics (corresponding to the smallest eigenvalue of a Hamiltonian)~\cite{Davidson1975,SaadChelikowskyShontz2010}, among many others. Within optimization, eigenvector computation is a basic primitive. For example, it arises in negative-curvature direction computation for escaping saddle points~\cite{AgarwalAllenZhuBullinsHazanMa2017,CarmonDuchiHinderSidford2018} and in the implementation of the linear minimization oracle of Frank--Wolfe methods over the spectrahedron~\cite{Hazan2008,Jaggi2013}. In deep learning, the top Hessian eigenvalue (``sharpness'') is a central diagnostic of training dynamics~\cite{GhorbaniKrishnanXiao2019,cohen2021gradient}, while spectral normalization estimates a leading singular value at every iteration~\cite{MiyatoKataokaKoyamaYoshida2018}. Many of these applications need both ends of the spectrum. For example, the largest Hessian eigenvalue of a function determines the ``safe'' stepsize for gradient descent updates, while the smallest eigenvalue carries information about its local landscape (e.g., strictly positive eigenvalue indicates that the function is locally convex, while strictly negative eigenvalue can trigger negative curvature exploration \cite{royer2020newton}).  

As an optimization problem, extremal eigenvector computation represents either minimization or maximization---depending on which extremal eigenspace we are interested in---of the quadratic form $\vx^\top\mA\vx$ over the Euclidean sphere $\sS^{d-1} := \{\vx \in \sR^d: \norm{\vx}_2 = 1\}$. As such, it represents perhaps one of the simplest nonconvex optimization problems, where nonconvexity appears both in the objective\footnote{Outside the neighborhoods of solutions, the quadratic form $\vx^\top\mA\vx$ is not geodesically convex, which is the typical notion of convexity considered on smooth manifolds, including subsets of the sphere.} and in the feasible set, yet very basic algorithms like the classical power iteration have been known to converge to optima. While various characterizations of benign nonconvexity of $\vx^\top\mA\vx$ exist (see \Cref{subsec:related} for an overview), there is no clear parallel to problems and algorithms in standard Euclidean settings. In particular, the minimization of quadratics using gradient descent is a textbook problem from which optimization theory and algorithms have been built in different directions. The reason is that it is the simplest example to consider that nevertheless captures fundamental properties of more general problems and algorithms, serving as a precursor to further development. For example, steepest descent stepsizes for gradient descent are expressible in closed form for quadratics and have motivated other stepsize choices (see, e.g., \cite{van2012chaotic}); fractal stepsizes for gradient descent on quadratics \cite{lebedev1971ordering,lebedev1973solution,agarwal2021acceleration} were the precursor to the recent silver stepsizes for more general smooth (strongly) convex objectives \cite{altschuler2025acceleration}; and heavy ball method \cite{polyak1964some}, which added momentum to gradient descent updates for quadratic objectives, was the precursor to Nesterov acceleration \cite{nesterov1983method}. Yet, the same type of theory is missing from the literature on Riemannian gradient descent (RGD) for eigenvector problems. In this work, we set out to build such a theory through a deep dive into convergence of RGD applied to minimizing $\vx^\top\mA \vx,$  for a broad family of stepsizes.

\subsection{Problem Setup and Main Results}

Let $\lambda_1 > \lambda_2 > \dots > \lambda_n$ ($n \leq d$) denote the distinct eigenvalues of $\mA$, and let $\mP_i$ denote the orthogonal projection onto the eigenspace corresponding to $\lambda_i$, $i \in\{1, \dots, n\}$.  
For notational convenience, we rescale the quadratic form $\vx^\top\mA\vx$ by a half, so that its gradient is simply $\mA \vx.$ The Riemannian gradient is then the component of the gradient orthogonal to $\vx,$ given by $\vg(\vx) = \mA \vx - (\vx^\top \mA\vx)\vx.$ 
Given parameters $\alpha \in [0, 1]$ and $c > 0,$ we consider RGD updates for a family of stepsizes $\eta_k = c\norm{\vg(\vx_k)}^{-\alpha},$ where $\norm{\cdot}$ is the Euclidean ($\ell_2$) norm. In parallel to the literature on gradient descent \cite{wilson2019accelerating}, we refer to the resulting version of RGD as \emph{rescaled Riemannian gradient descent} (RRGD). Starting with $\vx_0 \in \sS^{d-1},$ its updates are given by 
\begin{equation}\label{eq:rrgd}
 \vx_{k+1}
 =\frac{\vx_k-\eta_k\vg(\vx_k)}{\norm{\vx_k-\eta_k\vg(\vx_k)}},
 \qquad
 \eta_k=c\norm{\vg(\vx_k)}^{-\alpha}.
 \tag{$\RRGD_{\alpha,c}$}
\end{equation}
When $\alpha >0,$ the stepsize is adaptive. 
When $\alpha = 0,$ $\RRGD_{\alpha,c}$ update is a constant-stepsize update, with stepsize equal to $c$. In this case, we focus on ``unstable'' stepsizes $c > \frac{2}{\lambda_1 - \lambda_n}$, for which\new{, to our knowledge, RGD has not been analyzed before}, and, for completeness, include the convergence analysis for the ``stable'' stepsizes \new{$c\le \frac{2}{\lambda_1 - \lambda_n}$} in \Cref{app:stable}. Here, the algorithmic behavior for large stepsizes $c > \frac{2}{\lambda_1 - \lambda_n}$ can be likened to the \emph{edge of stability} phenomena\new{~\cite{cohen2021gradient}}, previously studied in the context of gradient descent on unconstrained convex logistic loss (and closely related generalizations)\new{ \cite{wu2023implicit,wu2024large}}, where gradient descent can converge beyond the stable ${2}/{L}$ stepsize threshold and where $L$ is the Lipschitz constant of the gradient.   

We also consider the limiting update as $c \to \infty$, which is independent of $\alpha:$
\begin{equation}\label{eq:rrgd-infinity}
  \vx_{k+1}=-\frac{\vg(\vx_k)}{\norm{\vg(\vx_k)}}.
 \tag{$\RRGD_\infty$}
\end{equation}
The latter update is equivalent to Frank--Wolfe applied to the Rayleigh quotient on the unit ball; see \Cref{rem:frank-wolfe}. 

\begin{figure}[t]
  \centering
  \hspace*{-1.8em}\includegraphics[width=\pendulumwidth]
  {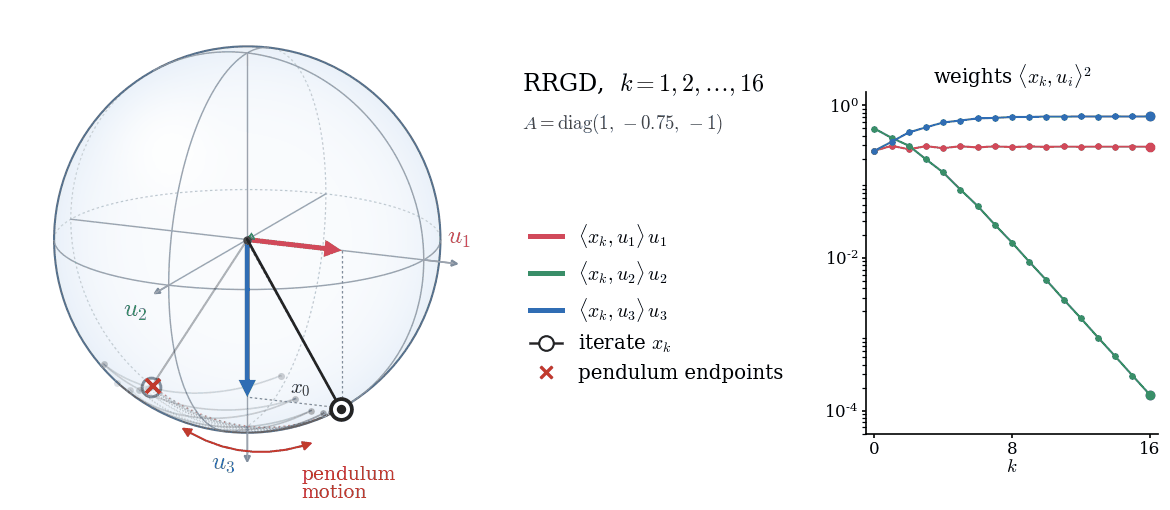}
  \caption{Pendulum motion of $\mathrm{RRGD}_{\alpha,c}$ with $\alpha=1/2$ on
  $\mA=\mathrm{diag}(1,-0.75,-1)$, started from $\vx_0\propto(0.5,0.7,0.5)$ with
  $c=2\|\vg(\vx_0)\|^{\alpha-1}$. The  depicted ball is the unit sphere in the eigenbasis
  $\vu_1,\vu_2,\vu_3$; the colored arrows are the projections $\langle \vx_k,\vu_i\rangle \vu_i$ and the gray dots are the iterates
  $\vx_0,\dots,\vx_{16}$ of $\RRGD_{\alpha, c}$ (consecutive iterates are joined by great-circle arcs).
  The component along the middle eigenvector $\vu_2$ decays geometrically
  (inset), and the iterates swing between the two pendulum endpoints
  $(\pm\sqrt{p_1^\star},0,\sqrt{p_3^\star})$ (red crosses).
  An animation illustrating the pendulum motion is available in the ancillary files accompanying this paper on arXiv. }\label{fig:pendulum-animation}
\end{figure}

We now overview our main technical contributions.  

\paragraph{Pendulum motion of RRGD.} The considered RRGD updates do not converge in a traditional sense. Instead, in the limit as $k \to \infty$, the algorithm reaches an oscillatory behavior, swinging like a pendulum between two points in the space spanned by the extremal eigenvectors, neither of which is an eigenvector of $\mA$. This behavior is illustrated in \Cref{fig:pendulum-animation}, for a simple diagonal matrix in $\sR^{3 \times 3}$. The observed pendulum motion corresponds to the iterates converging to subsequent updates of the form  
\begin{equation}\label{eq:pendulum-motion}
 \vx_k=\mP_1\vx_k+\mP_n\vx_k,
 \qquad
 \vx_{k+1}=-\mP_1\vx_k+\mP_n\vx_k.
\end{equation}
If such a behavior is exhibited by the neighboring  iterates, then it is immediate that $\vx_k + \vx_{k+1}$ is in the eigenspace of $\lambda_n$, while $\vx_k - \vx_{k+1}$ is in the eigenspace of $\lambda_1.$ Thus, simple unit-norm rescaling of $\vx_k + \vx_{k+1}$, $\vx_k - \vx_{k+1}$ gives eigenvectors from the two extremal eigenspaces. 

To provide a framework for the analysis of such oscillatory behavior, we view iterates $\vx_k$ of RRGD in their natural basis, defined by the orthogonal eigenspaces of $\mA$. In particular, we consider projections of $\vx_k$ onto the subspaces corresponding to the distinct eigenvalues, $\mP_i \vx_k$, and let $p_i(\vx) := \norm{\mP_i \vx}^2$ be the squared projection lengths, to which we refer as the \emph{weights}. The weight vector $\vp(\vx) := (p_1, \dots, p_n)^\top$ is then supported on the probability simplex of size $n.$ Letting $\vp_k = \vp(\vx_k),$ if $\vx_k$ converges to the pendulum motion in \eqref{eq:pendulum-motion}, then $\vp_k$ converges to a $\vp^\star$ on the simplex supported only on the first and the last coordinate, with values \new{$p_1^\star = \lim_{k\to\infty}\norm{\mP_1 \vx_k}^2$ and $p_n^\star = \lim_{k\to\infty}\norm{\mP_n \vx_k}^2$}. Thus, convergence of $\vx_k$ to the pendulum motion in \eqref{eq:pendulum-motion} maps to point convergence of the weight vectors $\vp_k.$ Our analysis thus characterizes the pendulum motion convergence (and the resulting convergence of $\vx_k + \vx_{k+1}$, $\vx_k - \vx_{k+1}$ to extremal eigenvectors) by analyzing the convergence of the weight vectors $\vp_k.$ Note that these vectors cannot be explicitly updated or even evaluated, as $\mP_i$ are not known a priori (in fact, knowing them would mean knowing the full eigendecomposition of $\mA$, which is much stronger than our problem asks for).

\paragraph{RRGD as natural gradient descent on an implicitly defined convex problem.} Using the definition of $\vp_k$ via $p_i(\vx_k) := \norm{\mP_i \vx_k}^2$, $i \in \{1, \dots, n\}$, we can map the RRGD update on $\vx_k$ to a corresponding update on $\vp_k.$ Then, if $\vp_k \to \vp^\star$ as $k \to \infty$ for some $\vp^\star$ on the probability simplex, $\vp^\star$ \new{is a fixed point} of the map defined by the updates $\vp_k \mapsto \vp_{k+1}$. This motivates our search for \new{a function $E(\vp)$ whose minimizer over the simplex is this fixed point $\vp^\star$}. In particular, using standard Karush--Kuhn--Tucker (KKT) conditions on the probability simplex, we reverse-engineer such a function that is furthermore convex. The obtained function $E(\vp)$ has an intuitive interpretation: if we view $\vp$ as a probability vector, assigning probabilities to $\mA$'s eigenvalues $\lambda_1, \dots, \lambda_n,$ then the constructed function can be seen as the difference between functions of the mean $\E_{\vp}[\lambda] = \sum_{i=1}^n \lambda_i p_i$ and of the variance $\sum_{i=1}^n p_i(\lambda_i - \E_{\vp}[\lambda])^2$. In that sense, $E(\vp)$ can be interpreted as favoring high-variance, low-mean solutions, which is consistent with spreading the mass between the lowest ($\lambda_n$) and the highest ($\lambda_1$) eigenvalues. We further show that the update $\vp_k \mapsto \vp_{k+1}$ corresponds to a natural gradient descent update---steepest descent update for the local \new{Fisher} metric on the probability simplex; see \Cref{subsec:natural-gradient}---over the constructed potential function $E(\vp).$ Moreover, this function is minimized at the sparse vector $\vp^\star$ corresponding to the pendulum motion in \eqref{eq:pendulum-motion}. 

\paragraph{Local convergence of RRGD.} Even though the potential function $E(\vp)$ is convex and the update $\vp_k \mapsto \vp_{k+1}$ is the natural gradient descent update on it, obtaining even a local convergence guarantee is not immediate from this observation. In particular, unlike for entropic mirror descent (a close relative of natural gradient descent, equivalent to it in the continuous-time limit), there is no widely-established theory for (discrete-update) natural gradient descent to which $\vp_k \mapsto \vp_{k+1}$ corresponds. Additionally, even if the update were the mirror descent update in place of natural gradient descent, it is still not  immediately clear that $E(\vp)$ would satisfy the properties (e.g., relative smoothness and relative strong convexity with respect to the negative entropy; see \cite{lu2018relatively,bauschke2017descent}) that would make RRGD linearly converging. 

Instead, we analyze the (local) convergence of RRGD in two steps, for almost the entire family of considered parameters, $\alpha \in [0, 1)$ and $c \in (0, \infty)$\new{, with $c > \frac{2}{\lambda_1 - \lambda_n}$ when $\alpha = 0$} (i.e., excluding $\alpha = 1$ and $c = \infty$; see below). We first show that the update on $\vp_k$ is a descent update for $E(\vp)$, reducing its value \new{by at least a multiple of} $\sum_{i=1}^n \frac{(p_{i, k+1} - p_{i, k})^2}{p_{i, k}},$ which is \new{the analogue of} the sufficient descent property of gradient descent, but in this case with respect to the local \new{Fisher} metric. \new{Using this property, we show that RRGD converges \emph{asymptotically} whenever $p_{1,k}$ and $p_{n,k}$ stay positive (\Cref{prop:rrgd-global}), which holds almost surely from a uniformly random start when $\alpha = 0$ (\Cref{prop:random-start}). However,} we cannot establish an end-to-end convergence guarantee in terms of $\norm{\vp_k - \vp^\star},$ which in turn maps to the $\ell_2$ distance between normalized values of $\vx_k + \vx_{k+1}$, $\vx_k - \vx_{k+1}$ and target eigenspaces. We prove that in a local region around $\vp^\star$\new{, where $E(\vp)-E(\vp^\star)$ is below a positive threshold,} \new{a Polyak--{\L}ojasiewicz (P\L) inequality holds for $E(\vp)$ in the Fisher metric}. We note here that while such a property was previously known for the quadratic form on the sphere\new{~\cite{zhang2016riemannian} and under the standard Euclidean norm}, those results do not transfer to the minimization problem for $E(\vp),$ not only because of the different norm, but, more importantly, because the two problems have distinct minimizers ($E(\vp)$ is \emph{not} minimized by the weights $\vp(\vu_n)$ of the bottom eigenvector $\vu_n$, which minimizes the quadratic form $\vx^\top\mA\vx$; see \Cref{sec:convex}). Using, in addition, the aforementioned descent property and establishing a lower bound on the stepsizes of the weight updates $\vp_k \mapsto \vp_{k+1}$ in a local region where $E(\vp_k)$ is suitably small, we then argue that $\vp_k$ converges locally linearly to $\vp^\star$ (\Cref{thm:LocalRRGD}). 

Finally, we provide examples that illustrate why getting an end-to-end linear convergence guarantee may be out of reach for the considered updates. Briefly, it is possible for the descent $\sum_{i=1}^n \frac{(p_{i, k+1} - p_{i, k})^2}{p_{i, k}}$ to be positive but arbitrarily close to zero while $\vp_k$ is still far from $\vp^\star,$ leading to arbitrarily slow progress in reducing $E(\vp).$ \new{Even when} the algorithm trajectory eventually escapes such regions, it appears challenging to either bound the number of iterations until the iterates exit the ``slow convergence region'' or guarantee that uniformly random initialization can fix this issue by itself.
See \new{\Cref{subsubsec:obstruction-global,subsec:obstruction-ultra-unstable}} for a more formal discussion of the associated challenges, including examples for which even the local convergence can fail for $\alpha = 1$ or $c = \infty.$

\paragraph{Lazy RRGD and global convergence.} Although we only prove local linear convergence of RRGD, the insights we obtain about the mechanisms that can cause slow convergence motivate updates that resolve slow descent on $E(\vp).$ In particular, we observe that lazily updating $\vp_k$---namely, taking the average of the current state and the RRGD mapping---fixes the slow convergence and leads to an end-to-end linear convergence guarantee. Unfortunately, it is unclear how to implement such an update, because, as noted before, $\vp_k$ update is \emph{implicit}, arising from the updates to $\vx_k$ on the sphere. Additionally, it is unclear which modification to the update for $\vx_k$ would map to the needed averaging in the space of $\vp_k$'s. Instead of searching for such a direct modification, we make the following observation: if $\vx, \vy \in \sS^{d-1}$ \new{satisfy $\mP_i\vx\perp\mP_i\vy$ for every $i$}, then $\norm{\mP_i(\vx + \vy)}^2 = \norm{\mP_i(\vx)}^2 + \norm{\mP_i(\vy)}^2 = p_i(\vx) + p_i(\vy).$ Moreover, a simple rescaling by $1/\sqrt{2}$ ensures that the update $\frac{\vx + \vy}{\sqrt{2}}$ remains on the sphere. In that case, $\norm{\mP_i(\vx + \vy)/\sqrt{2}}^2 = \frac{p_i(\vx)}{2} + \frac{p_i(\vy)}{2}$, so we get the desired averaging. We use this insight to develop lazy RRGD (LRRGD). \new{The vanilla RRGD step $\vy$ from $\vx$ does not in general satisfy this condition, since $\mP_i\vy$ is a multiple of $\mP_i\vx$. LRRGD therefore lifts the iterates to the unit sphere on $\sR^{2d}$ (two copies of $\sR^d$, with $\mA$ acting on each), which doubles the dimension of every eigenspace. This leaves room to rotate the RRGD step by 90 degrees within each eigenspace, which a fixed linear map can do without knowing the eigenspaces; the rotated step then satisfies this condition, and LRRGD averages each iterate with it.} We then formally argue that this sidesteps the ``slow region'' issue of RRGD, and we analyze end-to-end convergence of this iteration. In particular, with probability at least $1 - \delta$ ($\delta \in (0, 1)$) with respect to uniformly random initialization on the sphere, our algorithm outputs vectors $\vuh_1, \vuh_n$ with $\ell_2$ error at most $\varepsilon > 0$ ($\norm{\vuh_1 - \mP_1 \vuh_1} \leq \varepsilon$ and $\norm{\vuh_n - \mP_n \vuh_n} \leq \varepsilon$) using at most
\begin{equation}\label{eq:iteration-complexity+kappa}
    K = O\Big(\kappa \log\Big(\frac{d}{\delta \varepsilon}\Big)\Big), \qquad \kappa = \frac{\lambda_1 - \lambda_n}{\min\{\lambda_1 - \lambda_2,\,  \lambda_{n-1} - \lambda_n\}},
\end{equation}
iterations, each requiring $O(\nnz(\mA))$ arithmetic operations, where $\nnz(\mA)$ is the number of nonzeros in $\mA$. This matches the complexity of two runs of shifted power iteration, one for each end. \new{However,  shifted power iterations} require bounds on $\lambda_1$ and $\lambda_n$ (\Cref{tab:same-problem}) \new{while LRRGD does not}.
\new{The main convergence result for LRRGD is summarized in \Cref{thm:globalLRRGD}.}

To bound the number of iterations, we track the Kullback--Leibler (KL) divergence $\mathrm{KL}(\vp^\star\|\vp_k)$, a standard tool in the analysis of entropic mirror descent: we show that each step of LRRGD decreases $\mathrm{KL}(\vp^\star\|\vp_k)$ by at least a constant multiple of $E(\vp_k)-E(\vp^\star)$ (\Cref{prop:kl-descent}). Unlike the decrease of $E$ along RRGD, this decrease does not become small when $E(\vp_k)$ is far from $E(\vp^\star)$: outside a local region where the method converges linearly, the decrease is by at least a fixed amount. Since KL starts at $\mathrm{KL}(\vp^\star\|\vp_0)=p_1^\star\log(p_1^\star/p_1(\vx_0))+p_n^\star\log(p_n^\star/p_n(\vx_0))$ and cannot become negative, the weights $\vp_k$ enter the local linear convergence region within at most a multiple of $\mathrm{KL}(\vp^\star\|\vp_0)$ iterations. In the \new {convergence} bound stated in \Cref{thm:lrrgd-global} \new{(to which \Cref{thm:globalLRRGD} is a direct corollary)}, the initial weights appear only in $\mathrm{KL}(\vp^\star\|\vp_0)$, so the \new{convergence rate} depends on $p_1(\vx_0)$ and $p_n(\vx_0)$ only logarithmically, and the random start only serves to keep them from being too small.

\paragraph{AI Methodology.} All of the provided ideas and technical results originated from authors' own (human) work and are the intellectual ownership of the authors. In the process of writing the paper, OpenAI GPT models were used to test ideas, audit the proofs, and draft small sections of the paper, which were then edited by the authors. Both OpenAI GPT models and Anthropic Claude models were used as aids in the literature search, supplementing the manual search by the authors, and for drafting an initial version of related work that was then heavily edited by the authors. Claude was further used for generating the animation in \Cref{fig:pendulum-animation}, based on a detailed prompt supplied by the authors. The animation was then manually edited by the authors to align its appearance with the authors' preferences. 

\subsection{Related work}\label{subsec:related}

There is a long line of related research within optimization and numerical analysis. We review only those works that are most closely related to ours, placing our contributions in the context of related work.

\paragraph{Methods for the same problem.}
Recall that our goal is to compute unit vectors $\widehat\vu_1,\widehat\vu_n$ with
\(\norm{(\mI-\mP_1)\widehat\vu_1}\le\varepsilon\) and 
\(\norm{(\mI-\mP_n)\widehat\vu_n}\le\varepsilon\) 
with probability at least
$1-\delta$ ($\delta \in (0, 1)$) using matrix-vector products with $\mA$. Table~\ref{tab:same-problem} compares methods under this common accuracy criterion, with \(\kappa\) defined in \eqref{eq:iteration-complexity+kappa}. Shifted power iteration \cite{parlett1998symmetric} and
RGD with suitably small constant stepsizes \cite{ding2020tight,xu2021tight} attain \(O(\kappa\log(d/(\delta\varepsilon)))\) matrix-vector products using separate iterations for the two spectral extremes. Their shifts or stepsizes require spectral bounds, which can be estimated with \(O(\log(d/\delta))\) additional products, by estimating
$\norm{\mA-\rho\mI}$ for the Rayleigh quotient $\rho$ of any unit
vector~\cite{dixon1983estimating}. Steepest descent with exact line search requires no spectral bounds and attains the same order for separate minimization and maximization of the Rayleigh quotient \cite{neymeyr2011gradient}. The Lanczos method~\cite{lanczos1950iteration,cullum1978simultaneous,saad1980rates,kuczynski1994probabilistic}
obtains both ends from one Krylov space using 
$O(\min\{d,\, \sqrt\kappa\log(d\kappa/(\delta\varepsilon))\})$ matrix-vector products in the exact arithmetic, which follows
from~\cite[Theorem~1.8]{tropp2022randomized} applied to the largest and the smallest Ritz values. This square-root dependence is in general optimal for algorithms that access $\mA$ through matrix-vector products~\cite{simchowitz2018tight,musco2015randomized}. 
However, recovering the Ritz vectors in \cite{tropp2022randomized} requires retaining the Krylov basis or regenerating it in a second pass. In comparison, LRRGD attains the unaccelerated \(O(\kappa\log(d/(\delta\varepsilon)))\) order using two matrix-vector products per step, \(O(d)\) auxiliary storage, and no spectral estimates or line searches for its updates. Its convergence guarantee complements the structural interpretation of RGD developed in this paper. 

\begin{table}[t]
\centering
\small
\begin{tabularx}{\textwidth}{@{}>{\raggedright\arraybackslash}X>{\raggedright\arraybackslash}p{0.27\textwidth}cl@{}}
\toprule
Method & Spectral information & Runs & Matrix-vector products with $\mA$\\
\midrule
Power iteration on $s\mI-\mA$, $\mA-s'\mI$~\cite{parlett1998symmetric}
 & shifts\textsuperscript{\dag} $s\ge\lambda_1$, $s'\le\lambda_n$
 & 2 & $O(\kappa\log(d/(\delta\varepsilon)))$\\
RGD, stepsize $1/U$~\cite{xu2021tight}
 & $U\ge\lambda_1-\lambda_n$\textsuperscript{\ddag}
 & 2 & $O(\kappa\log(d/(\delta\varepsilon)))$\\
Steepest descent~\cite{neymeyr2011gradient}
 & none, but uses a line search & 2 & $O(\kappa\log(d/(\delta\varepsilon)))$\\
Lanczos~\cite{tropp2022randomized}
 & none & 1 & $O(\min\{d, \, \sqrt\kappa\log(d\kappa/(\delta\varepsilon))\})$\\
LRRGD (\Cref{thm:globalLRRGD})
 & none & 1 & $O(\kappa\log(d/(\delta\varepsilon)))$\\
\bottomrule
\end{tabularx}
\caption{Matrix-vector products with $\mA$ needed to compute $\widehat\vu_1$ and
$\widehat\vu_n$ to accuracy $\varepsilon$ with probability $1-\delta$ ($\delta \in (0, 1)$), where $\kappa = \frac{\lambda_1 - \lambda_n}{\min\{\lambda_1 - \lambda_2,\, \lambda_{n-1} - \lambda_n\}}$. 
\textsuperscript{\dag}Requires $s-\lambda_1, \lambda_n - s' = O(\lambda_1-\lambda_n$), \textsuperscript{\ddag}requires $U = \Theta(\lambda_1 - \lambda_n)$; both are 
obtainable with $O(\log(d/\delta))$ more matrix-vector
products using the results in \cite{dixon1983estimating}. }
\label{tab:same-problem}
\end{table}

\paragraph{Steepest descent for quadratics.}
A precursor to our results is the classical analysis of steepest descent for positive definite quadratics. Under exact line search, \new{its normalized gradients} satisfy the update \(\RRGD_{\infty}\). Akaike \cite{akaike1959}, resolving a conjecture of Forsythe and Motzkin \cite{forsythe1951asymptotic}, analyzed the associated probability distribution over the eigenvalues and proved asymptotic alternation between two distributions supported on the spectral extremes. These distributions generally differ, so concentration on the extremal subspace alone does not ensure that the sums and differences of consecutive iterates recover the individual extremal eigenspaces as in our work. Richt\'arik  \cite{richtarik2011extreme} used related dynamics in a method for simultaneous sparse extremal eigenvector approximation. Haycroft et al.\ \cite{haycroft2009studying} developed a broader connection between normalized gradient iterations and optimal-design criteria, and established asymptotic convergence for particular stepsizes. 
However, \new{among the methods in our rescaled Riemannian gradient descent algorithm family,} these works mainly focused on one special case ($\RRGD_\infty$), and do \new{not} provide non-asymptotic recovery rates for the extremal eigenvectors.

\paragraph{Natural gradient descent and optimal design.}
The implicit weight updates of RRGD and LRRGD are natural gradient
steps~\cite{amari1998natural} on the simplex, as we will show in \Cref{sec:convex} and \Cref{sec:lazyRRGD}. 
Natural gradient descent is often viewed as the 
first order approximation of  entropic mirror descent~\cite{kivinen1997exponentiated,gunasekar2021mirrorless}. 
For the special case $c=\infty$, a similar type of natural gradient descent algorithm corresponding to the implicit weight updates of $\LRRGD_{\infty}$ appears in the literature of optimal design~\cite{silvey1978optimal,pukelsheim2006optimal}.
In particular, the implicit
natural gradient descent update $\vp_k \mapsto \vp_{k+1}$ of $\LRRGD_{\infty}$ \new{coincides with} the classical multiplicative algorithm for $D$-optimal design~\cite{silvey1978optimal,pukelsheim2006optimal} with design vectors $\va_i=(1,\lambda_i)^\top$, for which a direct computation gives a value of \new{$\det(\sum_ip_i\va_i\va_i^\top)$} equal to the variance $\sum_{i=1}^n p_i(\lambda_i - \E_{\vp}[\lambda])^2$.
\new{For general $D$-optimal design, existing global analyses of this algorithm only obtain a sublinear rate for the objective gap~\cite{zhao2026gmg,chu2026multiplicative}.}
However, the natural gradient descent algorithm for optimal design is in a completely different setting: in optimal design the \new{design vectors} are given, and the task is to assign \new{weights to them}; while in our setting, the eigenvectors are unknown and are the objects we want to recover.
Furthermore, in this work, natural gradient descent is implemented implicitly through our design of the rescaled Riemannian gradient descent on the {sphere} as well as the special choice of the hidden convex potential (see \Cref{sec:convex} for details).
Therefore, the results from optimal design do not apply to \new{the iterates on the sphere or to the recovery of the extremal eigenvectors}.
Additionally, our work not only studied the special case $\LRRGD_{\infty}$, but also the general class of $\RRGD_{\alpha,c}$ and $\LRRGD_{\alpha,c}$, providing \new{linear} non-asymptotic convergence guarantees (local and global, respectively) for extremal eigenvector recovery.

\paragraph{Large stepsizes and the edge of stability.}
On the sphere, the smoothness (gradient Lipschitz) constant of $\frac12\vx^\top\mA\vx$ at every bottom
eigenvector is $\lambda_1-\lambda_n$, so RGD with constant stepsize $\eta$
is stable (converges to the eigenspace corresponding to the smallest eigenvalue) only if $\eta\le2/(\lambda_1-\lambda_n)$
(\Cref{thm:stable,thm:critical-rgd}). Motivated by the edge-of-stability phenomenon
in neural network training~\cite{cohen2021gradient}, recent work shows
convergence to period-two orbits in simple unconstrained machine learning problems for stepsizes above the
stability
threshold~\cite{arora2022understanding,chen2023beyond,macdonald2025convergence}.
It also explains how such dynamics reduce
the local smoothness constant \cite{arora2022understanding,damian2023self}, and shows that
large stepsizes can accelerate gradient
descent~\cite{wu2024large,grimmer2024provably,altschuler2025acceleration}.
The pendulum motion is a period-two orbit of this kind. Unlike
in~\cite{chen2023beyond,macdonald2025convergence}, our local rate holds for
every stepsize above the threshold, not only near it. Moreover, all bottom eigenvectors have the same local  smoothness constant, so the dynamics do not select among minimizers of differing local smoothness. The oscillation instead provides information about both spectral extremes, which can be extracted from consecutive iterates.

\paragraph{Other related work.}
The Rayleigh quotient is a standard example in Riemannian
optimization~\cite{edelman1998geometry,absil2008optimization,boumal2023introduction}.
Its landscape is benign: it satisfies a P{\L} inequality near its
minimizers~\cite{zhang2016riemannian}, its other critical points are strict
saddles~\cite{lee2019first}, and it is weakly-strongly convex and satisfies
Riemannian gradient
alignment~\cite{alimisis2024geodesic,wang2026efficient}. Other
gradient-type, accelerated, preconditioned, parameter-free, and
distributed methods compute eigenvectors at one end of the spectrum, often
from a start close to the target or for positive semidefinite
$\mA$~\cite{mahony1996gradient,alimisis2021distributed,alimisis2024gradient,alimisis2024nesterov,shao2025riemannian,shao2025epic,liu2026splitmerge,jedra2025ksvd}.
Shift-and-invert methods~\cite{garber2016faster,xu2021riemannian} improve
the dependence on the eigengap at the cost of a shift and a linear solve
in each step. Stochastic and streaming methods are studied
in~\cite{oja1982simplified,hardt2014noisy,shamir2015stochastic}.

\subsection{Organization of the Paper}

The rest of the paper is organized as follows. \Cref{sec:prelim} introduces the necessary notation and reviews the natural gradient on the probability simplex. \new{\Cref{sec:problem} formally introduces RRGD and LRRGD, defines the pendulum motion and the two outputs computed from consecutive iterates, and states our main results (\Cref{thm:LocalRRGD,thm:globalLRRGD}).} \Cref{sec:convex} maps RRGD to an implicit update of the weights on the probability simplex and shows that this update is natural gradient descent on a convex potential minimized at the weights of the pendulum motion (\Cref{prop:potential-minimum} and \Cref{prop:ng-update}). \new{\Cref{sec:local-rrgd} proves local linear convergence of RRGD (\Cref{thm:LocalRRGD}) and discusses its limitations, which motivate LRRGD. \Cref{sec:lazyRRGD} shows that the implicit update of LRRGD is natural gradient descent on the same potential with half the stepsize (\Cref{prop:rotation-weights}) and proves the end-to-end guarantees of LRRGD (\Cref{thm:globalLRRGD}). \Cref{app:stable} analyzes RGD with stable constant stepsizes, while \Cref{app:rrgd-asymptotic} proves the asymptotic convergence results for RRGD in \Cref{subsubsec:obstruction-global}.}

\section{Preliminaries}
\label{sec:prelim}

This section introduces the basic notation and reviews the natural gradient on the
probability simplex. We need the latter because \Cref{sec:convex}
maps RRGD to an implicit update on the probability simplex and shows that this implicit update is
natural gradient descent applied to a convex function.

\subsection{Basic notation}
\label{subsec:notation}
\new{For $n \in \sZ_+$, we denote $[n] \eqdef \{1, \ldots, n\}$.}
We write vectors in bold lowercase and matrices in bold uppercase; \new{for a vector $\vx\in\R^d$, we use $x_i$ and $[\vx]_i$ to denote the $i^{\mathrm{th}}$ coordinate of $\vx$, $i\in[d]$.}
$\norm{\cdot}$ is the Euclidean ($\ell_2$) norm and $\mI$ is the identity matrix.
We denote the Euclidean unit sphere in $\sR^d$ by $\sS^{d-1} := \{\vx \in \sR^d: \norm{\vx} = 1\}$, and use $\proj_{\sS^{d-1}}$ to denote the projection operator to $\sS^{d-1}$, i.e., for any non-zero vector $\vv\in\R^d$, $\proj_{\sS^{d-1}}(\vv) = \vv/\|\vv\|$.
Throughout, $\mA\in\R^{d\times d}$ is a real symmetric matrix. Let
$\lambda_1>\cdots>\lambda_n$ be its distinct eigenvalues, where
$2\le n\le d$, and write $\vlambda=(\lambda_1,\ldots,\lambda_n)$. We call
$\lambda_1$ the \emph{top eigenvalue} and $\lambda_n$ the \emph{bottom
eigenvalue} of $\mA$, and we call their corresponding eigenvectors and eigenspaces the
top and bottom eigenvectors and eigenspaces.
For each $i$, let $\mP_i$ be the orthogonal projector onto the
eigenspace for $\lambda_i$. If $\lambda_i$ has multiplicity one, then
$\mP_i=\vu_i\vu_i^\top$, where $\vu_i$ is a unit eigenvector for
$\lambda_i$. Otherwise, $\mP_i$ is the sum of the matrices
$\vu\vu^\top$ over the vectors $\vu$ of an orthonormal basis of the
eigenspace. Since $\mA$ is symmetric, its eigenspaces are mutually
orthogonal and span $\R^d$, so $\sum_{i=1}^n\mP_i=\mI$, $\mA=\sum_{i=1}^n\lambda_i\mP_i $.

The probability simplex in $\R^n$ is
\[
 \Delta_n=\Bigl\{\vp\in\R^n:p_i\ge0\text{ for all }i,\ \sum_{i=1}^np_i=1\Bigr\},
\]
and its vertices are the standard basis vectors $\ve_1,\ldots,\ve_n$ of
$\R^n$. Its relative interior $\relint(\Delta_n)$ is the set of
$\vp\in\Delta_n$ with $p_i>0$ for every $i$.
We use $\Delta_n^{(i,j)}$ to denote the edge of the simplex between two vertices $\ve_i,\ve_j$, i.e., $\Delta_n^{(i,j)} = \{\vp = p_i\ve_i + p_j\ve_j: p_i,p_j\in[0,1], p_i + p_j = 1 \}$. 
For any vector $\vx\in\sS^{d-1}$, we use $\vp(\vx)$ to denote the \new{mapping} of $\vx$ to the simplex $\Delta_n$ via: 
$$\vp(\vx)\eqdef (p_1(\vx),\dots,p_n(\vx)),\; p_i(\vx) = \|\mP_i\vx\|^2.$$
When $\vx_k$ is the algorithm iterate on the sphere, we will use $\vp_k = \vp(\vx_k)$ for simplicity when  the context is clear.
For some fixed real vector $\vlambda = (\lambda_1,\dots,\lambda_n)$ and any $\vp$ in the simplex $\Delta_n$, we can define a random variable: $X = \lambda_i$ with probability $p_i$, $i\in[n]$. We denote the mean and variance of this random variable $X$ by $\mu(\vp) = \sum_{i=1}^n \lambda_i p_i = \vlambda^\top\vp$ and $\sigma(\vp)^2 = \sum_{i=1}^n p_i(\lambda_i - \mu(\vp))^2$.
For $\vp,\vq\in\Delta_n$, the
Kullback--Leibler (KL) divergence 
is
\[
 \mathrm{KL}(\vq\|\vp)=\sum_{i=1}^n q_i\log\frac{q_i}{p_i},
\]
where, by convention, $0\log(0) = 0$, $0\log(0/0) = 0,$ and $c\log(c/0) = \infty$ for any $c > 0$.

The iterative methods in this paper produce sequences indexed by the
iteration count $k=0,1,2,\ldots$, which we write as a subscript, as in
$\vx_k$. 
For a sequence $\vp_k$ in $\Delta_n$, we write $p_{i,k}$ for
the $i$\textsuperscript{th} coordinate of $\vp_k$.

\subsection{Natural gradient on the simplex}
\label{subsec:natural-gradient}

Fix $\vp\in\relint(\Delta_n)$. Then $\vp$ can move a
little in any direction $\vw$ with $\sum_iw_i=0$ without leaving
$\Delta_n$; we call such $\vw$ \emph{tangent directions}. When some
coordinates of $\vp$ are zero, we apply this definition and the ones
below to the positive coordinates only. On tangent directions we use
the inner product and squared length
\begin{equation}\label{eq:metric}
 \langle\vv,\vw\rangle_\vp=\sum_i\frac{v_iw_i}{p_i},
 \qquad
 \norm{\vw}_\vp^2=\sum_i\frac{w_i^2}{p_i},
\end{equation}
known as the Fisher metric on the probability
simplex~\cite{shahshahani1979,amari1998natural}. \new{Each coordinate
contributes $w_i^2/p_i=p_i(w_i/p_i)^2$ to $\norm{\vw}_\vp^2$, which is its
squared relative change $(w_i/p_i)^2$ weighted by $p_i$.} So the same change
counts more for a smaller coordinate. For example, a change of $0.01$ dramatically changes a coordinate that equals
$0.01$ (doubles it or zeroes it out) but hardly matters for a coordinate that equals $0.5$, and
$\norm{\cdot}_\vp^2$ charges it fifty times more in the former case.

\begin{definition}[Natural gradient]\label{def:natural-gradient}
Let $F:\R^n_{>0}\to\R$ be differentiable at $\vp$.
Its derivative in a tangent direction $\vw$ is
$DF(\vp)[\vw]=\sum_i\partial_iF(\vp)\,w_i$. The \emph{natural gradient}
$\ngrad F(\vp)$ is the tangent direction with
\[
 \langle\ngrad F(\vp),\vw\rangle_\vp=DF(\vp)[\vw]
 \quad\text{for every tangent direction }\vw.
\]
\end{definition}

\begin{fact}[Coordinates of the natural gradient~\cite{shahshahani1979}]
\label{fact:ng-coordinates}
The natural gradient has the coordinates
\begin{equation}\label{eq:natural-gradient-coordinates}
 (\ngrad F(\vp))_i
 =p_i\Bigl(\partial_iF(\vp)-\sum_jp_j\partial_jF(\vp)\Bigr).
\end{equation}
\end{fact}

\begin{proof}
Let $\vz$ be the vector whose coordinates are the right side of
\eqref{eq:natural-gradient-coordinates}. We check that $\vz$ satisfies
\Cref{def:natural-gradient}. Since $\sum_ip_i=1$,
\[
 \sum_iz_i
 =\sum_ip_i\partial_iF(\vp)-\Bigl(\sum_ip_i\Bigr)\sum_jp_j\partial_jF(\vp)
 =0,
\]
so $\vz$ is a tangent direction. For every tangent direction $\vw$, by
\eqref{eq:metric} and the definition of $\vz$,
\[
 \langle\vz,\vw\rangle_\vp
 =\sum_i\frac{z_iw_i}{p_i}
 =\sum_i\partial_iF(\vp)\,w_i
  -\Bigl(\sum_jp_j\partial_jF(\vp)\Bigr)\sum_iw_i
 =DF(\vp)[\vw],
\]
since $\sum_iw_i=0$. Hence $\vz=\ngrad F(\vp)$.
\end{proof}

Similar to steepest descent in standard (unconstrained) Euclidean settings, on the probability simplex, the negative natural gradient is the direction of
steepest descent, now with lengths measured by \eqref{eq:metric}: by
\Cref{def:natural-gradient} and the
Cauchy--Schwarz inequality,
$DF(\vp)[\vw]\ge-\norm{\ngrad F(\vp)}_\vp\norm{\vw}_\vp$, with equality
when $\vw$ is a positive multiple of $-\ngrad F(\vp)$. 
Natural gradient descent moves $\vp$ in each step by a positive multiple
of $-\ngrad F(\vp)$. It is the explicit Euler discretization of the
natural gradient flow~\cite{alvarez2004hessian}:
\begin{equation}\label{eq:ng-flow}
 \dot\vp=-\ngrad F(\vp).
\end{equation}

For the usual gradient flow of a convex function, two quantities
decrease: the function and half the squared distance
$\frac12\norm{\vx-\vq}^2$ to a minimizer $\vq$, whose gradient is
$\vx-\vq$. For the Fisher metric, the KL divergence plays the role of this
squared distance: its natural gradient is $\vp-\vq$, and the two
quantities decrease along the flow \eqref{eq:ng-flow} in the same way as
for the usual gradient flow, as summarized in the following (folklore) fact. 

\begin{fact}[The objective and the KL divergence along the flow]
\label{fact:flow}
Let $\vq\in\Delta_n$. At every $\vp\in \relint(\Delta_n)$,
\begin{equation}\label{eq:kl-gradient}
 \ngrad_\vp\mathrm{KL}(\vq\|\vp)=\vp-\vq .
\end{equation}
Let $F$ be convex on $\Delta_n$ and differentiable on 
$\relint(\Delta_n)$. If $\vp$ follows the flow
\eqref{eq:ng-flow} started at $ \vp(0) \in \relint(\Delta_n)$, then $\vp$ stays in
$\relint(\Delta_n)$, and
\[
 \frac{d}{dt}F(\vp)=-\norm{\ngrad F(\vp)}_\vp^2,
 \qquad
 \frac{d}{dt}\mathrm{KL}(\vq\|\vp)\le F(\vq)-F(\vp).
\]
\end{fact}

\begin{proof}
The function $\vp\mapsto\mathrm{KL}(\vq\|\vp)$ has the partial derivatives
$-q_i/p_i$, so by \eqref{eq:natural-gradient-coordinates} its natural
gradient has the coordinates $p_i(-q_i/p_i+\sum_jq_j)=p_i-q_i$, which is
\eqref{eq:kl-gradient}. By \Cref{def:natural-gradient},
\[
 \frac{d}{dt}F(\vp)=DF(\vp)[\dot\vp]
 =\langle\ngrad F(\vp),\dot\vp\rangle_\vp
 =-\norm{\ngrad F(\vp)}_\vp^2 .
\]
In the same way, \eqref{eq:kl-gradient} gives
\[
 \frac{d}{dt}\mathrm{KL}(\vq\|\vp)
 =\langle\vp-\vq,\dot\vp\rangle_\vp
 =\langle\ngrad F(\vp),\vq-\vp\rangle_\vp ,
\]
and by \Cref{def:natural-gradient} and convexity of $F$, this is
$DF(\vp)[\vq-\vp]\le F(\vq)-F(\vp)$.

The computations of $dF(\vp)/dt$ and $d\,\mathrm{KL}(\vq\|\vp)/dt$ use
$\vp\in\relint(\Delta_n)$, so it remains to show that $\vp$ stays in
$\relint(\Delta_n)$. Take $\vq=\vp(0)$. As long as $\vp\in\relint(\Delta_n)$,
\[
 \frac{d}{dt}\mathrm{KL}\bigl(\vp(0)\|\vp\bigr)
 \le F(\vp(0))-F(\vp)
 \le F(\vp(0))-\inf_{\Delta_n}F ,
\]
and $\mathrm{KL}(\vp(0)\|\vp(0))=0$, so
$\mathrm{KL}(\vp(0)\|\vp(t))\le t\,(F(\vp(0))-\inf_{\Delta_n}F)$. Every
coordinate of $\vp(0)$ is positive, so $\mathrm{KL}(\vp(0)\|\vp(t))$
would tend to infinity if a coordinate of $\vp(t)$ tended to zero. Hence
no coordinate of $\vp$ reaches zero in finite time.
\end{proof}

The flow \eqref{eq:ng-flow} is also the continuous-time limit of mirror
descent with the negative entropy
$\sum_ip_i\log p_i$~\cite{gunasekar2021mirrorless,nemirovsky1983problem}, that is, of the
exponentiated gradient method~\cite{kivinen1997exponentiated}. The Bregman
divergence of the negative entropy is the KL divergence, and
Fact~\ref{fact:flow} is the continuous-time form of the standard analysis of mirror descent
through the decrease of the objective and of the Bregman divergence to a
minimizer~\cite{beck2003mirror,krichene2015accelerated}.

\section{Rescaled Riemannian Gradient Descent}
\label{sec:problem}

In this work, we study a family of parameter-free Riemannian gradient-based algorithms that, given a real symmetric matrix $\mA\in\R^{d\times d}$ and its associated quadratic form $f(\vx) = (1/2)\vx^\top\mA\vx$, uncover both the top and the bottom eigenvectors simultaneously.
Our algorithms, \emph{rescaled Riemannian gradient descent} (RRGD), run Riemannian gradient descent on $f(\vx)$ over the sphere $\vx\in\mathbb{S}^{d-1}$, with a particular choice of stepsize $\eta_k$:
\begin{align*}\vx_{k+1}
 =\frac{{\vx_k-\eta_k\vg(\vx_k)}}{\|\vx_k-\eta_k\vg(\vx_k)\|}.
\end{align*}
Since the (Euclidean) gradient of the quadratic form $f(\vx)$ is simply $\mA\vx$, the Riemannian gradient on the sphere is the part of $\mA\vx$ tangent to the sphere at
$\vx$:
\begin{equation}\label{eq:riemannian-gradient}
 \vg(\vx)=(\mI-\vx\vx^\top)\mA\vx=\mA\vx-(\vx^\top\mA\vx)\vx .
\end{equation}
At each iteration $k$, we choose the stepsizes
$\eta_k=c\norm{\vg(\vx_k)}^{-\alpha}$, where $0\le\alpha\le1$ and $c>0$
are given and fixed constants.
The pseudocode is the following:
\begin{algorithm}[H]
   \caption{$\RRGD_{\alpha,c}$}
   \label{alg:rrgd}
\begin{algorithmic}[1]
\State {\bfseries Input:} oracle $\vv\mapsto\mA\vv$; a unit vector $\vx_0\in\mathbb{S}^{d-1}$; constants $0\le\alpha \le 1$ and
$0<c<\infty$; number of iterations $K$. 
\For{$k = 0,\dots,K-1 $}
\State $\vg(\vx_k)\gets\mA\vx_k-(\vx_k^\top\mA\vx_k)\vx_k$.
\State $\eta_k\gets c\norm{\vg(\vx_k)}^{-\alpha}$.
\State $\vx_{k+1}
 \gets\proj_{\mathbb{S}^{d-1}}({\vx_k-\eta_k\vg(\vx_k)}).
 $\label{line:rrgd-update} \EndFor
\State $\wh{\vu}_1 \gets\proj_{\sS^{d-1}}(\vx_{K-1} - \vx_{K})$, $\wh{\vu}_n \gets\proj_{\sS^{d-1}}(\vx_{K-1} + \vx_{K})$.\label{line:rrgd-average-iterates}
\State {\bfseries Return:} $\wh{\vu}_1, \wh{\vu}_n$.
\end{algorithmic}
\end{algorithm}

When the parameter $c$ is chosen sufficiently large, \nameref{alg:rrgd} approximates the Frank--Wolfe method on the sphere.
\begin{remark}[\nameref{alg:rrgd} approximates the Frank--Wolfe method when $c\to\infty$]
\label{rem:frank-wolfe}
We observe that when $c = \infty$, $\RRGD_\infty$ is the Frank--Wolfe method~\cite{frank1956algorithm} with
stepsize one, applied to the Rayleigh quotient
$R(\vx)=\vx^\top\mA\vx/\vx^\top\vx$ over the unit ball, whose gradient at a unit vector $\vx_k$ is $2\vg(\vx_k)$. Recall that a Frank--Wolfe step from $\vx_k$ minimizes the linear function
$\vv\mapsto \new{2}\vg(\vx_k)^\top\vv$ over the unit ball.
The minimizer is $-\vg(\vx_k)/\norm{\vg(\vx_k)}$, and with stepsize one, the algorithm update becomes:
\begin{align*}
    \vx_{k+1} = -\frac{\vg(\vx_k)}{\norm{\vg(\vx_k)}}.
\end{align*}
On the other hand, when $c = \infty$, for any choice of $\alpha$ the stepsize remains the same: $\eta  = \infty$ and
the update of Line~\ref{line:rrgd-update} becomes:
\begin{align*}
    \vx_{k+1} = \proj_{\sS^{d-1}}(\vx_k - \eta\vg(\vx_k)) = \proj_{\sS^{d-1}}(-\vg(\vx_k)),
\end{align*}
which is exactly the Frank--Wolfe update.
\end{remark}

An intriguing aspect of our algorithm \nameref{alg:rrgd} is that it is {\it not} convergent on the sphere; rather, the algorithm iterates gradually behave like a pendulum swinging between two extreme points on the sphere, as displayed in \Cref{fig:pendulum-animation}. 
Critically, though neither of these two extreme points is an eigenvector, they are located on the plane of eigenvectors $\vu_1$ and $\vu_n$, and their midpoint lies on the $\vu_n$ axis. In other words, in the limit $k\to\infty$, our algorithm iterates satisfy:
\begin{equation*}
 \vx_k=\sqrt{p_1^\star}\,\vu_1+\sqrt{p_n^\star}\,\vu_n,
 \qquad
 \vx_{k+1}=-\sqrt{p_1^\star}\,\vu_1+\sqrt{p_n^\star}\,\vu_n,
\end{equation*}
\new{for some $p_1^\star,p_n^\star>0$ with $p_1^\star+p_n^\star=1$, given in \Cref{lem:pendulum-motion-RRGD-target-plane} below.}
Therefore, averaging and subtracting two consecutive iterates in Line~\ref{line:rrgd-average-iterates} yields approximations to the eigenvectors $\vu_1$ and $\vu_n$.
We formally capture this pendulum motion by the following definition:
\begin{definition}[Pendulum motion]\label{def:pendulum}
Let $\mathcal{A}: \sS^{d-1} \to \sS^{d-1}.$ Let $\vu,\vv$ be two distinct unit vectors.
We say that the mapping $\mathcal{A}$ has \emph{pendulum motion} at \emph{extreme points} $\vu,\vv$ if it satisfies
\[
 \mathcal{A}(\vu) = \vv,
 \qquad
 \mathcal{A}(\vv) = \vu.
\]
\end{definition}
\noindent Our first \new{result} is that \nameref{alg:rrgd} iterates have the pendulum motion at two distinct extreme points on the plane spanned by $\vu_1,\vu_n$:
\begin{restatable}[Target Pendulum Extreme Points of RRGD]{lemma}{extremePointsRRGDonEdge}\label{lem:pendulum-motion-RRGD-target-plane}
Let \new{$\alpha\in[0,1]$ and $c\in(0,\infty]$}, with $c>2/(\lambda_1-\lambda_n)$ if $\alpha=0$. 
    For any unit vector $\vx$, let $\vg(\vx) = \mA\vx - (\vx^\top\mA\vx)\vx$ and \new{$\eta(\vx) = c\|\vg(\vx)\|^{-\alpha}$. }
Define the mapping 
    $$\mathcal{A}_{\RRGD}(\vx) = \proj_{\sS^{d-1}}(\vx - \eta(\vx) \vg(\vx))$$
    \new{for $c<\infty$, and $\mathcal{A}_{\RRGD}(\vx)=-\vg(\vx)/\norm{\vg(\vx)}$, one step of \eqref{eq:rrgd-infinity}, for $c=\infty$.}
    Then, there exist $p_1^\star,p_n^\star>0$ with $p_n^\star + p_1^\star = 1$, such that for any unit vectors $\vu_1,\vu_n$ from the top and bottom eigenspace of $\mA$ respectively, the following distinct vectors $\vx^\star_+, \vx^\star_-\in\sS^{d-1}$ are the pendulum extreme points of $\mathcal{A}_{\RRGD}$:
    \begin{align*}
        \vx^\star_+=\sqrt{p_1^\star}\,\vu_1+\sqrt{p_n^\star}\,\vu_n,
        \qquad
        \vx^\star_-=-\sqrt{p_1^\star}\,\vu_1+\sqrt{p_n^\star}\,\vu_n.
    \end{align*}
    We call $\vx^\star_+,\vx^\star_-$  the \emph{target pendulum extreme points of }\nameref{alg:rrgd}.
    In particular, let $\vp^\star\eqdef \vp(\vx^\star_+) = \vp(\vx^\star_-)\in\Delta_n$, $\vp^\star = p_1^\star\ve_1 + p_n^\star\ve_n$. Then $\vp^\star$ is \new{uniquely determined by} the following condition:
    \begin{align*}
        \vlambda^\top\vp^\star+\frac{\sigma(\vp^\star)^\alpha}{c}=\frac{\lambda_1+\lambda_n}{2},\new{\qquad\text{that is,}\qquad\frac{\sigma(\vp^\star)^\alpha}{c}=\frac{(\lambda_1-\lambda_n)(p_n^\star-p_1^\star)}{2},}
\end{align*}
    where $\sigma(\vp^\star)^2 = p_1^\star p_n^\star (\lambda_1 - \lambda_n)^2$ is the variance associated with the distribution $\vp^\star$. We call $\vp^\star$ the \new{\emph{target weight vector}}. \end{restatable}

However, $\vx^\star_+,\vx^\star_-$ characterized in \Cref{lem:pendulum-motion-RRGD-target-plane} are {\it not} the only points where \nameref{alg:rrgd} exhibits a pendulum motion --- there exist other spurious pendulum extreme points on the sphere. 
In \Cref{lem:full-characterization-fixed-points}, 
we fully characterize all pendulum extreme points of \nameref{alg:rrgd}\new{ when $\alpha<1$ and $c<\infty$}.

Our first main result is the following local guarantee for \nameref{alg:rrgd}:
\begin{restatable}[Local Linear-rate Recovery of Top and Bottom Eigenvectors for RRGD]{theorem}{LocalRRGD}\label{thm:LocalRRGD}
Let
$\alpha\in[0,1)$ and $c\in(0,\infty)$ be fixed constants. Suppose $c>2/(\lambda_1 - \lambda_n)$ if $\alpha=0$. 
Let $\vx^\star_+$ be as in \Cref{lem:pendulum-motion-RRGD-target-plane}, let
\begin{equation}\label{eq:kappa}
 \kappa=\frac{\lambda_1-\lambda_n}{\min\{\lambda_1-\lambda_2,\lambda_{n-1}-\lambda_n\}},
 \qquad
 \gamma=\min\bigg\{\kappa^{-1},\;\new{\max\bigg\{\alpha,\;1-\frac{2}{c(\lambda_1-\lambda_n)^{1-\alpha}}\bigg\}}\bigg\},
\end{equation}
and let $0<\varepsilon<1$. For a unit vector $\vx$, let
\begin{equation}\label{eq:potential-sphere}
 \Phi(\vx)=\frac{\vx^\top\mA\vx}{c}-\frac{\norm{\vg(\vx)}^{2-\alpha}}{2-\alpha}.
\end{equation}
Then, on the unit sphere, $\Phi$ is minimized by $\vx^\star_\pm$ defined in \Cref{lem:pendulum-motion-RRGD-target-plane}. Suppose further that $\vx_0$ lies in the \emph{local region} defined via
\begin{equation}\label{eq:local-region-sphere}
 \Phi(\vx_0)-\Phi(\vx^\star_+)\le\frac{\gamma}{256}\,\norm{\vg(\vx^\star_+)}^{2-\alpha}.
\end{equation}
Then, starting at $\vx_0$ and running \nameref{alg:rrgd} for
\begin{align*}
    K = O\bigg(\frac{\new{1+c^2(\lambda_1-\lambda_n)^{2-2\alpha}}}{(1 - \alpha)\gamma}\log\bigg(\frac{1}{\varepsilon}\bigg)\bigg)
\end{align*}
iterations, the outputs $\wh{\vu}_1$ and $\wh{\vu}_n$ satisfy $\max\{\norm{(\mI-\mP_1)\widehat\vu_{1}},
             \norm{(\mI-\mP_n)\widehat\vu_{n}}\}
 \le\varepsilon$.
 \end{restatable}

 \begin{remark}[Unstable Parameter Regime]
     Recall that we have argued that when $\alpha = 0$, \nameref{alg:rrgd} is RGD with fixed stepsize $c$. When $c\leq 2/(\lambda_1 - \lambda_n)$, this is the classical stable regime for which \nameref{alg:rrgd} converges to the bottom eigenvector --- there is no pendulum motion; see \Cref{app:stable}. We call these choices of parameters $\alpha = 0, c\leq 2/(\lambda_1 - \lambda_n)$ the stable parameter regime. Furthermore, we call
     \begin{align}\label{eq:quasi-nonstable-parameter-regime}
         \{(\alpha,c): \alpha \in(0,1), \;c\in (0,\infty)\}\cup\{(0,c): c\in\new{(}2/(\lambda_1 - \lambda_n), \infty)\} \tag{weaklyUnstable}
     \end{align}
     the weakly unstable parameter regime.
     The reason we call these parameters `weakly' unstable is that for these parameters, \nameref{alg:rrgd} will stabilize at a pair of extreme pendulum points and exhibit stable pendulum motion. We will show that, in fact, there is an implicit algorithm corresponding to \nameref{alg:rrgd} that operates on the simplex domain and actually converges. This is the parameter regime upon which we establish the convergence property of \nameref{alg:rrgd}.
     \Cref{thm:LocalRRGD} excludes the choice of $\alpha = 1$ or $c = \infty$. As will be explained in \Cref{subsec:obstruction-ultra-unstable}, for these choices of parameters, \nameref{alg:rrgd} might not enter a stable pendulum motion. Therefore, we call these choices of parameters strongly unstable: \begin{align}\label{eq:ultra-nonstable-parameter-regime}
         \{(1,c): c\in (0,\infty)\}\cup\{(\alpha,\infty): \alpha\in[0,1]\} \tag{stronglyUnstable}
     \end{align}
     By introducing a lazy update step implicitly in the simplex domain, our \nameref{alg:lrrgd} enjoys a stable pendulum motion even under this \ref{eq:ultra-nonstable-parameter-regime} parameter regime (more details in \Cref{sec:lazyRRGD}). 
     Finally, we will call the unstable regime the union of \ref{eq:quasi-nonstable-parameter-regime} and \ref{eq:ultra-nonstable-parameter-regime}:
     \begin{align}\label{eq:nonstable-parameter-regime}
         \{(\alpha,c): \alpha \in(0,1], \;c\in (0,\infty]\}\cup\{(0,c): c\in\new{(}2/(\lambda_1 - \lambda_n), \infty]\} \tag{Unstable}
     \end{align}
     The stable, weakly unstable and strongly unstable regions of parameters completely characterize the whole set of natural choices of parameters 
     $$\{(\alpha,c):\alpha\in[0,1], \,c\in(0,\infty]\} = \text{stable}\cup\text{unstable} = \text{stable}\cup\text{weakly unstable}\cup\text{strongly unstable}.$$
\end{remark}

In particular, choosing $\alpha = 1/2$ and any \new{$c>0$}, we have the following guarantee:
\begin{corollary}[Local Rate of RRGD for $\alpha=1/2$]\label{cor:rrgd-half}
Let $\alpha=1/2$, $c>0$ and $0<\varepsilon<1$. Suppose that $\vx_0$ lies in the local region {within which}
\[
\Phi(\vx_0)-\Phi(\vx^\star_+)\le\frac{1}{512\,\kappa}\,\norm{\vg(\vx^\star_+)}^{3/2},
\]
where $\Phi$ is defined in \eqref{eq:potential-sphere} with $\alpha=1/2$, $\vx^\star_+$ is as in \Cref{lem:pendulum-motion-RRGD-target-plane}, and $\kappa$ is as in \eqref{eq:kappa}. Then, starting with $\vx_0$, running \nameref{alg:rrgd} for
\[
K=O\Bigl(\bigl(1+(\lambda_1-\lambda_n)c^2\bigr)\,\kappa\log\frac1\varepsilon\Bigr),
\]
iterations, the outputs $\wh{\vu}_1$ and $\wh{\vu}_n$ satisfy $\max\{\norm{(\mI-\mP_1)\widehat\vu_{1}},\norm{(\mI-\mP_n)\widehat\vu_{n}}\}\le\varepsilon$. \end{corollary}
\new{\Cref{cor:rrgd-half} follows from \Cref{thm:LocalRRGD} with $\alpha=1/2$: then $2-2\alpha=1$, and $\gamma\ge1/(2\kappa)$, since $\max\{\alpha,\cdot\}\ge\frac12$.}

To prove \Cref{thm:LocalRRGD}, our key conceptual  contribution lies in showing that \nameref{alg:rrgd} corresponds to an implicit natural gradient descent algorithm applied to a convex objective $E(\vp)$ on the simplex $\vp\in\Delta_n$.
Furthermore, we show that the objective $E(\vp)$ satisfies the {P\L} condition in the local region \eqref{eq:local-threshold}. Then, carefully bounding the stepsize of the implicit algorithm yields the desired convergence rate.
In \Cref{sec:local-rrgd}, we formalize these arguments and present the proof of \Cref{thm:LocalRRGD}.

\Cref{thm:LocalRRGD} establishes the linear convergence rate of \nameref{alg:rrgd} locally near the pendulum extreme points $\vx^\star_+$ and $\vx^\star_-$; yet it appears difficult to determine how long \nameref{alg:rrgd} would take to enter this local region when it is started from a uniformly random initial vector $\vx_0$.
In \Cref{subsec:discussion-rrgd}, we discuss in detail why \nameref{alg:rrgd} might take an arbitrarily long time to enter the local region.
Roughly speaking, due to the large stepsize that we take in the gradient descent steps (Line~\ref{line:rrgd-update}), the algorithm iterates might be trapped near  spurious pendulum extreme points as well as local stationary points of the quadratic form $f(\vx)$ (note that every eigenvector $\vu_i$ is a stationary point since $\vg(\vu_i) = (\mI - \vu_i\vu_i^\top)\mA\vu_i = \vzero$).
Moreover, the convergence rate in \Cref{thm:LocalRRGD} contains the factor $1/(1 -\alpha)$ and $c^2$; when $\alpha\to 1$ or $c\to\infty$, the algorithm admits a very slow convergence rate.

To overcome these obstructions, we introduce the Lazy RRGD algorithm, with pseudocode provided in \Cref{alg:lrrgd}. \begin{algorithm}[ht]
   \caption{$\LRRGD_{\alpha,c}$}  
   \label{alg:lrrgd}
\begin{algorithmic}[1]
\State\textbf{Input:} 
oracle $\vv\mapsto\mA\vv$; a unit vector $\vx_0\in\mathbb{S}^{d-1}$; constants $0\le\alpha \leq 1$ and
$0<c\leq \infty$; number of iterations $K$. 
\State $\vz_0\gets(\vx_0,\vzero)\in\R^{2d}$.
\State 
$
    \widetilde{\mA}\gets\begin{pmatrix}
        \mA & \vzero\\
        \vzero & \mA
    \end{pmatrix}\in\R^{2d\times 2d}, $ \Comment{Lifting the function to $\R^{2d}$ by creating a diagonal copy of $\mA$}
\State $\;\mJ\gets\begin{pmatrix}
        \vzero & -\mI_d\\
        \mI_d & \vzero
    \end{pmatrix}\in\R^{2d\times 2d}$ \Comment{90-degree rotation matrix}
\State $\mQ_a \gets \begin{pmatrix}
        \mI_d & \vzero
    \end{pmatrix}\in\R^{d\times 2d}, \; \mQ_b \gets \begin{pmatrix}
        \vzero & \mI_d
    \end{pmatrix}\in\R^{d\times 2d}.$ \Comment{$\mQ_a$ takes the first $d$ coordinates of $\vz = (\vz_a,\vz_b)\in\R^{2d}$; $\mQ_b$ takes the last $d$ coordinates of $\vz = (\vz_a,\vz_b)\in\R^{2d}$}
\For{$k = 0,\dots,K-1$}
\State $\vg(\vz_k)\gets\widetilde\mA\vz_k-(\vz_k^\top\widetilde\mA\vz_k)\vz_k$.
\If{$c = \infty$}
\State $\vy_{k+1}\gets-\vg(\vz_k)/\norm{\vg(\vz_k)}$. \Comment{Frank--Wolfe (\Cref{rem:frank-wolfe})}
\Else
\State $\eta_k\gets c\norm{\vg(\vz_k)}^{-\alpha}$.
\State $\vy_{k+1}=\proj_{\sS^{2d-1}}({\vz_k-\eta_k\vg(\vz_k)})$. \Comment{RRGD on $\vz_k$}
\EndIf
\State $\vz_{k+1}\gets(\vz_k+\mJ\vy_{k+1})/\sqrt2$ \label{line:lrrgd-rotate-0} \Comment{Rotate $\vy_{k+1}$ by 90-degree and add up with $\vz_{k}$ then normalize to unit norm}
\EndFor
\State$
 \new{\vv_1\gets\argmax_{\vv\in\{\mQ_a(\vz_{K-1}-\vy_K),\,\mQ_b(\vz_{K-1}-\vy_K)\}}\norm{\vv}}.
$
\State$\new{\vv_n\gets\argmax_{\vv\in\{\mQ_a(\vz_{K-1}+\vy_K),\,\mQ_b(\vz_{K-1}+\vy_K)\}}\norm{\vv}}.$
\State \textbf{Output:} $\widehat\vu_{1}=\vv_1/\norm{\vv_1}$, $\widehat\vu_{n}=\vv_n/\norm{\vv_n}$.
\end{algorithmic}
\end{algorithm}
The most critical step of \nameref{alg:lrrgd} is Line~\ref{line:lrrgd-rotate-0}, which rotates the gradient update $\vy_{k+1}$ by $90$ degrees and averages it with the prior step $\vz_k$.
\new{Crucially, this step creates a ``lazy'' implicit algorithm on the simplex domain.} In other words, the implicit natural gradient descent algorithm that optimizes the implicit convex objective $E(\vp)$ on the simplex now has a smaller stepsize.
With this smaller stepsize, we are able to avoid points that trap \nameref{alg:rrgd}, and obtain a global convergence guarantee. 
Our second main result is thus the following:
\begin{restatable}[Global Linear-rate Recovery of Top and Bottom Eigenvectors for LRRGD]{theorem}{GlobalLRRGD}\label{thm:globalLRRGD}
Let $\varepsilon,\delta\in(0,1)$. Let $\vx_0$ {be chosen uniformly at random from  
$\sS^{d-1}$}. For any fixed
$0\le\alpha\le1$, set $c=2\norm{\vg(\vx_0)}^{\alpha-1}$ and keep $c$ fixed. 
Then, starting with $\vx_0$, running \nameref{alg:lrrgd} for
\begin{equation}
K=O\left(\kappa\left(\log\frac{d}{\delta}+\log\frac{1}{\varepsilon}\right)\right)
 \label{eq:lazy-simple-complexity}
\end{equation}
iterations ($\kappa$ as in \eqref{eq:kappa}), with probability at least $1-\delta$, the
outputs $\wh{\vu}_1,\wh{\vu}_n$ satisfy \[\max\{\norm{(\mI-\mP_1)\widehat\vu_{1}}, \norm{(\mI-\mP_n)\widehat\vu_{n}}\}\le\varepsilon.\] 

The same result holds for $\LRRGD_\infty$ where $c = \infty$.
\end{restatable}
We prove \Cref{thm:globalLRRGD} in \Cref{sec:global-lrrgd-main-proof}. The main technical challenge is to show that \nameref{alg:lrrgd} decreases the KL-distance between the iterates of the implicit algorithm and the target weight by a non-trivial amount. 
To this end, we perform a careful analysis of the implicit algorithm updates, discussing scenarios where the implicit algorithm takes (comparatively) large and small steps and controlling the decrease of the aforementioned KL distance respectively.
This structural result is summarized in \Cref{prop:kl-descent}.
Based on the sufficient decrease of the KL distance to the target weight on the simplex for the implicit algorithm, we are able to upper bound the time required for \nameref{alg:lrrgd} to enter the local region where the {P\L} condition holds for the implicit objective $E(\vp)$, and \nameref{alg:lrrgd} converges linearly to the pendulum extreme points.
For more details, we refer to \Cref{sec:lazyRRGD}.

\section{Implicit RRGD Updates on a Simplex-Constrained Convex Program}\label{sec:convex}

As mentioned previously, the core of our approach is showing that  \nameref{alg:rrgd} is implicitly running a natural gradient descent algorithm on a convex potential on the simplex domain.
In this section, we characterize the implicit algorithm and derive the implicit convex potential it minimizes.

\subsection{The Implicit Algorithm Updates and Their Fixed Points}\label{sec:implicit-update-rrgd}
We map \nameref{alg:rrgd} to an implicit update on the probability simplex
$\Delta_n$. 
Recall that $\mA=\sum_{j=1}^n \lambda_j\mP_j$, where $\mP_j$ is the projection matrix to the eigenspace corresponding to eigenvalue $\lambda_j$, and for a vector $\vx$ on the sphere, we have defined its {\it weight} $\vp(\vx)$ by
\begin{align*}
    \vp(\vx) = \sum_{i=1}^n p_i(\vx)\ve_i = (p_1(\vx),\dots, p_n(\vx))\in\Delta_n,\quad \text{where } p_i(\vx) = \norm{\mP_i\vx}^2, \forall i\in[n].
\end{align*}
In the rest of the paper, we refer to $p_1(\vx)$ and $p_n(\vx)$ as the top and bottom weights, and when it is clear from the context, we will denote $\vp(\vx)$ by $\vp$ and $p_i(\vx)$ by $p_i$ for simplicity.

To motivate converting \nameref{alg:rrgd} to an implicit algorithm on the simplex, we revisit the target pendulum extreme points $\vx^\star_+, \vx^\star_-$ presented in \Cref{lem:pendulum-motion-RRGD-target-plane}, and observe that they
correspond to the {\it same} weight vector on the simplex:
\begin{align*}
    \vp(\vx^\star_+) = p_1^\star\ve_1 + p_n^\star\ve_n = \vp(\vx^\star_-).
\end{align*}
Therefore, on the weight space, the original oscillating algorithm becomes convergent. This provides us with simplicity when characterizing the convergence properties of \nameref{alg:rrgd}. Further context regarding the importance of considering the implicit algorithm on the simplex is provided in \Cref{remark:converting-algorithms}.

\subsubsection{Deriving the Implicit Algorithm Updates on the Simplex}
In the following,  we derive the implicit updates. We first observe that the quadratic form \new{$\vx^\top\mA\vx$} and the Riemannian gradient norm equal the mean $\mu(\vp(\vx))$  and the \new{standard deviation} $\sigma(\vp(\vx))$\new{,} respectively. \begin{claim}[The quadratic form and the gradient norm]
\label{lem:mean-variance}
For every unit vector $\vx$,
\[
 \vx^\top\mA\vx=\vlambda^\top\vp(\vx) = \mu(\vp(\vx)),
 \qquad
 \norm{\vg(\vx)}=\sigma(\vp(\vx)).
\]
\end{claim}
\begin{proof}
Since $\mA=\sum_i\lambda_i\mP_i$, we have
$\vx^\top\mA\vx=\sum_i\lambda_i\norm{\mP_i\vx}^2=\vlambda^\top\vp(\vx)$.
The projections $\mP_i\vg(\vx)=(\lambda_i-\vx^\top\mA\vx)\mP_i\vx$ are
mutually orthogonal, so their squared norms add:
\[
 \norm{\vg(\vx)}^2
 =\sum_i\norm{\mP_i\vg(\vx)}^2
 =\sum_ip_i(\vx)(\lambda_i-\vx^\top\mA\vx)^2 ,
\]
which is $\sigma(\vp(\vx))^2$ by the first identity.
\end{proof}

Then, directly computing the projection of the \eqref{eq:rrgd} step to the eigenspace $\mP_i\vx_{k+1}$ and its corresponding weights $p_i(\vx_{k+1}) = \|\mP_i\vx_{k+1}\|^2$, we obtain the following result: 
\begin{proposition}[Implicit weight update of \nameref{alg:rrgd}]
\label{prop:weight-map}
Let $(\alpha,c)$ be any parameter in the \ref{eq:nonstable-parameter-regime} regime. 
Let $\vx_k$, $k = 0,\dots,K-1$, be the iterates of
\nameref{alg:rrgd} in Line \ref{line:rrgd-update}. Then for every $i\in[n]$,
\begin{equation}\label{eq:vector-multiplier}
 \mP_i\vx_{k+1}=
 \begin{cases}
  \dfrac{\vlambda^\top\vp_k+\sigma(\vp_k)^\alpha/c-\lambda_i}
        {\sqrt{\sigma(\vp_k)^2+\sigma(\vp_k)^{2\alpha}/c^2}}\,\mP_i\vx_k,
   & \vg(\vx_k)\ne\vzero,\\[12pt]
  \mP_i\vx_k, & \vg(\vx_k)=\vzero.
 \end{cases}
\end{equation}
\new{As a result, we} have that at each iteration, \nameref{alg:rrgd} updates the weight vector $\vp_k = \vp(\vx_k)$ to $\vp_{k+1} = \vp(\vx_{k+1})$ via a \emph{weight map} $T_{\alpha,c}:\Delta_n\to\Delta_n$:
\begin{align}\label{eq:weight-map}
    \vp_{k+1} = T_{\alpha,c}(\vp_k), \;\;\text{where } [T_{\alpha,c}(\vp)]_i=
 \begin{cases}
  p_i\,\dfrac{\bigl(\vlambda^\top\vp+\sigma(\vp)^\alpha/c-\lambda_i\bigr)^2}
             {\sigma(\vp)^2+\sigma(\vp)^{2\alpha}/c^2}, & \sigma(\vp)>0,\\[10pt]
  p_i, & \sigma(\vp)=0.
 \end{cases}\tag{p-$\RRGD_{\alpha,c}$}
\end{align}

For $\RRGD_\infty$, the same holds with
$1/c=0$.
\end{proposition}
\begin{proof}
Suppose first that $\vg(\vx_k)\ne\vzero$. 
Since the Riemannian gradient of the quadratic form on the sphere $\vg(\vx)$ is orthogonal to $\vx$, one step of \nameref{alg:rrgd} update in Line \ref{line:rrgd-update} equals:
\begin{align*}
    \vx_{k+1} = \frac{\vx_k - \eta_k\vg(\vx_k)}{\|\vx_k - \eta_k\vg(\vx_k)\|} = \frac{\vx_k - \eta_k\vg(\vx_k)}{\sqrt{1 + \eta_k^2\|\vg(\vx_k)\|^2}} .
\end{align*}
Projecting $\vx_{k+1}$ to the eigenspace and noticing that $\mP_i\vg(\vx_k)=(\lambda_i-\vx_k^\top\mA\vx_k)\mP_i\vx_k$, we have
\[
 \mP_i\vx_{k+1}
 =\frac{1-\eta_k(\lambda_i-\vx_k^\top\mA\vx_k)}
       {\sqrt{1+\eta_k^2\norm{\vg(\vx_k)}^2}}\,\mP_i\vx_k
 =\frac{\vx_k^\top\mA\vx_k+\eta_k^{-1}-\lambda_i}
       {\sqrt{\norm{\vg(\vx_k)}^2+\eta_k^{-2}}}\,\mP_i\vx_k ,
\]
where the second expression divides the numerator and the denominator by
$\eta_k$. By \Cref{lem:mean-variance},
$\vx_k^\top\mA\vx_k=\vlambda^\top\vp_k$ and
$\norm{\vg(\vx_k)}=\sigma(\vp_k)$, so the stepsize satisfies
$\eta_k^{-1}=\norm{\vg(\vx_k)}^\alpha/c=\sigma(\vp_k)^\alpha/c$.
Substituting these quantities in the equation above yields:
\begin{align*}
    \mP_i\vx_{k+1}=\frac{\vlambda^\top\vp_k + \sigma(\vp_k)^\alpha/c -\lambda_i}
       {\sqrt{\sigma(\vp_{k})^2 + (\sigma(\vp_k)^\alpha/c)^2}}\,\mP_i\vx_k ,
\end{align*}
proving the first case of \eqref{eq:vector-multiplier}.
For $\RRGD_\infty$, applying $\mP_i$ to \eqref{eq:rrgd-infinity} gives
$\mP_i\vx_{k+1}=(\vlambda^\top\vp_k-\lambda_i)\mP_i\vx_k/\sigma(\vp_k)$,
which is the first case with $1/c=0$. If $\vg(\vx_k)=\vzero$, then RRGD
leaves $\vx_k$ unchanged, which is the second case.

To derive the implicit update of the weights, since $p_i(\vx) = \|\mP_i\vx\|^2$, we only need to take the square of each side of \eqref{eq:vector-multiplier}, which yields:
\begin{align*}
    p_i(\vx_{k+1}) = \|\mP_i\vx_{k+1}\|^2 = \frac{(\vlambda^\top\vp_k + \sigma(\vp_k)^\alpha/c -\lambda_i)^2}
       {\sigma(\vp_{k})^2 + \sigma(\vp_k)^{2\alpha}/c^2} p_i(\vx_k) = [T_{\alpha,c}(\vp(\vx_k))]_i,
\end{align*}
thus $\vp(\vx_{k+1}) = T_{\alpha,c}(\vp(\vx_k))$.
Finally, for any $\vp\in\Delta_n$, since $T_{\alpha,c}(\vp)$ corresponds to a weight vector of some vector on the sphere, it holds that $T_{\alpha,c}(\vp)\in\Delta_n$. In other words, $T_{\alpha,c}$ is indeed a mapping from $\Delta_n\to\Delta_n$.
This completes the proof.
\end{proof}

\begin{remark}[Reversed components and weights change]
\label{rem:one-step}
If $\vg(\vx_k)\ne\vzero$, then by \eqref{eq:vector-multiplier}, the step
keeps the direction of $\mP_i\vx_k$ if $\lambda_i$ is smaller than
$\vlambda^\top\vp_k+\sigma(\vp_k)^\alpha/c$, and reverses it if $\lambda_i$
is larger. If $\lambda_i$ equals this number, then
$\mP_i\vx_{k+1}=\vzero$, and thus $p_{i,k+1}=0$; by \eqref{eq:weight-map}, a zero weight always stays zero. The multiplicative factor for the update of weight $p_i$ in \eqref{eq:weight-map} grows with the distance between
$\lambda_i$ and $\vlambda^\top\vp_k+\sigma(\vp_k)^\alpha/c$. So one step
increases the weights of eigenvalues far from $\vlambda^\top\vp_k+\sigma(\vp_k)^\alpha/c$ relative to the
weights of eigenvalues close to it.
\Cref{subsec:rrgd-descent} builds on this observation to prove
that the potential decreases along the algorithm (\Cref{prop:rrgd-descent}). \end{remark}

\subsubsection{Characterizing the Pendulum Extreme Points via the Fixed Points of the Implicit Algorithm}

We are now ready to characterize the pendulum extreme points of \nameref{alg:rrgd}. We first argue that\new{, in the \ref{eq:quasi-nonstable-parameter-regime} regime,} every pendulum extreme point of \nameref{alg:rrgd} must be a fixed point of the implicit update \ref{eq:weight-map}.

\begin{lemma}[Pendulum Extreme Points Correspond to Fixed Points of the Weight Map]\label{lem:pendulum-points-are-fixed-points}
Let $(\alpha,c)$ be in the \new{\ref{eq:nonstable-parameter-regime}} regime, and let $\mathcal{A}_{\RRGD}$ be one step of \eqref{eq:rrgd}\new{, or of \eqref{eq:rrgd-infinity} if $c=\infty$}.
    \begin{enumerate}
    \item[(a)] For eigenvalues $\lambda_i>\lambda_j$, unit vectors $\vu_i,\vu_j$ in their eigenspaces, and a fixed point $q_i\ve_i+q_j\ve_j$ of $T_{\alpha,c}$ with $q_i,q_j>0$, the vectors
    \begin{align*}
        \vx_+=\sqrt{q_i}\,\vu_i+\sqrt{q_j}\,\vu_j,
        \qquad
        \vx_-=-\sqrt{q_i}\,\vu_i+\sqrt{q_j}\,\vu_j
    \end{align*}
    are pendulum extreme points of $\mathcal{A}_{\RRGD}$.
    \item[(b)] \new{If $(\alpha,c)$ is in the \ref{eq:quasi-nonstable-parameter-regime} regime, the converse of (a) also holds:} two distinct unit vectors are pendulum extreme points of $\mathcal{A}_{\RRGD}$ if and only if they are of the form in (a).
    \end{enumerate}
\end{lemma}
\begin{proof}
We first prove (a). Let $\vq=q_i\ve_i+q_j\ve_j$. Then $\sigma(\vq)^2=q_iq_j(\lambda_i-\lambda_j)^2>0$, so by the first case of \eqref{eq:weight-map}, the fixed-point equation $\vq=T_{\alpha,c}(\vq)$ gives $q_i=m_i^2q_i$ and $q_j=m_j^2q_j$, where
\[
 m_i=\frac{\vlambda^\top\vq+\sigma(\vq)^\alpha/c-\lambda_i}{\sqrt{\sigma(\vq)^2+\sigma(\vq)^{2\alpha}/c^2}},
 \qquad
 m_j=\frac{\vlambda^\top\vq+\sigma(\vq)^\alpha/c-\lambda_j}{\sqrt{\sigma(\vq)^2+\sigma(\vq)^{2\alpha}/c^2}}.
\]
Since $q_i,q_j>0$, we get $m_i,m_j\in\{-1,1\}$, and since $\lambda_i>\lambda_j$, we have $m_i<m_j$. Hence $m_i=-1$ and $m_j=1$.

Since $\vp(\vx_+)=\vp(\vx_-)=\vq$, \Cref{lem:mean-variance} gives $\norm{\vg(\vx_+)}=\norm{\vg(\vx_-)}=\sigma(\vq)>0$. So by the first case of \eqref{eq:vector-multiplier},
\[
 \mathcal{A}_{\RRGD}(\vx_+)=m_i\sqrt{q_i}\,\vu_i+m_j\sqrt{q_j}\,\vu_j=\vx_-,
 \qquad
 \mathcal{A}_{\RRGD}(\vx_-)=-m_i\sqrt{q_i}\,\vu_i+m_j\sqrt{q_j}\,\vu_j=\vx_+.
\]
Hence $\vx_+$ and $\vx_-$ are the pendulum extreme points of $\mathcal{A}_{\RRGD}$.

We now prove (b). Let $\vx_+$ and $\vx_-$ be the pendulum extreme points of $\mathcal{A}_{\RRGD}$, that is, $\mathcal{A}_{\RRGD}(\vx_+)=\vx_-$ and $\mathcal{A}_{\RRGD}(\vx_-)=\vx_+$. Since $\vx_+\ne\vx_-$, we have $\vg(\vx_+)\ne\vzero$ and $\vg(\vx_-)\ne\vzero$. For a unit vector $\vx$ with $\vg(\vx)\ne\vzero$, \Cref{lem:mean-variance} gives $\vlambda^\top\vp(\vx)=\vx^\top\mA\vx$ and $\sigma(\vp(\vx))=\norm{\vg(\vx)}$, so by \eqref{eq:vector-multiplier}, for every $l\in[n]$,
\begin{equation}\label{eq:pendulum-multiplier}
 \mP_l\,\mathcal{A}_{\RRGD}(\vx)=m_l(\vx)\,\mP_l\vx,
 \qquad\text{where}\quad
 m_l(\vx)=\frac{\vx^\top\mA\vx+\norm{\vg(\vx)}^\alpha/c-\lambda_l}{\sqrt{\norm{\vg(\vx)}^2+\norm{\vg(\vx)}^{2\alpha}/c^2}} .
\end{equation}
For a fixed $\vx$, $m_l(\vx)$ is strictly decreasing in $\lambda_l$. Moreover, $m_l(\vx)$ depends on $\vx$ only through $\vx^\top\mA\vx$ and $\norm{\vg(\vx)}$. We show that $\vx_+$ and $\vx_-$ have the same values of $\vx^\top\mA\vx$ and of $\norm{\vg(\vx)}$, so that $m_l(\vx_+)=m_l(\vx_-)$ for every $l$.

We first show that $\norm{\vg(\vx_+)}=\norm{\vg(\vx_-)}$. Let $\eta_+=\eta(\vx_+) = c\norm{\vg(\vx_+)}^{-\alpha}$ and $\eta_- = \eta(\vx_-)=c\norm{\vg(\vx_-)}^{-\alpha}$ be the stepsizes at $\vx_+$ and $\vx_-$. By the definition of $\mathcal{A}_{\RRGD}$, and since $\vg(\vx_+)\perp\vx_+$ and $\vg(\vx_-)\perp\vx_-$, the steps from $\vx_+$ and from $\vx_-$ are
\begin{equation}\label{eq:pendulum-steps}
 \vx_-=\frac{\vx_+-\eta_+\vg(\vx_+)}{\sqrt{1+\eta_+^2\norm{\vg(\vx_+)}^2}},
 \qquad
 \vx_+=\frac{\vx_--\eta_-\vg(\vx_-)}{\sqrt{1+\eta_-^2\norm{\vg(\vx_-)}^2}}.
\end{equation}
The step from $\vx_+$ moves $\vx_+$ to $\vx_-$, and the step from $\vx_-$ moves $\vx_-$ back to $\vx_+$, \new{so both steps rotate the vector by the same angle.}
We compute the cosine of the angle between $\vx_+$ and $\vx_-$ twice, once from each step: multiplying the expression for $\vx_-$ in \eqref{eq:pendulum-steps} by $\vx_+^\top$, and the expression for $\vx_+$ by $\vx_-^\top$, gives
\begin{equation}\label{eq:pendulum-cosine}
\begin{aligned}
 \vx_+^\top\vx_-&=\frac{\vx_+^\top\bigl(\vx_+-\eta_+\vg(\vx_+)\bigr)}{\sqrt{1+\eta_+^2\norm{\vg(\vx_+)}^2}}=\frac{1}{\sqrt{1+c^2\norm{\vg(\vx_+)}^{2(1-\alpha)}}},\\
 \vx_-^\top\vx_+&=\frac{\vx_-^\top\bigl(\vx_--\eta_-\vg(\vx_-)\bigr)}{\sqrt{1+\eta_-^2\norm{\vg(\vx_-)}^2}}=\frac{1}{\sqrt{1+c^2\norm{\vg(\vx_-)}^{2(1-\alpha)}}},
\end{aligned}
\end{equation}
where the second equalities use $\vx_+^\top\vg(\vx_+)=0$ and $\eta_+\norm{\vg(\vx_+)}=c\norm{\vg(\vx_+)}^{1-\alpha}$, and the same for $\vx_-$. Since $\vx_-^\top\vx_+=\vx_+^\top\vx_-$, \eqref{eq:pendulum-cosine} gives $\norm{\vg(\vx_+)}^{1-\alpha}=\norm{\vg(\vx_-)}^{1-\alpha}$, and since $\alpha<1$, we get $\norm{\vg(\vx_+)}=\norm{\vg(\vx_-)}$.

Next, we show that $\vx_+^\top\mA\vx_+=\vx_-^\top\mA\vx_-$. Let $\mu_+=\vx_+^\top\mA\vx_+$ and $\mu_-=\vx_-^\top\mA\vx_-$. Since $\norm{\vg(\vx_+)}=\norm{\vg(\vx_-)}$, the stepsizes $\eta_+$ and $\eta_-$ are equal, and we denote them by $\eta$. By \eqref{eq:pendulum-cosine}, the denominators in \eqref{eq:pendulum-steps} both equal $1/(\vx_+^\top\vx_-)$. So, using $\vg(\vx_+)=\mA\vx_+-\mu_+\vx_+$ and $\vg(\vx_-)=\mA\vx_--\mu_-\vx_-$ from \eqref{eq:riemannian-gradient}, the steps \eqref{eq:pendulum-steps} become
\[
 \vx_-=(\vx_+^\top\vx_-)\bigl((1+\eta\mu_+)\,\vx_+-\eta\mA\vx_+\bigr),
 \qquad
 \vx_+=(\vx_+^\top\vx_-)\bigl((1+\eta\mu_-)\,\vx_--\eta\mA\vx_-\bigr).
\]
Multiplying the expression for $\vx_-$ by $\vx_-^\top$, and the expression for $\vx_+$ by $\vx_+^\top$, gives
\begin{align*}
 1=\vx_-^\top\vx_-&=(\vx_+^\top\vx_-)\bigl((1+\eta\mu_+)\,\vx_+^\top\vx_--\eta\,\vx_-^\top\mA\vx_+\bigr),\\
 1=\vx_+^\top\vx_+&=(\vx_+^\top\vx_-)\bigl((1+\eta\mu_-)\,\vx_+^\top\vx_--\eta\,\vx_+^\top\mA\vx_-\bigr).
\end{align*}
When we subtract the two equations, the terms with $\vx_-^\top\mA\vx_+$ and $\vx_+^\top\mA\vx_-$ cancel, since $\mA$ is symmetric, and we get $\eta\,(\vx_+^\top\vx_-)^2(\mu_+-\mu_-)=0$. Since $\eta>0$ and $\vx_+^\top\vx_->0$ by \eqref{eq:pendulum-cosine}, we get $\mu_+=\mu_-$.

Finally, we show that $\vx_+$ and $\vx_-$ are of the stated form. Since $\vx_+^\top\mA\vx_+=\vx_-^\top\mA\vx_-$ and $\norm{\vg(\vx_+)}=\norm{\vg(\vx_-)}$, we have $m_l(\vx_+)=m_l(\vx_-)$ for every $l$, which we denote by $m_l$. Applying \eqref{eq:pendulum-multiplier} with $\vx=\vx_+$ and with $\vx=\vx_-$ then gives
\[
 \mP_l\vx_-=m_l\,\mP_l\vx_+,
 \qquad
 \mP_l\vx_+=m_l\,\mP_l\vx_-,
 \qquad\text{so}\quad
 \mP_l\vx_+=m_l^2\,\mP_l\vx_+ .
\]
Hence $m_l\in\{-1,1\}$ for every $l$ with $\mP_l\vx_+\ne\vzero$. Since $m_l$ is strictly decreasing in $\lambda_l$, we have $m_l=-1$ for at most one $l$ and $m_l=1$ for at most one $l$, so $\mP_l\vx_+\ne\vzero$ for at most two indices $l$. Since $\vg(\vx_+)\ne\vzero$, the vector $\vx_+$ is not an eigenvector, so $\mP_l\vx_+\ne\vzero$ for exactly two indices $i$ and $j$, where $\lambda_i>\lambda_j$. Let $q_i=\norm{\mP_i\vx_+}^2$ and $q_j=\norm{\mP_j\vx_+}^2$, and let $\vu_i=\mP_i\vx_+/\sqrt{q_i}$ and $\vu_j=\mP_j\vx_+/\sqrt{q_j}$, which are unit vectors in the eigenspaces of $\lambda_i$ and $\lambda_j$, so that $\vx_+=\sqrt{q_i}\,\vu_i+\sqrt{q_j}\,\vu_j$. Since $\lambda_i>\lambda_j$, we have $m_i<m_j$, so
\[
 m_i=-1,\quad m_j=1
 \quad\Longrightarrow\quad
 \vx_-=m_i\sqrt{q_i}\,\vu_i+m_j\sqrt{q_j}\,\vu_j=-\sqrt{q_i}\,\vu_i+\sqrt{q_j}\,\vu_j .
\]
Hence $\vp(\vx_+)=\vp(\vx_-)=q_i\ve_i+q_j\ve_j$. Since $\vp(\vx_-)=T_{\alpha,c}(\vp(\vx_+))$ by \Cref{prop:weight-map}, we get $q_i\ve_i+q_j\ve_j=T_{\alpha,c}(q_i\ve_i+q_j\ve_j)$, that is, $q_i\ve_i+q_j\ve_j$ is a fixed point of $T_{\alpha,c}$. This completes the proof.
\end{proof}

\Cref{lem:pendulum-points-are-fixed-points} above implies that\new{, in the \ref{eq:quasi-nonstable-parameter-regime} regime,} to characterize the pendulum extreme points, we only need to study the fixed points of the map $T_{\alpha,c}$ defined in \ref{eq:weight-map}, which we do in the following \Cref{lem:full-characterization-fixed-points}. \Cref{lem:full-characterization-fixed-points} indicates that the target  $\vx^\star_+,\vx^\star_-$ are not the only pair of pendulum extreme points, and 
\nameref{alg:rrgd} can be trapped in pendulum motion at points other than $\vx^\star_+,\vx^\star_-$. This is the reason that we cannot obtain a global convergence guarantee for \nameref{alg:rrgd}. 
\begin{proposition}[Fixed Points of the Weight Map]\label{lem:full-characterization-fixed-points}
Let $T_{\alpha,c}:\Delta_n\to\Delta_n$ be the weight map defined in \ref{eq:weight-map}.
    When the parameters $(\alpha,c)$ are in the   \ref{eq:nonstable-parameter-regime} parameter regime, then the fixed points of $T_{\alpha,c}(\vp)$ are the following:
\begin{enumerate}
        \item The vertices $\ve_i,i\in[n]$ of the simplex $\Delta_n$;
        \item Any point $\vq^{(i,j)}\eqdef q_i\ve_i + q_j\ve_j\in\Delta_n$, $i,j\in[n]$, \new{with $q_i,q_j>0$,} satisfying the following \emph{fixed point condition}
        \begin{equation}\label{eq:pair-fixed-point-weights}
 \vlambda^\top\vq+\frac{\sigma(\vq)^\alpha}{c}=\frac{\lambda_i+\lambda_j}{2}. \tag{FixPointCond} \end{equation} \end{enumerate}

Additionally, under the same parameter regime,
\begin{enumerate}
\setcounter{enumi}{2}
    \item there always exists a weight $\vq^{(1,n)} = q_1\ve_1 + q_n\ve_n\in\Delta_n$ \new{with $q_1,q_n>0$} satisfying \ref{eq:pair-fixed-point-weights};
\item for any index pair $(i,j)$, there can be at most one  $\vq^{(i,j)} = q_i\ve_i + q_j\ve_j\in\Delta_n$ satisfying \ref{eq:pair-fixed-point-weights}.
\end{enumerate}

    Correspondingly, when the parameters $(\alpha,c)$ are in the \new{\ref{eq:quasi-nonstable-parameter-regime} parameter regime}, the pendulum extreme points of \nameref{alg:rrgd} are
    \begin{align*}
        \vx^{(i,j)}_+ =\sqrt{q_i}\,\vu_i+\sqrt{q_j}\,\vu_j,
 \qquad
 \vx^{(i,j)}_- =-\sqrt{q_i}\,\vu_i+\sqrt{q_j}\,\vu_j,
    \end{align*}
    where $\vq^{(i,j)} = q_i\ve_i + q_j\ve_j\in\Delta_n$ satisfies \ref{eq:pair-fixed-point-weights}. 
\end{proposition}
\begin{proof}
    First, we observe that for every vertex $\ve_j$, $j\in[n]$, the variance $\sigma(\ve_j)^2 = (\lambda_j - \vlambda^\top\ve_j)^2 = 0$, therefore, by the weight update map \eqref{eq:weight-map}, it holds that $T_{\alpha,c}(\ve_j) = \ve_j$. In other words, every vertex of $\Delta_n$ is a fixed point of the map $T_{\alpha,c}$. 

    Next, we show that every point $\vq^{(i,j)} = q_i\ve_i + q_j\ve_j$ satisfying \ref{eq:pair-fixed-point-weights} is a fixed point of the map $T_{\alpha,c}$. Suppose for now that such weights exist.
\new{Since $q_i,q_j>0$ and $\lambda_i\neq\lambda_j$, we have $\sigma(\vq^{(i,j)})^2=q_iq_j(\lambda_i-\lambda_j)^2>0$, so the weight mapping $T_{\alpha,c}(\vq^{(i,j)})$ equals:}
    \begin{align*}
        [T_{\alpha,c}(\vq^{(i,j)})]_l = [\vq^{(i,j)}]_l\,\dfrac{\bigl(\vlambda^\top\vq^{(i,j)}+\sigma(\vq^{(i,j)})^\alpha/c-\lambda_l\bigr)^2}
             {\sigma(\vq^{(i,j)})^2+\sigma(\vq^{(i,j)})^{2\alpha}/c^2}, \;l\in\{i,j\},\; [T_{\alpha,c}(\vq^{(i,j)})]_l = 0,\;l\notin\{i,j\}.
    \end{align*}
\new{Moreover, the variance satisfies
    \begin{align}\label{eq:pair-fixed-point-variance}
        \sigma(\vq^{(i,j)})^2
        &=q_iq_j(\lambda_i-\lambda_j)^2
        =\bigl(q_j(\lambda_i-\lambda_j)\bigr)\bigl(q_i(\lambda_i-\lambda_j)\bigr)
        =\bigl(\lambda_i-\vlambda^\top\vq^{(i,j)}\bigr)\bigl(\vlambda^\top\vq^{(i,j)}-\lambda_j\bigr)\nonumber\\
        &=\Bigl(\frac{\lambda_i-\lambda_j}{2}+\frac{\sigma(\vq^{(i,j)})^\alpha}{c}\Bigr)\Bigl(\frac{\lambda_i-\lambda_j}{2}-\frac{\sigma(\vq^{(i,j)})^\alpha}{c}\Bigr)
        =\Bigl(\frac{\lambda_i-\lambda_j}{2}\Bigr)^2-\frac{\sigma(\vq^{(i,j)})^{2\alpha}}{c^2},
    \end{align}
    where the third equality holds since $\vlambda^\top\vq^{(i,j)}=q_i\lambda_i+q_j\lambda_j$ and $q_i+q_j=1$, and the fourth substitutes $\vlambda^\top\vq^{(i,j)}=(\lambda_i+\lambda_j)/2-\sigma(\vq^{(i,j)})^\alpha/c$ from \ref{eq:pair-fixed-point-weights}.
    Plugging \ref{eq:pair-fixed-point-weights} into the numerator and \eqref{eq:pair-fixed-point-variance} into the denominator of $[T_{\alpha,c}(\vq^{(i,j)})]_l$, $l\in\{i,j\}$, we obtain:}
    \begin{align*}
        [T_{\alpha,c}(\vq^{(i,j)})]_l =[\vq^{(i,j)}]_l\,\dfrac{\bigl((\lambda_i + \lambda_j)/2 -\lambda_l\bigr)^2}
             {((\lambda_i-\lambda_j)/2)^2} = [\vq^{(i,j)}]_l. 
    \end{align*}
    Thus, we obtain that $\vq^{(i,j)}$ is a fixed point of $T_{\alpha,c}$.

    We next prove the other direction, that is, when the parameters $(\alpha, c)$ are in the unstable regime \eqref{eq:nonstable-parameter-regime}, every non-vertex fixed point of $T_{\alpha,c}$ must satisfy \ref{eq:pair-fixed-point-weights} and has the form $\vq^{(i,j)}$ for some $i,j\in[n]$ with $\lambda_i>\lambda_j$. To this end, suppose $\vq$ is a fixed point of $T_{\alpha,c}$ and it is not a vertex. Then for any $l\in[n]$ such that $q_l\neq 0$, by the update rule \ref{eq:weight-map} it must hold:
    \begin{align*}
        [T_{\alpha,c}(\vq)]_l = q_l \,\dfrac{\bigl(\vlambda^\top\vq+\sigma(\vq)^\alpha/c-\lambda_l\bigr)^2}
             {\sigma(\vq)^2+\sigma(\vq)^{2\alpha}/c^2} = q_l \;\Rightarrow \; \bigl(\vlambda^\top\vq+\sigma(\vq)^\alpha/c-\lambda_l\bigr)^2 = \sigma(\vq)^2+\sigma(\vq)^{2\alpha}/c^2.
    \end{align*}
    Taking the square roots, the equality above becomes:
    \begin{align}\label{eq:fixed-point-condition}
        \lambda_l=\vlambda^\top\vq+\frac{\sigma(\vq)^\alpha}{c}
  \pm\Bigl(\sigma(\vq)^2+\frac{\sigma(\vq)^{2\alpha}}{c^2}\Bigr)^{1/2}.
    \end{align}
    Since the right-hand side of the equality above only takes two values, this implies that there can be at most two indices $l\in\{i,j\}$ such that $q_l\neq 0$; and since $\vq$ is not a vertex on the simplex, we further have that there are exactly two indices $l\in\{i,j\}$ with $q_l\neq 0$. Hence $\vq = q_i\ve_i + q_j\ve_j$. Arrange $i,j\in[n]$ so that $\lambda_i$ takes the larger value in the right-hand side of \eqref{eq:fixed-point-condition}.
Then, since $\lambda_i,\lambda_j$ satisfy \eqref{eq:fixed-point-condition}, we obtain:
    \begin{align*}
        \lambda_i + \lambda_j = 2\bigg(\vlambda^\top\vq+\frac{\sigma(\vq)^\alpha}{c}\bigg). \end{align*}
\new{Dividing both sides by two gives \ref{eq:pair-fixed-point-weights}.}

    We still need to argue that in the \ref{eq:nonstable-parameter-regime} parameter regime, the condition \ref{eq:pair-fixed-point-weights} has solutions. 
\begin{claim}
        When $(\alpha,c)$ is in the \ref{eq:nonstable-parameter-regime} regime, there always exists a weight $\vq^{(1,n)} = q_1\ve_1 + q_n\ve_n\in\Delta_n$ \new{with $q_1,q_n>0$} satisfying \ref{eq:pair-fixed-point-weights}.
    \end{claim}
    \begin{proof}
    For $\vq^{(1,n)}$, we have $\vlambda^\top\vq^{(1,n)} = (\lambda_1 - \lambda_n) q_1 + \lambda_n$ and $\sigma(\vq^{(1,n)})^2 =  q_1 (1 - q_1)(\lambda_1 - \lambda_n)^2$. 
    
    Consider first $c = \infty$, i.e., $1/c = 0$. In this setting, it is immediate that $q_1 = q_n = 1/2$ satisfies \ref{eq:pair-fixed-point-weights}.
    Now consider $c<\infty$.  By \ref{eq:pair-fixed-point-weights}, $q_1$ should satisfy
    \begin{align*}
         q_1^{\alpha/2} (1 - q_1)^{\alpha/2} (\lambda_1 - \lambda_n)^{\alpha} =  c\frac{\lambda_1 - \lambda_n}{2}(1 - 2q_1). \end{align*}
    Suppose first $\alpha = 0$. Since $(\alpha,c)$ is in the \ref{eq:nonstable-parameter-regime} regime, $c(\lambda_1 - \lambda_n)/2>1$. Then $q_1 = \frac{1}{2}(1 - \frac{2}{c(\lambda_1 - \lambda_n)})>0$ is the solution to \ref{eq:pair-fixed-point-weights}. Now suppose $\alpha>0$ and let $l(q) = q^{\alpha/2} (1 - q)^{\alpha/2} (\lambda_1 - \lambda_n)^{\alpha}$ and $r(q) = c\frac{\lambda_1 - \lambda_n}{2}(1 - 2q)$. Then on the interval $q\in[0,1/2]$, $l(q)$ is an increasing function from $l(0) = 0$ to $l(1/2) = ((\lambda_1 - \lambda_n)/2)^{\alpha}>0$. On the other hand, on the interval $[0,1/2]$, $r(q)$ is a decreasing function from $r(0) = c(\lambda_1 - \lambda_n)/2 > 0$ to $r(1/2) = 0$. Thus, the equality above must have a unique solution $q_1\in(0,1/2)$.
\end{proof}

    For the uniqueness of the solution $\vq^{(i,j)}$, \new{we may assume $\lambda_i>\lambda_j$ (otherwise swap $i$ and $j$). For a weight $\vq=q_i\ve_i+q_j\ve_j\in\Delta_n$, we have $\vlambda^\top\vq=(\lambda_i-\lambda_j)q_i+\lambda_j$ and $\sigma(\vq)^2=q_i(1-q_i)(\lambda_i-\lambda_j)^2$. If $\vq$ satisfies \ref{eq:pair-fixed-point-weights}, then $\vlambda^\top\vq\le(\lambda_i+\lambda_j)/2$ since $\sigma(\vq)^\alpha/c\ge0$, that is, $q_i\le1/2$. On the interval $q_i\in[0,1/2]$, $\vlambda^\top\vq$ is strictly increasing and $\sigma(\vq)$ is nondecreasing, so $\vlambda^\top\vq+\sigma(\vq)^\alpha/c$ is strictly increasing. Hence at most one weight $q_i\ve_i+q_j\ve_j\in\Delta_n$ satisfies \ref{eq:pair-fixed-point-weights}.}

    Finally, since we proved in \Cref{lem:pendulum-points-are-fixed-points} that when $(\alpha,c)$ is in the \new{\ref{eq:quasi-nonstable-parameter-regime} regime}, the pendulum extreme points of \nameref{alg:rrgd} are exactly the non-vertex fixed points of $T_{\alpha,c}$, by the inverse of $\vp(\vx^{(i,j)}) = \vq^{(i,j)}$, we immediately obtain that the pendulum extreme points of \nameref{alg:rrgd} are 
    \begin{align*}
        \vx^{(i,j)}_+ =\sqrt{q_i}\,\vu_i+\sqrt{q_j}\,\vu_j,
 \qquad
 \vx^{(i,j)}_- =-\sqrt{q_i}\,\vu_i+\sqrt{q_j}\,\vu_j,
    \end{align*}
    with values $q_i,q_j$ defined in $\vq^{(i,j)}$ above.
\end{proof}

\Cref{lem:pendulum-motion-RRGD-target-plane} is a direct corollary of \Cref{lem:full-characterization-fixed-points}, which we restate and prove below:
\extremePointsRRGDonEdge*
\begin{proof}
\new{By the assumptions, $(\alpha,c)$ is in the \ref{eq:nonstable-parameter-regime} regime, and we apply \Cref{lem:full-characterization-fixed-points} with $i=1$ and $j=n$. Exactly one weight $\vp^\star=p_1^\star\ve_1+p_n^\star\ve_n\in\Delta_n$ with $p_1^\star,p_n^\star>0$ satisfies \ref{eq:pair-fixed-point-weights}, which is the condition in \Cref{lem:pendulum-motion-RRGD-target-plane}, and by \Cref{lem:pendulum-points-are-fixed-points}(a) the corresponding vectors $\vx^\star_\pm=\pm\sqrt{p_1^\star}\,\vu_1+\sqrt{p_n^\star}\,\vu_n$ are pendulum extreme points of $\mathcal{A}_{\RRGD}$.}
\end{proof}

\subsection{The Implicit Convex Potential}

After deriving the implicit algorithm update on the simplex \eqref{eq:weight-map} and characterizing its fixed points, we move on to our second main result, that is, \nameref{alg:rrgd} is implicitly running natural gradient descent on an implicit convex potential on the simplex domain. We will first derive this potential via reverse engineering the KKT condition on the simplex; then we show that the weight update map $T_{\alpha,c}$ defined in \ref{eq:weight-map} can be expressed as a natural gradient descent step.

\subsubsection{Deriving the Implicit Potential}
The Rayleigh quotient $f(\vx) = (1/2)\vx^\top\mA\vx$ projected onto the simplex, $\bar{f}(\vp) = (1/2)\vlambda^\top\vp$ is not minimized at our target weight $\vp^\star$. By
\Cref{lem:mean-variance}, minimizing it means minimizing the mean
$\vlambda^\top\vp$, which is smallest at the vertex $\ve_n$. By contrast,
$\vp^\star$ has a larger mean, but it spreads the weight to both ends of
the spectrum: its standard deviation is
$\sigma(\vp^\star)=(p_1^\star p_n^\star(\lambda_1 - \lambda_n)^2)^{1/2}>0$, while it is zero at
$\ve_n$. This suggests that RRGD balances a small mean against a large
standard deviation. We therefore look for a potential of the form
\[
 E(\vp)=\frac{\vlambda^\top\vp}{c}-\psi(\sigma(\vp))
\]
with an increasing function $\psi$, chosen so that $\vp^\star$ minimizes
$E$.
If $E(\vp)$ were minimized at $\vp^\star$, it would satisfy the following KKT conditions:
\begin{fact}[KKT on Simplex]\label{fct:KKT-simplex}
    Let $\vp^\star = (p^\star_1,\dots,p^\star_n)\in\Delta_n$ be a minimizer of a differentiable function $E(\vp)$ on the simplex $\Delta_n$. Then, there exists a constant $\beta$ such that:
    \begin{align*}
       \partial_i E(\vp^\star)= \beta,  \forall i\in[n], p^\star_i\neq 0; \;\text{and }\;  \partial_i E(\vp^\star) \geq \beta, \forall i\in[n], p^\star_i = 0.
    \end{align*}
\end{fact}

By
\Cref{lem:pendulum-motion-RRGD-target-plane}, $\vp^\star$ is the point on the edge that
satisfies $\vlambda^\top\vp^\star+\sigma(\vp^\star)^\alpha/c=(\lambda_1 + \lambda_n)/2$ \eqref{eq:pair-fixed-point-weights}. 
We therefore choose $\psi$ so that the equation
$\partial_1E(\vp^\star)=\partial_nE(\vp^\star)$ is \textbf{equivalent} to
\ref{eq:pair-fixed-point-weights}. This is where
RRGD enters the construction: 
there can be infinitely many potentials $E$ that are convex and minimized at $\vp^\star$; however, there is only one of them whose KKT condition is equivalent to the fixed point condition \eqref{eq:pair-fixed-point-weights} of the weight map $T_{\alpha,c}(\vp)$ (the implicit algorithm on the simplex).

Since for any weight $\vp\in\Delta_n$ it holds
$\partial_i(\vlambda^\top\vp)=\lambda_i$ and
$\partial_i(\sigma(\vp)^2)=(\lambda_i-\vlambda^\top\vp)^2$, by the
chain rule, we obtain
\[
 \partial_iE(\vp)
 =\frac{\lambda_i}{c}
  -\psi'(\sigma(\vp))\,\frac{(\lambda_i-\vlambda^\top\vp)^2}{2\sigma(\vp)}.
\]
Therefore, when $\vp = \vp^\star$ \[
 \partial_1E(\vp^\star)-\partial_nE(\vp^\star)
 =\frac{\lambda_1 - \lambda_n}{c}+\frac{\psi'(\sigma(\vp^\star))}{2\sigma(\vp^\star)}\,(\lambda_1 - \lambda_n)(2\vlambda^\top\vp^\star - (\lambda_1 + \lambda_n)) .
\]
This vanishes exactly when
$\vlambda^\top\vp^\star + \sigma(\vp^\star)/(c\,\psi'(\sigma(\vp^\star))) = (\lambda_1 + \lambda_n)/2$, while
\ref{eq:pair-fixed-point-weights} says $\vlambda^\top\vp^\star+\sigma(\vp^\star)^\alpha/c=(\lambda_1 + \lambda_n)/2$. 
The
two equations are the same if $\psi'(r)=r^{1-\alpha}$ for $r>0$, and
integrating gives $\psi(r)=r^{2-\alpha}/(2-\alpha)$. 
We therefore obtain the potential we are looking for:
\[
 E(\vp)=\frac{\vlambda^\top\vp}{c}-\frac{\sigma(\vp)^{2-\alpha}}{2-\alpha}.
\]

By \Cref{lem:mean-variance}, $\sigma(\vp(\vx)) = \|\vg(\vx)\|$. Therefore, the potential is, in terms of $\vx$, the
Rayleigh quotient divided by $c$ minus a power of the gradient norm:
\[
 \Phi(\vx) = E(\vp(\vx))=\frac{\vx^\top\mA\vx}{c}-\frac{\norm{\vg(\vx)}^{2-\alpha}}{2-\alpha}.
\]
For $\RRGD_\infty$, where $1/c=0$, only the second term remains. Since
$\RRGD_\infty$ does not depend on $\alpha$, we may take this term with any
$\alpha\in[0,1]$ as its potential.

\begin{lemma}[The Implicit Convex Potential on the Simplex]\label{prop:potential-minimum}
    Let $(\alpha,c)$ be parameters in the  \ref{eq:nonstable-parameter-regime} regime. Define
    \begin{align}\label{eq:potential}
        E(\vp)\eqdef \frac{\vlambda^\top\vp}{c}-\frac{\sigma(\vp)^{2-\alpha}}{2-\alpha}.
    \end{align}
    Then,  $E(\vp)$ is a convex function on $\Delta_n$ and has a unique minimizer at the target $\vp^\star$. Furthermore, for any $\vp\in\Delta_n$:
    \begin{equation}\label{eq:kkt-bound}
 E(\vp)-E(\vp^\star)
 \ge\sum_{i=2}^{n-1}\frac{(\lambda_1 - \lambda_i)(\lambda_i - \lambda_n)}{2(\lambda_1 - \lambda_n)^\alpha (p_1^\star p_n^\star)^{\alpha/2}}\,p_i.
\end{equation}
\end{lemma}
\begin{proof}
Expanding the square in the definition of $\sigma(\vp)$ gives
$\sigma(\vp)^2=\sum_ip_i\lambda_i^2-(\vlambda^\top\vp)^2$, a linear
function of $\vp$ minus the square of a linear function. So
$\sigma(\vp)^2$ is concave on $\Delta_n$, and it is nonnegative there. The
function $u\mapsto u^{1-\alpha/2}$ is increasing and concave on
$[0,\infty)$, and an increasing concave function of a concave function is
concave, so $\sigma(\vp)^{2-\alpha}=(\sigma(\vp)^2)^{1-\alpha/2}$ is
concave. Hence $E$, a linear function minus a positive multiple of
$\sigma(\vp)^{2-\alpha}$, is convex.

Next we prove \eqref{eq:kkt-bound} and show $E(\vp)$ has a unique minimizer at $\vp^\star$ on the simplex. Note that 
\[
 \partial_i\bigl(\sigma(\vp)^2\bigr)
 =(\lambda_i-\vlambda^\top\vp)^2
  -2\lambda_i\sum_jp_j(\lambda_j-\vlambda^\top\vp)
 =(\lambda_i-\vlambda^\top\vp)^2.
\]
    Directly computing the gradient, we have \begin{align}\label{eq:potential-partials}
        \partial_i E(\vp) = \frac{\lambda_i}{c} - \frac{(\lambda_i - \vlambda^\top\vp)^2}{2\sigma(\vp)^{\alpha}}.
    \end{align}
Since
$(\lambda_i-\vlambda^\top\vp^\star)^2-(\lambda_1-\vlambda^\top\vp^\star)^2
=(\lambda_i-\lambda_1)(\lambda_i + \lambda_1-2\vlambda^\top\vp^\star)$, using \eqref{eq:potential-partials}, for every $i$: 
\[
 \partial_iE(\vp^\star)-\partial_1E(\vp^\star)
 =\frac{\lambda_1-\lambda_i}{2\sigma(\vp^\star)^\alpha}
  \Bigl(\lambda_1 + \lambda_i-2\vlambda^\top\vp^\star-\frac{2\sigma(\vp^\star)^\alpha}{c}\Bigr).
\]
By the characterization of the target weight (\Cref{lem:pendulum-motion-RRGD-target-plane}), $\vp^\star$ satisfies \ref{eq:pair-fixed-point-weights}:
$\vlambda^\top\vp^\star+\sigma(\vp^\star)^\alpha/c=(\lambda_1 + \lambda_n)/2$. 
In addition, plugging in $\sigma(\vp^\star)^2=(\lambda_1 - \lambda_n)^2p_1^\star p_n^\star$
from \Cref{lem:pendulum-motion-RRGD-target-plane}, we have
\begin{equation}\label{eq:kkt-difference}
 \partial_iE(\vp^\star)-\partial_1E(\vp^\star)
 =\frac{(\lambda_1 - \lambda_i)(\lambda_i - \lambda_n)}{2(\lambda_1 - \lambda_n)^\alpha (p_1^\star p_n^\star)^{\alpha/2}}.
\end{equation}
This is zero for $i=1$ and $i=n$, and it is positive for $1<i<n$, because
the intermediate eigenvalues lie strictly between $\lambda_n$ and $\lambda_1$.
So
$\vp^\star$ satisfies the KKT conditions: we imposed the equality
$\partial_1E(\vp^\star)=\partial_nE(\vp^\star)$ when choosing $\psi$, and
the inequalities for $1<i<n$ hold strictly. Convexity turns these
conditions into a lower bound on $E$: for every $\vp\in\Delta_n$,
\begin{align*}
 E(\vp)-E(\vp^\star)
 &\ge\sum_i\partial_iE(\vp^\star)(p_i-p_i^\star)
  =\sum_i\bigl(\partial_iE(\vp^\star)-\partial_1E(\vp^\star)\bigr)
   (p_i-p_i^\star)\\
 &=\sum_{i=2}^{n-1}\frac{(\lambda_1 - \lambda_i)(\lambda_i - \lambda_n)}{2(\lambda_1 - \lambda_n)^\alpha (p_1^\star p_n^\star)^{\alpha/2}}\,p_i .
\end{align*}
The first equality holds
because $\sum_i(p_i-p_i^\star)=0$. The second uses
\eqref{eq:kkt-difference}, which is zero for $i=1$ and $i=n$, and
$p_i^\star=0$ for $1<i<n$. This proves \eqref{eq:kkt-bound}. Its
coefficients are positive, so
$E(\vp)\ge E(\vp^\star)$, with equality only if $p_i=0$ for $1<i<n$, that
is, only if $\vp$ lies on the target edge $\Delta_n^{(1,n)}$.
On the edge, $\vp= p_1\ve_1 + (1 - p_1)\ve_n$, and $\sigma(\vp)^2 = (\lambda_1 - \lambda_n)^2 p_1(1-p_1)$. Therefore, on $\Delta_n^{(1,n)}$,
\begin{align*}
E(\vp) = E(p_1) = \new{\frac{\lambda_1 p_1 + \lambda_n (1 - p_1)}{c} - \frac{\bigl((\lambda_1 - \lambda_n)^2 p_1(1-p_1)\bigr)^{1-\alpha/2}}{2 - \alpha}}.
\end{align*}
This is a strictly convex function of $p_1$\new{: the first term is linear in $p_1$, and the second term is strictly convex because $u\mapsto u^{1-\alpha/2}$ is increasing and concave and $p_1(1-p_1)$ is strictly concave. So $\vp^\star$ is the only minimizer of $E$ on $\Delta_n^{(1,n)}$}. 
Thus, we conclude that $\vp^\star$ is the unique minimizer of $E$
in $\Delta_n$.
\end{proof}

\subsubsection{The Implicit Algorithm is Natural Gradient Descent}

We are now ready to show that the implicit algorithm on the simplex is, in fact, a natural gradient descent step on the potential $E(\vp)$. 
The natural gradient of $E(\vp)$, as we have defined it in \Cref{def:natural-gradient}, 
has the following coordinate representation according to \Cref{fact:ng-coordinates}:
\begin{equation*}
 (\ngrad E(\vp))_i
 =p_i\Bigl(\partial_iE(\vp)-\sum_jp_j\partial_j E(\vp)\Bigr).
\end{equation*}
Recall that on the simplex, \nameref{alg:rrgd} updates the weight vector via the weight map $\vp_{k+1} = T_{\alpha,c}(\vp_k)$ \eqref{eq:weight-map}.

\begin{proposition}[RRGD is natural gradient descent on the potential]
\label{prop:ng-update}
Let $(\alpha,c)$ be parameters in the \ref{eq:nonstable-parameter-regime} regime. Let $\vp_k\in\Delta_n$ with $\sigma(\vp_k)>0$, and let
$\vp_{k+1}=T_{\alpha,c}(\vp_k)$. Then
\begin{equation}\label{eq:ng-update}
 \vp_{k+1}-\vp_k=-2h(\vp_k)\ngrad E(\vp_k),
 \qquad\text{where}\qquad
 h(\vp)=\frac{\sigma(\vp)^\alpha}{\sigma(\vp)^2+\sigma(\vp)^{2\alpha}/c^2}. \tag{NGD}
\end{equation}
\end{proposition}

\begin{proof}
By Fact~\ref{fact:ng-coordinates} and the partial derivatives
\eqref{eq:potential-partials} of $E$, and since
$\sum_jp_{j,k}\lambda_j=\vlambda^\top\vp_k$ and
$\sum_jp_{j,k}(\lambda_j-\vlambda^\top\vp_k)^2=\sigma(\vp_k)^2$, the
natural gradient has the coordinates
\[
 (\ngrad E(\vp_k))_i
 =p_{i,k}\Bigl(\frac{\lambda_i-\vlambda^\top\vp_k}{c}
  -\frac{(\lambda_i-\vlambda^\top\vp_k)^2-\sigma(\vp_k)^2}{2\sigma(\vp_k)^\alpha}\Bigr).
\]
On the other hand, writing
$\vlambda^\top\vp_k+\sigma(\vp_k)^\alpha/c-\lambda_i
=\sigma(\vp_k)^\alpha/c-(\lambda_i-\vlambda^\top\vp_k)$ in the weight
map \eqref{eq:weight-map} and expanding the square gives
\[
 p_{i,k+1}-p_{i,k}
 =p_{i,k}\,\frac{(\lambda_i-\vlambda^\top\vp_k)^2-\sigma(\vp_k)^2
            -2\sigma(\vp_k)^\alpha(\lambda_i-\vlambda^\top\vp_k)/c}
           {\sigma(\vp_k)^2+\sigma(\vp_k)^{2\alpha}/c^2}.
\]
Factoring $-2\sigma(\vp_k)^\alpha$ out of the numerator gives
\[
 p_{i,k+1}-p_{i,k}
 =-\frac{2\sigma(\vp_k)^\alpha}{\sigma(\vp_k)^2+\sigma(\vp_k)^{2\alpha}/c^2}\,
  p_{i,k}\Bigl(\frac{\lambda_i-\vlambda^\top\vp_k}{c}
  -\frac{(\lambda_i-\vlambda^\top\vp_k)^2-\sigma(\vp_k)^2}{2\sigma(\vp_k)^\alpha}\Bigr)
 =-2h(\vp_k)(\ngrad E(\vp_k))_i ,
\]
where the last step uses the coordinates of $\ngrad E(\vp_k)$ computed
above and the definition of $h$ in \eqref{eq:ng-update}.
\end{proof}

In terms of the weights, RRGD is thus natural gradient descent on the
potential $E$, which is convex on the simplex by
\Cref{prop:potential-minimum}. In terms of the iterates, RRGD
is a gradient method on the sphere, where the Rayleigh quotient is not
even geodesically convex outside a neighborhood of its
minimizers~\cite{alimisis2024geodesic}; the convex structure appears only
once we look at the weights. Our analysis builds on this structure.
By \Cref{fact:flow}, along the natural gradient flow $\dot\vp=-\ngrad E(\vp)$, both the potential and the KL divergence
$\mathrm{KL}(\vp^\star\|\vp)$ decrease. 
The step \eqref{eq:ng-update} is one explicit Euler step, with time step
$2h(\vp_k)$, of the natural gradient flow $\dot\vp=-\ngrad E(\vp)$.
Yet the results on the gradient flow cannot be converted to convergence guarantees for our natural gradient descent algorithm, due to the discretization error. 
Standard analyses of natural gradient descent on the simplex do not
apply directly either: they choose the stepsize by backtracking, reducing
the stepsize until the function
is sufficiently decreased~\cite{tseng2011interior,bomze2019hessian}.

\begin{remark}[Riemannian Gradient Descent and Natural Gradient Descent]\label{remark:converting-algorithms}
    It is common that a Riemannian gradient descent algorithm on $h(\vx), \vx\in\sS^{d-1}$ can be converted to another Riemannian natural gradient descent algorithm on $h(\phi(\vp))$ on the simplex under the Fisher metric, where $\phi:\vp\mapsto\vx$ is a diffeomorphism mapping from the positive simplex $\Delta_d^+$ to the positive orthant of the unit sphere via (suppose for simplicity the multiplicity of each eigenvalue of $\mA$ is 1):
    \begin{align}\label{eq:diffeomorphism}
     \phi(\vp) = \sum_{i=1}^d \sqrt{p_i}\vu_i, \;\phi:\Delta_d^+ \to\sS^{d-1}.   
    \end{align}
Indeed, we have the following fact showing that a Riemannian gradient descent step on $h(\vx)$ using the Exponential map on the sphere is equivalent to a natural gradient step on $h(\phi(\vp))$ using the Exponential map on the simplex. Here, the Exponential map is a canonical retraction that maps a tangent vector to a point on the manifold by following the geodesic with the prescribed initial velocity; see \cite{boumal2023introduction,lee2018introduction} for a formal definition.
    \begin{fact}
    Let $\phi:\Delta_d^+\to\sS^{d-1}$ be the function defined in \eqref{eq:diffeomorphism}. Let $h:\sS^{d-1}\to\R$ be a differentiable function and $\vx = \phi(\vp)$. Then for sufficiently small $\eta>0$
        it holds that $\phi(\mathrm{Exp}_{\vp}^{\Delta_d}(-\eta\nabla^{\mathrm{nat}}h(\phi(\vp)))) = \mathrm{Exp}_{\vx}^{\sS^{d-1}}(-(\eta/4)\nabla^{\mathrm{R}}h(\vx))$.
    \end{fact}
    \begin{proof}
        Let $F(\vp) = h(\phi(\vp))$. We first observe that: $\nabla^{\mathrm{R}} h(\vx) = 4D\phi(\vp)[\ngrad F(\vp)]$.
To prove this, note that $D\phi(\vp)[\vu] = \vu/(2\sqrt{\vp})$. Furthermore, by definition,
\begin{align*}
    \ngrad F(\vp) = \vp\odot(\nabla h(\phi(\vp))/(2\sqrt{\vp}) - (\nabla h(\phi(\vp))/(2\sqrt{\vp}))\cdot\vp).
\end{align*}
In other words, for any index $i$:
\begin{align*}
    (\ngrad F(\vp))_i = \frac{p_i}{2}\bigg(\partial_i h(\phi(\vp))/\sqrt{p_i} - \sum_{j=1}^d (\partial_j h(\phi(\vp))/\sqrt{p_j})p_j\bigg) = \frac{\sqrt{p_i}}{2}\partial_i h(\phi(\vp)) - \frac{p_i}{2}\sum_{j=1}^d \sqrt{p_j}\partial_j h(\phi(\vp)).
\end{align*}
Therefore, 
\begin{align*}
    (D\phi(\vp)[\ngrad F(\vp)])_i = \frac{1}{4}\partial_i h(\phi(\vp)) - \frac{1}{4}\sqrt{p_i}\sum_{j=1}^d \sqrt{p_j}\partial_j h(\phi(\vp)).
\end{align*}
Bringing in the fact that $\sqrt{p_i} = \vx\cdot\vu_i$, we obtain:
\begin{align*}
    4(D\phi(\vp)[\ngrad F(\vp)])_i = \partial_i h(\vx) - x_i(\vx^\top\nabla h(\vx)),
\end{align*}
and hence $\nabla^{\mathrm{R}} h(\vx) = 4D\phi(\vp)[\ngrad F(\vp)]$. 
Then, the equivalence of the Riemannian gradient steps follows directly from the naturality of the exponential map; see, for example, Proposition 5.20 from \cite{lee2018introduction}.
    \end{proof}

    However, it is surprising to see that our converted implicit algorithm on the simplex is a natural gradient descent without retraction (or Exponential map), on a potential $E(\vp)$ that is different from $f(\phi(\vp)) = \frac{1}{2}\vlambda^\top\vp$. Therefore, considering the implicit algorithm on the simplex is not for mere technical reasons --- it uncovers the hidden convex structure of the problem that \nameref{alg:rrgd} implicitly exploits. 
\end{remark}

\begin{remark}[Local Minima of Rayleigh Quotient, Fixed Points of (Implicit) RRGD, and Minimum of Implicit Potential]\label{rmk:stationarities}
    We comment on the different layers of `stationarity' encountered in this paper. 
    Regarding the local minima of the Rayleigh quotient $f(\vx) = (1/2)\vx^\top\mA\vx$, note first that $f(\vx)$ is not geodesically convex outside a small neighborhood of its
minimizers $\vu_n$, as argued in~\cite{alimisis2024geodesic}. In particular, any eigenvector $\vu_i, i\in[n]$ of $\mA$ is a stationary point: $\vg(\vu_i) = \vzero$. At these points, our algorithm \nameref{alg:rrgd} stalls.

These stationary points $\vu_i$ of the Rayleigh quotient on the sphere
correspond to the vertices $\ve_i$ of the simplex, which are the fixed points of the weight map $T_{\alpha,c}$ \eqref{eq:weight-map}. Yet, $\ve_i$ are not the only type of fixed points of $T_{\alpha,c}$ ---
the rest correspond to the pendulum extreme points of \nameref{alg:rrgd}. Thus, on the sphere, \nameref{alg:rrgd} exhibits different types of dynamics: it could converge and stop at a stationary point, or it could have pendulum motion at some extreme vectors; but on the simplex, the transformed implicit algorithm has only one type of limiting behavior, that is, converging to its fixed points. 
In order to show that \nameref{alg:rrgd} eventually performs the pendulum motion at the target pendulum extreme points $\vx^\star_+, \vx^\star_-$, we need to make sure it avoids both the stationary points (the eigenvectors $\vu_i$) and the other spurious extreme points.
On the simplex, the image is unified: it only requires arguing that the implicit algorithm \eqref{eq:weight-map} is not trapped at its spurious fixed points.

From the viewpoint of optimizing the convex potential $E(\vp)$, there seems to be a contradiction at the first glance. 
Because $E(\vp)$ is convex and has a unique minimizer $\vp^\star$, at any point $\vp\in\Delta_n$ that is not $\vp^\star$, $\nabla E(\vp)$ does not vanish. Therefore, for the {\it Euclidean} gradient descent on $E(\vp)$, there is no spurious fixed point of the map $\vp\mapsto \vp - \eta \nabla E(\vp)$.
However, the implicit algorithm \ref{eq:weight-map} is equivalent to the {\it natural} gradient descent on $E(\vp)$ \eqref{eq:ng-update}, which uses the natural gradient $\nabla^{\mathrm{nat}} E(\vp)$ for its updates. The natural gradient {\it can} vanish at points that are not the minimizer $\vp^\star$ of the potential $E(\vp)$.
These vanishing points are exactly the fixed points of the map $T_{\alpha,c}$.

The discussion above is restricted to the \ref{eq:quasi-nonstable-parameter-regime} parameter regime. 
When $(\alpha,c)$ are in the \ref{eq:ultra-nonstable-parameter-regime} regime, \new{the implicit algorithm might not converge to its fixed points and can be oscillating around the target. }
We provide further discussion in \Cref{subsec:obstruction-ultra-unstable}. \end{remark}

\section{Local Recovery Guarantees for RRGD}\label{sec:local-rrgd}

In this section, we prove the main result for the convergence property of \nameref{alg:rrgd} --- \Cref{thm:LocalRRGD}, which we restate below:
\LocalRRGD*

To prove \Cref{thm:LocalRRGD}, our roadmap is the following: we first show that the implicit natural gradient descent \eqref{eq:ng-update} on $E(\vp)$ \new{never increases its value; more precisely, after one iteration the decrease $E(\vp_k)-E(\vp_{k+1})$ is at least a multiple of $\|\nabla^{\mathrm{nat}} E(\vp_k)\|_{\vp_k}^2$}, where $\|\cdot\|_{\vp}$ is the Fisher metric at point $\vp$ (\Cref{prop:rrgd-descent}).
Then, we prove that locally around $\vp^\star$ when $E(\vp) - E(\vp^\star)\leq C_1 \sigma(\vp^\star)^{2 - \alpha}$ for some constant $C_1$ depending on $\vlambda,\alpha,c$, the potential satisfies the Polyak--{\L}ojasiewicz (P\L) condition: $\|\nabla^{\mathrm{nat}} E(\vp)\|_{\vp}^2\geq \mu (E(\vp) - E(\vp^\star))$ (\Cref{prop:local-gradient}).
Combining the results, we can show that locally, after one iteration, it holds $E(\vp_{k+1}) - E(\vp^\star)\leq (1 - C_2)(E(\vp_{k}) - E(\vp^\star))$ where $C_2$ is a parameter depending on $\vlambda,\alpha,c$. This implies that  \ref{eq:ng-update} converges to $\vp^\star$ at a linear rate, proving \Cref{thm:LocalRRGD}.

\subsection{Implicit Natural Gradient Descent Decreases the Potential}\label{subsec:rrgd-descent}

Fix weights $\vp_k$ with $\sigma(\vp_k)>0$, and let
$\vp_{k+1}=T_{\alpha,c}(\vp_k) = \vp_k - 2h(\vp_k)\ngrad E(\vp_k)$ be the weights after one step of the natural gradient descent update \eqref{eq:ng-update}. 
A crucial ingredient for obtaining the convergence guarantee is to show a `descent lemma', that is 
$E(\vp_{k+1})\le E(\vp_k) - \delta E_k$ where \new{$\delta E_k > 0$ whenever $\vp_{k+1}\ne\vp_k$}.
Normally, this type of descent lemma is argued via smoothness and choosing the stepsize of the algorithm appropriately.
However, our potential function \new{need not be} relatively smooth under the Fisher metric and the stepsize of \ref{eq:ng-update} might be large.
Instead of the usual argument, we use that $E$ is, by its definition
\eqref{eq:potential}, a function of the mean $\vlambda^\top\vp$ and the
standard deviation $\sigma(\vp)$, so
its change in one step can be written exactly in terms of these two
quantities:
\begin{equation}\label{eq:potential-change}
 E(\vp_k)-E(\vp_{k+1})
 =\frac{\sigma(\vp_{k+1})^{2-\alpha}-\sigma(\vp_k)^{2-\alpha}}{2-\alpha}
  -\frac{\vlambda^\top\vp_{k+1}-\vlambda^\top\vp_k}{c}.
\end{equation}
Focusing on the term with the standard deviation $\sigma$ first, let $\psi:r\mapsto|r|^{2-\alpha}/(2-\alpha)$. Since $2-\alpha\ge1$, $\psi$ is convex on the
whole real line. Therefore, by convexity, it holds that:
\begin{align}\label{eq:potential-change-2}
    \frac{\sigma(\vp_{k+1})^{2-\alpha}-\sigma(\vp_k)^{2-\alpha}}{2-\alpha}  = \psi(\sigma(\vp_{k+1})) - \psi(\sigma(\vp_{k}))\geq \psi'(\sigma(\vp_{k}))(\sigma(\vp_{k+1}) - \sigma(\vp_{k})).
\end{align}
Our goal is thus to show that the right-hand side of the inequality above is at least the change in mean, $(\vlambda^\top\vp_{k+1} - \vlambda^\top\vp_k)/c$.
Observe that $\psi'(\sigma(\vp_{k}))(r - \sigma(\vp_{k}))$ is increasing in $r$ as $\psi'(\sigma(\vp_{k}))>0$ whenever the standard deviation $\sigma(\vp_{k})$ is strictly positive.
This implies that if $\sigma(\vp_{k+1})$ is at least the value $|s_k|$ defined by
\begin{equation*}s_k=\sigma(\vp_k)+\frac{1}{c\,\psi'(\sigma(\vp_{k}))}\,
     (\vlambda^\top\vp_{k+1}-\vlambda^\top\vp_k)
 =\new{\sigma(\vp_k)+\frac{\sigma(\vp_k)^{\alpha-1}}{c}\,(\vlambda^\top\vp_{k+1}-\vlambda^\top\vp_k)} ,
\end{equation*}
then \eqref{eq:potential-change-2} would immediately imply that
\begin{align}\label{eq:potential-change-3}
    \frac{\sigma(\vp_{k+1})^{2-\alpha}-\sigma(\vp_k)^{2-\alpha}}{2-\alpha}  &\geq \psi'(\sigma(\vp_{k}))(\sigma(\vp_{k+1}) - \sigma(\vp_{k})) = \psi'(\sigma(\vp_{k}))(\sigma(\vp_{k+1}) - |s_k| + |s_k| -  \sigma(\vp_{k})) \nonumber\\
    &\geq \psi'(\sigma(\vp_{k}))(\sigma(\vp_{k+1}) - |s_k|) + \frac{\vlambda^\top\vp_{k+1}-\vlambda^\top\vp_k}{c}.
\end{align}
Combining \eqref{eq:potential-change-3} with  \eqref{eq:potential-change} then yields $E(\vp_k)\geq E(\vp_{k+1})$.
Our first step is to prove that indeed, $\sigma(\vp_{k+1})\geq |s_k|$.

\begin{lemma}[The variance after one step]\label{lem:variance-step}
Let $(\alpha,c)$ be parameters in the \ref{eq:nonstable-parameter-regime} regime. Let $\vp_k\in\Delta_n$ with $\sigma(\vp_k)>0$, let
$\vp_{k+1}=T_{\alpha,c}(\vp_k)$, and let 
\begin{equation}\label{eq:threshold}
 s_k=\sigma(\vp_k)+\frac{\sigma(\vp_{k})^{\alpha - 1}}{c}\,
     (\vlambda^\top\vp_{k+1}-\vlambda^\top\vp_k).
\end{equation}
Then
\begin{equation}\label{eq:rrgd-variance-exact}
 \sigma(\vp_{k+1})^2
 =s_k^2+\Bigl(\sigma(\vp_k)^2+\frac{\sigma(\vp_k)^{2\alpha}}{c^2}\Bigr)
  \Bigl(\norm{\vp_{k+1}-\vp_k}_{\vp_k}^2
        -\frac{(\vlambda^\top\vp_{k+1}-\vlambda^\top\vp_k)^2}{\sigma(\vp_k)^2}\Bigr).
\end{equation}
Moreover,
\begin{equation}\label{eq:mean-cs}
 (\vlambda^\top\vp_{k+1}-\vlambda^\top\vp_k)^2\le\sigma(\vp_k)^2\norm{\vp_{k+1}-\vp_k}_{\vp_k}^2,
\end{equation}
so the last factor in \eqref{eq:rrgd-variance-exact} is nonnegative, and
$\sigma(\vp_{k+1})\ge|s_k|$.
\end{lemma}
\begin{proof}
For simplicity of notation, we denote
$\nu_k=\vlambda^\top\vp_k+\sigma(\vp_k)^\alpha/c$. Intuitively, compared to the fixed point conditions \eqref{eq:pair-fixed-point-weights} for the map $T_{\alpha,c}$, the quantity $\nu_k$ measures the `slackness' of the iterate $\vp_k$ to a fixed point of $T_{\alpha,c}$.
Note that by the definition of the variance, $\sigma(\vp)^2 = \mathbb{E}_{\vp}[(\lambda - \mathbb{E}_{\vp}[\lambda])^2]$, where $\lambda$ is a random variable that takes value $\lambda_i$ with probability $p_i$, $i\in[n]$.
In addition, recall that constant shifts do not change the variance of a random variable, thus for any constant $\nu$ it holds $\sigma(\vp)^2 = \mathbb{E}_{\vp}[(\lambda - \nu)^2] - (\mathbb{E}_{\vp}[\lambda] - \nu)^2$.
Thus,
\begin{align}\label{eq:center-distance-0}
    \sigma(\vp_{k+1})^2 = \mathbb{E}_{\vp_{k+1}}[(\lambda - \nu_k)^2] - (\mathbb{E}_{\vp_{k+1}}[\lambda] - \nu_k)^2 = \sum_{i=1}^n p_{i,k+1}(\nu_k - \lambda_i)^2 - (\nu_k - \vlambda^\top\vp_{k+1})^2.
\end{align}
By the update rule of the implicit algorithm and the map $T_{\alpha,c}$ \eqref{eq:weight-map}, for every $i\in[n]$ with $p_{i,k}>0$, we have
\begin{align*}
    p_{i,k+1} = [T_{\alpha,c}(\vp_k)]_i = p_{i,k}\,\dfrac{\bigl(\vlambda^\top\vp_k+\sigma(\vp_k)^\alpha/c-\lambda_i\bigr)^2}
             {\sigma(\vp_k)^2+\sigma(\vp_k)^{2\alpha}/c^2}
    = \new{p_{i,k}\,\dfrac{(\nu_k-\lambda_i)^2}{\sigma(\vp_k)^2+\sigma(\vp_k)^{2\alpha}/c^2}},
\end{align*}
\new{where the last equality uses the definition of $\nu_k$. Dividing both sides by $p_{i,k}$ and multiplying them by $\sigma(\vp_k)^2+\sigma(\vp_k)^{2\alpha}/c^2$, we get}
\begin{equation}\label{eq:center-distance}
 (\nu_k-\lambda_i)^2
 =\Bigl(\sigma(\vp_k)^2+\frac{\sigma(\vp_k)^{2\alpha}}{c^2}\Bigr)
  \frac{p_{i,k+1}}{p_{i,k}} .
\end{equation}
Multiplying \eqref{eq:center-distance} by
$p_{i,k+1}$ and summing over $i$ gives that $\mathbb{E}_{\vp_{k+1}}[(\lambda - \nu_k)^2]$ equals:
\begin{equation}\label{eq:center-distance-sum}
 \sum_ip_{i,k+1}(\nu_k-\lambda_i)^2
 =\Bigl(\sigma(\vp_k)^2+\frac{\sigma(\vp_k)^{2\alpha}}{c^2}\Bigr)
  \sum_i\frac{p_{i,k+1}^2}{p_{i,k}} =\Bigl(\sigma(\vp_k)^2+\frac{\sigma(\vp_k)^{2\alpha}}{c^2}\Bigr) \|\vp_{k+1}\|_{\vp_k}^2.
\end{equation}
Recall that, as defined in \eqref{eq:metric}, the Fisher norm of $\vp_{k+1}$ at the point $\vp_k$ is $\|\vp_{k+1}\|_{\vp_k}^2 = \sum_{i=1}^n p_{i,k+1}^2/p_{i,k}$.
Writing
$p_{i,k+1}=p_{i,k}+(p_{i,k+1}-p_{i,k})$ and expanding the square, we get
\begin{equation}\label{eq:fisher-norm-step}
 \|\vp_{k+1}\|_{\vp_k}^2 = \sum_i\frac{p_{i,k+1}^2}{p_{i,k}}
 =\sum_ip_{i,k}+2\sum_i(p_{i,k+1}-p_{i,k})
  +\sum_i\frac{(p_{i,k+1}-p_{i,k})^2}{p_{i,k}}
 =1+\norm{\vp_{k+1}-\vp_k}_{\vp_k}^2 ,
\end{equation}
since $\vp_k$ and $\vp_{k+1}$ both sum to one, and by the definition
\eqref{eq:metric} of the Fisher metric. 
\new{Therefore, plugging \eqref{eq:center-distance-sum} and \eqref{eq:fisher-norm-step} into \eqref{eq:center-distance-0} yields}
\begin{align*}
 \sigma(\vp_{k+1})^2
 &=\sum_ip_{i,k+1}(\nu_k-\lambda_i)^2-(\nu_k-\vlambda^\top\vp_{k+1})^2\\
 &\overset{(i)}{=}\Bigl(\sigma(\vp_k)^2+\frac{\sigma(\vp_k)^{2\alpha}}{c^2}\Bigr)
   \bigl(1+\norm{\vp_{k+1}-\vp_k}_{\vp_k}^2\bigr)
  -\Bigl(\frac{\sigma(\vp_k)^\alpha}{c}-(\vlambda^\top\vp_{k+1}-\vlambda^\top\vp_k)\Bigr)^2\\
 &\overset{(ii)}{=}\sigma(\vp_k)^2+\frac{2\sigma(\vp_k)^\alpha}{c}\,(\vlambda^\top\vp_{k+1}-\vlambda^\top\vp_k)
  -(\vlambda^\top\vp_{k+1}-\vlambda^\top\vp_k)^2\\
 &\qquad+\Bigl(\sigma(\vp_k)^2+\frac{\sigma(\vp_k)^{2\alpha}}{c^2}\Bigr)
   \norm{\vp_{k+1}-\vp_k}_{\vp_k}^2 ,
\end{align*}
where $(i)$ uses 
\new{\eqref{eq:center-distance-sum} and \eqref{eq:fisher-norm-step} for the first term, and the definition $\nu_k=\vlambda^\top\vp_k+\sigma(\vp_k)^\alpha/c$ for the second;}
$(ii)$ then expands the square and rearranges the terms.
Since
$s_k^2=(\sigma(\vp_k)+\sigma(\vp_k)^{\alpha-1}(\vlambda^\top\vp_{k+1}-\vlambda^\top\vp_k)/c)^2$
by the definition \eqref{eq:threshold}, completing the square in the first
two terms gives
\[
 \sigma(\vp_{k+1})^2
 =s_k^2+\Bigl(\sigma(\vp_k)^2+\frac{\sigma(\vp_k)^{2\alpha}}{c^2}\Bigr)
  \norm{\vp_{k+1}-\vp_k}_{\vp_k}^2
  -\Bigl(1+\frac{\sigma(\vp_k)^{2\alpha-2}}{c^2}\Bigr)
   (\vlambda^\top\vp_{k+1}-\vlambda^\top\vp_k)^2 ,
\]
and since
$1+\sigma(\vp_k)^{2\alpha-2}/c^2
=(\sigma(\vp_k)^2+\sigma(\vp_k)^{2\alpha}/c^2)/\sigma(\vp_k)^2$, this proves the first statement
\eqref{eq:rrgd-variance-exact}.

For the second statement \eqref{eq:mean-cs}, since the
coordinates of $\vp_{k+1}-\vp_k$ sum to zero, we can subtract
$\vlambda^\top\vp_k$ from each $\lambda_i$ in the change of the mean:
\[
 \vlambda^\top\vp_{k+1}-\vlambda^\top\vp_k
 =\sum_i\lambda_i(p_{i,k+1}-p_{i,k})
 =\sum_i(\lambda_i-\vlambda^\top\vp_k)(p_{i,k+1}-p_{i,k}).
\]
Writing each term of the last sum as
$\sqrt{p_{i,k}}\,(\lambda_i-\vlambda^\top\vp_k)$ times
$(p_{i,k+1}-p_{i,k})/\sqrt{p_{i,k}}$, the Cauchy--Schwarz inequality bounds
the square of the mean difference by
\[
 (\vlambda^\top\vp_{k+1}-\vlambda^\top\vp_k)^2\leq \sum_ip_{i,k}(\lambda_i-\vlambda^\top\vp_k)^2
 \cdot\sum_i\frac{(p_{i,k+1}-p_{i,k})^2}{p_{i,k}}
 =\sigma(\vp_k)^2\norm{\vp_{k+1}-\vp_k}_{\vp_k}^2 ,
\]
which is \eqref{eq:mean-cs}.
\end{proof}

\Cref{lem:variance-step} shows $\sigma(\vp_{k+1})\ge|s_k|$, so by \eqref{eq:potential-change-3} and the previous arguments, we have:
\begin{align*}
    E(\vp_k)-E(\vp_{k+1})
 &=\frac{\sigma(\vp_{k+1})^{2-\alpha}-\sigma(\vp_k)^{2-\alpha}}{2-\alpha}
  -\frac{\vlambda^\top\vp_{k+1}-\vlambda^\top\vp_k}{c}\geq \psi'(\sigma(\vp_{k}))(\sigma(\vp_{k+1}) - |s_k|)\ge0.
\end{align*}
The inequality above provides one source for bounding $E(\vp_k) - E(\vp_{k+1})$. Additionally, (when $\alpha<1$) the curvature of $\psi:r\mapsto|r|^{2-\alpha}/(2-\alpha)$ between $\sigma(\vp_k)$ and $s_k$ also contributes to the lower bound on the decrease of the potential.
Our main result for this subsection (\Cref{prop:rrgd-descent}) controls these two factors and proves that $E(\vp_k)-E(\vp_{k+1})\geq C(\vp_k,\vp_{k+1})\|\ngrad E(\vp_k)\|_{\vp_k}^2$.

\begin{proposition}[Potential decrease in one step of RRGD]
\label{prop:rrgd-descent}
\new{Let $(\alpha,c)$ be parameters in the \ref{eq:nonstable-parameter-regime} regime.} Let $\vp_k\in\Delta_n$ with $\sigma(\vp_k)>0$, and let
$\vp_{k+1}=T_{\alpha,c}(\vp_k)$. Then
\begin{align}
 E(\vp_k)-E(\vp_{k+1})
&\ge\frac{2(1-\alpha)\,\sigma(\vp_k)^{2\alpha}\,h(\vp_k)^2}
          {c^2\max\{\sigma(\vp_k),\sigma(\vp_{k+1})\}^\alpha}
     \norm{\ngrad E(\vp_k)}_{\vp_k}^2 .
 \label{eq:rrgd-descent-gradient}
\end{align}
In particular, the potential never increases. If $\alpha<1$ and
$c<\infty$, it strictly decreases whenever $\vp_{k+1}\ne\vp_k$.
\end{proposition}

\begin{proof}
Let $M=\max\{\sigma(\vp_k),\sigma(\vp_{k+1})\}$. Since
$|s_k|\le\sigma(\vp_{k+1})$ by \Cref{lem:variance-step}, the three
quantities $\sigma(\vp_k)$, $|s_k|$, and $\sigma(\vp_{k+1})$ are all at most
$M$. We split the
decrease \eqref{eq:potential-change} into two parts,
\[
 E(\vp_k)-E(\vp_{k+1})
 =\biggl[\frac{\sigma(\vp_{k+1})^{2-\alpha}-|s_k|^{2-\alpha}}{2-\alpha}\biggr]
  +\biggl[\frac{|s_k|^{2-\alpha}-\sigma(\vp_k)^{2-\alpha}}{2-\alpha}
          -\frac{\vlambda^\top\vp_{k+1}-\vlambda^\top\vp_k}{c}\biggr].
\]
The first part is the gain from the variance $\sigma(\vp_{k+1})^2$
exceeding $s_k^2$. The function $u\mapsto u^{1-\alpha/2}/(2-\alpha)$ has
the derivative $u^{-\alpha/2}/2$, which is at least $1/(2M^\alpha)$ for
$0<u\le M^2$. 
Recall that in \Cref{lem:variance-step}, we proved
\begin{align*}
    \sigma(\vp_{k+1})^2
 =s_k^2+\Bigl(\sigma(\vp_k)^2+\frac{\sigma(\vp_k)^{2\alpha}}{c^2}\Bigr)
  \Bigl(\norm{\vp_{k+1}-\vp_k}_{\vp_k}^2
        -\frac{(\vlambda^\top\vp_{k+1}-\vlambda^\top\vp_k)^2}{\sigma(\vp_k)^2}\Bigr).
\end{align*}
Since $s_k^2\le\sigma(\vp_{k+1})^2\le M^2$, the mean value
theorem gives
\begin{align*}
 \frac{\sigma(\vp_{k+1})^{2-\alpha}-|s_k|^{2-\alpha}}{2-\alpha}
 &=\frac{(\sigma(\vp_{k+1})^2)^{1-\alpha/2}-(s_k^2)^{1-\alpha/2}}{2-\alpha}
  \ge\frac{\sigma(\vp_{k+1})^2-s_k^2}{2M^\alpha}\\
 &=\frac{1}{2M^\alpha}\Bigl(\sigma(\vp_k)^2+\frac{\sigma(\vp_k)^{2\alpha}}{c^2}\Bigr)
  \Bigl(\norm{\vp_{k+1}-\vp_k}_{\vp_k}^2
        -\frac{(\vlambda^\top\vp_{k+1}-\vlambda^\top\vp_k)^2}{\sigma(\vp_k)^2}\Bigr).
\end{align*}

By the definition \eqref{eq:threshold} of $s_k$,
$(\vlambda^\top\vp_{k+1}-\vlambda^\top\vp_k)/c
=\sigma(\vp_k)^{1-\alpha}(s_k-\sigma(\vp_k))$, so the second part is
\[
 \frac{|s_k|^{2-\alpha}}{2-\alpha}
 -\Bigl(\frac{\sigma(\vp_k)^{2-\alpha}}{2-\alpha}
        +\sigma(\vp_k)^{1-\alpha}\bigl(s_k-\sigma(\vp_k)\bigr)\Bigr),
\]
the amount by which $|s_k|^{2-\alpha}/(2-\alpha)$ exceeds its tangent line
at $\sigma(\vp_k)$. The function $|r|^{2-\alpha}/(2-\alpha)$ is strongly
convex on $[-M,M]$ with parameter $(1-\alpha)/M^\alpha$. Indeed, for
$r\ne0$ its derivative $\sign(r)|r|^{1-\alpha}$ increases at the rate
$(1-\alpha)|r|^{-\alpha}\ge(1-\alpha)/M^\alpha$, and it does not decrease
across $r=0$: it is continuous there if $\alpha<1$ and jumps from $-1$ to
$1$ if $\alpha=1$. So on $[-M,M]$ the derivative increases by at least
$(1-\alpha)/M^\alpha$ times the length of every subinterval. Since $\sigma(\vp_k)$ and
$s_k$ lie in $[-M,M]$, strong convexity shows that the second part is at
least
\[
 \frac{1-\alpha}{2M^\alpha}\bigl(s_k-\sigma(\vp_k)\bigr)^2
 =\frac{1}{2M^\alpha}\cdot(1-\alpha)\frac{\sigma(\vp_k)^{2\alpha}}{c^2}\cdot
  \frac{(\vlambda^\top\vp_{k+1}-\vlambda^\top\vp_k)^2}{\sigma(\vp_k)^2},
\]
where the equality uses the definition of $s_k$ again. Adding the lower
bounds for the two parts gives:
\begin{align}
    E(\vp_k)-E(\vp_{k+1})
 &\ge\frac{1}{2\max\{\sigma(\vp_k),\sigma(\vp_{k+1})\}^\alpha}
  \biggl[\Bigl(\sigma(\vp_k)^2+\frac{\sigma(\vp_k)^{2\alpha}}{c^2}\Bigr)
  \Bigl(\norm{\vp_{k+1}-\vp_k}_{\vp_k}^2
        -\frac{(\vlambda^\top\vp_{k+1}-\vlambda^\top\vp_k)^2}{\sigma(\vp_k)^2}\Bigr)
  \notag\\
 &\hspace{14em}
  +(1-\alpha)\frac{\sigma(\vp_k)^{2\alpha}}{c^2}\cdot
   \frac{(\vlambda^\top\vp_{k+1}-\vlambda^\top\vp_k)^2}{\sigma(\vp_k)^2}\biggr].
 \label{eq:rrgd-descent-separated}
\end{align}

We bound the sum in square brackets
in \eqref{eq:rrgd-descent-separated} from below.
Since
$\sigma(\vp_k)^2+\sigma(\vp_k)^{2\alpha}/c^2\ge(1-\alpha)\sigma(\vp_k)^{2\alpha}/c^2$
and the last factor of the first term is nonnegative by \eqref{eq:mean-cs},
the sum is at least
\[
 (1-\alpha)\frac{\sigma(\vp_k)^{2\alpha}}{c^2}\norm{\vp_{k+1}-\vp_k}_{\vp_k}^2
 =4(1-\alpha)\frac{\sigma(\vp_k)^{2\alpha}}{c^2}\,h(\vp_k)^2
  \norm{\ngrad E(\vp_k)}_{\vp_k}^2,
\]
where we used $\vp_{k+1}-\vp_k=-2h(\vp_k)\ngrad E(\vp_k)$ from the \ref{eq:ng-update} step in 
\Cref{prop:ng-update}. 
Plugging the equality above back into \eqref{eq:rrgd-descent-separated} proves \eqref{eq:rrgd-descent-gradient}.
If $\alpha<1$,
$c<\infty$, and $\vp_{k+1}\ne\vp_k$, then $\ngrad E(\vp_k)\ne\vzero$, and
the right side of \eqref{eq:rrgd-descent-gradient} is positive.
\end{proof}

\subsection{The Potential Satisfies the Polyak--{\L}ojasiewicz Condition Near the Target}

In this subsection, we prove our next main structural result (\Cref{prop:local-gradient}), which shows that the implicit potential $E(\vp)$ satisfies the Polyak--{\L}ojasiewicz (P{\L}) condition in the {\bf Fisher metric} locally near the target $\vp^\star$:
\[
 \norm{\ngrad E(\vp)}_\vp^2\ge\mu\bigl(E(\vp)-E(\vp^\star)\bigr),
\]
where $\mu>0$ is a constant.
Combining the local P{\L} condition with \Cref{prop:rrgd-descent}, we then  prove the local linear convergence rate of \ref{eq:ng-update} in \Cref{subsec:rrgd-main-proof}.

A P{\L} inequality cannot hold on the whole simplex in general. By
\Cref{lem:full-characterization-fixed-points} (and \Cref{rmk:stationarities}), the natural gradient vanishes at every
fixed point of the weight map with $\sigma(\vp)>0$, and the weight map can
have such fixed points with $E(\vp)>E(\vp^\star)$. The P{\L} inequality known for the
Rayleigh quotient does not give one for $E$, because the two functions
have different minimizers. On the sphere, the Rayleigh quotient satisfies
a P{\L} inequality near the bottom
eigenvectors~\cite{zhang2016riemannian,alimisis2024geodesic}, that is,
for weights near the vertex $\ve_n$, where it is minimized. The potential
$E$ is minimized at $\vp^\star$ instead, and there the Rayleigh quotient is
not even stationary: at a unit vector $\vx$ with weights $\vp^\star$, its
Riemannian gradient $\vg(\vx)$ has the norm   $\sigma(\vp^\star)>0$, by
\Cref{lem:mean-variance}.

\begin{proposition}[P{\L} inequality near the target]
\label{prop:local-gradient}
Let $(\alpha,c)$ be parameters in the \ref{eq:nonstable-parameter-regime} regime. Let
$\kappa=(\lambda_1-\lambda_n)/\min\{\lambda_1-\lambda_2,\lambda_{n-1}-\lambda_n\}$ and $\gamma=\min\{\kappa^{-1},\max\{\alpha,1-2/(c(\lambda_1-\lambda_n)^{1-\alpha})\}\}$ be as in \Cref{thm:LocalRRGD}, 
and $\vp^\star = p_1^\star\ve_1 + p_n^\star\ve_n$ be the target weight defined in \Cref{lem:pendulum-motion-RRGD-target-plane}.
Then, for any $\vp\in\Delta_n$ satisfying the \emph{geometric conditions}
    \begin{align}\label{eq:small-errors}
        1 - p_1 - p_n\leq \frac{p_1^\star p_n^\star}{4}, \quad |\vlambda^\top(\vp - \vp^\star)|\leq \frac{(\lambda_1-\lambda_n)\,p_1^\star p_n^\star}{4} \tag{GeoCond}
\end{align}
it holds
\begin{equation}\label{eq:local-gradient}
 \norm{\ngrad E(\vp)}_\vp^2
\ge\frac{\gamma\,(\lambda_1-\lambda_n)^{2-\alpha}}{72\,(p_1^\star p_n^\star)^{\alpha/2}}
    \bigl(E(\vp)-E(\vp^\star)\bigr). \tag{P\L}
\end{equation}
\new{Moreover, $\vp$ satisfies the quadratic growth bound}
\begin{equation}\label{eq:local-growth}
 \new{\norm{\vp-\vp^\star}_\vp^2
 \le\frac{72\,(p_1^\star p_n^\star)^{\alpha/2}}{\gamma\,(\lambda_1-\lambda_n)^{2-\alpha}}
    \bigl(E(\vp)-E(\vp^\star)\bigr).} \tag{QG}
\end{equation}
\end{proposition}

\Cref{lem:local-geometry} in \Cref{subsec:rrgd-main-proof} shows that the weights of every point in the local region \eqref{eq:local-region-sphere} of \Cref{thm:LocalRRGD} satisfy \eqref{eq:small-errors}, so \Cref{prop:local-gradient} applies there.

For a convex function, a P{\L} inequality near the minimizer follows from
quadratic growth. For weights $\vp$ with $p_1,p_n>0$, convexity of $E$,
\Cref{def:natural-gradient} of the natural gradient, and the
Cauchy--Schwarz inequality give
\begin{equation}\label{eq:convexity-gradient-distance}
 E(\vp)-E(\vp^\star)\le DE(\vp)[\vp-\vp^\star]
 =\langle\ngrad E(\vp),\vp-\vp^\star\rangle_\vp
 \le\norm{\ngrad E(\vp)}_\vp\norm{\vp-\vp^\star}_\vp .
\end{equation}
So it suffices to prove the quadratic growth bound \eqref{eq:local-growth}: squaring \eqref{eq:convexity-gradient-distance} and inserting \eqref{eq:local-growth} gives \eqref{eq:local-gradient}. We prove the quadratic growth bound by comparing both the optimality gap $E(\vp) - E(\vp^\star)$ and the squared Fisher distance $\|\vp - \vp^\star\|_\vp^2$ to the minimizer with the squared $\vlambda$-weighted distance $\bigl(\vlambda^\top(\vp-\vp^\star)\bigr)^2$ and the distance $1-p_1-p_n$ to the target edge $\Delta_n^{(1,n)}$. Under \eqref{eq:small-errors}, the quadratic growth bound follows in two steps:
\[
 \norm{\vp-\vp^\star}_\vp^2
 \le2(1-p_1-p_n)
    +\frac{4\bigl(\vlambda^\top(\vp-\vp^\star)\bigr)^2}{(\lambda_1-\lambda_n)^2p_1^\star p_n^\star}
 \le\frac{72\,(p_1^\star p_n^\star)^{\alpha/2}}{\gamma\,(\lambda_1-\lambda_n)^{2-\alpha}}\bigl(E(\vp)-E(\vp^\star)\bigr).
\]
The first inequality is \Cref{lem:two-errors}. The second follows from the two lower bounds on $E(\vp)-E(\vp^\star)$ in \Cref{lem:gap-mean}.

\subsubsection{Lower Bounding the Optimality Gap}
We first bound the optimality gap $E(\vp)-E(\vp^\star)$ from below by the distance to the target edge $1-p_1-p_n$, for every $\vp$, and by the squared $\vlambda$-weighted distance $\bigl(\vlambda^\top(\vp-\vp^\star)\bigr)^2$, under the geometric conditions \eqref{eq:small-errors}.
\begin{lemma}[Lower Bounds on the Optimality Gap]\label{lem:gap-mean}Let $\vp\in\Delta_n$. Then it holds\begin{equation}\label{eq:gap-intermediate}
E(\vp)-E(\vp^\star)
 \geq \frac{(\lambda_1 - \lambda_n)^{2 - \alpha}}{4\kappa (p_1^\star p_n^\star)^{\alpha/2}}(1 - p_1 - p_n).
\end{equation}
If moreover $\vp$ satisfies \eqref{eq:small-errors}, then
\begin{equation}\label{eq:gap-mean}
E(\vp)-E(\vp^\star)
\ge\frac{1-(1-\alpha)(p_n^\star-p_1^\star)^2}{16\,(\lambda_1-\lambda_n)^{\alpha}(p_1^\star p_n^\star)^{1+\alpha/2}}
    \bigl(\vlambda^\top(\vp-\vp^\star)\bigr)^2 .
\end{equation}
\end{lemma}
\begin{proof}
We first prove \eqref{eq:gap-intermediate}. Recall that in \Cref{prop:potential-minimum} we proved the lower bound \eqref{eq:kkt-bound} on $E(\vp) - E(\vp^\star)$, whose coefficients contain $(\lambda_1-\lambda_i)(\lambda_i-\lambda_n)$, and we bound these products from below.
By the definition \eqref{eq:kappa} of $\kappa$,
$\min\{\lambda_1-\lambda_2,\lambda_{n-1} - \lambda_n\}=(\lambda_1 - \lambda_n)/\kappa$. So for $1<i<n$,
\[
 \lambda_1-\lambda_i\ge \lambda_1-\lambda_2\ge (\lambda_1 - \lambda_n)/\kappa,
 \qquad
 \lambda_i- \lambda_n\ge \lambda_{n-1}- \lambda_n\ge(\lambda_1 - \lambda_n)/\kappa .
\]
Since $\lambda_1-\lambda_i$ and $\lambda_i- \lambda_n$ add up to $\lambda_1 - \lambda_n$, the larger of the two
is at least $(\lambda_1 - \lambda_n)/2$, while the smaller is at least $(\lambda_1 - \lambda_n)/\kappa$, and hence $(\lambda_1-\lambda_i)(\lambda_i- \lambda_n)\geq (\lambda_1 - \lambda_n)^2/(2\kappa)$.
Therefore
\begin{align*}
     E(\vp)-E(\vp^\star)
 \ge\sum_{i=2}^{n-1}\frac{(\lambda_1 - \lambda_i)(\lambda_i - \lambda_n)}{2(\lambda_1 - \lambda_n)^\alpha (p_1^\star p_n^\star)^{\alpha/2}}\,p_i\overset{(i)}{\geq} \sum_{i=2}^{n-1}\frac{(\lambda_1 - \lambda_n)^{2 - \alpha}}{4\kappa (p_1^\star p_n^\star)^{\alpha/2}}\,p_i = \frac{(\lambda_1 - \lambda_n)^{2 - \alpha}}{4\kappa (p_1^\star p_n^\star)^{\alpha/2}}(1 - p_1 - p_n),
\end{align*}
where in $(i)$ we plugged in the lower bound on $(\lambda_1-\lambda_i)(\lambda_i- \lambda_n)$ derived above.
This is \eqref{eq:gap-intermediate}.

We now prove \eqref{eq:gap-mean}, first for points on the edge $\vp\in\Delta_n^{(1,n)}$. Then we will observe that for any 
$\vp\in\Delta_n$, it holds $E(\vp)\ge E(\vq)$ for the point $\vq\in\Delta_n^{(1,n)}$
satisfying $\vlambda^\top\vq = \vlambda^\top\vp$. This extends \eqref{eq:gap-mean} from points on the edge to all points on the simplex that satisfy \eqref{eq:small-errors}.

Let $\vp$ lie on the edge $\Delta_n^{(1,n)}$.
Since $p_i=p_i^\star=0$ for $1<i<n$,
and $p_n-p_n^\star=-(p_1-p_1^\star)$, the
difference of the means is $\vlambda^\top(\vp-\vp^\star)=(\lambda_1 - \lambda_n)(p_1-p_1^\star)$.
By the second inequality in \eqref{eq:small-errors}, $|\vlambda^\top(\vp-\vp^\star)|\le(\lambda_1-\lambda_n)p_1^\star p_n^\star/4$, which is equivalent to $|p_1-p_1^\star|\le p_1^\star p_n^\star/4$.

On the edge, regard $E$ as a function of $p_1$:
\begin{align*}
E(\vp) = E(p_1) = \frac{\lambda_1 p_1 + \lambda_n (1 - p_1)}{c} - \frac{\bigl((\lambda_1 - \lambda_n)^2 p_1(1-p_1)\bigr)^{1-\alpha/2}}{2 - \alpha}.
\end{align*}
\new{The first derivative is $E'(p_1)=(\lambda_1-\lambda_n)/c-(\lambda_1-\lambda_n)^2(1-2p_1)/(2\sigma(\vp)^\alpha)$, where $\sigma(\vp)^2=(\lambda_1-\lambda_n)^2p_1(1-p_1)$. At $p_1^\star$ the derivative vanishes:
\[
 E'(p_1^\star)=\frac{\lambda_1-\lambda_n}{c}-\frac{(\lambda_1-\lambda_n)^2(1-2p_1^\star)}{2\,\sigma(\vp^\star)^\alpha}=\frac{\lambda_1-\lambda_n}{c}-\frac{\lambda_1-\lambda_n}{\sigma(\vp^\star)^\alpha}\Bigl(\frac{\lambda_1+\lambda_n}{2}-\vlambda^\top\vp^\star\Bigr)=0,
\]
where the second equality uses $\vlambda^\top\vp^\star=\lambda_1p_1^\star+\lambda_n(1-p_1^\star)$, and the last one uses \eqref{eq:pair-fixed-point-weights} with $i=1$ and $j=n$, $(\lambda_1+\lambda_n)/2-\vlambda^\top\vp^\star=\sigma(\vp^\star)^\alpha/c$.}

Since $E'(p_1^\star)=0$, Taylor's formula reduces \eqref{eq:gap-mean} to a lower bound on the second derivative of $E$. We show that
the second derivative of $E$ between $p_1^\star$ and $p_1$ is at least half
of its value at $p_1^\star$. Let $t$ lie between $p_1^\star$ and $p_1$.
Differentiating $E'(p_1)$ once more at $p_1=t$, where $\sigma(\vp)^2=(\lambda_1-\lambda_n)^2t(1-t)$, and using $(1-2t)^2=1-4t(1-t)$, we have
\begin{equation}\label{eq:E''(t)}
\begin{aligned}
 E''(t)
 &=\new{(\lambda_1-\lambda_n)^{2-\alpha}\,\frac{t(1-t)+\alpha(1-2t)^2/4}{(t(1-t))^{1+\alpha/2}}}
 =2^\alpha(\lambda_1-\lambda_n)^{2-\alpha}\,\frac{1-(1-\alpha)(1-2t)^2}{(4t(1-t))^{1+\alpha/2}}\\
 &=2^\alpha(\lambda_1-\lambda_n)^{2-\alpha}\Bigl(\frac{\alpha}{(4t(1-t))^{1+\alpha/2}}+\frac{1-\alpha}{(4t(1-t))^{\alpha/2}}\Bigr) .
\end{aligned}
\end{equation}
Neither of the two terms in the parentheses increases when $4t(1-t)$
increases, so we bound $4t(1-t)$ from above. Since $p_n^\star=1-p_1^\star$,
\[
 4t(1-t)-4p_1^\star p_n^\star
 =4(t-p_1^\star)(1-t-p_1^\star)\le p_1^\star p_n^\star ,
\]
where the inequality uses $|t-p_1^\star|\le p_1^\star p_n^\star/4$ and
$|1-t-p_1^\star|\le1$. So $4t(1-t)\le\frac54\cdot4p_1^\star p_n^\star$, and hence
\begin{align*}
 E''(t)
 &\overset{(i)}{\ge}2^\alpha(\lambda_1-\lambda_n)^{2-\alpha}\Bigl(\Bigl(\frac45\Bigr)^{1+\alpha/2}
     \frac{\alpha}{(4p_1^\star p_n^\star)^{1+\alpha/2}}
    +\Bigl(\frac45\Bigr)^{\alpha/2}
     \frac{1-\alpha}{(4p_1^\star p_n^\star)^{\alpha/2}}\Bigr)\\
 &\overset{(ii)}{\ge}\Bigl(\frac45\Bigr)^{3/2}2^\alpha(\lambda_1-\lambda_n)^{2-\alpha}
     \biggl(\frac{\alpha}{(4p_1^\star p_n^\star)^{1+\alpha/2}}
    +\frac{1-\alpha}{(4p_1^\star p_n^\star)^{\alpha/2}}\biggr)\\
 &\overset{(iii)}{=}\Bigl(\frac45\Bigr)^{3/2}E''(p_1^\star)
  \overset{(iv)}{\ge}\frac12\,E''(p_1^\star) ,
\end{align*}
where $(i)$ uses this bound on $4t(1-t)$, $(ii)$ holds because both exponents $1+\alpha/2$ and
$\alpha/2$ are at most $3/2$, $(iii)$ is \eqref{eq:E''(t)} at $t=p_1^\star$, where $4t(1-t)=4p_1^\star p_n^\star$, and
$(iv)$ holds because $(4/5)^{3/2}>(4/5)^2=16/25>1/2$.

Taylor's formula gives a point $t$ between $p_1^\star$ and $p_1$ with
\begin{align*}
 E(\vp)-E(\vp^\star)
 &=\frac12\,E''(t)\,(p_1-p_1^\star)^2
  \ge\frac14\,E''(p_1^\star)\,(p_1-p_1^\star)^2\\
 &=\frac{(\lambda_1-\lambda_n)^{2-\alpha}\bigl(1-(1-\alpha)(p_n^\star-p_1^\star)^2\bigr)}{16\,(p_1^\star p_n^\star)^{1+\alpha/2}}
  (p_1-p_1^\star)^2 ,
\end{align*}
where the inequality uses that the second derivative at $t$ is at least
half of its value at $p_1^\star$, and the last step uses \eqref{eq:E''(t)} at $t=p_1^\star$, where $1-2t=p_n^\star-p_1^\star$. Since
$(p_1-p_1^\star)^2=(\vlambda^\top(\vp-\vp^\star))^2/(\lambda_1-\lambda_n)^2$, the resulting bound
is \eqref{eq:gap-mean}.

Now let $\vp\in\Delta_n$ satisfy \eqref{eq:small-errors}, and let $\vq$ be the point on the edge with the same mean as $\vp$, that is, $q_1=(\vlambda^\top\vp-\lambda_n)/(\lambda_1-\lambda_n)$ and $q_n=1-q_1$.
Since every $\lambda_i$ lies in $[\lambda_n,\lambda_1]$, we have $(\lambda_1-\lambda_i)(\lambda_i-\lambda_n)\ge0$, that is, $\lambda_i^2\le(\lambda_1+\lambda_n)\lambda_i-\lambda_1\lambda_n$, so the variance of $\vp$ is at most that of $\vq$:
\begin{align*}
 \sigma(\vp)^2&=\sum_ip_i\lambda_i^2-(\vlambda^\top\vp)^2
 \le(\lambda_1+\lambda_n)\vlambda^\top\vp-\lambda_1\lambda_n-(\vlambda^\top\vp)^2\\
 &=(\lambda_1-\vlambda^\top\vp)(\vlambda^\top\vp-\lambda_n)=(\lambda_1-\lambda_n)^2q_1q_n=\sigma(\vq)^2 .
\end{align*}
So, by the definition \eqref{eq:potential} of $E$,
\[
 E(\vp)=\frac{\vlambda^\top\vp}{c}-\frac{\sigma(\vp)^{2-\alpha}}{2-\alpha}
 \ge\frac{\vlambda^\top\vq}{c}-\frac{\sigma(\vq)^{2-\alpha}}{2-\alpha}
 =E(\vq) .
\]
The point $\vq$ lies on the edge, so $1-q_1-q_n=0$, and $\vlambda^\top\vq=\vlambda^\top\vp$. So $\vq$ also satisfies \eqref{eq:small-errors}, and
\[
 E(\vp)-E(\vp^\star)\ge E(\vq)-E(\vp^\star)
 \ge\frac{1-(1-\alpha)(p_n^\star-p_1^\star)^2}{16\,(\lambda_1-\lambda_n)^{\alpha}(p_1^\star p_n^\star)^{1+\alpha/2}}
    \bigl(\vlambda^\top(\vp-\vp^\star)\bigr)^2 ,
\]
where the first inequality uses $E(\vp)\ge E(\vq)$, and the second is \eqref{eq:gap-mean} for $\vq$, with $\vlambda^\top(\vq-\vp^\star)=\vlambda^\top(\vp-\vp^\star)$. This is \eqref{eq:gap-mean} for $\vp$.
\end{proof}

\subsubsection{Upper Bounding the Fisher Distance to the Target Weight}
Next, we show that the Fisher distance to the target weight $\|\vp - \vp^\star\|_\vp$ can be bounded from above using the same types of geometric metrics we used to lower bound the optimality gap in \Cref{lem:gap-mean}, namely the $\vlambda$-weighted distance $|\vlambda^\top(\vp - \vp^\star)|$ and the distance $1-p_1-p_n$ to the target edge $\Delta_n^{(1,n)}$.

\begin{lemma}[Upper Bound on the Fisher Distance to the Target Weight]\label{lem:two-errors}
Let $\vp\in\Delta_n$ satisfy \eqref{eq:small-errors}.
Then, it holds
$p_1\ge p_1^\star/2$, $p_n\ge p_n^\star/2$, and
\begin{equation}\label{eq:distance-two-errors}
 \norm{\vp-\vp^\star}_\vp^2
 \le2(1-p_1-p_n)
+\frac{4\bigl(\vlambda^\top(\vp-\vp^\star)\bigr)^2}{(\lambda_1-\lambda_n)^2\,p_1^\star p_n^\star} .
\end{equation}
\end{lemma}

\begin{proof}
Let $\vp\in\Delta_n$. We first write $p_1-p_1^\star$ and $p_n-p_n^\star$ in terms of $\vlambda^\top(\vp-\vp^\star)$ and the intermediate weights $p_i$, $1<i<n$. Since the entries of $\vp$ and of $\vp^\star$ both sum to one and $p_i^\star=0$ for $1<i<n$,
\[
 (p_1-p_1^\star)+(p_n-p_n^\star)=-\sum_{i=2}^{n-1}p_i ,
 \qquad
 \lambda_1(p_1-p_1^\star)+\lambda_n(p_n-p_n^\star)=\vlambda^\top(\vp-\vp^\star)-\sum_{i=2}^{n-1}\lambda_ip_i .
\]
Subtracting $\lambda_n$ times the first equation from the second, and $\lambda_1$ times the first from the second, gives
\[
 (\lambda_1-\lambda_n)(p_1-p_1^\star)=\vlambda^\top(\vp-\vp^\star)-\sum_{i=2}^{n-1}(\lambda_i-\lambda_n)p_i,
 \qquad
 (\lambda_1-\lambda_n)(p_n-p_n^\star)=-\vlambda^\top(\vp-\vp^\star)-\sum_{i=2}^{n-1}(\lambda_1-\lambda_i)p_i.
\]
Since every $\lambda_i$ lies in $[\lambda_n,\lambda_1]$, the coefficients $\lambda_i-\lambda_n$ and $\lambda_1-\lambda_i$ lie in $[0,\lambda_1-\lambda_n]$; with $\sum_{i=2}^{n-1}p_i=1-p_1-p_n$, we get, for $j\in\{1,n\}$,
\begin{equation}\label{eq:endpoint-error}
 |p_j-p_j^\star|
 \le\frac{\bigl|\vlambda^\top(\vp-\vp^\star)\bigr|}{\lambda_1-\lambda_n}+(1-p_1-p_n) .
\end{equation}

By \eqref{eq:endpoint-error} and \eqref{eq:small-errors}, for $j\in\{1,n\}$, $|p_j-p_j^\star|\le p_1^\star p_n^\star/4+p_1^\star p_n^\star/4=p_1^\star p_n^\star/2\le p_j^\star/2$,
where the last step uses \new{$p_n^\star\le1$ for $j=1$ and $p_1^\star\le1$ for $j=n$}. So
$p_1\ge p_1^\star/2>0$ and $p_n\ge p_n^\star/2>0$.

Since $p_1$ and $p_n$ are positive, by the definition \eqref{eq:metric} of the Fisher
metric, the squared Fisher distance is
\begin{equation}\label{eq:weighted-target-distance}
\begin{aligned}
 \norm{\vp-\vp^\star}_\vp^2
 &=\sum_{i:\,p_i>0}\frac{(p_i-p_i^\star)^2}{p_i}
  =\sum_{\substack{1<i<n\\ p_i>0}}\frac{p_i^2}{p_i}
   +\frac{(p_1-p_1^\star)^2}{p_1}+\frac{(p_n-p_n^\star)^2}{p_n}\\
 &=(1-p_1-p_n)+\frac{(p_1-p_1^\star)^2}{p_1}+\frac{(p_n-p_n^\star)^2}{p_n}.
\end{aligned}
\end{equation}
The second equality uses $p_i^\star=0$ for $1<i<n$. For \eqref{eq:distance-two-errors}
it remains to bound the last two terms $(p_1-p_1^\star)^2/p_1$ and
$(p_n-p_n^\star)^2/p_n$ of \eqref{eq:weighted-target-distance}.
By \eqref{eq:endpoint-error} and $(a+b)^2\le2a^2+2b^2$, for
$j\in\{1,n\}$,
\[
 (p_j-p_j^\star)^2
\le\frac{2\bigl(\vlambda^\top(\vp-\vp^\star)\bigr)^2}{(\lambda_1-\lambda_n)^2}+2(1-p_1-p_n)^2 .
\]
Since $p_1\ge p_1^\star/2$ and $p_n\ge p_n^\star/2$, we have
$1/p_1+1/p_n\le2/p_1^\star+2/p_n^\star=2/(p_1^\star p_n^\star)$, where the
last step uses $p_1^\star+p_n^\star=1$. By the bounds on
$(p_j-p_j^\star)^2$ and on $1/p_1+1/p_n$, the last two terms of
\eqref{eq:weighted-target-distance} satisfy
\begin{align*}
 \frac{(p_1-p_1^\star)^2}{p_1}+\frac{(p_n-p_n^\star)^2}{p_n}
&\le\Bigl(\frac{2\bigl(\vlambda^\top(\vp-\vp^\star)\bigr)^2}{(\lambda_1-\lambda_n)^2}
          +2(1-p_1-p_n)^2\Bigr)\Bigl(\frac1{p_1}+\frac1{p_n}\Bigr)\\
 &\le\frac{4\bigl(\vlambda^\top(\vp-\vp^\star)\bigr)^2/(\lambda_1-\lambda_n)^2+4(1-p_1-p_n)^2}{p_1^\star p_n^\star}\\
 &\le\frac{4\bigl(\vlambda^\top(\vp-\vp^\star)\bigr)^2}{(\lambda_1-\lambda_n)^2\,p_1^\star p_n^\star}
    +(1-p_1-p_n),
\end{align*}
where the last step uses $4(1-p_1-p_n)\le p_1^\star p_n^\star$, the first
condition in \eqref{eq:small-errors}. Adding the first term $1-p_1-p_n$ of
\eqref{eq:weighted-target-distance} gives
\eqref{eq:distance-two-errors}.
\end{proof}

\subsubsection{Proof of \Cref{prop:local-gradient}}
After obtaining \Cref{lem:gap-mean} and \Cref{lem:two-errors}, we are ready to prove our main local structural result.

\begin{proof}[Proof of \Cref{prop:local-gradient}]
Since $\vp$ satisfies \eqref{eq:small-errors}, \Cref{lem:two-errors} gives $p_1,p_n>0$
and the bound \eqref{eq:distance-two-errors} on the squared Fisher distance $\norm{\vp-\vp^\star}_\vp^2$. The lower bound on the optimality gap \eqref{eq:gap-mean}, which we proved in \Cref{lem:gap-mean}, depends on the factor $1-(1-\alpha)(p_n^\star-p_1^\star)^2$, which is not transparent in the dependence on the eigengaps and the parameters $(\alpha,c)$. The following claim bounds this factor by  $\gamma=\min\{\kappa^{-1},\max\{\alpha,1-2/(c(\lambda_1-\lambda_n)^{1-\alpha})\}\}$.
\begin{claim}\label{clm:gamma-bound}
\new{$\gamma\le1-(1-\alpha)(p_n^\star-p_1^\star)^2$.}
\end{claim}
\begin{proof}
\new{By \Cref{lem:pendulum-motion-RRGD-target-plane}, $\sigma(\vp^\star)^\alpha/c=(\lambda_1-\lambda_n)(p_n^\star-p_1^\star)/2$. So $0\le p_n^\star-p_1^\star\le1$, and since $\sigma(\vp^\star)\le(\lambda_1-\lambda_n)/2$,
\[
 (1-\alpha)(p_n^\star-p_1^\star)^2\le\min\{1-\alpha,\;p_n^\star-p_1^\star\}\le\min\Bigl\{1-\alpha,\;\frac{2}{c\,(\lambda_1-\lambda_n)^{1-\alpha}}\Bigr\}.
\]
Hence $1-(1-\alpha)(p_n^\star-p_1^\star)^2\ge\max\{\alpha,1-2/(c(\lambda_1-\lambda_n)^{1-\alpha})\}\ge\gamma$.}
\end{proof}
With Claim~\ref{clm:gamma-bound}, we obtain the quadratic growth bound \eqref{eq:local-growth}:
\begin{align*}
 \norm{\vp-\vp^\star}_\vp^2
 &\overset{(i)}{\le}2(1-p_1-p_n)
    +\frac{4\bigl(\vlambda^\top(\vp-\vp^\star)\bigr)^2}{(\lambda_1-\lambda_n)^2\,p_1^\star p_n^\star}\\
 &\overset{(ii)}{\le}(8+64)\,\frac{(p_1^\star p_n^\star)^{\alpha/2}}{\gamma\,(\lambda_1-\lambda_n)^{2-\alpha}}
    \bigl(E(\vp)-E(\vp^\star)\bigr)
 =\frac{72\,(p_1^\star p_n^\star)^{\alpha/2}}{\gamma\,(\lambda_1-\lambda_n)^{2-\alpha}}
    \bigl(E(\vp)-E(\vp^\star)\bigr),
\end{align*}
where $(i)$ is \eqref{eq:distance-two-errors}, and $(ii)$ bounds the first term by \eqref{eq:gap-intermediate} and $\gamma\le\kappa^{-1}$, and the second term by \eqref{eq:gap-mean} and Claim~\ref{clm:gamma-bound}.
Since $p_1,p_n>0$, the inequality \eqref{eq:convexity-gradient-distance},
$E(\vp)-E(\vp^\star)\le\norm{\ngrad E(\vp)}_\vp\norm{\vp-\vp^\star}_\vp$, holds at $\vp$. Squaring \eqref{eq:convexity-gradient-distance} and
inserting the quadratic growth bound gives
\[
 \bigl(E(\vp)-E(\vp^\star)\bigr)^2
 \le\norm{\ngrad E(\vp)}_\vp^2\norm{\vp-\vp^\star}_\vp^2
\le\frac{72\,(p_1^\star p_n^\star)^{\alpha/2}}{\gamma\,(\lambda_1-\lambda_n)^{2-\alpha}}\,
    \norm{\ngrad E(\vp)}_\vp^2\bigl(E(\vp)-E(\vp^\star)\bigr).
\]
If $E(\vp)>E(\vp^\star)$, dividing by $E(\vp)-E(\vp^\star)$ gives \eqref{eq:local-gradient}; if $E(\vp)=E(\vp^\star)$, \eqref{eq:local-gradient} holds trivially because its right-hand side is zero.
\end{proof}

\subsection{Proof of the Main Local Recovery Result for RRGD}\label{subsec:rrgd-main-proof}

In terms of the weights, the local region \eqref{eq:local-region-sphere} of \Cref{thm:LocalRRGD} is the condition \eqref{eq:local-threshold} below. We first show that \eqref{eq:local-threshold} implies the geometric conditions \eqref{eq:small-errors} of \Cref{prop:local-gradient}.

\begin{lemma}[The local region implies the geometric conditions]\label{lem:local-geometry}
Let $\vp\in\Delta_n$ be any point satisfying the \emph{local region condition} with respect to the target weight $\vp^\star$, defined by:
    \begin{equation}\label{eq:local-threshold}
     E(\vp)-E(\vp^\star)\le\frac{\gamma}{256}\,((\lambda_1 - \lambda_n)^2 p_1^\star p_n^\star)^{1-\alpha/2}, \tag{Local}
    \end{equation}
    where $\gamma$ is as in \Cref{thm:LocalRRGD}. Then, $\vp$ satisfies the geometric conditions \eqref{eq:small-errors}:
    \[
     1-p_1-p_n\le\frac{p_1^\star p_n^\star}{4},\qquad |\vlambda^\top(\vp-\vp^\star)|\le\frac{(\lambda_1-\lambda_n)\,p_1^\star p_n^\star}{4}.
    \]
\end{lemma}
\begin{proof}
For the first inequality in \eqref{eq:small-errors}, we have
\begin{align*}
 1-p_1-p_n
 &\overset{(i)}{\le} \frac{4\kappa\,(p_1^\star p_n^\star)^{\alpha/2}}{(\lambda_1 - \lambda_n)^{2 - \alpha}}\bigl(E(\vp)-E(\vp^\star)\bigr)
 \overset{(ii)}{\le}\frac{4\,(p_1^\star p_n^\star)^{\alpha/2}}{\gamma(\lambda_1 - \lambda_n)^{2 - \alpha}}
    \bigl(E(\vp)-E(\vp^\star)\bigr)\\
 &\overset{(iii)}{\le}\frac{4\,(p_1^\star p_n^\star)^{\alpha/2}}{\gamma(\lambda_1 - \lambda_n)^{2 - \alpha}} \cdot
 \frac{\gamma}{256}\,((\lambda_1 - \lambda_n)^2 p_1^\star p_n^\star)^{1-\alpha/2}
 =\frac{p_1^\star p_n^\star}{64}<\frac{p_1^\star p_n^\star}{4},
\end{align*}
where $(i)$ rearranges \eqref{eq:gap-intermediate} of \Cref{lem:gap-mean}, $(ii)$ uses $\gamma\le\kappa^{-1}$, and $(iii)$ uses the definition \eqref{eq:local-threshold} of the local region.

For the second inequality in \eqref{eq:small-errors}, suppose that $|\vlambda^\top(\vp-\vp^\star)|>(\lambda_1-\lambda_n)p_1^\star p_n^\star/4$. \new{We bound $E(\vp)$ from below to contradict \eqref{eq:local-threshold}. For this, we first find a point $\vq$ between $\vp^\star$ and $\vp$ that satisfies \eqref{eq:small-errors}, so that \Cref{lem:gap-mean} applies at $\vq$. Let $\vq=\vp^\star+t(\vp-\vp^\star)$ with $t=\frac{(\lambda_1-\lambda_n)p_1^\star p_n^\star}{4|\vlambda^\top(\vp-\vp^\star)|}\in(0,1)$, so that $|\vlambda^\top(\vq-\vp^\star)|=t\,|\vlambda^\top(\vp-\vp^\star)|=(\lambda_1-\lambda_n)p_1^\star p_n^\star/4$. Since $p_i^\star=0$ for $1<i<n$, we have $q_i=tp_i$ there, so $1-q_1-q_n=t\,(1-p_1-p_n)\le1-p_1-p_n\le p_1^\star p_n^\star/4$ by the first part. So $\vq$ satisfies \eqref{eq:small-errors}.} By \eqref{eq:gap-mean} of \Cref{lem:gap-mean} at $\vq$,
\begin{align*}
 E(\vq)-E(\vp^\star)
 &\ge\frac{1-(1-\alpha)(p_n^\star-p_1^\star)^2}{16\,(\lambda_1-\lambda_n)^{\alpha}(p_1^\star p_n^\star)^{1+\alpha/2}}
    \Bigl(\frac{(\lambda_1-\lambda_n)p_1^\star p_n^\star}{4}\Bigr)^2\\
 &=\frac{1-(1-\alpha)(p_n^\star-p_1^\star)^2}{256}\,
  \bigl((\lambda_1-\lambda_n)^2p_1^\star p_n^\star\bigr)^{1-\alpha/2}.
\end{align*}
By the convexity of $E$ (\Cref{prop:potential-minimum}), $t<1$, and $\gamma\le1-(1-\alpha)(p_n^\star-p_1^\star)^2$ (Claim~\ref{clm:gamma-bound}),
\[
 E(\vp)-E(\vp^\star)
 \ge\frac{E(\vq)-E(\vp^\star)}{t}
 >E(\vq)-E(\vp^\star)
 \ge\frac{\gamma}{256}\,\bigl((\lambda_1-\lambda_n)^2p_1^\star p_n^\star\bigr)^{1-\alpha/2},
\]
contradicting \eqref{eq:local-threshold}. So $|\vlambda^\top(\vp-\vp^\star)|\le(\lambda_1-\lambda_n)p_1^\star p_n^\star/4$, which is the second inequality in \eqref{eq:small-errors}.
\end{proof}

Let $\vp_k$ lie in the local region \eqref{eq:local-threshold}, and let
$\vp_{k+1}=T_{\alpha,c}(\vp_k)$. By the bound
\eqref{eq:rrgd-descent-gradient} of \Cref{prop:rrgd-descent},
\begin{equation}\label{eq:local-descent}
 E(\vp_k)-E(\vp_{k+1})
 \ge\frac{2(1-\alpha)\,\sigma(\vp_k)^{2\alpha}\,h(\vp_k)^2}
      {c^2\max\{\sigma(\vp_k),\sigma(\vp_{k+1})\}^\alpha}
 \norm{\ngrad E(\vp_k)}_{\vp_k}^2 ,
\end{equation}
where
$h(\vp)=\sigma(\vp)^\alpha/(\sigma(\vp)^2+\sigma(\vp)^{2\alpha}/c^2)$, as in
\eqref{eq:ng-update}. Together with the P{\L} inequality
\eqref{eq:local-gradient} of \Cref{prop:local-gradient}, the
lower bound on $E(\vp_k)-E(\vp_{k+1})$ shows that one step removes a fixed
fraction of $E(\vp_k)-E(\vp^\star)$, once we bound the coefficient of
$\norm{\ngrad E(\vp_k)}_{\vp_k}^2$ from below, that is, bound
$\sigma(\vp_k)^{2\alpha}/c^2$ and $h(\vp_k)$ from below and
$\max\{\sigma(\vp_k),\sigma(\vp_{k+1})\}^\alpha$ from above. The next lemma bounds the variance and $h$ under \eqref{eq:small-errors}, which holds in the local region by \Cref{lem:local-geometry}; the bounds on the other two quantities follow from the bound on the variance.

\begin{lemma}[The variance and the stepsize under the geometric conditions]\label{lem:local-comparison}
Let $\vp\in\Delta_n$ satisfy \eqref{eq:small-errors}. Then the
variance is within a factor of two of its value at $\vp^\star$:
\begin{equation}\label{eq:local-comparison}
 \tfrac12\,\sigma(\vp^\star)^2\le\sigma(\vp)^2\le2\,\sigma(\vp^\star)^2 .
\end{equation}
In addition, let $h(\vp)$ be as in \eqref{eq:ng-update}, so that $2h(\vp)$ is the stepsize. Then
\begin{align}\label{eq:local-stepsize}
    h(\vp)\geq \frac{h(\vp^\star)}{2\sqrt{2}} = \frac{2 (p_1^\star p_n^\star)^{\alpha/2}}{\sqrt{2}(\lambda_1-\lambda_n)^{2 - \alpha}}. \end{align}
\end{lemma}

\begin{proof}
\new{Let $s=(\lambda_1+\lambda_n)/2$. Then
\begin{align*}
 \sigma(\vp)^2
 &=\sum_ip_i(\lambda_i-s)^2-(\vlambda^\top\vp-s)^2\\
 &=\frac{(\lambda_1-\lambda_n)^2}{4}-\sum_{i=1}^{n}\Bigl(\frac{(\lambda_1-\lambda_n)^2}{4}-(\lambda_i-s)^2\Bigr)p_i-(\vlambda^\top\vp-s)^2 ,
\end{align*}
where the first equality holds because constant shifts do not change the variance, and the second because $\sum_ip_i=1$. The terms with $i=1$ and $i=n$ of the sum vanish, since $(\lambda_1-s)^2=(\lambda_n-s)^2=(\lambda_1-\lambda_n)^2/4$. For $\vp^\star$, whose intermediate weights are also zero, the whole sum vanishes, so $\sigma(\vp^\star)^2=(\lambda_1-\lambda_n)^2/4-(\vlambda^\top\vp^\star-s)^2$. Subtracting yields
\[
 \sigma(\vp)^2-\sigma(\vp^\star)^2
 =\bigl((\vlambda^\top\vp^\star-s)^2-(\vlambda^\top\vp-s)^2\bigr)
  -\sum_{i=2}^{n-1}\Bigl(\frac{(\lambda_1-\lambda_n)^2}{4}-(\lambda_i-s)^2\Bigr)p_i .
\]}By \eqref{eq:small-errors}, $|\vlambda^\top(\vp-\vp^\star)|\le(\lambda_1-\lambda_n)p_1^\star p_n^\star/4$
and $1-p_1-p_n\le p_1^\star p_n^\star/4$, so the two terms on the right side
satisfy
\begin{align*}
 \bigl|(\vlambda^\top\vp^\star-s)^2-(\vlambda^\top\vp-s)^2\bigr|
 &=\bigl|\vlambda^\top(\vp-\vp^\star)\bigr|\,
  \bigl|\vlambda^\top(\vp+\vp^\star)-2s\bigr|\\
 &\le\frac{(\lambda_1-\lambda_n)p_1^\star p_n^\star}{4}\cdot(\lambda_1-\lambda_n)
 =\frac{(\lambda_1-\lambda_n)^2p_1^\star p_n^\star}{4} ,\\
 0\le\sum_{i=2}^{n-1}\Bigl(\frac{(\lambda_1-\lambda_n)^2}{4}-(\lambda_i-s)^2\Bigr)p_i
 &\le\frac{(\lambda_1-\lambda_n)^2}{4}(1-p_1-p_n)\le\frac{(\lambda_1-\lambda_n)^2p_1^\star p_n^\star}{16} .
\end{align*}
The first bound uses that both means lie in $[\lambda_n,\lambda_1]$, and the second that
$0\le(\lambda_1-\lambda_n)^2/4-(\lambda_i-s)^2\le(\lambda_1-\lambda_n)^2/4$. Hence
$|\sigma(\vp)^2-\sigma(\vp^\star)^2|<(\lambda_1-\lambda_n)^2p_1^\star p_n^\star/2
=\frac12\sigma(\vp^\star)^2$, where the equality uses $\sigma(\vp^\star)^2=(\lambda_1-\lambda_n)^2p_1^\star p_n^\star$ (\Cref{lem:pendulum-motion-RRGD-target-plane}). This gives \eqref{eq:local-comparison}.

For \eqref{eq:local-stepsize}, by \eqref{eq:local-comparison} and $\alpha\le1$, we have 
$\sigma(\vp)^2\le2\sigma(\vp^\star)^2$ and
$\sigma(\vp)^{2\alpha}/c^2\le2^{\alpha}\sigma(\vp^\star)^{2\alpha}/c^2\leq 2\sigma(\vp^\star)^{2\alpha}/c^2$. Then, by the definition of
$h$ in \eqref{eq:ng-update} we have
\begin{align}\label{eq:local-comparison-0}
 h(\vp)&=\frac{\sigma(\vp)^\alpha}{\sigma(\vp)^2+\sigma(\vp)^{2\alpha}/c^2}
 \ge\frac{\sigma(\vp)^\alpha}{2(\sigma(\vp^\star)^2+\sigma(\vp^\star)^{2\alpha}/c^2)} = \frac{\sigma(\vp^\star)^\alpha}{2(\sigma(\vp^\star)^2+\sigma(\vp^\star)^{2\alpha}/c^2)}\Bigl(\frac{\sigma(\vp)^2}{\sigma(\vp^\star)^2}\Bigr)^{\alpha/2} \nonumber\\
 &\overset{(i)}{\geq}\frac{\sigma(\vp^\star)^\alpha}{2\sqrt{2}(\sigma(\vp^\star)^2+\sigma(\vp^\star)^{2\alpha}/c^2)} = \frac{h(\vp^\star)}{2\sqrt{2}}.
\end{align}
The inequality $(i)$ is due to \eqref{eq:local-comparison}, by which $\sigma(\vp)^2\ge\frac12\sigma(\vp^\star)^2$; additionally, using the fact that $\alpha\leq 1$, we have $({\sigma(\vp)^2}/{\sigma(\vp^\star)^2})^{\alpha/2}\geq 1/\sqrt{2}$.
\new{It remains to compute $h(\vp^\star)$:
\[
 h(\vp^\star)=\frac{\sigma(\vp^\star)^\alpha}{\sigma(\vp^\star)^2+\sigma(\vp^\star)^{2\alpha}/c^2}
 =\frac{(\lambda_1-\lambda_n)^\alpha(p_1^\star p_n^\star)^{\alpha/2}}{(\lambda_1-\lambda_n)^2\bigl(p_1^\star p_n^\star+(p_n^\star-p_1^\star)^2/4\bigr)}
 =\frac{4\,(p_1^\star p_n^\star)^{\alpha/2}}{(\lambda_1-\lambda_n)^{2-\alpha}},
\]
where the first equality uses $\sigma(\vp^\star)^2=(\lambda_1-\lambda_n)^2p_1^\star p_n^\star$ and $\sigma(\vp^\star)^\alpha/c=(\lambda_1-\lambda_n)(p_n^\star-p_1^\star)/2$ from \Cref{lem:pendulum-motion-RRGD-target-plane}, and the second uses $p_1^\star p_n^\star+(p_n^\star-p_1^\star)^2/4=(p_1^\star+p_n^\star)^2/4=1/4$. Dividing by $2\sqrt2$ gives the value in \eqref{eq:local-stepsize}.} This completes the proof of \Cref{lem:local-comparison}.
\end{proof}

\new{The outputs $\widehat\vu_1$ and $\widehat\vu_n$ of \nameref{alg:rrgd} are the vectors $\vx_{K-1}-\vx_K$ and $\vx_{K-1}+\vx_K$ scaled to unit length (Line~\ref{line:rrgd-average-iterates}). At the target pendulum extreme points of \Cref{lem:pendulum-motion-RRGD-target-plane}, $\vx^\star_+-\vx^\star_-=2\sqrt{p_1^\star}\,\vu_1$ and $\vx^\star_++\vx^\star_-=2\sqrt{p_n^\star}\,\vu_n$, so the outputs computed from $\vx^\star_+$ and $\vx^\star_-$ are exact. Near the target, the outputs are not exact, but their errors are small: by the next lemma with $\vx=\vx_{K-1}$, the squared errors $\norm{(\mI-\mP_1)\widehat\vu_1}^2$ and $\norm{(\mI-\mP_n)\widehat\vu_n}^2$ are at most a multiple of the optimality gap $E(\vp(\vx_{K-1}))-E(\vp^\star)$.}

\begin{lemma}[Small optimality gap of the potential implies small $\ell_2$ error for eigenvector approximation]\label{lem:outputs}
\new{Let $\vx$ be a unit vector whose weights $\vp=\vp(\vx)$ satisfy \eqref{eq:local-threshold}, let $\vx'=\mathcal{A}_{\RRGD}(\vx)$ be one step of \nameref{alg:rrgd} from $\vx$ (\Cref{lem:pendulum-motion-RRGD-target-plane}), and let $\widehat\vu_1$ and $\widehat\vu_n$ be the vectors $\vx-\vx'$ and $\vx+\vx'$ scaled to unit length. Then}
\begin{equation}\label{eq:output-error}
 \new{\max\bigl\{\norm{(\mI-\mP_1)\widehat\vu_1}^2,\norm{(\mI-\mP_n)\widehat\vu_n}^2\bigr\}
 \le\frac{144\,\bigl(E(\vp)-E(\vp^\star)\bigr)}{\gamma\,\bigl((\lambda_1-\lambda_n)^2p_1^\star p_n^\star\bigr)^{1-\alpha/2}}} .
\end{equation}
\end{lemma}
\begin{proof}
Let $\vp'=\vp(\vx')$ be the weights of $\vx'$. We prove the bound for $\widehat\vu_1$; the bound for $\widehat\vu_n$ follows in the same way, with $\vx+\vx'$ in place of $\vx-\vx'$ and the roles of $1$ and $n$ exchanged. We first collect the bounds on $\vp$ and $\vp'$ that we use. Next, we show that $\mP_1\vx'$ points opposite to $\mP_1\vx$, while $\mP_n\vx'$ points in the same direction as $\mP_n\vx$. Finally, we bound $\norm{(\mI-\mP_1)\widehat\vu_1}^2$ by the squared Fisher distances from $\vp$ and $\vp'$ to $\vp^\star$, and these by the optimality gap.

We start by showing that both $\vp$ and $\vp'$ satisfy the geometric conditions \eqref{eq:small-errors}, so that the following bounds hold for both of them. Recall that, by \Cref{lem:local-comparison} and \Cref{lem:two-errors}, every $\vq\in\Delta_n$ satisfying \eqref{eq:small-errors} satisfies
\begin{equation}\label{eq:outputs-bounds}
 \tfrac12\,\sigma(\vp^\star)^2\le\sigma(\vq)^2\le2\,\sigma(\vp^\star)^2,
 \qquad
 q_1\ge\frac{p_1^\star}{2},
 \qquad
 q_n\ge\frac{p_n^\star}{2}.
\end{equation}
Since $\vp$ satisfies \eqref{eq:local-threshold}, it satisfies \eqref{eq:small-errors} by \Cref{lem:local-geometry}, so \eqref{eq:outputs-bounds} holds for $\vq=\vp$; in particular, $\sigma(\vp)>0$. As for $\vp'$, we have $\vp'=T_{\alpha,c}(\vp)$ by \Cref{prop:weight-map}, so $E(\vp')\le E(\vp)$ by \Cref{prop:rrgd-descent}. Hence $\vp'$ also satisfies \eqref{eq:local-threshold}, and therefore \eqref{eq:small-errors} and \eqref{eq:outputs-bounds}.

Next, we show that $\mP_1\vx'$ is a negative multiple of $\mP_1\vx$, and $\mP_n\vx'$ is a positive multiple of $\mP_n\vx$. Recall from \Cref{prop:weight-map} that, since $\norm{\vg(\vx)}=\sigma(\vp)>0$ (\Cref{lem:mean-variance}),
\[
 \mP_i\vx'=\frac{\vlambda^\top\vp+\sigma(\vp)^\alpha/c-\lambda_i}{\sqrt{\sigma(\vp)^2+\sigma(\vp)^{2\alpha}/c^2}}\,\mP_i\vx ,
 \qquad i\in[n].
\]
Since the denominator is positive, it suffices to show that
\[
 \lambda_n<\vlambda^\top\vp+\frac{\sigma(\vp)^\alpha}{c}<\lambda_1 .
\]
The lower bound holds since $\sigma(\vp)>0$: \new{$\vlambda^\top\vp+\sigma(\vp)^\alpha/c\ge\vlambda^\top\vp>\lambda_n$}. For the upper bound, recall that at $\vp^\star$ the same quantity is the midpoint of $\lambda_1$ and $\lambda_n$: by \eqref{eq:pair-fixed-point-weights} with $i=1$ and $j=n$, $\vlambda^\top\vp^\star+\sigma(\vp^\star)^\alpha/c=(\lambda_1+\lambda_n)/2$. Hence
\begin{align*}
 \vlambda^\top\vp+\frac{\sigma(\vp)^\alpha}{c}
 &=\frac{\lambda_1+\lambda_n}{2}+\vlambda^\top(\vp-\vp^\star)+\frac{\sigma(\vp)^\alpha-\sigma(\vp^\star)^\alpha}{c}\\
 &\overset{(i)}{\le}\frac{\lambda_1+\lambda_n}{2}+\frac{\lambda_1-\lambda_n}{16}+\frac{\sigma(\vp)^\alpha-\sigma(\vp^\star)^\alpha}{c}\\
 &\overset{(ii)}{\le}\frac{\lambda_1+\lambda_n}{2}+\frac{\lambda_1-\lambda_n}{16}+(\sqrt2-1)\,\frac{\sigma(\vp^\star)^\alpha}{c}\\
 &\overset{(iii)}{\le}\frac{\lambda_1+\lambda_n}{2}+\frac{\lambda_1-\lambda_n}{16}+(\sqrt2-1)\,\frac{\lambda_1-\lambda_n}{2}
 \overset{(iv)}{<}\lambda_1 .
\end{align*}
Here, $(i)$ uses $|\vlambda^\top(\vp-\vp^\star)|\le(\lambda_1-\lambda_n)p_1^\star p_n^\star/4$ in \eqref{eq:small-errors} and $p_1^\star p_n^\star\le1/4$; $(ii)$ uses $\sigma(\vp)^\alpha\le\sqrt2\,\sigma(\vp^\star)^\alpha$, which follows from $\sigma(\vp)^2\le2\,\sigma(\vp^\star)^2$ in \eqref{eq:outputs-bounds} and $\alpha\le1$; $(iii)$ uses $\sigma(\vp^\star)^\alpha/c=(\lambda_1+\lambda_n)/2-\vlambda^\top\vp^\star\le(\lambda_1-\lambda_n)/2$, by \eqref{eq:pair-fixed-point-weights} and $\vlambda^\top\vp^\star\ge\lambda_n$; and $(iv)$ holds since $1/16+(\sqrt2-1)/2<1/2$.

Finally, we bound $\norm{(\mI-\mP_1)\widehat\vu_1}^2$ by the optimality gap. Since the projections $\mP_i$ are mutually orthogonal and sum to $\mI$,
\[
 \norm{(\mI-\mP_1)\widehat\vu_1}^2=\frac{\sum_{i=2}^n\norm{\mP_i(\vx-\vx')}^2}{\norm{\vx-\vx'}^2} .
\]
We bound the denominator from below and the numerator from above, using $\norm{\mP_i\vx}=\sqrt{p_i}$ and $\norm{\mP_i\vx'}=\sqrt{p_i'}$. For the denominator, since $\mP_1\vx'$ is a negative multiple of $\mP_1\vx$,
\[
 \norm{\vx-\vx'}^2\ge\norm{\mP_1(\vx-\vx')}^2=\bigl(\norm{\mP_1\vx}+\norm{\mP_1\vx'}\bigr)^2=\bigl(\sqrt{p_1}+\sqrt{p_1'}\bigr)^2\ge2p_1^\star ,
\]
where the last step uses $p_1,p_1'\ge p_1^\star/2$ from \eqref{eq:outputs-bounds}. For the numerator,
\begin{align*}
 \sum_{i=2}^n\norm{\mP_i(\vx-\vx')}^2
 &\overset{(i)}{\le}\sum_{i=2}^{n-1}\bigl(\sqrt{p_i}+\sqrt{p_i'}\bigr)^2+\bigl(\sqrt{p_n}-\sqrt{p_n'}\bigr)^2\\
 &\overset{(ii)}{\le}2\sum_{i=2}^n\bigl(\sqrt{p_i}-\sqrt{p_i^\star}\bigr)^2+2\sum_{i=2}^n\bigl(\sqrt{p_i'}-\sqrt{p_i^\star}\bigr)^2
 \overset{(iii)}{\le}2\norm{\vp-\vp^\star}_\vp^2+2\norm{\vp'-\vp^\star}_{\vp'}^2 ,
\end{align*}
where $(i)$ uses $\norm{\mP_i(\vx-\vx')}\le\norm{\mP_i\vx}+\norm{\mP_i\vx'}$ for $1<i<n$, and $\norm{\mP_n(\vx-\vx')}=|\norm{\mP_n\vx}-\norm{\mP_n\vx'}|$ since $\mP_n\vx'$ is a positive multiple of $\mP_n\vx$; \new{$(ii)$ uses $(a+b)^2\le2a^2+2b^2$, for $1<i<n$ with $a=\sqrt{p_i}$ and $b=\sqrt{p_i'}$, since $p_i^\star=0$, and for $i=n$ with $a=\sqrt{p_n}-\sqrt{p_n^\star}$ and $b=\sqrt{p_n^\star}-\sqrt{p_n'}$};
and $(iii)$ compares term by term with the definition \eqref{eq:metric} of the squared Fisher distance: $(\sqrt{p_i}-\sqrt{p_i^\star})^2=(p_i-p_i^\star)^2/(\sqrt{p_i}+\sqrt{p_i^\star})^2\le(p_i-p_i^\star)^2/p_i$, and the same for $\vp'$.

It remains to bound the squared Fisher distances by the optimality gap. Since $\vp$ satisfies \eqref{eq:small-errors}, the quadratic growth bound \eqref{eq:local-growth} of \Cref{prop:local-gradient} gives
\[
 \norm{\vp-\vp^\star}_\vp^2
 \le\frac{72\,(p_1^\star p_n^\star)^{\alpha/2}}{\gamma\,(\lambda_1-\lambda_n)^{2-\alpha}}\bigl(E(\vp)-E(\vp^\star)\bigr),
\]
and the same bound holds for $\vp'$, which also satisfies \eqref{eq:small-errors}. Bringing the bounds on the denominator and the numerator and these two bounds back leads to
\begin{align*}
 \norm{(\mI-\mP_1)\widehat\vu_1}^2
 &\overset{(i)}{\le}\frac{\norm{\vp-\vp^\star}_\vp^2+\norm{\vp'-\vp^\star}_{\vp'}^2}{p_1^\star}
 \overset{(ii)}{\le}\frac{72\,(p_1^\star p_n^\star)^{\alpha/2}}{\gamma\,(\lambda_1-\lambda_n)^{2-\alpha}\,p_1^\star}\bigl(E(\vp)+E(\vp')-2E(\vp^\star)\bigr)\\
 &\overset{(iii)}{\le}\frac{144\,(p_1^\star p_n^\star)^{\alpha/2}}{\gamma\,(\lambda_1-\lambda_n)^{2-\alpha}\,p_1^\star}\bigl(E(\vp)-E(\vp^\star)\bigr)
 \overset{(iv)}{\le}\frac{144\,\bigl(E(\vp)-E(\vp^\star)\bigr)}{\gamma\,\bigl((\lambda_1-\lambda_n)^2p_1^\star p_n^\star\bigr)^{1-\alpha/2}} ,
\end{align*}
where $(i)$ uses the bounds on the denominator and the numerator, $(ii)$ uses the quadratic growth bounds for $\vp$ and $\vp'$, $(iii)$ uses $E(\vp')\le E(\vp)$, and $(iv)$ uses $p_1^\star\ge p_1^\star p_n^\star$. This completes the proof of \Cref{lem:outputs}.
\end{proof}

\LocalRRGD*
\begin{proof}[Proof of \Cref{thm:LocalRRGD}]
Let $\vp_k=\vp(\vx_k)$ be the weights of the iterates. By \Cref{prop:weight-map}, $\vp_{k+1}=T_{\alpha,c}(\vp_k)$. By \Cref{lem:mean-variance}, $\Phi(\vx)=E(\vp(\vx))$ for every unit vector $\vx$, and since $\vp(\vx^\star_+)=\vp^\star$ (\Cref{lem:pendulum-motion-RRGD-target-plane}), $\norm{\vg(\vx^\star_+)}=\sigma(\vp^\star)=((\lambda_1-\lambda_n)^2p_1^\star p_n^\star)^{1/2}$. So the local region \eqref{eq:local-region-sphere} for $\vx_0$ is the condition \eqref{eq:local-threshold} on $\vp_0$.

By \Cref{prop:rrgd-descent}, the potential does not increase: $E(\vp_{k+1})\le E(\vp_k)$ for every $k$ (when $\sigma(\vp_k)=0$, $\vp_{k+1}=\vp_k$ by \eqref{eq:weight-map}). So the weights $\vp_k$ of all iterates satisfy \eqref{eq:local-threshold}, and hence \eqref{eq:small-errors} by \Cref{lem:local-geometry}. Fix $k$. By \Cref{lem:local-comparison}, $\sigma(\vp_k)>0$, so \Cref{prop:rrgd-descent} applies and we have:
\begin{align}\label{eq:mian-0}
    E(\vp_k)-E(\vp_{k+1})
 &\ge\frac{2(1-\alpha)\,\sigma(\vp_k)^{2\alpha}\,h(\vp_k)^2}
      {c^2\max\{\sigma(\vp_k),\sigma(\vp_{k+1})\}^\alpha}
 \norm{\ngrad E(\vp_k)}_{\vp_k}^2.
\end{align}
By \Cref{lem:local-comparison}, for any weight $\vp$ satisfying \eqref{eq:small-errors} we have
\begin{align}\label{eq:local-comparison-n}
    \tfrac12\,\sigma(\vp^\star)^2\le\sigma(\vp)^2\le2\,\sigma(\vp^\star)^2,\;h(\vp)\geq \frac{2 (p_1^\star p_n^\star)^{\alpha/2}}{\sqrt{2}(\lambda_1-\lambda_n)^{2 - \alpha}}. \end{align}
Since both $\vp_k,\vp_{k+1}$ satisfy \eqref{eq:small-errors}, we can further obtain the following bounds:
\[
 \frac{\sigma(\vp_k)^{2\alpha}}{c^2}\ge\frac{(\lambda_1-\lambda_n)^2(p_n^\star-p_1^\star)^2}{8},
 \quad
 \max\{\sigma(\vp_k),\sigma(\vp_{k+1})\}^\alpha\le \sqrt{2}(p_1^\star p_n^\star)^{\alpha/2}(\lambda_1 - \lambda_n)^{\alpha}. \]
\new{The first bound follows from the lower bound $\tfrac12\,\sigma(\vp^\star)^2\le\sigma(\vp)^2$ in \eqref{eq:local-comparison-n}, $\alpha\le1$, and $\sigma(\vp^\star)^\alpha/c=(\lambda_1-\lambda_n)(p_n^\star-p_1^\star)/2$ (\Cref{lem:pendulum-motion-RRGD-target-plane}).}
The second follows from the upper bound $\sigma(\vp)^2\le2\,\sigma(\vp^\star)^2$ in \eqref{eq:local-comparison-n}, and the fact that $\sigma(\vp^\star)^2 = (p_1^\star p_n^\star)(\lambda_1 - \lambda_n)^2$ (\Cref{lem:pendulum-motion-RRGD-target-plane}), which implies that
\begin{align*}
    \max\{\sigma(\vp_k),\sigma(\vp_{k+1})\}^\alpha\leq 2^{\alpha/2}\sigma(\vp^\star)^{\alpha}\leq \sqrt{2}(p_1^\star p_n^\star)^{\alpha/2}(\lambda_1 - \lambda_n)^{\alpha},
\end{align*}
since $\alpha\le1$. Hence plugging the bounds on $\sigma(\vp_k)^{2\alpha}/c^2, h(\vp_k)$ and $\max\{\sigma(\vp_k),\sigma(\vp_{k+1})\}^\alpha$ back into \eqref{eq:mian-0} yields
\begin{align*}
 E(\vp_k)-E(\vp_{k+1})
 &\ge\frac{2(1-\alpha)\,\sigma(\vp_k)^{2\alpha}\,h(\vp_k)^2}
      {c^2\max\{\sigma(\vp_k),\sigma(\vp_{k+1})\}^\alpha}
 \norm{\ngrad E(\vp_k)}_{\vp_k}^2\\
 &\ge2(1-\alpha)\cdot\frac{(\lambda_1-\lambda_n)^2(p_n^\star-p_1^\star)^2}{8}\cdot
  \frac{2 (p_1^\star p_n^\star)^{\alpha}}{(\lambda_1-\lambda_n)^{4 - 2\alpha}}\\
 &\qquad\cdot
   \frac{1}{\sqrt{2}(p_1^\star p_n^\star)^{\alpha/2}(\lambda_1 - \lambda_n)^{\alpha}}\,
   \norm{\ngrad E(\vp_k)}_{\vp_k}^2\\
&\ge\frac{(1-\alpha)(p_n^\star-p_1^\star)^2\,(p_1^\star p_n^\star)^{\alpha/2}}{3\,(\lambda_1-\lambda_n)^{2 - \alpha}}\,
   \norm{\ngrad E(\vp_k)}_{\vp_k}^2. \end{align*}
Now since the potential $E(\vp)$ satisfies the following P{\L}
inequality in the \ref{eq:small-errors} region (\Cref{prop:local-gradient}):
$$\norm{\ngrad E(\vp_k)}_{\vp_k}^2
\ge\frac{\gamma(\lambda_1-\lambda_n)^{2-\alpha}}{72(p_1^\star p_n^\star)^{\alpha/2}}(E(\vp_k)-E(\vp^\star)),$$
we further obtain:
\begin{align*}
    E(\vp_k)-E(\vp_{k+1})\geq \frac{(1 - \alpha)(p_n^\star-p_1^\star)^2\gamma}{216}\bigl(E(\vp_k)-E(\vp^\star)\bigr).
\end{align*}
Since
$E(\vp_{k+1})-E(\vp^\star)=(E(\vp_k)-E(\vp^\star))-(E(\vp_k)-E(\vp_{k+1}))$,
this lower bound gives, for every $k$,
\begin{equation}\label{eq:potential-rate}
 E(\vp_k)-E(\vp^\star)\le\Bigl[1-\frac{(1-\alpha)(p_n^\star-p_1^\star)^2}{216}\,\gamma\Bigr]^k\bigl(E(\vp_0)-E(\vp^\star)\bigr).
\end{equation}

Finally, we bound the outputs. By Line~\ref{line:rrgd-average-iterates} of \nameref{alg:rrgd}, $\widehat\vu_1$ and $\widehat\vu_n$ are $\vx_{K-1}-\vx_K$ and $\vx_{K-1}+\vx_K$ scaled to unit length, and $\vx_K$ is one step of \nameref{alg:rrgd} from $\vx_{K-1}$. Since $\vp_{K-1}$ satisfies \eqref{eq:local-threshold}, \Cref{lem:outputs} applies to this step and bounds the squared errors of the outputs by a multiple of the optimality gap $E(\vp_{K-1})-E(\vp^\star)$. Hence
\begin{align*}
 &\max\bigl\{\norm{(\mI-\mP_1)\widehat\vu_1}^2,\norm{(\mI-\mP_n)\widehat\vu_n}^2\bigr\}
 \overset{(i)}{\le}\frac{144\,\bigl(E(\vp_{K-1})-E(\vp^\star)\bigr)}{\gamma\,\bigl((\lambda_1-\lambda_n)^2p_1^\star p_n^\star\bigr)^{1-\alpha/2}}\\
 &\qquad\overset{(ii)}{\le}\frac{144}{\gamma\,\bigl((\lambda_1-\lambda_n)^2p_1^\star p_n^\star\bigr)^{1-\alpha/2}}\Bigl[1-\frac{(1-\alpha)(p_n^\star-p_1^\star)^2}{216}\,\gamma\Bigr]^{K-1}\bigl(E(\vp_0)-E(\vp^\star)\bigr)\\
 &\qquad\overset{(iii)}{\le}\frac{144}{256}\Bigl[1-\frac{(1-\alpha)(p_n^\star-p_1^\star)^2}{216}\,\gamma\Bigr]^{K-1}
 \overset{(iv)}{\le}\exp\Bigl(-\frac{(1-\alpha)(p_n^\star-p_1^\star)^2\,\gamma}{216}\,(K-1)\Bigr) ,
\end{align*}
where $(i)$ is \eqref{eq:output-error} of \Cref{lem:outputs}, $(ii)$ is the rate \eqref{eq:potential-rate} with $k=K-1$, $(iii)$ uses \eqref{eq:local-threshold} for $\vp_0$, that is, $E(\vp_0)-E(\vp^\star)\le\gamma((\lambda_1-\lambda_n)^2p_1^\star p_n^\star)^{1-\alpha/2}/256$, and $(iv)$ uses $144/256<1$ and $1-t\le e^{-t}$.

It remains to bound $(p_n^\star-p_1^\star)^2$ from below by the parameters:
\begin{align*}
 c^2(\lambda_1-\lambda_n)^{2-2\alpha}(p_n^\star-p_1^\star)^2
 &\overset{(i)}{=}\frac{4\,\sigma(\vp^\star)^{2\alpha}}{(\lambda_1-\lambda_n)^{2\alpha}}
 \overset{(ii)}{=}4\,(p_1^\star p_n^\star)^\alpha
 \overset{(iii)}{\ge}4\,p_1^\star p_n^\star
 \overset{(iv)}{=}1-(p_n^\star-p_1^\star)^2 ,
\end{align*}
where $(i)$ squares $\sigma(\vp^\star)^\alpha/c=(\lambda_1-\lambda_n)(p_n^\star-p_1^\star)/2$ and $(ii)$ uses $\sigma(\vp^\star)^2=(\lambda_1-\lambda_n)^2p_1^\star p_n^\star$, both from \Cref{lem:pendulum-motion-RRGD-target-plane}, $(iii)$ uses $t^\alpha\ge t$ for $0\le t\le1$, as $\alpha<1$, and $(iv)$ uses $4p_1^\star p_n^\star=(p_1^\star+p_n^\star)^2-(p_n^\star-p_1^\star)^2$ and $p_1^\star+p_n^\star=1$. Rearranging gives $(p_n^\star-p_1^\star)^2\ge1/(1+c^2(\lambda_1-\lambda_n)^{2-2\alpha})$. Hence, if
\[
 K\ge1+\frac{432\,\bigl(1+c^2(\lambda_1-\lambda_n)^{2-2\alpha}\bigr)}{(1-\alpha)\,\gamma}\log\frac1\varepsilon ,
\]
then $(1-\alpha)(p_n^\star-p_1^\star)^2\gamma(K-1)/216\ge2\log(1/\varepsilon)$, so the bound on the outputs above is at most $\varepsilon^2$. This $K$ is of the order stated in \Cref{thm:LocalRRGD}. Taking square roots gives $\max\{\norm{(\mI-\mP_1)\widehat\vu_1},\norm{(\mI-\mP_n)\widehat\vu_n}\}\le\varepsilon$. This completes the proof of \Cref{thm:LocalRRGD}.
\end{proof}

\subsection{\new{Limitations of RRGD}}\label{subsec:discussion-rrgd}

\nameref{alg:rrgd} has two major limitations.
First, reaching the local region of \Cref{thm:LocalRRGD} can take arbitrarily long (\Cref{subsubsec:obstruction-global}). Second, for fixed $\alpha$ and $c$, the iteration bound of \Cref{thm:LocalRRGD} grows with the spectral width $\lambda_1-\lambda_n$, and \nameref{alg:rrgd} can fail to converge when $\alpha=1$ or $c=\infty$ (\Cref{subsec:obstruction-ultra-unstable}).
We discuss these limitations in detail.

\subsubsection{Obstructions to Fast Global Convergence}\label{subsubsec:obstruction-global}

\Cref{thm:LocalRRGD} leaves two questions: whether the iterates
reach the local region \eqref{eq:local-region-sphere} from a general starting
point, and how long this takes. Towards answering them, we show the following. 
For $(\alpha,c)$ in the \ref{eq:quasi-nonstable-parameter-regime} regime, the weights
converge to $\vp^\star$ whenever $p_1$
and $p_n$ stay positive, and hence eventually enter the local region (\Cref{prop:rrgd-global}). For
$\alpha=0$, $p_1$ and $p_n$ stay positive almost surely from a uniformly
random start, so the weights then converge to $\vp^\star$ in the limit as $k \to \infty$
(\Cref{prop:random-start}); we expect the same for
$0<\alpha<1$. 
However, we currently lack a uniform control on the {\it trajectory} of \nameref{alg:rrgd} with a randomly chosen starting point, which would prevent the weights from being trapped near the spurious fixed points of the implicit updates $T_{\alpha,c}$ (\Cref{lem:full-characterization-fixed-points}) for many steps.
In fact, reaching the local region can take arbitrarily long  even for initialization that ensures all weights are bounded away from zero
(\Cref{prop:cancellation})\new{; we do not have a proof whether uniformly random initialization 
can prevent such delays with high probability}.

\new{Since the weight update is multiplicative (Remark~\ref{rem:one-step}), once $p_1$ or $p_n$ becomes zero, it stays zero. As $p_1^\star$
and $p_n^\star$ are positive,
the weights can approach $\vp^\star$ only if $p_1$ and $p_n$ stay
positive. The next proposition, proved in \Cref{app:rrgd-global}, shows that this condition is also
sufficient.}

\begin{proposition}[\new{Convergence when $p_1$ and $p_n$ stay positive}]
\label{prop:rrgd-global}
\new{Let $(\alpha,c)$ be parameters in the \ref{eq:quasi-nonstable-parameter-regime} regime, let $\vx_0$ be a unit vector, and let $\vx_k$ be the iterates of $\RRGD_{\alpha,c}$ started at $\vx_0$. If $p_1(\vx_k)>0$ and
$p_n(\vx_k)>0$ for every $k$, then $\vp(\vx_k)\to\vp^\star$ as $k \to \infty$. In particular, some iterate $\vx_K$ lies in
the local region \eqref{eq:local-region-sphere}, so \Cref{thm:LocalRRGD} applies with $\vx_K$ as the starting point.}
\end{proposition}

We next argue asymptotic convergence for $\alpha = 0$. 
\begin{proposition}[Convergence from a uniformly random start for $\alpha=0$]
\label{prop:random-start}
Let $(\alpha,c)$ be parameters in the \ref{eq:quasi-nonstable-parameter-regime} regime with $\alpha=0$, let $\vx_0$ be chosen uniformly at random from $\sS^{d-1}$, and let $\vx_k$ be the iterates of $\RRGD_{0,c}$ started at $\vx_0$. Then, almost surely, $p_1(\vx_k)>0$ and
$p_n(\vx_k)>0$ for every $k$, and $\vp(\vx_k)\to\vp^\star$ as $k\to\infty$. In particular, almost surely some iterate $\vx_K$ lies in the local region \eqref{eq:local-region-sphere}, so \Cref{thm:LocalRRGD} applies with $\vx_K$ as the starting point.
\end{proposition}
\new{By \Cref{prop:rrgd-global}, \Cref{prop:random-start} follows once $p_1$
and $p_n$ stay positive. Since $p_1$ and $p_n$ stay zero once they become zero, it suffices to ask whether one step from weights with $p_1,p_n>0$ can make $p_1$ or $p_n$ zero. So let $\vp_k=\vp(\vx_k)$ with $p_{1,k}>0$ and $p_{n,k}>0$. Then $\sigma(\vp_k)>0$, so by
\eqref{eq:weight-map}, the step multiplies each weight by a factor:}
\begin{equation}\label{eq:weight-map-step}
 \new{p_{l,k+1}=\rho_l(\vp_k)\,p_{l,k},\qquad\text{where}\quad \rho_l(\vp)=\frac{\bigl(\vlambda^\top\vp+\sigma(\vp)^\alpha/c-\lambda_l\bigr)^2}{\sigma(\vp)^2+\sigma(\vp)^{2\alpha}/c^2},\qquad l\in[n].}
\end{equation}
\new{So, for $l=1$ and $l=n$, the weight $p_{l,k+1}$ is zero
exactly when $\vlambda^\top\vp_k+\sigma(\vp_k)^\alpha/c=\lambda_l$. For the
bottom weight this never happens, since
$\vlambda^\top\vp_k+\sigma(\vp_k)^\alpha/c\ge\vlambda^\top\vp_k>\lambda_n$, as
$p_{1,k}>0$. For the top weight it happens exactly when}
\begin{equation}\label{eq:top-deletion}
 \new{\vlambda^\top\vp_k+\frac{\sigma(\vp_k)^\alpha}{c}=\lambda_1 ,} \tag{Cancellation}
\end{equation}
\new{which can occur (\Cref{prop:cancellation} gives an example). For $\alpha=0$, \Cref{app:random-start} shows that from a uniformly
random start, \eqref{eq:top-deletion} almost surely fails at every step; so $p_1$ and $p_n$ stay positive, and \Cref{prop:rrgd-global} gives \Cref{prop:random-start}.}

\Cref{prop:rrgd-global,prop:random-start} do not
bound the time needed to reach the
local region \eqref{eq:local-region-sphere}, where \Cref{thm:LocalRRGD}
applies. The next example shows that this time can be arbitrarily long,
even for initial weights bounded away from zero: one step can nearly
remove the top weight, and a tiny top weight takes many steps to grow
back.

\begin{lemma}[Arbitrarily long delays]
\label{prop:cancellation}
Let $\mA=\operatorname{diag}(1,1/3,-1)$, $0\le\alpha<1$, and
$c=3(2/3)^\alpha$, so that $(\alpha,c)$ is in the \ref{eq:quasi-nonstable-parameter-regime} regime, and let $\bar\vx=(\sqrt3/2,\sqrt2/4,\sqrt2/4)$, whose weights are $\bar\vp=\vp(\bar\vx)=(3/4,1/8,1/8)$. One $\RRGD_{\alpha,c}$ step from $\vx_0=\bar\vx$ gives $p_1(\vx_1)=0$. Moreover, \new{for every integer $K\ge1$, there is a
neighborhood $U_K$ of $\bar\vx$ on the unit sphere such that, from every
$\vx_0\in U_K$,} the iterates $\vx_1,\ldots,\vx_K$ lie outside the local region
\eqref{eq:local-region-sphere}.
\end{lemma}

\begin{proof}
The weights $\bar\vp$ have mean $\vlambda^\top\bar\vp=2/3$ and variance
$\sigma(\bar\vp)^2=\sum_i\bar p_i\lambda_i^2-(\vlambda^\top\bar\vp)^2
=8/9-4/9=4/9$. So $\sigma(\bar\vp)=2/3$, and
\[
 \vlambda^\top\bar\vp+\frac{\sigma(\bar\vp)^\alpha}{c}
 =\frac23+\frac{(2/3)^\alpha}{3(2/3)^\alpha}=1 .
\]
By \eqref{eq:top-deletion}, one step from $\bar\vx$ makes the top weight
zero, and it then stays zero (Remark~\ref{rem:one-step}). The weight map
$T_{\alpha,c}$ is continuous by
\Cref{lem:continuity}, so for each fixed $k$ the weights after $k$
steps depend continuously on the initial weights $\vp(\vx_0)$, which depend continuously on $\vx_0$. Hence, \new{for every
$K\ge1$, there is a neighborhood $U_K$ of $\bar\vx$ such that, from every
$\vx_0\in U_K$,} the top weights $p_1(\vx_1),\ldots,p_1(\vx_K)$
are less than $p_1^\star/2$. \new{By \Cref{lem:local-geometry}, the weights of every point of the local region \eqref{eq:local-region-sphere} satisfy
\eqref{eq:small-errors}, and hence
$p_1\ge p_1^\star/2$ by \Cref{lem:two-errors}. So} $\vx_1,\ldots,\vx_K$ lie outside the local region.
\end{proof}

\begin{figure}[t]
\centering
\includegraphics[width=\textwidth]{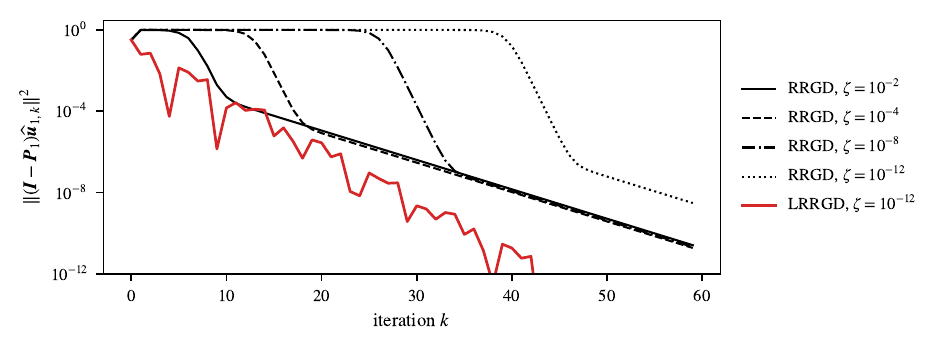}
\caption{The example of \Cref{prop:cancellation} with
$\alpha=1/2$, so that $c=\sqrt6$, started from the weights
$\vp_0(\zeta)=(3/4+\zeta,\,1/8-\zeta,\,1/8)$ with $\vx_0=(\sqrt{p_{1,0}},\sqrt{p_{2,0}},\sqrt{p_{3,0}})$.
Black: the squared error $\norm{(\mI-\mP_1)\widehat\vu_{1,k}}^2$ of the
RRGD output $\widehat\vu_{1,k}$, computed from $\vx_k$ and $\vx_{k+1}$ as in \Cref{alg:rrgd}, for four values of $\zeta$. Red: the squared error of the
corresponding output of LRRGD (\Cref{alg:lrrgd}), from the same start with
$\zeta=10^{-12}$. }
\label{fig:delay}
\end{figure}

\new{This value of $c$ is the choice $c=2\norm{\vg(\vx_0)}^{\alpha-1}$ of \Cref{thm:globalLRRGD} at $\vx_0=\bar\vx$, since $\norm{\vg(\bar\vx)}=\sigma(\bar\vp)=2/3$ (\Cref{lem:mean-variance}). So the delays are not caused by a poor choice of $c$: with the same $c$, the iteration bound of \nameref{alg:lrrgd} in \Cref{thm:lrrgd-global} depends on the start only through $\mathrm{KL}(\vp^\star\|\vp(\vx_0))$, which is bounded for all $\vx_0$ near $\bar\vx$, where $p_1(\vx_0)$ and $p_n(\vx_0)$ stay near $3/4$ and $1/8$.}

Figure~\ref{fig:delay} shows such delays, starting from the weights
$\vp_0(\zeta)=(3/4+\zeta,\,1/8-\zeta,\,1/8)$ near $\bar\vp$. \new{The first step makes the top weight of order $\zeta^2$. Indeed, $\vlambda^\top\vp_0(\zeta)=\frac23(1+\zeta)$ and $\sigma(\vp_0(\zeta))^2=\frac49(1-\zeta^2)$, so $\sigma(\vp_0(\zeta))^\alpha/c=(1-\zeta^2)^{\alpha/2}/3$. Plugging $\vlambda^\top\vp_0(\zeta)$, $\sigma(\vp_0(\zeta))^2$, and $\sigma(\vp_0(\zeta))^\alpha/c$ into the definition of $\rho_1$ in \eqref{eq:weight-map-step} gives
\begin{align*}
 \rho_1(\vp_0(\zeta))
 &=\frac{\bigl(\frac23(1+\zeta)+\frac13(1-\zeta^2)^{\alpha/2}-1\bigr)^2}{\frac49(1-\zeta^2)+\frac19(1-\zeta^2)^\alpha}
 =\frac{\bigl(\frac23\zeta+O(\zeta^2)\bigr)^2}{\frac59+O(\zeta^2)}
 =\frac45\zeta^2+O(\zeta^3).
\end{align*}}

\new{While the top weight is this small, the iterates nearly lie in the plane of the eigenvectors for $1/3$ and $-1$, where \nameref{alg:rrgd} moves toward a pendulum motion whose weights form the spurious fixed point $\vq=\vq^{(2,3)}$ of \Cref{lem:full-characterization-fixed-points}. Then}
$\widehat\vu_{1,k}$ approaches the eigenvector for $1/3$
instead of the eigenvector for $\lambda_1=1$, so $\norm{(\mI-\mP_1)\widehat\vu_{1,k}}^2$ is close to one.
\new{Near $\vq$, the factor $\rho_1$ is close to $\rho_1(\vq)=4$. Indeed, by \eqref{eq:pair-fixed-point-weights}, $\vlambda^\top\vq+\sigma(\vq)^\alpha/c=(\lambda_2+\lambda_3)/2=-1/3$. Since $\vq$ is a fixed point with $q_2>0$, the factor $\rho_2(\vq)$ in \eqref{eq:weight-map-step} is one:
\[
 \rho_2(\vq)=\frac{(-1/3-\lambda_2)^2}{\sigma(\vq)^2+\sigma(\vq)^{2\alpha}/c^2}=1,
 \qquad\text{so}\qquad
 \sigma(\vq)^2+\frac{\sigma(\vq)^{2\alpha}}{c^2}=\Bigl(-\frac13-\lambda_2\Bigr)^2=\frac49 .
\]
As $\rho_1(\vq)$ has the same denominator $\sigma(\vq)^2+\sigma(\vq)^{2\alpha}/c^2=4/9$, $\rho_1(\vq)=(-1/3-\lambda_1)^2/(4/9)=(16/9)/(4/9)=4$.
So the top weight needs roughly $\log_4(\zeta^{-2})=\log_2(1/\zeta)$ steps to grow back to order one, and $\norm{(\mI-\mP_1)\widehat\vu_{1,k}}^2$ stays close to one until then.}

\subsubsection{\new{Obstructions to Fast Local Convergence}}\label{subsec:obstruction-ultra-unstable}
\nameref{alg:rrgd} has \new{two local} drawbacks. \new{First, the iteration bound of \Cref{thm:LocalRRGD} tends to infinity as $\alpha\to1$ or $c\to\infty$, so the theorem gives no guarantee in the \ref{eq:ultra-nonstable-parameter-regime} regime (i.e., when $\alpha=1$ or $c=\infty$), and the algorithm can fail to converge there. Second,} even in the local region, for natural choices of parameters $\alpha = 1/2$ and $c = 1$ in the weakly unstable regime \eqref{eq:quasi-nonstable-parameter-regime}, the convergence rate is lower than for standard power iteration \new{when $\lambda_1-\lambda_n$ is large}; as shown in \Cref{cor:rrgd-half}, under these parameter choices, to recover the top and bottom eigenvectors to $\varepsilon$-$\ell_2$ distance, we need
\begin{align*}
\new{K=O\Bigl(\bigl(1+\lambda_1-\lambda_n\bigr)\,\kappa\log\frac1\varepsilon\Bigr)}
\end{align*}
 iterations. \new{For fixed $\kappa$, this bound grows with the spectral width $\lambda_1-\lambda_n$.}
Ideally, we would like to recover the top and bottom eigenvectors using the number of iterations at most $K=O(\kappa\log(1/\varepsilon))$, with $\kappa$ as in \eqref{eq:kappa}.
The reason that \nameref{alg:rrgd} has these \new{two} drawbacks is that the implicit natural gradient descent update \eqref{eq:ng-update} uses a large stepsize:
\begin{align*}
    \vp_{k+1} = \vp_k - \eta_{\alpha,c}^{\mathrm{NGD}}(\vp_k)\ngrad E_{\alpha,c}(\vp_k), \;\text{where }\eta_{\alpha,c}^{\mathrm{NGD}}(\vp) = 2h_{\alpha,c}(\vp).
\end{align*}
Note that we added the subscript $(\alpha,c)$ to emphasize that the stepsize and potential are dependent on these parameters.
Indeed, defining the local relative smoothness parameter at weight $\vp\in\Delta_n$ of the potential function by:
    \begin{align}\label{eq:local-rel-smoothness}
        L_{\alpha,c}^{\mathrm{rel}}(\vp) = \max_{\vv\in\R^n, \langle\vv,\vp\rangle_\vp = 0}\frac{\vv^\top\nabla^2 E(\vp)\vv}{\|\vv\|_{\vp}^2},
    \end{align}
    we prove in \Cref{lem:large-stepsize-twoL} that at the target weight $\vp^\star$, the stepsize equals 
    $$\eta_{\alpha,c}^{\mathrm{NGD}}(\vp^\star) = \frac{2(1 - \delta^\star_{\alpha,c})}{L_{\alpha,c}^{\mathrm{rel}}(\vp^\star)},$$
    and in particular, the factor $\delta^\star_{\alpha,c}\to 0$ when $\alpha\to 1$ or $c \to \infty$. 
    By the continuity of the local smoothness parameter and the stepsize $\eta^{\mathrm{NGD}}_{\alpha,c}$, the equality above also holds approximately around the target $\vp^\star$.
    This implies that locally around $\vp^\star$, the implicit natural gradient descent algorithm \eqref{eq:ng-update} is taking a large stepsize close to the edge of stability $2/L_{\alpha,c}^{\mathrm{rel}}(\vp^\star)$, therefore
causing oscillation near the target and slowing down the convergence (\Cref{thm:LocalRRGD}).
Moreover, \Cref{lem:large-stepsize-twoL} shows that when the parameters are \ref{eq:ultra-nonstable-parameter-regime}, the stepsize $\eta^{\mathrm{NGD}}_{\alpha,c}$ equals exactly $2/L_{\alpha,c}^{\mathrm{rel}}$, at the edge of stability. This causes the implicit natural gradient algorithm to oscillate around the target, and thus both the implicit algorithm and \nameref{alg:rrgd} \new{can} fail to converge in the \ref{eq:ultra-nonstable-parameter-regime} parameter regime.
\new{A concrete example showcasing this intuition is given in \Cref{lem:rrgd-oscillation-2d}.}

\begin{lemma}[Implicit Stepsize at the Target]\label{lem:large-stepsize-twoL}
    Let $(\alpha,c)$ be parameters in the \ref{eq:nonstable-parameter-regime} parameter regime. 
    Let $L_{\alpha,c}^{\mathrm{rel}}(\vp^\star)$ be the local relative smoothness parameter of the potential  at $\vp^\star$, defined in \eqref{eq:local-rel-smoothness}.
    Let $\eta_{\alpha,c}^{\mathrm{NGD}}(\vp) = 2h_{\alpha,c}(\vp)$ be the stepsize of the \ref{eq:ng-update} algorithm. Then it holds:
    \begin{align*}
        \eta_{\alpha,c}^{\mathrm{NGD}}(\vp^\star) = \frac{2(1 - \delta_{\alpha,c}^\star)}{L_{\alpha,c}^{\mathrm{rel}}(\vp^\star)},\; \text{where }\; \delta_{\alpha,c}^\star = (1 - \alpha)(p_n^\star - p_1^\star)^2.
    \end{align*}
    In particular, $ \eta_{\alpha,c}^{\mathrm{NGD}}(\vp^\star) \to 2/L_{\alpha,c}^{\mathrm{rel}}(\vp^\star)$ when $\alpha\to 1$ or $c\to\infty$, and $\eta_{\alpha,c}^{\mathrm{NGD}}(\vp^\star) = 2/L_{\alpha,c}^{\mathrm{rel}}(\vp^\star)$ when $(\alpha,c)$ is in the \ref{eq:ultra-nonstable-parameter-regime} regime.
\end{lemma}
\begin{proof}
We first determine the local relative smoothness parameter of the potential at $\vp^\star$.
    Note that, by definition of the target weight $\vp^\star$, $p_i^\star = 0$ for all $i\notin\{1,n\}$. Therefore, in order for the norm $\|\vv\|_{\vp^\star}^2 = \sum v_i^2/p_i^{\star}$ to be well defined, $\vv$ must satisfy $v_i = 0$ for all $i\notin\{1,n\}$.
    In addition, $\langle\vv,\vp^\star\rangle_{\vp^\star} = \sum_{i=1}^n v_i = 0$ implies that it must hold $v_1 + v_n = 0$. In other words, $\vv = v (\ve_1 - \ve_n)$ for $v\in\R$. Thus, the local relative smoothness parameter of the potential at $\vp^\star$ equals:
    \begin{align*}
        L_{\alpha,c}^{\mathrm{rel}}(\vp^\star) &= \max_{\vv\in\R^n, \langle\vv,\vp^\star\rangle_{\vp^\star} = 0}\frac{\vv^\top\nabla^2 E(\vp^\star)\vv}{\|\vv\|_{\vp^\star}^2} = \max_{v\in\R}\frac{v^2(\ve_1 - \ve_n)^\top\nabla^2 E(\vp^\star)(\ve_1 - \ve_n)}{v^2/p_1^\star + v^2/p_n^\star}\\
        &= \frac{(\ve_1 - \ve_n)^\top\nabla^2 E(\vp^\star)(\ve_1 - \ve_n)}{1/p_1^\star + 1/p_n^\star} = p_1^\star p_n^\star(\ve_1 - \ve_n)^\top\nabla^2 E(\vp^\star)(\ve_1 - \ve_n).
    \end{align*}
    Now directly calculating the Hessian of the potential $E(\vp)$ (or, since $(\ve_1 - \ve_n)^\top\nabla^2 E(\vp^\star)(\ve_1 - \ve_n) = E''(p_1^\star)$, we can use the expression of $E''(p_1)$ on the edge $\Delta_n^{(1,n)}$ derived in \eqref{eq:E''(t)}, \Cref{lem:gap-mean}), we further have:
    \begin{align*}
        L_{\alpha,c}^{\mathrm{rel}}(\vp^\star) = p_1^\star p_n^\star 2^\alpha(\lambda_1-\lambda_n)^{2-\alpha}\,\frac{1-(1-\alpha)(p_n^\star - p_1^\star)^2}{(4p_1^\star p_n^\star)^{1+\alpha/2}} = \frac{(\lambda_1 - \lambda_n)^{2 - \alpha}(1 - \delta^\star_{\alpha,c})}{4(p_1^\star p_n^\star)^{\alpha/2}} \overset{(i)}{=} \frac{(\lambda_1 - \lambda_n)^{2}(1 - \delta^\star_{\alpha,c})}{4\sigma(\vp^\star)^\alpha},
    \end{align*}
    where in $(i)$ we plugged in the equality that $\sigma(\vp^\star)^2 = (\lambda_1 - \lambda_n)^{2} p_1^\star p_n^\star$ from \Cref{lem:pendulum-motion-RRGD-target-plane}. On the other hand, \new{by \Cref{lem:pendulum-motion-RRGD-target-plane}, $\sigma(\vp^\star)^\alpha/c=(\lambda_1-\lambda_n)(p_n^\star-p_1^\star)/2$. Plugging this and $\sigma(\vp^\star)^2=(\lambda_1-\lambda_n)^2p_1^\star p_n^\star$ into the definition of $h$ in \eqref{eq:ng-update}, and using $p_1^\star+p_n^\star=1$,} we have
    \begin{align*}
        h(\vp^\star) = \frac{\sigma(\vp^\star)^\alpha}{\sigma(\vp^\star)^2 + \sigma(\vp^\star)^{2\alpha}/c^2} \mathrel{\new{=}} \new{\frac{\sigma(\vp^\star)^\alpha}{(\lambda_1-\lambda_n)^2\bigl(p_1^\star p_n^\star+(p_n^\star-p_1^\star)^2/4\bigr)} = \frac{\sigma(\vp^\star)^\alpha}{(\lambda_1-\lambda_n)^2(p_1^\star+p_n^\star)^2/4}} = \new{\frac{4\sigma(\vp^\star)^\alpha}{(\lambda_1 - \lambda_n)^{2}}}.
    \end{align*}
    Thus, we conclude that $2h_{\alpha,c}(\vp^\star) = {2(1 - \delta_{\alpha,c}^\star)}/{L_{\alpha,c}^{\mathrm{rel}}(\vp^\star)}.$

    Finally, recall that in  \Cref{clm:gamma-bound} we proved that:
    \begin{align*}
        \delta_{\alpha,c}^\star = (1-\alpha)(p_n^\star-p_1^\star)^2\le\min\Bigl\{1-\alpha,\;\frac{2}{c\,(\lambda_1-\lambda_n)^{1-\alpha}}\Bigr\},
    \end{align*}
    therefore $\delta_{\alpha,c}^\star\to 0$ when $\alpha\to 1$ or $c\to\infty$ and $\delta_{\alpha,c}^\star = 0$ when $(\alpha,c)$ is \ref{eq:ultra-nonstable-parameter-regime}. This completes the proof.
\end{proof}

With this intuition in mind, we show that for a simple two-dimensional example, the weight oscillates around the target weight vector, yielding a slow convergence rate \new{when $\delta^\star$ is small and positive} and failing to converge when $(\alpha,c)$ are strongly unstable. \new{Here $\delta^\star$ is small when $\alpha$ is close to $1$, when $c$ is large, or, for fixed $\alpha$ and $c$, when $\lambda_1-\lambda_n$ is large.} 

\begin{lemma}[Oscillation in two dimensions]
\label{lem:rrgd-oscillation-2d}
Consider $\R^2$, and let $(\alpha,c)$ be parameters in the \ref{eq:nonstable-parameter-regime} regime. 
Let $\delta^\star=(1-\alpha)(p_n^\star - p_1^\star)^2$. 
Suppose \nameref{alg:rrgd} is started from $\vx_0\in\sS^1$ that is sufficiently close to $\vx_+^\star$\new{, with $p_{1,0}\ne p_1^\star$}. If $0<\delta^\star<1/2$, then 
the implicit algorithm iterates $p_{1,k}$ oscillate around $p_1^\star$ and converge to it, with the rate
\[
  \lim_{k\to\infty}\frac{p_{1,k+1}-p_1^\star}{p_{1,k}-p_1^\star}
     =2\delta^\star-1 \in (-1,0).
\]
If $(\alpha,c)$ is in the \ref{eq:ultra-nonstable-parameter-regime} regime, then $\delta^\star=0$ and the implicit algorithm iterates $p_{1,k}$ oscillate between two points and do not converge.
\end{lemma}

\begin{proof}
Let $\tau(\vp)=[T_{\alpha,c}(\vp)]_1$, so that
$p_{1,k+1}=\tau(\vp_k)$.
Then when $p_{1,k}$ is sufficiently close to $p_1^\star$ we have
\begin{align*}
    \frac{p_{1,k+1}-p_1^\star}{p_{1,k}-p_1^\star} = \frac{\tau(\vp_k) - p_1^\star}{p_{1,k}-p_1^\star} \to\frac{\partial\tau(\vp^\star)}{\partial p_1}.
\end{align*}
Therefore, to characterize the limit of ${(p_{1,k+1}-p_1^\star)}/{(p_{1,k}-p_1^\star)}$, we turn to ${\partial\tau(\vp^\star)}/{\partial p_1}$. 
Since $p_2=1-p_1$, we view $\tau$ as a function of $p_1$ and differentiate
along the simplex.
Recall that by \Cref{fact:ng-coordinates} and \Cref{prop:ng-update},
\begin{align*}
    \tau(\vp)
    = p_1-\eta_{\alpha,c}^{\mathrm{NGD}}(\vp)\,p_1p_2
    \frac{\mathrm{d}}{\mathrm{d} p_1}E(\vp).
\end{align*}
Since $\vp^\star$ minimizes $E(\vp)$ and $0<p_1^\star<1$,
${\mathrm{d}}E(\vp)/{\mathrm{d} p_1}$ vanishes at $\vp^\star$.
Hence
$\tau(\vp^\star)=p_1^\star$, and the derivative is
\begin{align*}
    \frac{\mathrm{d}}{\mathrm{d} p_1}\tau(\vp^\star)
    &= 1
    - \frac{\mathrm{d}}{\mathrm{d} p_1}
    \left(\eta_{\alpha,c}^{\mathrm{NGD}}(\vp^\star)p_1^\star p_2^\star \right)
    \frac{\mathrm{d}}{\mathrm{d} p_1}E(\vp^\star)
     - \eta_{\alpha,c}^{\mathrm{NGD}}(\vp^\star)p_1^\star p_2^\star 
    \frac{\mathrm{d}^2}{\mathrm{d} p_1^2}E(\vp^\star)\\
    &=1
     - \eta_{\alpha,c}^{\mathrm{NGD}}(\vp^\star)p_1^\star p_2^\star 
    \frac{\mathrm{d}^2}{\mathrm{d} p_1^2}E(\vp^\star).
\end{align*}
Note that by the calculations in \Cref{lem:large-stepsize-twoL}, we have
\begin{align*}
    p_1^\star p_2^\star 
    \frac{\mathrm{d}^2}{\mathrm{d} p_1^2}E(\vp^\star) = L_{\alpha,c}^{\mathrm{rel}}(\vp^\star),\quad \eta_{\alpha,c}^{\mathrm{NGD}}(\vp^\star) = \frac{2(1 - \delta^\star)}{L_{\alpha,c}^{\mathrm{rel}}(\vp^\star)}.
\end{align*}
Therefore, it holds
\[
    \lim_{\vp\to\vp^\star}
  \frac{\tau(\vp)-p_1^\star}{p_1-p_1^\star} = \frac{\mathrm{d}}{\mathrm{d} p_1} \tau(\vp^\star)= 1-\eta_{\alpha,c}^{\mathrm{NGD}}(\vp^\star)
    p_1^\star p_2^\star
    \frac{\mathrm{d}^2}{\mathrm{d} p_1^2}E(\vp^\star)
    = 1-2(1-\delta^\star)
    = 2\delta^\star-1.
\]

Suppose first that $0<\delta^\star<1/2$.
Since $-1+\delta^\star<2\delta^\star-1<0$, the above limit
implies that whenever $p_{1,k}$ is sufficiently close to
$p_1^\star$ and $p_{1,k}\ne p_1^\star$,
\[
    -1+\delta^\star
    < \frac{p_{1,k+1}-p_1^\star}{p_{1,k}-p_1^\star}
    < 0.
\]
Thus the gap on the edge $p_{1,k}-p_1^\star$ changes sign and shrinks at every step.
By induction, since the algorithm starts with some point $p_{1,0}$ sufficiently close to $p_1^\star$ as we have assumed, the inequality holds for every $k$ and
\[
    0<|p_{1,k}-p_1^\star|
    \le (1-\delta^\star)^k |p_{1,0}-p_1^\star|.
\]
Hence $\vp_k\to\vp^\star$, and therefore, we have the following limit:
\begin{align*}
    \lim_{k\to\infty}
  \frac{p_{1,k+1} - p_1^\star}{p_{1,k} - p_1^\star}= \frac{\mathrm{d}}{\mathrm{d} p_1} \tau(\vp^\star)
    = 2\delta^\star-1.
\end{align*}

Now suppose that $\delta^\star=0$.
\new{Then $\frac{\mathrm{d}}{\mathrm{d} p_1}\tau(\vp^\star)=2\delta^\star-1=-1$}, so $p_{1,0}$ and $p_{1,1}$ lie on
opposite sides of $p_1^\star$.
It remains to show that $\vx_2=\vx_0$.
Indeed, since $\vg(\vx_k)\perp\vx_k$ and $\delta^\star=0$
implies $\alpha=1$ or $c=\infty$, we have that every step rotates the iterate from $\vx_k$ to $\vx_{k+1}$ by  constant angle:
\[
    \angle(\vx_k,\vx_{k+1}) =
    \begin{cases}
        \arctan(\eta_k\|\vg(\vx_k)\|)=\arctan c,
        & \alpha=1,\ c<\infty,\\
        \pi/2, & c=\infty.
    \end{cases}
\]
\new{By continuity, the first two steps turn in opposite directions, as they do at the target pendulum points.}
Thus the second step reverses the first, giving $\vx_2=\vx_0$.
It follows that $p_{1,k}$ alternates between $p_{1,0}$
and $p_{1,1}$.
\end{proof}

\section{Lazy RRGD and Global Recovery Guarantees}\label{sec:lazyRRGD}

The key idea to overcome the obstacles we discussed in \Cref{subsec:obstruction-ultra-unstable} is to reduce the stepsize of the implicit natural gradient descent from $2h(\vp)$ to $h(\vp)$ (in other words, from $2/L_{\alpha,c}^{\mathrm{rel}}$ to $1/L_{\alpha,c}^{\mathrm{rel}}$).
Unfortunately, this cannot be done by simply adjusting the parameters $(\alpha,c)$ for the stepsize $\eta_{\alpha,c} = c/\|\vg(\vx)\|^{\alpha}$ of the original algorithm on the sphere. 
For example, halving the stepsize on the sphere with $\frac{1}{2}\eta_{\alpha,c} = c/(2\|\vg(\vx)\|^\alpha)$ is equivalent to choosing a new parameter $c' = c/2$. 
This alters the potential to $E_{\alpha,c'}$, and the implicit natural gradient descent corresponding to $\RRGD_{\alpha,c'}$ has the same type of stepsize $2h_{\alpha,c'}(\vp)$ --- still lying on the edge of stability $2/L_{\alpha,c'}^{\mathrm{rel}}$, but now for the new potential $E_{\alpha,c'}$.

\new{Instead, our algorithm \nameref{alg:lrrgd}, restated below, contains a new mechanism that manipulates the stepsize on the simplex directly and halves the implicit natural gradient descent step.}
Hence, we refer to the modified method as \emph{lazy
rescaled Riemannian gradient descent} (LRRGD).
\begin{algorithm}[H]
   \caption{$\LRRGD_{\alpha,c}$}  
   \label{alg:lrrgd-1}
\begin{algorithmic}[1]
\State\textbf{Input:} 
oracle $\vv\mapsto\mA\vv$; a unit vector $\vx_0\in\mathbb{S}^{d-1}$; constants $0\le\alpha \leq 1$ and
$0<c\leq \infty$; number of iterations $K$. 
\State $\vz_0\gets(\vx_0,\vzero)\in\R^{2d}$.
\State 
$
    \widetilde{\mA}\gets\begin{pmatrix}
        \mA & \vzero\\
        \vzero & \mA
    \end{pmatrix}\in\R^{2d\times 2d}.$ \Comment{Lifting the function to $\R^{2d}$ by creating a diagonal copy of $\mA$}
\State $\mJ\gets\begin{pmatrix}
        \vzero & -\mI_d\\
        \mI_d & \vzero
    \end{pmatrix}\in\R^{2d\times 2d}. $ \Comment{90-degree rotation matrix}
\State $\mQ_a \gets \begin{pmatrix}
        \mI_d & \vzero
    \end{pmatrix}\in\R^{d\times 2d}, \; \mQ_b \gets \begin{pmatrix}
        \vzero & \mI_d
    \end{pmatrix}\in\R^{d\times 2d}.$ \Comment{$\mQ_a$ takes the first $d$ coordinates of $\vz = (\vz_a,\vz_b)\in\R^{2d}$; $\mQ_b$ takes the last $d$ coordinates of $\vz = (\vz_a,\vz_b)\in\R^{2d}$}
\For{$k = 0,\dots,K-1$}
\State $\vg(\vz_k)\gets\widetilde\mA\vz_k-(\vz_k^\top\widetilde\mA\vz_k)\vz_k$.
\If{$c = \infty$}
\State $\vy_{k+1}\gets-\vg(\vz_k)/\norm{\vg(\vz_k)}$. \Comment{Frank--Wolfe (\Cref{rem:frank-wolfe})} \label{line:lrrgd-FW}
\Else
\State $\eta_k\gets c\norm{\vg(\vz_k)}^{-\alpha}$.
\State $\vy_{k+1}\gets\proj_{\sS^{2d-1}}({\vz_k-\eta_k\vg(\vz_k)})$. \Comment{RRGD on $\vz_k$} \label{line:lrrgd-gd}
\EndIf
\State $\vz_{k+1}\gets(\vz_k+\mJ\vy_{k+1})/\sqrt2$ \Comment{Rotate $\vy_{k+1}$ by 90-degree and add up with $\vz_{k}$ then normalize to unit norm}\label{line:lrrgd-rotate}
\EndFor
\State$
 \vv_1\gets\argmax_{\vv\in\{\mQ_a(\vz_{K-1}-\vy_K),\,\mQ_b(\vz_{K-1}-\vy_K)\}}\norm{\vv}.
$
\State$\vv_n\gets\argmax_{\vv\in\{\mQ_a(\vz_{K-1}+\vy_K),\,\mQ_b(\vz_{K-1}+\vy_K)\}}\norm{\vv}.$
\State \textbf{Output:} $\widehat\vu_{1}=\vv_1/\norm{\vv_1}$, $\widehat\vu_{n}=\vv_n/\norm{\vv_n}$.
\end{algorithmic}
\end{algorithm}

The core idea is to lift the problem from $\R^d$ to $\R^{2d}$ by considering the objective
\begin{align*}
    \widetilde{f}(\vz) = \frac{1}{2}\vz^\top\widetilde{\mA}\vz,\quad \widetilde{\mA} = \begin{pmatrix}
        \mA & \vzero\\
        \vzero & \mA
    \end{pmatrix}\in\R^{2d\times 2d}, \quad\vz = \begin{pmatrix}
        \vz_a\\
        \vz_b
    \end{pmatrix}, \;\vz_a,\vz_b\in\R^d,
\end{align*}
where $\vz$ is restricted to the unit sphere $\sS^{2d-1}$.
Note that a vector
$\vw\in\R^{2d}$ satisfies $\widetilde\mA\vw=\lambda\vw$ exactly when
$\mA\vw_a=\lambda\vw_a$ and $\mA\vw_b=\lambda\vw_b$. So $\widetilde\mA$ has
the same eigenvalues $\lambda_1>\cdots>\lambda_n$ as $\mA$, its eigenspace
for $\lambda_i$ consists of the vectors whose two components both lie in the
eigenspace of $\mA$ for $\lambda_i$, and the projector onto it is
$\widetilde\mP_i=\operatorname{diag}(\mP_i,\mP_i)$. Hence the weights of a
unit vector $\vz\in\R^{2d}$ are
\[
 p_i(\vz)=\norm{\widetilde\mP_i\vz}^2=\norm{\mP_i\vz_a}^2+\norm{\mP_i\vz_b}^2 ,
\]
and we write $\vp_k=\vp(\vz_k)$.
We now explain how the update $\vz_{k+1}=(\vz_k+\mJ\vy_{k+1})/\sqrt2$ in Line \ref{line:lrrgd-rotate} of
\nameref{alg:lrrgd-1} maps a unit vector with weights $\vp_k$ to a
unit vector with weights $(\vp_k+T_{\alpha,c}(\vp_k))/2$. To see why the
update has this form, we first try to obtain such a vector in $\R^d$. Let
$\vx\in\R^d$ be a unit vector with weights $\vp_k$, and let $\vy$ be the
step of RRGD from $\vx$, which has the weights $T_{\alpha,c}(\vp_k)$. The
simplest candidate is the normalized sum of $\vx$ and $\vy$. Expanding the
square gives
\[
 \norm{\mP_i(\vx+\vy)}^2=p_i(\vx)+p_i(\vy)+2(\mP_i\vx)^\top\mP_i\vy .
\]
Without the cross term $2(\mP_i\vx)^\top\mP_i\vy$, $(\vx+\vy)/\sqrt2$
would be a unit vector with exactly the weights
$(\vp_k+T_{\alpha,c}(\vp_k))/2$. But by \Cref{prop:weight-map}, \eqref{eq:vector-multiplier},
$\mP_i\vy$ is a multiple of $\mP_i\vx$, so the cross term is negative
whenever $\mP_i\vy$ points opposite to $\mP_i\vx$. At the target weights,
for example, $\mP_1\vy=-\mP_1\vx$ by \Cref{lem:pendulum-motion-RRGD-target-plane} since $\vx,\vy$ are the pendulum extreme points, so
$\mP_1(\vx+\vy)=\vzero$: the normalized sum loses the top weight, which is 
the weight that averaging is meant to protect.

To avoid the cross term, we would like to add, in place of
$\mP_i\vy$, a vector of the same length that lies in the same
eigenspace but is perpendicular to $\mP_i\vx$; by the Pythagorean
theorem, the squared length of the sum would then be
$p_i(\vx)+p_i(\vy)$. In $\R^d$ such a vector need not exist. For
example, if the eigenspace for $\lambda_i$ is a line, spanned by a unit
eigenvector $\vu$, then every vector in it is a multiple of $\vu$, and
none except zero is perpendicular to $\mP_i\vx$.

\nameref{alg:lrrgd-1} therefore doubles the dimension: its iterates
are unit vectors in $\R^{2d}$, and in place of $\mA$ it uses
$\widetilde\mA=\operatorname{diag}(\mA,\mA)$. In the example above, the
eigenspace for $\lambda_i$, which in $\R^d$ is the line of multiples of
$\vu$, becomes the plane in $\R^{2d}$ spanned by the orthogonal unit
vectors $(\vu,\vzero)$ and $(\vzero,\vu)$, that is, the plane of pairs
$(s\vu,t\vu)$ with real numbers $s$ and $t$. In this plane,  there is room
to rotate a vector by 90 degrees: rotating $(s\vu,t\vu)$ gives
$(-t\vu,s\vu)$, which has the same length as $(s\vu,t\vu)$ and is
perpendicular to it. The map $\mJ$ in Line \ref{line:lrrgd-rotate} of \nameref{alg:lrrgd-1} changes
the two components of every $\vw=(\vw_a,\vw_b)\in\R^{2d}$ in the same way:
\[
 \mJ\begin{pmatrix}\vw_a\\\vw_b\end{pmatrix}
   =\begin{pmatrix}-\vw_b\\\vw_a\end{pmatrix}.
\]
Since $\widetilde\mP_i=\operatorname{diag}(\mP_i,\mP_i)$ applies the same
matrix to both components, $\widetilde\mP_i\mJ\vw=\mJ\widetilde\mP_i\vw$ for
every $i$: the component of $\mJ\vw$ in the eigenspace for $\lambda_i$ is
the component of $\vw$ rotated by 90 degrees. So $\mJ$ rotates  the components in all eigenspaces at the same
time, and applying it requires no \new{knowledge of} eigenvector\new{s}. Instead of adding $\vy_{k+1}$ to $\vz_k$,
\nameref{alg:lrrgd-1} adds the rotated vector $\mJ\vy_{k+1}$:
\begin{equation}\label{eq:lrrgd-step}
 \vz_{k+1}=\frac{\vz_k+\mJ\vy_{k+1}}{\sqrt2}.
\end{equation}
For each $i$, $\mJ\widetilde\mP_i\vy_{k+1}$ is then the kind of vector that
$\R^d$ lacked: it lies in the same eigenspace as $\widetilde\mP_i\vz_k$, has
the same length as $\widetilde\mP_i\vy_{k+1}$, and is perpendicular to
$\widetilde\mP_i\vz_k$, so the cross term disappears.

With this reduced implicit stepsize of natural gradient descent, we are able to guarantee global convergence and a faster local convergence rate. The main result is \Cref{thm:globalLRRGD}, restated below.

\GlobalLRRGD*
To prove \Cref{thm:globalLRRGD}, our roadmap is the following:
first, similar to the analysis of \nameref{alg:rrgd}, we convert \nameref{alg:lrrgd-1} to the simplex and derive its implicit update scheme (\Cref{prop:rotation-weights}). Note that the implicit potential $E(\vp)$, which was derived using the \new{fixed points of the weight map $T_{\alpha,c}$}, remains the same for \nameref{alg:lrrgd-1} (since \new{its implicit weight map $\vp\mapsto(\vp+T_{\alpha,c}(\vp))/2$ has the same fixed points as $T_{\alpha,c}$}).
Next, we prove that the implicit algorithm of \nameref{alg:lrrgd-1} decreases the potential with a larger gap after one step (\Cref{lem:lazy-descent}). Since the potential $E(\vp)$ satisfies the P{\L} condition as we have proved in \Cref{prop:local-gradient}, combining \Cref{lem:lazy-descent} with \Cref{prop:local-gradient} leads to an improved local convergence rate.
Finally, we present our most technical structural result \Cref{prop:kl-descent}, which shows that every step of \nameref{alg:lrrgd-1} decreases the KL divergence $\mathrm{KL}(\vp^\star\|\vp)$ by an amount proportional to $E(\vp) - E(\vp^\star)$. With a high probability bound on the initial KL distance $\mathrm{KL}(\vp^\star\|\vp_0)$, this then leads to a uniform upper bound on the time required to enter the local linear-convergent region. The whole \Cref{subsec:proof-main-structural-lrrgd} is devoted to the proof of \Cref{prop:kl-descent}.
Combining the required number of iterations to enter the local region and the linear convergence rate inside, we prove \Cref{thm:globalLRRGD} in \Cref{sec:global-lrrgd-main-proof}.

\subsection{The Implicit Updates of LRRGD}

\new{We begin by characterizing the implicit updates of LRRGD.}

\begin{proposition}[Implicit Updates of LRRGD]
\label{prop:rotation-weights}
Let $(\alpha,c)$ be parameters in the \ref{eq:nonstable-parameter-regime} regime.
Let $\vz_k\in\R^{2d}$ be a unit vector with $\vg(\vz_k)\ne\vzero$, let
$\vy_{k+1}$ be computed by Line \ref{line:lrrgd-FW} or Line \ref{line:lrrgd-gd} from \nameref{alg:lrrgd-1}, and let
$\vz_{k+1}=(\vz_k+\mJ\vy_{k+1})/\sqrt2$, as computed in Line \ref{line:lrrgd-rotate}. Then for every $i\in[n]$,
\begin{equation}\label{eq:lazy-multiplier}
 \widetilde\mP_i\vz_{k+1}
 =\frac{\widetilde\mP_i\vz_k+\mJ\widetilde\mP_i\vy_{k+1}}{\sqrt2} .
\end{equation}
Moreover, let $T_{\alpha,c}(\vp)$ be the same map defined in \ref{eq:weight-map} and $h(\vp)$ be the same stepsize defined in \ref{eq:ng-update}. 
Suppose $\vp_k = \vp(\vz_k)$ satisfies $\sigma(\vp_k)>0$.
Then, the weight $\vp_{k+1} = \vp(\vz_{k+1})$ satisfies:
\begin{align}
    &\vp_{k+1} = \frac{\vp_k+T_{\alpha,c}(\vp_k)}{2}, \tag{p-$\LRRGD_{\alpha,c}$} \label{eq:l-weight-map}\\
    &\vp_{k+1} = \vp_k - h(\vp_k)\ngrad E(\vp_k). \tag{LNGD} \label{eq:l-ng-update}
\end{align}
\end{proposition}
\begin{proof}
We observe first that $\vy_{k+1}$ is one step \ref{eq:rrgd} update from $\vz_k$ using the Riemannian gradient of $\widetilde{f}(\vz) = (1/2)\vz^\top\widetilde{\mA}\vz$. According to its construction, the matrix $\widetilde{\mA}$ has the same spectrum $\lambda_1>\dots>\lambda_n$ as $\mA$.
Therefore, the updated vector $\vy_{k+1}$ satisfies the same rules we showed in \Cref{prop:weight-map}, with the only difference being that now, we are using projection matrix $\widetilde{\mP}_i = \mathrm{diag}(\mP_i,\mP_i)$. That is, $\vy_{k+1}$ satisfies:
\begin{align}\label{eq:rotation-weights-0}
    \widetilde{\mP}_i\vy_{k+1} = \dfrac{\vlambda^\top\vp(\vz_k)+\sigma(\vp(\vz_k))^\alpha/c-\lambda_i}
        {\sqrt{\sigma(\vp(\vz_k))^2+\sigma(\vp(\vz_k))^{2\alpha}/c^2}}\,\widetilde{\mP}_i\vz_k,\;
\end{align}
and furthermore, \begin{align}\label{eq:rotation-weights-1}
   \vp(\vy_{k+1}) = T_{\alpha,c}(\vp(\vz_k)),\;\text{where }\;[T_{\alpha,c}(\vp)]_i=
  p_i\,\dfrac{\bigl(\vlambda^\top\vp+\sigma(\vp)^\alpha/c-\lambda_i\bigr)^2}
             {\sigma(\vp)^2+\sigma(\vp)^{2\alpha}/c^2}.
\end{align}

To proceed, note that the matrices $\mJ$ and $\widetilde{\mP}_i$ are commutative: $\mJ\widetilde{\mP}_i = \widetilde{\mP}_i\mJ$.
Therefore, applying $\widetilde\mP_i$ to the update $\vz_{k+1}=(\vz_k+\mJ\vy_{k+1})/\sqrt2$ and using
$\widetilde\mP_i\mJ=\mJ\widetilde\mP_i$ gives \eqref{eq:lazy-multiplier}. To find the length of $[\vp(\vz_{k+1})]_i$, $i\in[n]$, we expand the squared norm $\|\widetilde\mP_i\vz_{k+1}\|^2$:
\begin{align}\label{eq:rotation-weights-2}
[\vp(\vz_{k+1})]_i = \norm{\widetilde\mP_i\vz_{k+1}}^2
 =\frac{\norm{\widetilde\mP_i\vz_k}^2
   +2(\widetilde\mP_i\vz_k)^\top\mJ\widetilde\mP_i\vy_{k+1}
   +\norm{\mJ\widetilde\mP_i\vy_{k+1}}^2}{2}.    
\end{align}
By the definition of $\mJ$, every $\vw\in\R^{2d}$ satisfies
$\norm{\mJ\vw}=\norm{\vw}$, therefore, 
$\norm{\mJ\widetilde\mP_i\vy_{k+1}}^2 = \norm{\widetilde\mP_i\vy_{k+1}}^2=[\vp(\vy_{k+1})]_i = [T_{\alpha,c}(\vp_k)]_i,$
according to \eqref{eq:rotation-weights-1}.
Next, we show that the cross product term in the numerator is zero. 
Note that by the definition of the rotation matrix $\mJ$, it holds $\vw^\top\mJ\vw=-\vw_a^\top\vw_b+\vw_b^\top\vw_a=0$.
In addition, by \eqref{eq:rotation-weights-0}, it holds $\widetilde{\mP}_i\vy_{k+1} = C(\vz_k)\widetilde{\mP}_i\vz_{k}$ where $C(\vz_k)$ is a real number. Therefore, $\widetilde{\mP}_i\vy_{k+1}$ and $\widetilde{\mP}_i\vz_{k}$ are on the same line, therefore, the cross term 
equals
$(\widetilde\mP_i\vz_k)^\top\mJ\widetilde\mP_i\vy_{k+1} = C(\vz_k)(\widetilde\mP_i\vz_k)^\top\mJ\widetilde\mP_i\vz_k=0$.
Thus, \eqref{eq:rotation-weights-2} implies $[\vp(\vz_{k+1})]_i = ([\vp(\vz_{k})]_i +  [T_{\alpha,c}(\vp(\vz_k))]_i)/2$ and we conclude that $\vp_{k+1} = \vp(\vz_{k+1}) = (\vp_k + T_{\alpha,c}(\vp_k))/2$, which is \ref{eq:l-weight-map}.

Furthermore, since $\vp(\vy_{k+1}) = T_{\alpha,c}(\vp(\vz_k))$, according to \Cref{prop:ng-update} we know that $\vp(\vy_{k+1}) = \vp(\vz_k) - 2h(\vp(\vz_k))\ngrad E(\vp(\vz_k))$, where $h(\vp)$ is the stepsize defined in \ref{eq:ng-update}. Thus, plugging $T_{\alpha,c}(\vp(\vz_k)) = \vp(\vz_k) - 2h(\vp(\vz_k))\ngrad E(\vp(\vz_k))$ into \ref{eq:l-weight-map} we immediately obtain $\vp_{k+1} = \vp_k - h(\vp_k)\ngrad E(\vp_k)$. This is \ref{eq:l-ng-update}.
\end{proof}

\begin{remark}[\nameref{alg:lrrgd} avoids spurious fixed points]
    As discussed previously, in addition to the target fixed point $\vp^\star = \vq^{(1,n)}$, the implicit update map $T_{\alpha,c}$ has many other spurious fixed points $\vq^{(i,j)}$ on the edges $\Delta_{n}^{(i,j)}$ (\Cref{lem:full-characterization-fixed-points}), and these spurious fixed points are precisely the reason why \nameref{alg:rrgd} \new{can be slow to enter the local region}: they can trap the algorithm and cause the iterates to dwell in a small region around them for many iterations (\Cref{prop:cancellation}).

    We argue that taking a smaller implicit stepsize, and in particular, creating a lazy update $\vp_{k+1} = (\vp_k + T_{\alpha,c}(\vp_k))/2$, prevents the algorithm from being trapped by these spurious fixed points $\vq^{(i,j)}$. Note that to arrive at a spurious fixed point $\vq^{(i,j)}$ at step $k+1$, the update must eliminate the component in $\ve_1$, i.e., $p_{1,k+1} = 0$ \new{(recall from the discussion after \Cref{prop:random-start} that $p_{n,k+1}>0$ whenever $p_{1,k}>0$ and $p_{n,k}>0$)}. However, whenever the initialized weight $\vp_0$ satisfies $p_{1,0}>0$\new{ and $p_{n,0}>0$}, this is not possible for the lazy update \ref{eq:l-weight-map}: it holds $p_{i,k+1} = (p_{i,k} + [T_{\alpha,c}(\vp_k)]_i)/2 \geq p_{i,k}/2>0$, by induction. \new{For example, in \Cref{prop:cancellation}, the first step of \nameref{alg:rrgd} from initial weights $\vp_0$ near $\bar\vp=(3/4,1/8,1/8)$ makes the top weight $p_{1,1}$ zero or nearly zero, and the top weight then takes many steps to grow back. The first lazy step from the same $\vp_0$ gives $p_{1,1}\ge p_{1,0}/2$, which is close to $3/8$, so this delay does not occur.} Therefore, the lazy update prevents the algorithm from being trapped by the spurious fixed points\new{ (\Cref{cor:entry} bounds the time that \nameref{alg:lrrgd-1} needs to enter the local region)}.  
\end{remark}

\subsection{Faster Local Convergence}

For \nameref{alg:rrgd}, the iteration bound in
\Cref{thm:LocalRRGD} has the factor $(1+c^2(\lambda_1-\lambda_n)^{2-2\alpha})/((1 - \alpha)\gamma)$,
\new{which tends to infinity as $\alpha\to1$ or $c\to\infty$, so \Cref{thm:LocalRRGD} gives no guarantee in the \ref{eq:ultra-nonstable-parameter-regime} regime (i.e., when $\alpha=1$ or $c=\infty$)}.
This is mainly because after one step of implicit natural gradient update \eqref{eq:ng-update}, the potential $E(\vp)$ \new{is only guaranteed to decrease} by (\Cref{prop:rrgd-descent}): 
\begin{align*}
    E(\vp_k)-E(\vp_{k+1})
 &\ge\frac{2(1-\alpha)\,\sigma(\vp_k)^{2\alpha}\,h(\vp_k)^2}
          {c^2\max\{\sigma(\vp_k),\sigma(\vp_{k+1})\}^\alpha}
     \norm{\ngrad E(\vp_k)}_{\vp_k}^2 ,
\end{align*}
\new{where the factor $(1-\alpha)/c^2$ vanishes when $\alpha=1$ or $c=\infty$.}
The next lemma shows that one step of LRRGD decreases the
potential by at least a multiple of $\norm{\ngrad E(\vp_k)}_{\vp_k}^2$
without a diminishing factor when $\alpha =1$ or $c = \infty$. 
Together with the fact that the potential $E(\vp)$ satisfies the P{\L} condition
\eqref{eq:local-gradient} locally (\Cref{prop:local-gradient}),
we obtain a faster
geometric convergence in the local region for all parameters in the \ref{eq:nonstable-parameter-regime} parameter regime
(\Cref{prop:lrrgd-local}).

\begin{lemma}[Potential decrease in one step of LRRGD]
\label{lem:lazy-descent}
Let $(\alpha,c)$ be parameters in the \ref{eq:nonstable-parameter-regime} parameter regime.
Let $\vp_k\in\Delta_n$ be any weight with $\sigma(\vp_k)>0$, and let $\vp_{k+1}$ be the weight after one step of \ref{eq:l-ng-update} update: $\vp_{k+1}=\vp_k-h(\vp_k)\ngrad E(\vp_k)$. Then, $\vp_{k+1}$ satisfies:
\begin{equation}\label{eq:lazy-potential-decrease}
 E(\vp_k)-E(\vp_{k+1})
 \ge\frac{h(\vp_k)}2\Bigl(\frac{\sigma(\vp_k)}{\sigma(\vp_{k+1})}\Bigr)^\alpha
    \norm{\ngrad E(\vp_k)}_{\vp_k}^2 .
\end{equation}
\end{lemma}

\begin{proof}
We follow similar steps for the proof of \Cref{prop:rrgd-descent}. By the same arguments we had from \eqref{eq:potential-change} to \eqref{eq:potential-change-3},
we let
$s_k=\sigma(\vp_k)+\sigma(\vp_k)^{\alpha-1}(\vlambda^\top\vp_{k+1}-\vlambda^\top\vp_k)/c$, and then decompose the potential decrease $E(\vp_k) - E(\vp_{k+1})$ into (using the definition of the potential $E(\vp) = \vlambda^\top\vp/c - \sigma(\vp)^{2-\alpha}/(2 - \alpha)$)
\begin{align}\label{eq:lazy-variance-square-0}
 E(\vp_k)-E(\vp_{k+1})
 =\underbrace{\biggl[\frac{\sigma(\vp_{k+1})^{2-\alpha}-|s_k|^{2-\alpha}}{2-\alpha}\biggr]}_{Q_1}
  +\underbrace{\biggl[\frac{|s_k|^{2-\alpha}-\sigma(\vp_k)^{2-\alpha}}{2-\alpha}
          -\frac{\vlambda^\top\vp_{k+1}-\vlambda^\top\vp_k}{c}\biggr].}_{Q_2}
\end{align}
We bound these two terms $Q_1,Q_2$ from below respectively.

Following the proof of \Cref{lem:variance-step}, we first prove that $|s_{k}|\leq \sigma(\vp_{k+1})$: 
\begin{claim}
    It holds that
    \begin{align}\label{eq:lazy-variance-square}
        \sigma(\vp_{k+1})^2\geq s_k^2 +\Bigl(\sigma(\vp_k)^2+\frac{\sigma(\vp_k)^{2\alpha}}{c^2}\Bigr)
   \norm{\vp_{k+1}-\vp_k}_{\vp_k}^2 .
    \end{align}
\end{claim}
\begin{proof}
Similar to the proof of \Cref{lem:variance-step}, we define $\nu_k=\vlambda^\top\vp_k+\sigma(\vp_k)^\alpha/c$, which measures the `slackness' of a point $\vp$ to a fixed point according to \ref{eq:pair-fixed-point-weights}. 
In addition, recall that because variance is invariant to constant shifts, for any constant $\nu$ it holds $\sigma(\vp)^2 = \mathbb{E}_{\vp}[(\lambda - \nu)^2] - (\mathbb{E}_{\vp}[\lambda] - \nu)^2$.
Thus,
\begin{align}\label{eq:lrrgd-center-distance-0}
    \sigma(\vp_{k+1})^2 = \mathbb{E}_{\vp_{k+1}}[(\lambda - \nu_k)^2] - (\mathbb{E}_{\vp_{k+1}}[\lambda] - \nu_k)^2 = \sum_{i=1}^n p_{i,k+1}(\nu_k - \lambda_i)^2 - (\nu_k - \vlambda^\top\vp_{k+1})^2.
\end{align}

Recall that $\vp_{k+1} = (\vp_k + T_{\alpha,c}(\vp_k))/2$ according to \Cref{prop:rotation-weights}, hence $T_{\alpha,c}(\vp_k) = 2\vp_{k+1} - \vp_k$. 
Therefore, by the definition of the weight map \eqref{eq:weight-map},
$T_{\alpha,c}(\vp_k)_i=p_{i,k}(\nu_k-\lambda_i)^2/(\sigma(\vp_k)^2+\sigma(\vp_k)^{2\alpha}/c^2)$,
we have that for every $i$ with $p_{i,k}>0$,
\[
 (\nu_k-\lambda_i)^2
 =\Bigl(\sigma(\vp_k)^2+\frac{\sigma(\vp_k)^{2\alpha}}{c^2}\Bigr)
  \frac{2p_{i,k+1}-p_{i,k}}{p_{i,k}} .
\]
Multiplying by $p_{i,k+1}$ and summing over $i$ gives the mean squared
distance to $\nu_k$ with the weights $\vp_{k+1}$:
\begin{align*}
 \sum_ip_{i,k+1}(\nu_k-\lambda_i)^2
 &=\Bigl(\sigma(\vp_k)^2+\frac{\sigma(\vp_k)^{2\alpha}}{c^2}\Bigr)
  \Bigl(2\sum_i\frac{p_{i,k+1}^2}{p_{i,k}}-\sum_ip_{i,k+1}\Bigr)\\
 &=\Bigl(\sigma(\vp_k)^2+\frac{\sigma(\vp_k)^{2\alpha}}{c^2}\Bigr)
  \bigl(1+2\norm{\vp_{k+1}-\vp_k}_{\vp_k}^2\bigr),
\end{align*}
where the second equality uses $\sum_ip_{i,k+1}=1$ and
$\sum_ip_{i,k+1}^2/p_{i,k}=1+\norm{\vp_{k+1}-\vp_k}_{\vp_k}^2$ from the
proof of \Cref{lem:variance-step}. 
Bringing the equality above and the definition of $\nu_k$ back to \eqref{eq:lrrgd-center-distance-0} we obtain
\begin{align*}
 \sigma(\vp_{k+1})^2
 &=\sum_ip_{i,k+1}(\nu_k-\lambda_i)^2-(\nu_k-\vlambda^\top\vp_{k+1})^2
  \notag\\
 &=\Bigl(\sigma(\vp_k)^2+\frac{\sigma(\vp_k)^{2\alpha}}{c^2}\Bigr)
   \bigl(1+2\norm{\vp_{k+1}-\vp_k}_{\vp_k}^2\bigr)
  -\Bigl(\frac{\sigma(\vp_k)^\alpha}{c}-(\vlambda^\top\vp_{k+1}-\vlambda^\top\vp_k)\Bigr)^2
  \notag\\
 &\overset{(i)}{=}\sigma(\vp_k)^2+\frac{2\sigma(\vp_k)^\alpha}{c}\,(\vlambda^\top\vp_{k+1}-\vlambda^\top\vp_k)
  -(\vlambda^\top\vp_{k+1}-\vlambda^\top\vp_k)^2
  \notag\\
 &\qquad+2\Bigl(\sigma(\vp_k)^2+\frac{\sigma(\vp_k)^{2\alpha}}{c^2}\Bigr)
   \norm{\vp_{k+1}-\vp_k}_{\vp_k}^2
  \notag\\
 &\overset{(ii)}{=}s_k^2
  +\Bigl(\sigma(\vp_k)^2+\frac{\sigma(\vp_k)^{2\alpha}}{c^2}\Bigr)
   \Bigl(\norm{\vp_{k+1}-\vp_k}_{\vp_k}^2
         -\frac{(\vlambda^\top\vp_{k+1}-\vlambda^\top\vp_k)^2}{\sigma(\vp_k)^2}\Bigr)
  \notag\\
 &\qquad+\Bigl(\sigma(\vp_k)^2+\frac{\sigma(\vp_k)^{2\alpha}}{c^2}\Bigr)
   \norm{\vp_{k+1}-\vp_k}_{\vp_k}^2 .
\end{align*}
In $(i)$ we expand the square, and the terms $\sigma(\vp_k)^{2\alpha}/c^2$
cancel, and in $(ii)$ we bring in the definition of $s_k$. 
The middle term in $(ii)$
is again nonnegative: by the Cauchy--Schwarz inequality, as in
\eqref{eq:mean-cs},
$(\vlambda^\top\vp_{k+1}-\vlambda^\top\vp_k)^2
\le\sigma(\vp_k)^2\norm{\vp_{k+1}-\vp_k}_{\vp_k}^2$. This proves \eqref{eq:lazy-variance-square}.
\end{proof}

Compared with \eqref{eq:rrgd-variance-exact} for RRGD, \new{the bound on $\sigma(\vp_{k+1})^2$} in \eqref{eq:lazy-variance-square} 
has an extra positive term.

The rest follows the proof of \Cref{prop:rrgd-descent}. 
The term $Q_2$ in \eqref{eq:lazy-variance-square-0} is nonnegative by convexity of the function $\psi(r) = |r|^{2 - \alpha}/(2 - \alpha)$ and the definition of $s_k$:
\begin{equation*}\label{eq:threshold-tangent}
 \frac{|s_k|^{2-\alpha}}{2-\alpha}
 \ge\frac{\sigma(\vp_k)^{2-\alpha}}{2-\alpha}
   +\sigma(\vp_k)^{1-\alpha}\bigl(s_k-\sigma(\vp_k)\bigr)
 =\frac{\sigma(\vp_k)^{2-\alpha}}{2-\alpha}
   +\frac{\vlambda^\top\vp_{k+1}-\vlambda^\top\vp_k}{c}.
\end{equation*}
For $Q_1$, we argue as in
\Cref{prop:rrgd-descent}, but with
\eqref{eq:lazy-variance-square} in place of
\Cref{lem:variance-step}. Between $s_k^2$ and $\sigma(\vp_{k+1})^2$,
the function $u\mapsto u^{1-\alpha/2}/(2-\alpha)$ has the derivative
$u^{-\alpha/2}/2\ge1/(2\sigma(\vp_{k+1})^\alpha)$. Hence
\[
 Q_1 = \frac{\sigma(\vp_{k+1})^{2-\alpha}-|s_k|^{2-\alpha}}{2-\alpha}
 \ge\frac{\sigma(\vp_{k+1})^2-s_k^2}{2\sigma(\vp_{k+1})^\alpha}
 \ge\frac{\bigl(\sigma(\vp_k)^2+\sigma(\vp_k)^{2\alpha}/c^2\bigr)
          \norm{\vp_{k+1}-\vp_k}_{\vp_k}^2}
         {2\sigma(\vp_{k+1})^\alpha},
\]
where the first inequality follows from the mean value theorem, and the
second from \eqref{eq:lazy-variance-square}.
Adding the lower bounds for the two parts $Q_1,Q_2$ gives
\[
 E(\vp_k)-E(\vp_{k+1})
 \ge\frac{\bigl(\sigma(\vp_k)^2+\sigma(\vp_k)^{2\alpha}/c^2\bigr)h(\vp_k)^2}
         {2\sigma(\vp_{k+1})^\alpha}\norm{\ngrad E(\vp_k)}_{\vp_k}^2
 =\frac{h(\vp_k)}2\Bigl(\frac{\sigma(\vp_k)}{\sigma(\vp_{k+1})}\Bigr)^\alpha
  \norm{\ngrad E(\vp_k)}_{\vp_k}^2 ,
\]
which is \eqref{eq:lazy-potential-decrease}. The inequality also uses
$\vp_{k+1}-\vp_k=-h(\vp_k)\ngrad E(\vp_k)$, and the equality uses
$h(\vp_k)\bigl(\sigma(\vp_k)^2+\sigma(\vp_k)^{2\alpha}/c^2\bigr)
=\sigma(\vp_k)^\alpha$, from the definition of the stepsize $h$ from \eqref{eq:ng-update}.
\end{proof}

Applying \Cref{lem:lazy-descent}, we are able to show that in the local region \eqref{eq:local-threshold}, the optimality gap of the potential contracts by \new{the factor $1-\gamma/216$ in every step}:
\begin{proposition}[Local convergence of LRRGD]\label{prop:lrrgd-local}
Let $(\alpha,c)$ be parameters in the \ref{eq:nonstable-parameter-regime} parameter regime.
If $\vp_k$ lies in the local region \eqref{eq:local-threshold}, then so
does $\vp_{k+1}=\vp_k-h(\vp_k)\ngrad E(\vp_k)$, and
\begin{equation}\label{eq:lazy-local-rate}
 E(\vp_{k+1})-E(\vp^\star)
 \le\Bigl(1-\frac{\gamma}{216}\Bigr)\bigl(E(\vp_k)-E(\vp^\star)\bigr),
\end{equation}
where $\gamma=\min\{\kappa^{-1},\new{\max\{\alpha,1-2/(c(\lambda_1-\lambda_n)^{1-\alpha})\}}\}$ \new{is as in \Cref{thm:LocalRRGD}}.
\end{proposition}

\begin{proof}
Since $\vp_k$ lies in the local region, \new{it satisfies \eqref{eq:small-errors} by \Cref{lem:local-geometry}, so} \Cref{lem:local-comparison}
applies to it. By its bound \eqref{eq:local-comparison} on the variance: 
$$\tfrac12\,\sigma(\vp^\star)^2\le\sigma(\vp)^2\le2\,\sigma(\vp^\star)^2,$$
it holds
$\sigma(\vp_k)>0$, so \Cref{lem:lazy-descent} applies; in particular,
$E(\vp_{k+1})\le E(\vp_k)$, and $\vp_{k+1}$ also lies in the local region.
Furthermore, using the inequalities $\tfrac12\,\sigma(\vp^\star)^2\le\sigma(\vp_k)^2$ and $\sigma(\vp_{k+1})^2\le2\,\sigma(\vp^\star)^2$ presented above, we have
\[
 \Bigl(\frac{\sigma(\vp_k)}{\sigma(\vp_{k+1})}\Bigr)^\alpha
 =\Bigl(\frac{\sigma(\vp_k)^2}{\sigma(\vp_{k+1})^2}\Bigr)^{\alpha/2}
 \ge \Bigl(\frac{\frac12\cdot\sigma(\vp^\star)^2}{2\cdot\sigma(\vp^\star)^2}\Bigr)^{\alpha/2} =2^{-\alpha}\ge\frac12 ,
\]
where the last step uses $\alpha\le1$. We insert this bound and the inequality $h(\vp_k)\geq \frac{2 (p_1^\star p_n^\star)^{\alpha/2}}{\sqrt{2}(\lambda_1-\lambda_n)^{2 - \alpha}}$ from \eqref{eq:local-stepsize}
into the bound
\eqref{eq:lazy-potential-decrease} of \Cref{lem:lazy-descent}:
\begin{align*}
 E(\vp_k)-E(\vp_{k+1})
 &\ge\frac12\cdot\frac{2 (p_1^\star p_n^\star)^{\alpha/2}}{\sqrt{2}(\lambda_1-\lambda_n)^{2 - \alpha}}\cdot\frac12\,
   \norm{\ngrad E(\vp_k)}_{\vp_k}^2 \ge\frac{ (p_1^\star p_n^\star)^{\alpha/2}}{3(\lambda_1-\lambda_n)^{2 - \alpha}}\,
   \norm{\ngrad E(\vp_k)}_{\vp_k}^2. \end{align*}
The second inequality uses $2\sqrt2<3$. 
Applying
the P{\L} inequality
from \Cref{prop:local-gradient},
\begin{align*}
    \norm{\ngrad E(\vp_k)}_{\vp_k}^2
\ge\frac{\gamma(\lambda_1-\lambda_n)^{2-\alpha}}{72(p_1^\star p_n^\star)^{\alpha/2}}(E(\vp_k)-E(\vp^\star)),
\end{align*}
which holds at $\vp_k$ since $\vp_k$ lies in the
local region, we finally get:
\begin{align*}
     E(\vp_k) - E(\vp^\star) + E(\vp^\star) - E(\vp_{k+1}) = E(\vp_k)-E(\vp_{k+1}) \geq \frac{\gamma}{216}(E(\vp_k)-E(\vp^\star)),
\end{align*}
and rearranging the terms gives \eqref{eq:lazy-local-rate}.
\end{proof}

\subsection{Main Structural Result and Proof of Global Recovery Guarantee for LRRGD}\label{sec:global-lrrgd-main-proof}

In this section, we prove the main convergence result for \nameref{alg:lrrgd-1}. 
To obtain global convergence guarantees, we apply our main structural result, \Cref{prop:kl-descent} displayed below, to bound the number of iterations for \nameref{alg:lrrgd-1} to enter the local, fast-converging region.
Namely, \Cref{prop:kl-descent} states that after one step of implicit natural gradient descent of \nameref{alg:lrrgd-1}, the $\mathrm{KL}$ divergence between the algorithm iterates and the target weight vector decreases by some constant factor (when the weights are outside the \ref{eq:local-threshold} region).

\begin{restatable}[KL decrease]{proposition}{KLdescent}\label{prop:kl-descent}
Let $(\alpha,c)$ be parameters in the \ref{eq:nonstable-parameter-regime} regime. 
\new{Let
$$B_{\alpha,c} = \bigg(\frac{\lambda_1 - \lambda_n}{2}\bigg)^{2 - \alpha} + \frac{1}{c^2}\bigg(\frac{\lambda_1 - \lambda_n}{2}\bigg)^{\alpha}.$$}
For every $\vp_k\in\Delta_n$ with $p_{1,k}p_{n,k}>0$\new{, the weights $\vp_{k+1}$ after one step \eqref{eq:l-ng-update} of LRRGD from $\vp_k$ satisfy}
\begin{equation}\label{eq:global-kl-decrease}
 \mathrm{KL}(\vp^\star\|\vp_k)-\mathrm{KL}(\vp^\star\|\vp_{k+1})
 \ge \frac{E(\vp_k)-E(\vp^\star)}{6B_{\alpha,c}}\end{equation}
\end{restatable}
The proof of \Cref{prop:kl-descent} is technical, and we defer it to \Cref{subsec:proof-main-structural-lrrgd}.
Summed over the steps, \Cref{prop:kl-descent} bounds the
potential, and hence the time needed to enter the local region
\eqref{eq:local-threshold}:
\begin{corollary}[Time to enter the local region]\label{cor:entry}
Let $B_{\alpha,c}$ be as defined in \Cref{prop:kl-descent}.
Along an LRRGD trajectory with $p_{1,0}p_{n,0}>0$, for every $k\ge0$,
\begin{equation}\label{eq:global-potential-bound}
 E(\vp_k)-E(\vp^\star)\le\frac{6B_{\alpha,c}}{k+1}\,
                 \mathrm{KL}(\vp^\star\|\vp_0).
\end{equation}
In particular, $\vp_k$ lies in the local region \eqref{eq:local-threshold}
at every iteration $k$ with
\begin{equation}\label{eq:entry-time}
 k+1\ge
 1536\,\frac{B_{\alpha,c}}{\gamma((\lambda_1 - \lambda_n)^2 p_1^\star p_n^\star)^{1-\alpha/2}}\,
 \mathrm{KL}(\vp^\star\|\vp_0),
\end{equation}
where $\gamma=\min\{\kappa^{-1},\new{\max\{\alpha,1-2/(c(\lambda_1-\lambda_n)^{1-\alpha})\}}\}$ \new{is as in \Cref{thm:LocalRRGD}}.
\end{corollary}

\begin{proof}
Since $p_{1,0}p_{n,0}>0$, induction on $t$ gives $p_{1,t}p_{n,t}>0$ for
every $t$: if $p_{1,t}p_{n,t}>0$, then $\sigma(\vp_t)>0$, so
\Cref{prop:rotation-weights} applies to $\vp_t$, indicating that
$p_{1,t+1} = (p_{1,t} + [T_{\alpha,c}(\vp_t)]_1)/2 \ge p_{1,t}/2>0$ and similarly $p_{n,t+1}\ge p_{n,t}/2>0$. So
\eqref{eq:global-kl-decrease} from \Cref{prop:kl-descent} holds at every step. Furthermore, by \Cref{lem:lazy-descent}, $E(\vp_k)\leq E(\vp_t)$ for all $t\leq k$. Thus, we have
\begin{align*}
 (k+1)\bigl(E(\vp_k)-E(\vp^\star)\bigr)
 &\le\sum_{t=0}^k\bigl(E(\vp_t)-E(\vp^\star)\bigr)
 \le6 B_{\alpha,c}\bigl[\mathrm{KL}(\vp^\star\|\vp_0)
       -\mathrm{KL}(\vp^\star\|\vp_{k+1})\bigr]\\
 &\le6 B_{\alpha,c}\,\mathrm{KL}(\vp^\star\|\vp_0).
\end{align*}
Dividing the inequality above by
$k+1$ gives \eqref{eq:global-potential-bound}. So $\vp_k$ lies in the local
region \eqref{eq:local-threshold} if
\[
 \frac{6B_{\alpha,c}}{k+1}\,\mathrm{KL}(\vp^\star\|\vp_0)
 \le \frac{\gamma}{256}\,((\lambda_1 - \lambda_n)^2 p_1^\star p_n^\star)^{1-\alpha/2}, \]
and solving for $k+1$ gives \eqref{eq:entry-time}, since $6\cdot256=1536$.
\end{proof}

Combining the local convergence result in \Cref{prop:lrrgd-local} and the upper bound on the time to enter the local region in \Cref{cor:entry}, we are ready to provide the following global convergence result:
\begin{proposition}
    [Convergence of LRRGD]
\label{thm:lrrgd-global}
Let $(\alpha,c)$ be parameters from the \ref{eq:nonstable-parameter-regime} parameter regime, $B_{\alpha,c}$ be the parameter defined in \Cref{prop:kl-descent} and $\varepsilon\in(0,1)$. Let $\vx_0$
be a unit vector with
$\mP_1\vx_0\ne\vzero$ and $\mP_n\vx_0\ne\vzero$. Let $\vp_0 = \vp(\vx_0)\in\Delta_n$ and $\vp^\star = p_1^\star \ve_1 + p_n^\star \ve_n\in\Delta_n$ be the target weight defined in \Cref{lem:pendulum-motion-RRGD-target-plane}.
Then running \nameref{alg:lrrgd-1} initialized at $\vx_0$ for
\begin{equation}\label{eq:lazy-general-complexity}
 K\ge\frac{1536}{\gamma}\left[
 \frac{B_{\alpha,c} \mathrm{KL}(\vp^\star\|\vp_0)}{((\lambda_1 - \lambda_n)^2 p_1^\star p_n^\star)^{1-\alpha/2}}
 +\new{\log\frac2\varepsilon}\right] \end{equation}
iterations, its outputs $\widehat\vu_{1},\widehat\vu_{n}$ satisfy $\max\bigl\{\norm{(\mI-\mP_1)\widehat\vu_{1}}^2,
             \norm{(\mI-\mP_n)\widehat\vu_{n}}^2\bigr\}\leq \varepsilon^2.$
\end{proposition}

\begin{proof}
We track the progress of \nameref{alg:lrrgd-1} by looking at the implicit weights on the simplex. 
By \Cref{cor:entry}, \nameref{alg:lrrgd-1} enters the \ref{eq:local-threshold} region after $k_0$ iterations, where
\begin{align*}
    k_0\le
 1536\,\frac{B_{\alpha,c}}{\gamma((\lambda_1 - \lambda_n)^2 p_1^\star p_n^\star)^{1-\alpha/2}}\,
 \mathrm{KL}(\vp^\star\|\vp_0).
\end{align*}
Let $\vp_{k_0}$ be the first iterate entering the local region. Recall the local region is characterized by:
\begin{equation*}
     E(\vp)-E(\vp^\star)\le\frac{\gamma}{256}\,((\lambda_1 - \lambda_n)^2 p_1^\star p_n^\star)^{1-\alpha/2} 
    \end{equation*}
By \Cref{prop:lrrgd-local}, after step $k_0$, every iteration contracts the optimality gap by:
\begin{align*}
    E(\vp_{k+1})-E(\vp^\star)
 \le\Bigl(1-\frac{\gamma}{216}\Bigr)\bigl(E(\vp_k)-E(\vp^\star)\bigr).
\end{align*}
Therefore, the iterates stay in the local region \eqref{eq:local-threshold} and after another $k_1$ iterations, we have:
\begin{align}\label{eq:bound-opt-gap-lrrgd}
    E(\vp_{k_0+k_1}) - E(\vp^\star) \leq \Bigl(1-\frac{\gamma}{216}\Bigr)^{k_1}(E(\vp_{k_0})-E(\vp^\star))\leq\exp\bigg(-\frac{\gamma k_1}{216}\bigg)\cdot\frac{\gamma}{256}\,((\lambda_1 - \lambda_n)^2 p_1^\star p_n^\star)^{1-\alpha/2}.
\end{align}
Let $K = k_0 + k_1$. We determine how many iterations $k_1$ are required so that the output of \nameref{alg:lrrgd-1}, $\widehat\vu_{1}$ satisfies $\|\widehat\vu_{1} - \mP_1\widehat\vu_{1}\|\leq \varepsilon$.
Note that the output $\widehat\vu_{1}=\vv_1/\norm{\vv_1}$ is the longer of the
two components of $\vz_{K-1}-\vy_K$.
In general, let $\vw\in\R^{2d}$ be a nonzero vector with components $\vw_a$ and $\vw_b$, and
let $\vv$ be the longer of the two components. Then for every $i$, it holds:
\begin{equation}\label{eq:real-output-bound}
 \frac{\norm{(\mI-\mP_i)\vv}^2}{\norm{\vv}^2}
 \le2\,\frac{\norm{(\mI-\widetilde\mP_i)\vw}^2}{\norm{\vw}^2}.
\end{equation} 
This is because, since $\vv$ is the longer component, $\norm{\vv}^2\ge\norm{\vw}^2/2$, and
$\norm{(\mI-\widetilde\mP_i)\vw}^2
=\norm{(\mI-\mP_i)\vw_a}^2+\norm{(\mI-\mP_i)\vw_b}^2
\ge\norm{(\mI-\mP_i)\vv}^2$. Dividing the second inequality by the first
gives \eqref{eq:real-output-bound}. Therefore,
\begin{align*}
    \norm{(\mI-\mP_1)\widehat\vu_{1}}^2
 &=\frac{\norm{(\mI-\mP_1)\vv_1}^2}{\norm{\vv_1}^2}
  \le2\,\frac{\norm{(\mI-\widetilde\mP_1)(\vz_{K-1}-\vy_K)}^2}
            {\norm{\vz_{K-1}-\vy_K}^2}
\end{align*}
Now since $\vy_K = \mathcal{A}_{\RRGD}(\vz_{K-1})$, applying \Cref{lem:outputs} with $\vz_{K-1},\vy_{K}$, we have:
\begin{equation*}\bigg\|(\mI - \widetilde{\mP}_1)\frac{\vz_{K-1} - \vy_K}{\|\vz_{K-1} - \vy_K\|}\bigg\|^2\leq 
\frac{144\,\bigl(E(\vp(\vz_{K-1}))-E(\vp^\star)\bigr)}{\gamma\,\bigl((\lambda_1-\lambda_n)^2p_1^\star p_n^\star\bigr)^{1-\alpha/2}}.
\end{equation*}
Combining with \eqref{eq:bound-opt-gap-lrrgd} then yields:
\begin{align*}
    \norm{(\mI-\mP_1)\widehat\vu_{1}}^2\leq \frac{2\cdot 144\, e^{-{\gamma (k_1-1)}/{216}}\cdot{\gamma}\,((\lambda_1 - \lambda_n)^2 p_1^\star p_n^\star)^{1-\alpha/2}}{256 \cdot \gamma\,((\lambda_1-\lambda_n)^2p_1^\star p_n^\star)^{1-\alpha/2}}\leq 2e^{-{\gamma (k_1-1)}/{216}}.
\end{align*}
Thus, with 
\begin{align*}
    k_1 \geq 1 + \frac{216}{\gamma}\log\bigg(\frac{2}{\varepsilon^2}\bigg)
\end{align*}
iterations, we guarantee that $\|\widehat\vu_{1} - \mP_1\widehat\vu_{1}\|\leq \varepsilon$. The same result also holds for $\|\widehat\vu_{n} - \mP_n\widehat\vu_{n}\|\leq \varepsilon$.
Combining $k_1$ and $k_0$ finishes the proof.
\end{proof}

\Cref{thm:globalLRRGD} is almost a direct corollary of \Cref{thm:lrrgd-global}. What remains to be argued is that the KL divergence of the initial point $\mathrm{KL}(\vp^\star\|\vp_0)$ is bounded with high probability, and that the choice $c = 2\|\vg(\vx_0)\|^{\alpha-1}$ or $c = \infty$ ensures the multiplicative factor in the convergence rate in \eqref{eq:lazy-general-complexity} is bounded by $\kappa$.
We now provide the proof of our recovery guarantee of \Cref{thm:globalLRRGD}:
\begin{proof}[Proof of \Cref{thm:globalLRRGD}]
    First, we bound the KL divergence $\mathrm{KL}(\vp^\star\|\vp_0)$ when $\vx_0$ is sampled uniformly at random on the unit sphere. We use the following fact:
    \begin{fact}[One coordinate of a random unit
vector~{\cite[Lemma~2.2]{dasgupta2003elementary}}]
\label{fact:dg}
Let $\vx$ be uniform on $\sS^{d-1}$, where $d\ge2$, let
$\vu$ be a fixed unit vector, and let $0<s<1$. Then
\[
 \Pr\Bigl\{(\vu^\top\vx)^2\le\frac sd\Bigr\}
 \le\exp\Bigl(\frac{1-s+\log s}{2}\Bigr).
\]
\end{fact}
Fix $i\in\{1,n\}$ and a unit vector $\vu_i$ in the eigenspace of
$\lambda_i$. Then $p_{i,0}=\norm{\mP_i\vx_0}^2\ge(\vu_i^\top\vx_0)^2$, and
Fact~\ref{fact:dg} with $s=\delta^2/16$ gives
\[
 \Pr\Bigl\{p_{i,0}<\frac{\delta^2}{16d}\Bigr\}
 \le\exp\Bigl(\frac{1-s+\log s}{2}\Bigr)\le\sqrt{es}
 =\frac{\sqrt e\,\delta}{4}\le\frac\delta2 ,
\]
where the second inequality uses $e^{-s}\le1$ and the last uses $\sqrt e<2$.
A union bound over $i\in\{1,n\}$ yields $p_{1,0}\ge{\delta^2}/{(16d)}$ and $p_{n,0}\ge{\delta^2}/{(16d)}$ \new{with probability at least $1-\delta$}.
On this event, $\log(1/p_{1,0})$ and $\log(1/p_{n,0})$ are at most
$\log(16d/\delta^2)$, so
\[
 \mathrm{KL}(\vp^\star\|\vp_0)
 =p_1^\star\log\frac{p_1^\star}{p_{1,0}}+p_n^\star\log\frac{p_n^\star}{p_{n,0}}
 \le p_1^\star\log\frac1{p_{1,0}}+p_n^\star\log\frac1{p_{n,0}}
 \le\log\frac{16d}{\delta^2}.
\]
The first inequality holds since $p_1^\star,p_n^\star\le1$, and the second
since $p_1^\star+p_n^\star=1$.

Next, we observe that when \new{$c/2\geq (2/(\lambda_1 - \lambda_n))^{1-\alpha}$},  the parameters are bounded:
\begin{claim}\label{lem:c-two}
Let $(\alpha,c)$ be parameters in the \ref{eq:nonstable-parameter-regime} regime satisfying the additional assumption that $c/2\geq (2/(\lambda_1 - \lambda_n))^{1 - \alpha}$. 
Let $B_{\alpha,c}$ be the parameter defined in \Cref{prop:kl-descent}. Then
$p_n^\star-p_1^\star\le1/2$, \[
 \frac{B_{\alpha,c}}{((\lambda_1 - \lambda_n)^2 p_1^\star p_n^\star)^{1-\alpha/2}}\le2,
 \qquad\text{and}\qquad
 \new{\gamma\ge\frac{1}{3\kappa}},
\]
where $\gamma=\min\{\kappa^{-1},\new{\max\{\alpha,1-2/(c(\lambda_1-\lambda_n)^{1-\alpha})\}}\}$ \new{is as in \Cref{thm:LocalRRGD}}.
\end{claim}

\begin{proof}
Since $p_1^\star + p_n^\star = 1$, we have $4p_1^\star p_n^\star = (p_1^\star + p_n^\star)^2 - (p_n^\star - p_1^\star)^2 = 1- (p_n^\star - p_1^\star)^2$. Therefore, by the expression for $\sigma(\vp^\star)^2$ we obtained from \Cref{lem:pendulum-motion-RRGD-target-plane}, we have
\begin{align*}
    \sigma(\vp^\star)^2 =  4(p_1^\star p_n^\star)((\lambda_1 - \lambda_n)/2)^2 = (1 - (p_n^\star-p_1^\star)^2)\bigg(\frac{\lambda_1 - \lambda_n}{2}\bigg)^2\leq \bigg(\frac{\lambda_1 - \lambda_n}{2}\bigg)^2.
\end{align*}
Therefore, $\sigma(\vp^\star)^\alpha\leq ((\lambda_1 - \lambda_n)/2)^\alpha$.
By \Cref{lem:pendulum-motion-RRGD-target-plane}, 
\begin{align*}
    0\leq p_n^\star - p_1^\star = \frac{\sigma(\vp^\star)^\alpha }{c ((\lambda_1 - \lambda_n)/2)}\leq \frac{1}{c}\bigg(\frac{\lambda_1 - \lambda_n}{2}\bigg)^{\alpha - 1}\overset{(i)}{\leq} \frac{1}{2}
\end{align*}
where in $(i)$ we plugged in the assumption that $c\geq 2^{2 -\alpha}/(\lambda_1 - \lambda_n)^{1 - \alpha}$.
Thus, using the fact that $4p_1^\star p_n^\star = 1- (p_n^\star - p_1^\star)^2$ again, we have $3/4\leq 4p_1^\star p_n^\star\le 1$ under the choice of $c$.
Recall that as we defined in \Cref{prop:kl-descent},
$$B_{\alpha,c} = \bigg(\frac{\lambda_1 - \lambda_n}{2}\bigg)^{2 - \alpha} + \frac{1}{c^2}\bigg(\frac{\lambda_1 - \lambda_n}{2}\bigg)^{\alpha}.$$
Therefore,
\begin{align*}
    \frac{B_{\alpha,c}}{((\lambda_1 - \lambda_n)^2 p_1^\star p_n^\star)^{1-\alpha/2}} = \frac{((\lambda_1 - \lambda_n)/2)^{2 - \alpha} + {(1/c^2)}((\lambda_1 - \lambda_n)/2)^{\alpha}}{(((\lambda_1 - \lambda_n)/2)^2 4p_1^\star p_n^\star)^{1-\alpha/2}} = \frac{1 + \frac{1}{c^2}((\lambda_1 - \lambda_n)/2)^{2\alpha - 2}}{(4p_1^\star p_n^\star)^{1-\alpha/2}}\overset{(i)}{\leq }2,
\end{align*}
where in $(i)$ we used that $\alpha\leq 1$, $3/4\leq 4p_1^\star p_n^\star$ and $c\geq 2^{2 -\alpha}/(\lambda_1 - \lambda_n)^{1 - \alpha}$.

\new{Finally, the assumption on $c$ gives $2/(c(\lambda_1-\lambda_n)^{1-\alpha})\le 2^{\alpha-1}$, so}
\[
 \new{\max\Bigl\{\alpha,\,1-\frac{2}{c(\lambda_1-\lambda_n)^{1-\alpha}}\Bigr\}
 \ge\max\Bigl\{\alpha,\,1-\frac{2^{\alpha}}{2}\Bigr\}
 \ge\max\Bigl\{\alpha,\,\frac{1-\alpha}{2}\Bigr\}
 \ge\frac13.}
\]
\new{The second inequality uses $2^\alpha\le1+\alpha$ for $\alpha\in[0,1]$, which holds by convexity, as both sides agree at $\alpha=0$ and $\alpha=1$. The last holds since the first term is at least $1/3$ when $\alpha\ge1/3$, and the second term is at least $1/3$ when $\alpha\le1/3$. Hence $\gamma\ge\min\{\kappa^{-1},1/3\}\ge1/(3\kappa)$, as $\kappa\ge1$.}
\end{proof}
It remains to show that choosing $c = 2\|\vg(\vx_0)\|^{\alpha - 1}$ satisfies the condition in \Cref{lem:c-two}. By \Cref{lem:mean-variance}, $\|\vg(\vx_0)\|^2 = \sigma(\vp_0)^2 = \sum (\lambda_i - \vlambda^\top\vp_0)^2 p_{i,0}$. 
\new{Hence}
\[
 \new{\|\vg(\vx_0)\|^2\le\sum_i\Bigl(\lambda_i-\frac{\lambda_1+\lambda_n}{2}\Bigr)^2p_{i,0}\le\Bigl(\frac{\lambda_1-\lambda_n}{2}\Bigr)^2.}
\]
\new{The first inequality holds since the mean $\vlambda^\top\vp_0$ minimizes $\sum_i(\lambda_i-t)^2p_{i,0}$ over $t\in\R$, and the second since $|\lambda_i-(\lambda_1+\lambda_n)/2|\le(\lambda_1-\lambda_n)/2$.}
Therefore, since $\alpha\leq 1$ we have $c = 2\|\vg(\vx_0)\|^{\alpha - 1}\geq 2(2/(\lambda_1 - \lambda_n))^{1 - \alpha}$, satisfying the condition in \Cref{lem:c-two}. Thus, plugging  the bounds from \Cref{lem:c-two}, and $\mathrm{KL}(\vp^\star\|\vp_0)\leq \log(16d/\delta^2)$ back into \eqref{eq:lazy-general-complexity} in \Cref{thm:lrrgd-global}, we obtain that starting with this randomly initialized $\vx_0$ and using our choice of $c$, running \nameref{alg:lrrgd} for
\begin{equation}
K=O\left(\kappa\left(\log\frac{d}{\delta}+\log\frac{1}{\varepsilon}\right)\right)
\end{equation}
iterations, with probability at least $1-\delta$, the
outputs $\wh{\vu}_1,\wh{\vu}_n$ satisfy $\max\{\norm{(\mI-\mP_1)\widehat\vu_{1}}, \norm{(\mI-\mP_n)\widehat\vu_{n}}\}\le\varepsilon$. Finally, since $c = \infty$ also satisfies the condition in \Cref{lem:c-two}, the same results also hold for $c = \infty$.
\end{proof}

\subsection{Proof of the Main Structural Result}\label{subsec:proof-main-structural-lrrgd}

\new{This subsection proves \Cref{prop:kl-descent}, which bounds the decrease of
$\mathrm{KL}(\vp^\star\|\vp_k)$ in one step of \nameref{alg:lrrgd-1} from below by a multiple of
the optimality gap $E(\vp_k)-E(\vp^\star)$. \Cref{subsec:endpoint-kl} proves
such a bound for weights on the target edge $\Delta_n^{(1,n)}$
(\Cref{prop:endpoint-kl}), and
\Cref{subsec:general-kl} reduces the general case to the edge.}

\subsubsection{KL decrease on the target edge}
\label{subsec:endpoint-kl}

We first consider weights
$\vp_k$ on the target edge $\Delta_n^{(1,n)}$, where $p_{1,k}$ is the only
free variable and $p_{n,k}=1-p_{1,k}$. 
\new{On the edge, $\vp=p_1\ve_1+(1-p_1)\ve_n$, and we regard $E$ and $\mathrm{KL}(\vp^\star\|\vp)$ as functions of $p_1$:}
\begin{align*}
 \new{E(\vp)=E(p_1),\qquad \mathrm{KL}(\vp^\star\|\vp)=\mathrm{KL}(p_1)=p_1^\star\log\frac{p_1^\star}{p_1}+p_n^\star\log\frac{p_n^\star}{1-p_1}.}
\end{align*}
We write $E'(p_1)$ and $\mathrm{KL}'(p_1)$ for their derivatives.

\new{Recall that on the simplex, \nameref{alg:lrrgd-1} updates the weight vector via \eqref{eq:l-ng-update} in \Cref{prop:rotation-weights}:} $\vp_{k+1}=\vp_k-h(\vp_k)\ngrad E(\vp_k)$. \new{This step} is an Euler step of
the natural gradient flow with time step $h(\vp_k)$, so to first order it
decreases KL by at least $h(\vp_k)(E(\vp_k)-E(\vp^\star))$
(Fact~\ref{fact:flow}). 
The next lemma checks this first-order decrease
on the edge.

\begin{lemma}[First-order decrease on the edge]\label{lem:edge-step}
Let $\vp_k\in\Delta_n^{(1,n)}$ with $0<p_{1,k}<1$, and let $\vp_{k+1}$ be the
weights after one step \eqref{eq:l-ng-update} of \nameref{alg:lrrgd-1} from $\vp_k$. Then
$\vp_{k+1}\in\Delta_n^{(1,n)}$, and the change of $p_1$ and the derivative of
KL are
\begin{equation}\label{eq:endpoint-ng-kl}
 p_{1,k+1}-p_{1,k}=-h(\vp_k)\,p_{1,k}(1-p_{1,k})\,E'(p_{1,k}),
 \qquad
 \mathrm{KL}'(p_1)=\frac{p_1-p_1^\star}{p_1(1-p_1)}
\end{equation}
for $0<p_1<1$. The first-order decrease of KL in this step\new{, that is, the first-order approximation of $\mathrm{KL}(p_{1,k})-\mathrm{KL}(p_{1,k+1})$ at $p_{1,k}$,} satisfies
\begin{equation}\label{eq:endpoint-first-order}
 \mathrm{KL}'(p_{1,k})\,(p_{1,k}-p_{1,k+1})
 \mathrel{\new{=}}\new{\frac{(p_{1,k}-p_{1,k+1})(p_{1,k}-p_1^\star)}{p_{1,k}(1-p_{1,k})}}
 \ge h(\vp_k)\bigl(E(\vp_k)-E(\vp^\star)\bigr).
\end{equation}
Moreover, if $p_{1,k}\ne p_1^\star$, then
$(p_{1,k}-p_{1,k+1})(p_{1,k}-p_1^\star)>0$, that is, the step moves $p_1$ toward
$p_1^\star$.
\end{lemma}

\begin{proof}
We first prove the two formulas in \eqref{eq:endpoint-ng-kl}. On the edge,
$\sigma(\vp_k)^2=(\lambda_1-\lambda_n)^2p_{1,k}p_{n,k}>0$, so
\Cref{prop:rotation-weights} applies, and the step satisfies
\eqref{eq:l-ng-update}:
\[
 \vp_{k+1}-\vp_k=-h(\vp_k)\ngrad E(\vp_k).
\]
On the edge, $p_i=0$ for $1<i<n$, so the coordinates of the natural gradient
in Fact~\ref{fact:ng-coordinates} vanish for $1<i<n$, and $\vp_{k+1}$ also
lies on the edge. The first coordinate is
\[
 \bigl(\ngrad E(\vp)\bigr)_1
 =p_1\bigl(\partial_1E(\vp)-p_1\partial_1E(\vp)-p_n\partial_nE(\vp)\bigr)
 =p_1p_n\bigl(\partial_1E(\vp)-\partial_nE(\vp)\bigr)
 =p_1p_n\,E'(p_1),
\]
where the last equality holds since $\vp=p_1\ve_1+(1-p_1)\ve_n$ on the
edge. At $\vp=\vp_k$, this gives the first formula in
\eqref{eq:endpoint-ng-kl}. Differentiating $\mathrm{KL}(p_1)$ gives the second formula:
\[
 \mathrm{KL}'(p_1)
 =-\frac{p_1^\star}{p_1}+\frac{p_n^\star}{1-p_1}
 =\frac{p_1-p_1^\star}{p_1(1-p_1)}.
\]

Next, we bound the first-order decrease of KL:
\[
 \mathrm{KL}'(p_{1,k})\,(p_{1,k}-p_{1,k+1})
 \overset{(i)}{=}\frac{(p_{1,k}-p_{1,k+1})(p_{1,k}-p_1^\star)}{p_{1,k}(1-p_{1,k})}
 \overset{(ii)}{=}h(\vp_k)(p_{1,k}-p_1^\star)E'(p_{1,k})
 \overset{(iii)}{\ge}h(\vp_k)\bigl(E(\vp_k)-E(\vp^\star)\bigr),
\]
where \new{$(i)$ is the formula for $\mathrm{KL}'$ in \eqref{eq:endpoint-ng-kl} at $p_1=p_{1,k}$, $(ii)$ replaces $p_{1,k}-p_{1,k+1}$ by $h(\vp_k)\,p_{1,k}(1-p_{1,k})\,E'(p_{1,k})$, the first formula in \eqref{eq:endpoint-ng-kl}, and $(iii)$} holds since $E$ is convex (\Cref{prop:potential-minimum}), thus
$E(\vp^\star)\ge E(\vp_k)+E'(p_{1,k})(p_1^\star-p_{1,k})$. This is
\eqref{eq:endpoint-first-order}.

Finally, we show that the step moves $p_1$ toward $p_1^\star$. Let
$p_{1,k}\ne p_1^\star$. Then $E(\vp_k)>E(\vp^\star)$, since $\vp^\star$ is
the unique minimizer of $E$ (\Cref{prop:potential-minimum}), so multiplying \eqref{eq:endpoint-first-order} by $p_{1,k}(1-p_{1,k})>0$ gives
\[
 (p_{1,k}-p_{1,k+1})(p_{1,k}-p_1^\star)
 \ge p_{1,k}(1-p_{1,k})\,h(\vp_k)\bigl(E(\vp_k)-E(\vp^\star)\bigr)>0 .
\]
This completes the proof of \Cref{lem:edge-step}.
\end{proof}

\new{The first-order decrease bounded in \Cref{lem:edge-step} is close to the actual decrease of KL only when the step is small, and the step of \nameref{alg:lrrgd-1} need not be small.} Since KL is convex in $p_1$, the
first-order decrease overestimates the
actual decrease of KL, near the ends of the edge possibly by a large factor.
The step can also move $p_1$ past $p_1^\star$,
beyond which KL increases again. The next proposition shows that, up to
the factor $1/6$, the decrease is still at least
$h(\vp_k)(E(\vp_k)-E(\vp^\star))$ with $h(\vp_k)$ replaced by the smaller
of $h(\vp_k)$ and the stepsize $h(\vp^\star)$ at the target.

\begin{proposition}[KL decrease on the edge]\label{prop:endpoint-kl}
Let $\vp_k\in\Delta_n^{(1,n)}$ with $0<p_{1,k}<1$, and let $\vp_{k+1}$ be the
weights after one step \eqref{eq:l-ng-update} of \nameref{alg:lrrgd-1} from $\vp_k$. Then
\begin{equation}\label{eq:endpoint-kl-decrease}
 \mathrm{KL}(\vp^\star\|\vp_k)-\mathrm{KL}(\vp^\star\|\vp_{k+1})
 \ge\frac{\min\{h(\vp_k),h(\vp^\star)\}}{6}\bigl(E(\vp_k)-E(\vp^\star)\bigr).
\end{equation}
\end{proposition}

\begin{proof}
If $p_{1,k}=p_1^\star$, then $E'(p_{1,k})=0$, since $p_1^\star\in(0,1)$
minimizes $E$ on the edge (\Cref{prop:potential-minimum}); so
$p_{1,k+1}=p_1^\star$ by \eqref{eq:endpoint-ng-kl} in \Cref{lem:edge-step},
and both sides of \eqref{eq:endpoint-kl-decrease} vanish. Assume from now on
that $p_{1,k}\ne p_1^\star$. By \Cref{lem:edge-step}, the step moves $p_{1,k}$
toward $p_1^\star$.
\new{In addition, by the
formula for $\mathrm{KL}'$ in \eqref{eq:endpoint-ng-kl} in \Cref{lem:edge-step}, we have the following integral form of the difference $\mathrm{KL}(\vp^\star\|\vp_k)-\mathrm{KL}(\vp^\star\|\vp_{k+1})$ on the edge $\Delta_n^{(1,n)}$:
\begin{align}\label{eq:int-form-kl-difference}
    \mathrm{KL}(\vp^\star\|\vp_k)-\mathrm{KL}(\vp^\star\|\vp_{k+1}) =\int_{p_{1,k+1}}^{p_{1,k}}\kl'(p_1)\diff p_1 = \int_{p_{1,k+1}}^{p_{1,k}}\frac{p_1-p_1^\star}{p_1(1-p_1)}\,\diff p_1.
\end{align}
}
We say that the step moves $p_{1,k}$ past $p_1^\star$ if
$(p_{1,k}-p_1^\star)(p_{1,k+1}-p_1^\star)<0$. Therefore, by \eqref{eq:int-form-kl-difference} above, if the step does not move $p_{1,k}$
past $p_1^\star$, then the integral always remains positive, and KL decreases along the whole step; we bound the decrease from
below by integrating $\mathrm{KL}'$ along the step, and compare the bound with
the optimality gap $E(\vp_k)-E(\vp^\star)$ by the first-order bound in
\Cref{lem:edge-step} and by \Cref{lem:kl-angle}. If the step moves $p_{1,k}$ past
$p_1^\star$, KL increases again after $p_1$ passes $p_1^\star$; we show instead
that $\mathrm{KL}(\vp^\star\|\vp_{k+1})\le\frac12\mathrm{KL}(\vp^\star\|\vp_k)$
(Lemmas~\ref{lem:endpoint-compare} and~\ref{lem:endpoint-crossing}), and compare
with the optimality gap by \Cref{lem:kl-angle}.

Suppose first that the step does not move $p_{1,k}$ past $p_1^\star$. \new{The first-order decrease $\mathrm{KL}'(p_{1,k})(p_{1,k}-p_{1,k+1})$ is the integral in \eqref{eq:int-form-kl-difference} with the integrand $\mathrm{KL}'(p_1)$ replaced by the constant $\mathrm{KL}'(p_{1,k})$, since integrating a constant from $p_{1,k+1}$ to $p_{1,k}$ multiplies it by $p_{1,k}-p_{1,k+1}$. By \eqref{eq:endpoint-first-order}, this first-order decrease is at least $h(\vp_k)(E(\vp_k)-E(\vp^\star))$. To use this bound, we compare the denominator $p_1(1-p_1)$ and the numerator $p_1-p_1^\star$ of the integrand $\mathrm{KL}'(p_1)=(p_1-p_1^\star)/\bigl(p_1(1-p_1)\bigr)$ in \eqref{eq:int-form-kl-difference} with their values at $p_{1,k}$, and then bring the comparisons back into the integral.

For the denominator $p_1(1-p_1)$, every $p_1$ between $p_{1,k+1}$ and $p_{1,k}$ satisfies $|p_{1,k}-p_1|\le|p_{1,k}-p_{1,k+1}|$ and $|p_{1,k}+p_1-1|\le1$, so}
\[
 p_1(1-p_1)
 =p_{1,k}(1-p_{1,k})+(p_{1,k}-p_1)(p_{1,k}+p_1-1)
 \le p_{1,k}(1-p_{1,k})+|p_{1,k}-p_{1,k+1}|.
\]
\new{For the numerator $p_1-p_1^\star$, integrating directly gives
\[
 \begin{aligned}
 \int_{p_{1,k+1}}^{p_{1,k}}(p_1-p_1^\star)\,\diff p_1
 &=\frac{(p_{1,k}-p_1^\star)^2-(p_{1,k+1}-p_1^\star)^2}{2}
 =\frac{(p_{1,k}-p_{1,k+1})\bigl((p_{1,k}-p_1^\star)+(p_{1,k+1}-p_1^\star)\bigr)}{2}\\
 &\ge\frac{(p_{1,k}-p_{1,k+1})(p_{1,k}-p_1^\star)}{2},
 \end{aligned}
\]
where the inequality holds since $(p_{1,k}-p_{1,k+1})(p_{1,k+1}-p_1^\star)\ge0$, as the step moves $p_{1,k}$ toward $p_1^\star$ without passing it.

Since the step does not move $p_{1,k}$ past $p_1^\star$, a larger denominator in \eqref{eq:int-form-kl-difference} gives a smaller integral, so bringing the two bounds into \eqref{eq:int-form-kl-difference} yields}
\begin{equation}\label{eq:endpoint-short-step}
 \new{\begin{aligned}
 \mathrm{KL}(\vp^\star\|\vp_k)-\mathrm{KL}(\vp^\star\|\vp_{k+1})
 &\ge\frac{1}{p_{1,k}(1-p_{1,k})+|p_{1,k}-p_{1,k+1}|}\int_{p_{1,k+1}}^{p_{1,k}}(p_1-p_1^\star)\,\diff p_1\\
 &\ge\frac{(p_{1,k}-p_{1,k+1})(p_{1,k}-p_1^\star)}
   {2\bigl(p_{1,k}(1-p_{1,k})+|p_{1,k}-p_{1,k+1}|\bigr)}.
 \end{aligned}}
\end{equation}

\new{Without the extra term $|p_{1,k}-p_{1,k+1}|$ in its denominator, the right side of \eqref{eq:endpoint-short-step} would be half the first-order decrease in \eqref{eq:endpoint-first-order}:
\[
 \frac{(p_{1,k}-p_{1,k+1})(p_{1,k}-p_1^\star)}{2p_{1,k}(1-p_{1,k})}
 =\frac12\,\mathrm{KL}'(p_{1,k})(p_{1,k}-p_{1,k+1})
 \ge\frac{h(\vp_k)\bigl(E(\vp_k)-E(\vp^\star)\bigr)}{2}.
\]
Rearranging \eqref{eq:endpoint-first-order} bounds the first term $p_{1,k}(1-p_{1,k})$ of the denominator:
\[
 p_{1,k}(1-p_{1,k})
 \le\frac{(p_{1,k}-p_{1,k+1})(p_{1,k}-p_1^\star)}{h(\vp_k)\bigl(E(\vp_k)-E(\vp^\star)\bigr)}.
\]
We now bound the extra term $|p_{1,k}-p_{1,k+1}|$ in the same form. Since the step moves $p_{1,k}$ toward $p_1^\star$, the two factors of the numerator $(p_{1,k}-p_{1,k+1})(p_{1,k}-p_1^\star)$ have the same sign, so
\[
 |p_{1,k}-p_{1,k+1}|
 =\frac{|p_{1,k}-p_{1,k+1}|\,|p_{1,k}-p_1^\star|}{|p_{1,k}-p_1^\star|}
 =\frac{(p_{1,k}-p_{1,k+1})(p_{1,k}-p_1^\star)}{|p_{1,k}-p_1^\star|}.
\]
As for $p_{1,k}(1-p_{1,k})$, we want to bound the right side by the numerator $(p_{1,k}-p_{1,k+1})(p_{1,k}-p_1^\star)$ divided by a multiple of $E(\vp_k)-E(\vp^\star)$. For this, we need to bound the distance $|p_{1,k}-p_1^\star|$ from below by a multiple of $E(\vp_k)-E(\vp^\star)$. This is the bound in \Cref{lem:kl-angle}:
\[
 h(\vp^\star)\bigl(E(\vp_k)-E(\vp^\star)\bigr)\le2\,|p_{1,k}-p_1^\star|.
\]}\new{Inserting this bound into the expression of $|p_{1,k}-p_{1,k+1}|$ gives
\[
 |p_{1,k}-p_{1,k+1}|
 \le\frac{2(p_{1,k}-p_{1,k+1})(p_{1,k}-p_1^\star)}{h(\vp^\star)\bigl(E(\vp_k)-E(\vp^\star)\bigr)}.
\]
Adding the bounds on the two terms and inserting the sum into \eqref{eq:endpoint-short-step} gives
\[
 \mathrm{KL}(\vp^\star\|\vp_k)-\mathrm{KL}(\vp^\star\|\vp_{k+1})
 \ge\frac{E(\vp_k)-E(\vp^\star)}{2\bigl(1/h(\vp_k)+2/h(\vp^\star)\bigr)}
 \ge\frac{\min\{h(\vp_k),h(\vp^\star)\}}{6}\bigl(E(\vp_k)-E(\vp^\star)\bigr),
\]
which is \eqref{eq:endpoint-kl-decrease} when the step does not move $p_{1,k}$ past $p_1^\star$.}

Suppose now that the step moves $p_{1,k}$ past $p_1^\star$. By
\Cref{lem:endpoint-compare}(a), a step from $p_{1,k}>p_1^\star$ ends at
$p_{1,k+1}\ge p_1^\star$, so it does not move $p_{1,k}$ past $p_1^\star$. Hence
$p_{1,k}<p_1^\star<p_{1,k+1}$, and
\[
 \mathrm{KL}(\vp^\star\|\vp_k)-\mathrm{KL}(\vp^\star\|\vp_{k+1})
 \overset{(i)}{\ge}\frac12\,\mathrm{KL}(\vp^\star\|\vp_k)
 \overset{(ii)}{\ge}\frac{h(\vp^\star)}{4}\bigl(E(\vp_k)-E(\vp^\star)\bigr)
 \ge\frac{\min\{h(\vp_k),h(\vp^\star)\}}{6}\bigl(E(\vp_k)-E(\vp^\star)\bigr),
\]
where $(i)$ is \Cref{lem:endpoint-crossing} and $(ii)$ is the bound
$h(\vp^\star)(E(\vp_k)-E(\vp^\star))\le2\,\mathrm{KL}(\vp^\star\|\vp_k)$ in
\Cref{lem:kl-angle}.
This completes the proof of \Cref{prop:endpoint-kl}.
\end{proof}

It remains to prove Lemmas~\ref{lem:kl-angle}--\ref{lem:endpoint-crossing}.
Their proofs are simplest with an angle in place of $p_1$.

\begin{fact}[Angles on the target edge]\label{fact:edge-angles}
Let $\vu_1$ and $\vu_n$ be unit vectors in the top and bottom eigenspaces of
$\mA$. For $\vp\in\Delta_n^{(1,n)}$ with $0<p_1<1$, let $\theta\in(0,\pi/2)$
be given by $p_1=\sin^2\theta$, so that $p_n=\cos^2\theta$. Then $\vp$ is the
weight vector of the unit vector $\cos\theta\,\vu_n+\sin\theta\,\vu_1$, which
makes the angle $\theta$ with $\vu_n$, and the mean and the standard deviation
of $\vp$ are
\begin{equation}\label{eq:edge-angle-moments}
 \vlambda^\top\vp=\frac{\lambda_1+\lambda_n}{2}-\frac{\lambda_1-\lambda_n}{2}\cos2\theta,
 \qquad
 \sigma(\vp)=\frac{\lambda_1-\lambda_n}{2}\sin2\theta.
\end{equation}
In particular, $\vp^\star$ is the weight vector of
$\vx^\star_+=\cos\theta^\star\,\vu_n+\sin\theta^\star\,\vu_1$ from
\Cref{lem:pendulum-motion-RRGD-target-plane}, where
$p_1^\star=\sin^2\theta^\star$.
\end{fact}

\begin{proof}
First, the unit vector $\cos\theta\,\vu_n+\sin\theta\,\vu_1$ has the weights
$\sin^2\theta=p_1$ on $\vu_1$ and $\cos^2\theta=p_n$ on $\vu_n$. Next,
$\vlambda^\top\vp=\lambda_1\sin^2\theta+\lambda_n\cos^2\theta$ gives the
formula for the mean. The variance of the two values $\lambda_1$ and
$\lambda_n$ with weights $p_1$ and $p_n$ is
$\sigma(\vp)^2=(\lambda_1-\lambda_n)^2p_1p_n
=(\lambda_1-\lambda_n)^2\sin^2\theta\cos^2\theta$, and
$\sin2\theta>0$ gives the formula for the standard
deviation.
\end{proof}

In the proof of \Cref{prop:endpoint-kl}, we used two upper bounds on the
optimality gap, by $|p_1-p_1^\star|$ and by $\mathrm{KL}(\vp^\star\|\vp)$. We
prove both by comparing all three quantities with $\sin^2(\theta-\theta^\star)$,
the squared sine of the angle between the unit vector
$\cos\theta\,\vu_n+\sin\theta\,\vu_1$ and $\vx^\star_+$.

\begin{lemma}[The optimality gap is upper bounded by $|p_1-p_1^\star|$ and by KL]\label{lem:kl-angle}
Let $\vp\in\Delta_n^{(1,n)}$ with $0<p_1<1$, and let $\theta$ and $\theta^\star$
be the angles of $\vp$ and $\vp^\star$ in Fact~\ref{fact:edge-angles}. Then
\begin{equation}\label{eq:endpoint-square-kl}
 h(\vp^\star)\bigl(E(\vp)-E(\vp^\star)\bigr)
 \le2\sin^2(\theta-\theta^\star)
 \le2\min\bigl\{|p_1-p_1^\star|,\ \mathrm{KL}(\vp^\star\|\vp)\bigr\}.
\end{equation}
\end{lemma}

\begin{proof}
We first bound the optimality gap by the angle, which is the first inequality
in \eqref{eq:endpoint-square-kl}. By \Cref{lem:pendulum-motion-RRGD-target-plane}
and $p_n^\star-p_1^\star=\cos^2\theta^\star-\sin^2\theta^\star=\cos2\theta^\star$,
\begin{equation}\label{eq:target-angle}
 \frac{\sigma(\vp^\star)^\alpha}{c}=\frac{(\lambda_1-\lambda_n)(p_n^\star-p_1^\star)}{2}
 =\frac{\lambda_1-\lambda_n}{2}\cos2\theta^\star.
\end{equation}
So, by the definition of $h$ in \eqref{eq:ng-update}, by
\eqref{eq:edge-angle-moments} in Fact~\ref{fact:edge-angles}, and by
\eqref{eq:target-angle},
\[
 h(\vp^\star)
 =\frac{\sigma(\vp^\star)^\alpha}{\sigma(\vp^\star)^2+\sigma(\vp^\star)^{2\alpha}/c^2}
 =\frac{\sigma(\vp^\star)^\alpha}
       {\bigl(\frac{\lambda_1-\lambda_n}{2}\bigr)^2\bigl(\sin^22\theta^\star+\cos^22\theta^\star\bigr)}
 =\Bigl(\frac{2}{\lambda_1-\lambda_n}\Bigr)^2\sigma(\vp^\star)^\alpha .
\]
Then
\[
 \begin{aligned}
 h(\vp^\star)\bigl(E(\vp)-E(\vp^\star)\bigr)
 &\overset{(i)}{=}h(\vp^\star)\Bigl(\frac{\vlambda^\top\vp-\vlambda^\top\vp^\star}{c}
   -\frac{\sigma(\vp)^{2-\alpha}-\sigma(\vp^\star)^{2-\alpha}}{2-\alpha}\Bigr)\\
 &\overset{(ii)}{\le}h(\vp^\star)\Bigl(\frac{\vlambda^\top\vp-\vlambda^\top\vp^\star}{c}
   -\sigma(\vp^\star)^{1-\alpha}\bigl(\sigma(\vp)-\sigma(\vp^\star)\bigr)\Bigr)\\
 &\overset{(iii)}{=}\Bigl(\frac{2}{\lambda_1-\lambda_n}\Bigr)^2
   \Bigl(\frac{\sigma(\vp^\star)^\alpha}{c}\bigl(\vlambda^\top\vp-\vlambda^\top\vp^\star\bigr)
   -\sigma(\vp^\star)\bigl(\sigma(\vp)-\sigma(\vp^\star)\bigr)\Bigr)\\
 &\overset{(iv)}{=}\cos2\theta^\star\,(\cos2\theta^\star-\cos2\theta)
   -\sin2\theta^\star\,(\sin2\theta-\sin2\theta^\star)\\
 &=\cos^22\theta^\star+\sin^22\theta^\star
   -(\cos2\theta\cos2\theta^\star+\sin2\theta\sin2\theta^\star)\\
 &=1-\cos(2\theta-2\theta^\star)=2\sin^2(\theta-\theta^\star),
 \end{aligned}
\]
where $(i)$ is the definition \eqref{eq:potential} of $E$, $(ii)$ holds since
$u\mapsto u^{2-\alpha}/(2-\alpha)$ is convex for $u\ge0$ (as $2-\alpha\ge1$)
and so lies above its tangent line at $\sigma(\vp^\star)$, $(iii)$ inserts the
value of $h(\vp^\star)$, and $(iv)$ inserts \eqref{eq:edge-angle-moments} in
Fact~\ref{fact:edge-angles} and \eqref{eq:target-angle}.

Next, we bound $\sin^2(\theta-\theta^\star)$ by $|p_1-p_1^\star|$ and by
$\mathrm{KL}(\vp^\star\|\vp)$, which gives the second inequality in
\eqref{eq:endpoint-square-kl}. For the first bound, we write
$|p_1-p_1^\star|$ in terms of $\sin\theta\cos\theta^\star$ and
$\cos\theta\sin\theta^\star$, whose difference is $\sin(\theta-\theta^\star)$:
by $p_1=\sin^2\theta$ and $p_1^\star=\sin^2\theta^\star$ in
Fact~\ref{fact:edge-angles},
\[
 \begin{aligned}
 |p_1-p_1^\star|
 &=\bigl|\sin^2\theta\,(\cos^2\theta^\star+\sin^2\theta^\star)
  -(\cos^2\theta+\sin^2\theta)\sin^2\theta^\star\bigr|
 =\bigl|(\sin\theta\cos\theta^\star)^2-(\cos\theta\sin\theta^\star)^2\bigr|\\
 &=(\sin\theta\cos\theta^\star+\cos\theta\sin\theta^\star)\,
   |\sin\theta\cos\theta^\star-\cos\theta\sin\theta^\star|
 \overset{(i)}{\ge}(\sin\theta\cos\theta^\star-\cos\theta\sin\theta^\star)^2
 =\sin^2(\theta-\theta^\star),
 \end{aligned}
\]
where $(i)$ holds since $x+y\ge|x-y|$ for the positive numbers
$x=\sin\theta\cos\theta^\star$ and $y=\cos\theta\sin\theta^\star$.
For KL,
\[
 \begin{aligned}
 \mathrm{KL}(\vp^\star\|\vp)
 &=-2\Bigl(p_1^\star\log\sqrt{p_1/p_1^\star}+p_n^\star\log\sqrt{p_n/p_n^\star}\Bigr)
 \overset{(i)}{\ge}-2\log\bigl(\sqrt{p_1^\star p_1}+\sqrt{p_n^\star p_n}\bigr)\\
 &=-2\log(\sin\theta^\star\sin\theta+\cos\theta^\star\cos\theta)
 =-\log\cos^2(\theta-\theta^\star)
 \overset{(ii)}{\ge}1-\cos^2(\theta-\theta^\star)=\sin^2(\theta-\theta^\star),
 \end{aligned}
\]
where $(i)$ is Jensen's inequality for the concave function $\log$ with
weights $p_1^\star$ and $p_n^\star$, and $(ii)$ uses $-\log y\ge1-y$. This completes the proof of
\Cref{lem:kl-angle}.
\end{proof}

The remaining Lemmas~\ref{lem:endpoint-compare}--\ref{lem:endpoint-crossing}
are used for steps that move $p_1$ past $p_1^\star$. \Cref{lem:endpoint-compare}
bounds how far a step can move $p_1$ past $p_1^\star$, and
\Cref{lem:endpoint-crossing} uses this bound to show that such a step at least
halves KL. We prove \Cref{lem:endpoint-compare}
by comparing the step with the steps for $\alpha=0$ and $\alpha=1$ that have the
same target weight vector $\vp^\star$; these two steps can be computed exactly.

\begin{lemma}[How far a step can move $p_1$ past $p_1^\star$]\label{lem:endpoint-compare}
Let $\vp_k\in\Delta_n^{(1,n)}$ with $0<p_{1,k}<1$, let $\vp_{k+1}$ be the
weights after one step \eqref{eq:l-ng-update} of \nameref{alg:lrrgd-1} from $\vp_k$, and let
$\theta_k$ and $\theta^\star$ be the angles of $\vp_k$ and $\vp^\star$ in
Fact~\ref{fact:edge-angles}.
\begin{enumerate}
\item[(a)] If $p_{1,k}\ge p_1^\star$, then $p_{1,k+1}\ge p_1^\star$.
\item[(b)] If $p_{1,k}<p_1^\star$, then
\begin{equation}\label{eq:endpoint-crossing-distance}
 p_{1,k+1}-p_1^\star\le(p_n^\star-p_1^\star)\sin^2(\theta_k-\theta^\star).
\end{equation}
\end{enumerate}
\end{lemma}

\begin{proof}
We first prove (a) when $p_{1,k}\ge2p_1^\star$. By \eqref{eq:l-weight-map} in
\Cref{prop:rotation-weights}, which applies since $\sigma(\vp_k)>0$, $p_{1,k+1}$
is the average of $p_{1,k}$ and the top weight after one step of RRGD:
\begin{equation}\label{eq:endpoint-average}
 p_{1,k+1}=\frac{p_{1,k}+[T_{\alpha,c}(\vp_k)]_1}{2}.
\end{equation}
Since $[T_{\alpha,c}(\vp_k)]_1\ge0$, \eqref{eq:endpoint-average} gives
$p_{1,k+1}\ge p_{1,k}/2\ge p_1^\star$. In the rest of the proof, we assume
$p_{1,k}<2p_1^\star$.

Next, fix $\vp_k$ and $\vp^\star$, and let $\alpha$ vary in
$[0,1]$, with $c$ changing so that the target weight vector stays $\vp^\star$. We show that $p_{1,k+1}$ is monotone in $\alpha$; then $p_{1,k+1}$ lies
between its values for $\alpha=0$ and $\alpha=1$, and we only need to compute
these two values.
By \Cref{lem:pendulum-motion-RRGD-target-plane},
$\sigma(\vp^\star)^\alpha/c=(\lambda_1-\lambda_n)(p_n^\star-p_1^\star)/2$ for
each $\alpha$, so
\[
 \frac{\sigma(\vp_k)^\alpha}{c}
 =\Bigl(\frac{\sigma(\vp_k)}{\sigma(\vp^\star)}\Bigr)^\alpha\frac{\sigma(\vp^\star)^\alpha}{c}
 =\frac{\lambda_1-\lambda_n}{2}\,(p_n^\star-p_1^\star)
  \Bigl(\frac{\sigma(\vp_k)}{\sigma(\vp^\star)}\Bigr)^\alpha .
\]
Inserting this value into the weight map \eqref{eq:weight-map}, together with
$\vlambda^\top\vp_k-\lambda_1=-(\lambda_1-\lambda_n)p_{n,k}$ and
$\sigma(\vp_k)^2=(\lambda_1-\lambda_n)^2p_{1,k}p_{n,k}$, gives
\begin{equation}\label{eq:endpoint-top-weight}
 \begin{aligned}
 [T_{\alpha,c}(\vp_k)]_1
 &=p_{1,k}\,\frac{\bigl(\vlambda^\top\vp_k+\sigma(\vp_k)^\alpha/c-\lambda_1\bigr)^2}
        {\sigma(\vp_k)^2+\sigma(\vp_k)^{2\alpha}/c^2}\\
 &=p_{1,k}\,\frac{\bigl(-(\lambda_1-\lambda_n)p_{n,k}
        +\frac{\lambda_1-\lambda_n}{2}(p_n^\star-p_1^\star)(\sigma(\vp_k)/\sigma(\vp^\star))^\alpha\bigr)^2}
        {(\lambda_1-\lambda_n)^2p_{1,k}p_{n,k}
        +\frac{(\lambda_1-\lambda_n)^2}{4}(p_n^\star-p_1^\star)^2(\sigma(\vp_k)/\sigma(\vp^\star))^{2\alpha}}\\
 &=p_{1,k}\,\frac{\bigl(2p_{n,k}-(p_n^\star-p_1^\star)(\sigma(\vp_k)/\sigma(\vp^\star))^\alpha\bigr)^2}
        {4p_{1,k}p_{n,k}+(p_n^\star-p_1^\star)^2(\sigma(\vp_k)/\sigma(\vp^\star))^{2\alpha}}.
 \end{aligned}
\end{equation}

By \eqref{eq:endpoint-top-weight}, $[T_{\alpha,c}(\vp_k)]_1$ depends on $\alpha$
only through the number $(\sigma(\vp_k)/\sigma(\vp^\star))^\alpha$, which is
monotone in $\alpha$. As this number increases, the denominator in
\eqref{eq:endpoint-top-weight} does not decrease, and the numerator does not
increase provided that
\[
 2p_{n,k}-(p_n^\star-p_1^\star)\Bigl(\frac{\sigma(\vp_k)}{\sigma(\vp^\star)}\Bigr)^\alpha>0
 \qquad\text{for all }\alpha\in[0,1].
\]
As
$2p_{n,k}-(p_n^\star-p_1^\star)(\sigma(\vp_k)/\sigma(\vp^\star))^\alpha$ is
monotone in $\alpha$, it suffices to check the inequality for $\alpha=0$
and $\alpha=1$:
\begin{align*}
 2p_{n,k}-(p_n^\star-p_1^\star)
 &=p_{n,k}+(2p_1^\star-p_{1,k})\overset{(i)}{>}p_{n,k},\\
 2p_{n,k}-(p_n^\star-p_1^\star)\frac{\sigma(\vp_k)}{\sigma(\vp^\star)}
 &\overset{(ii)}{=}2p_{n,k}-(p_n^\star-p_1^\star)
   \Bigl(\frac{p_{1,k}}{p_1^\star}\cdot\frac{p_{n,k}}{p_n^\star}\Bigr)^{1/2}
  \overset{(iii)}{>}2p_{n,k}-p_{n,k}
   \Bigl(\frac{p_{1,k}}{p_1^\star}\cdot\frac{p_{n,k}}{p_n^\star}\Bigr)^{1/2}\\
 &\overset{(iv)}{>}2p_{n,k}-p_{n,k}(2\cdot2)^{1/2}=0,
\end{align*}
where $(i)$ uses $p_{1,k}<2p_1^\star$, $(ii)$ uses
$\sigma(\vp)^2=(\lambda_1-\lambda_n)^2p_1p_n$ for $\vp_k$ and for $\vp^\star$,
$(iii)$ uses $p_n^\star-p_1^\star<p_{n,k}$ from the first line, and $(iv)$ uses
$p_{1,k}/p_1^\star<2$ and $p_{n,k}/p_n^\star\le1/p_n^\star\le2$, as
$p_n^\star\ge1/2$ \new{by $p_1^\star+p_n^\star=1$ and
$(\lambda_1-\lambda_n)(p_n^\star-p_1^\star)/2=\sigma(\vp^\star)^\alpha/c\ge0$}. Hence $[T_{\alpha,c}(\vp_k)]_1$, and with
it $p_{1,k+1}$ by \eqref{eq:endpoint-average}, is monotone in $\alpha$.

We now compute $p_{1,k+1}$ for $\alpha=0$. Setting $\alpha=0$ in
\eqref{eq:endpoint-top-weight} and inserting the result into
\eqref{eq:endpoint-average} gives
\begin{align*}
 p_{1,k+1}
 &=\frac{p_{1,k}}2\cdot
   \frac{4p_{1,k}p_{n,k}+(p_n^\star-p_1^\star)^2+\bigl(2p_{n,k}-(p_n^\star-p_1^\star)\bigr)^2}
        {4p_{1,k}p_{n,k}+(p_n^\star-p_1^\star)^2}\\
 &=\frac{p_{1,k}}2\cdot
   \frac{4p_{n,k}\bigl(1-(p_n^\star-p_1^\star)\bigr)+2(p_n^\star-p_1^\star)^2}
        {4p_{1,k}p_{n,k}+(p_n^\star-p_1^\star)^2}\\
 &=\frac{p_{1,k}}2\cdot
   \frac{8p_1^\star p_{n,k}+2(p_n^\star-p_1^\star)^2}
        {4p_{1,k}p_{n,k}+(p_n^\star-p_1^\star)^2}
  =\frac{4p_{1,k}p_{n,k}\,p_1^\star+(p_n^\star-p_1^\star)^2\,p_{1,k}}
        {4p_{1,k}p_{n,k}+(p_n^\star-p_1^\star)^2}.
\end{align*}
So, for $\alpha=0$, $p_{1,k+1}$ is
a weighted average of $p_1^\star$ and $p_{1,k}$.

Then we compute $p_{1,k+1}$ for $\alpha=1$, using the angles. By
Fact~\ref{fact:edge-angles}, $p_{1,k}=\sin^2\theta_k$ and
$p_{n,k}=\cos^2\theta_k$, so $4p_{1,k}p_{n,k}=\sin^22\theta_k$, and
$p_n^\star-p_1^\star=\cos^2\theta^\star-\sin^2\theta^\star=\cos2\theta^\star$;
by \eqref{eq:edge-angle-moments} in Fact~\ref{fact:edge-angles},
$\sigma(\vp_k)/\sigma(\vp^\star)=\sin2\theta_k/\sin2\theta^\star$. Inserting
these values into \eqref{eq:endpoint-top-weight} with $\alpha=1$ gives
\[
 \begin{aligned}
 [T_{1,c}(\vp_k)]_1
 &=\sin^2\theta_k\,
   \frac{\bigl(2\cos^2\theta_k-\cos2\theta^\star\,\sin2\theta_k/\sin2\theta^\star\bigr)^2}
        {\sin^22\theta_k+\cos^22\theta^\star\,\sin^22\theta_k/\sin^22\theta^\star}
  \overset{(i)}{=}\sin^2\theta_k\,
   \frac{\bigl(2\cos^2\theta_k\sin2\theta^\star-\cos2\theta^\star\sin2\theta_k\bigr)^2}
        {\sin^22\theta_k}\\
 &=\bigl(\cos\theta_k\sin2\theta^\star-\sin\theta_k\cos2\theta^\star\bigr)^2
  =\sin^2(2\theta^\star-\theta_k),
 \end{aligned}
\]
where $(i)$ multiplies the numerator and the denominator by
$\sin^22\theta^\star$. The angles $\theta_k$
and $2\theta^\star-\theta_k$ are symmetric about $\theta^\star$, so we write
them as $\theta^\star\pm(\theta_k-\theta^\star)$. Then, by
\eqref{eq:endpoint-average},
\[
 \begin{aligned}
 p_{1,k+1}
 &=\frac12\bigl[\sin^2\theta_k+\sin^2(2\theta^\star-\theta_k)\bigr]
  =\frac12\Bigl[\sin^2\bigl(\theta^\star+(\theta_k-\theta^\star)\bigr)
               +\sin^2\bigl(\theta^\star-(\theta_k-\theta^\star)\bigr)\Bigr]\\
 &\overset{(i)}{=}\sin^2\theta^\star\cos^2(\theta_k-\theta^\star)
   +\cos^2\theta^\star\sin^2(\theta_k-\theta^\star)\\
 &=\sin^2\theta^\star
   +(\cos^2\theta^\star-\sin^2\theta^\star)\sin^2(\theta_k-\theta^\star)
  =p_1^\star+(p_n^\star-p_1^\star)\sin^2(\theta_k-\theta^\star),
 \end{aligned}
\]
where $(i)$ expands $\sin\bigl(\theta^\star\pm(\theta_k-\theta^\star)\bigr)$,
and the cross terms cancel.

Finally, $p_{1,k+1}$ lies between its values for $\alpha=0$ and $\alpha=1$.
The value for $\alpha=0$ is a weighted average of $p_{1,k}$ and $p_1^\star$,
and the value for $\alpha=1$ is at least $p_1^\star$, as
$p_n^\star\ge p_1^\star$. Hence
\[
 \min\{p_{1,k},p_1^\star\}\le p_{1,k+1}
 \le\max\bigl\{p_{1,k},\,p_1^\star+(p_n^\star-p_1^\star)\sin^2(\theta_k-\theta^\star)\bigr\}.
\]
If $p_{1,k}\ge p_1^\star$, the minimum is $p_1^\star$, which completes the
proof of (a). If $p_{1,k}<p_1^\star$, the maximum is its second entry, which
gives \eqref{eq:endpoint-crossing-distance}. This completes the proof of
\Cref{lem:endpoint-compare}.
\end{proof}

\begin{lemma}[A step that moves $p_1$ past $p_1^\star$ from below at least halves KL]\label{lem:endpoint-crossing}
Let $\vp_k\in\Delta_n^{(1,n)}$ with $0<p_{1,k}<p_1^\star$, and let $\vp_{k+1}$ be
the weights after one step \eqref{eq:l-ng-update} of \nameref{alg:lrrgd-1} from $\vp_k$. If
$p_{1,k+1}>p_1^\star$, then
\[
 \mathrm{KL}(\vp^\star\|\vp_{k+1})
 \le\frac12\mathrm{KL}(\vp^\star\|\vp_k).
\]
\end{lemma}

\begin{proof}
Let $\theta_k$ and $\theta^\star$ be the angles of $\vp_k$ and $\vp^\star$ in
Fact~\ref{fact:edge-angles}. By \eqref{eq:endpoint-square-kl} in
\Cref{lem:kl-angle}, $\mathrm{KL}(\vp^\star\|\vp_k)\ge\sin^2(\theta_k-\theta^\star)$,
so it suffices to show that
$\mathrm{KL}(\vp^\star\|\vp_{k+1})\le\sin^2(\theta_k-\theta^\star)/2$.
By \eqref{eq:endpoint-crossing-distance} in \Cref{lem:endpoint-compare}(b),
\[
 p_{1,k+1}\le p_1^\star+(p_n^\star-p_1^\star)\sin^2(\theta_k-\theta^\star)
 \le p_n^\star,
\]
and $p_1(1-p_1)\ge p_1^\star p_n^\star$ for $p_1\in[p_1^\star,p_n^\star]$, since
$p_1(1-p_1)$ is concave and equals $p_1^\star p_n^\star$ at both ends. We
integrate $\mathrm{KL}'$ in \eqref{eq:endpoint-ng-kl} from $p_1^\star$, where
KL vanishes:
\begin{align*}
 \mathrm{KL}(\vp^\star\|\vp_{k+1})
 &=\int_{p_1^\star}^{p_{1,k+1}}\frac{p_1-p_1^\star}{p_1(1-p_1)}\,\diff p_1
  \overset{(i)}{\le}\frac{(p_{1,k+1}-p_1^\star)^2}{2p_1^\star p_n^\star}
  \overset{(ii)}{\le}\frac{(p_n^\star-p_1^\star)^2\sin^4(\theta_k-\theta^\star)}{2p_1^\star p_n^\star}\\
 &\overset{(iii)}{\le}\frac{(p_n^\star-p_1^\star)^2}{2p_n^\star}\sin^2(\theta_k-\theta^\star)
  \overset{(iv)}{\le}\frac{p_n^\star}2\sin^2(\theta_k-\theta^\star)
  \le\frac12\sin^2(\theta_k-\theta^\star),
\end{align*}
where $(i)$ uses $p_1(1-p_1)\ge p_1^\star p_n^\star$ on
$[p_1^\star,p_{1,k+1}]$, $(ii)$ squares \eqref{eq:endpoint-crossing-distance},
$(iii)$ uses $\sin^2(\theta_k-\theta^\star)\le\sin^2\theta^\star=p_1^\star$, as
$0<\theta_k<\theta^\star$, and $(iv)$ uses $0\le p_n^\star-p_1^\star\le p_n^\star$. This completes the proof of
\Cref{lem:endpoint-crossing}.
\end{proof}

\subsubsection{KL decrease for general weights}
\label{subsec:general-kl}

We now prove \Cref{prop:kl-descent} for all weights $\vp_k$ with
$p_{1,k}p_{n,k}>0$, so that $\sigma(\vp_k)>0$, by reducing it to the target edge
$\Delta_n^{(1,n)}$, where \Cref{prop:endpoint-kl} applies. Since
$\vp^\star\in\Delta_n^{(1,n)}$, only $p_1^\star$ and $p_n^\star$ are nonzero, so the
decrease of KL in one step is
\begin{align}\label{eq:kl-diff-log}
 \mathrm{KL}(\vp^\star\|\vp_k)-\mathrm{KL}(\vp^\star\|\vp_{k+1})
 =p_1^\star\log\frac{p_{1,k+1}}{p_{1,k}}+p_n^\star\log\frac{p_{n,k+1}}{p_{n,k}}.
\end{align}
By \eqref{eq:l-weight-map} in \Cref{prop:rotation-weights}, which applies
since $\sigma(\vp_k)>0$, $\vp_{k+1}=(\vp_k+T_{\alpha,c}(\vp_k))/2$, so, for $j\in\{1,n\}$,
\begin{align}\label{eq:ratio}
 \frac{p_{j,k+1}}{p_{j,k}}
 =\frac12\biggl(1+\frac{(\mu(\vp_k)+\sigma(\vp_k)^\alpha/c-\lambda_j)^2}
{\sigma(\vp_k)^2+\sigma(\vp_k)^{2\alpha}/c^2}\biggr),
\end{align}
where $\mu(\vp_k)=\vlambda^\top\vp_k$ is the mean of $\vp_k$.
\new{The numerator of the fraction in \eqref{eq:ratio} is the squared distance from $\lambda_j$ to $\mu(\vp_k)+\sigma(\vp_k)^\alpha/c$. Compared with the fixed point condition \eqref{eq:pair-fixed-point-weights}, the value $\mu(\vp_k)+\sigma(\vp_k)^\alpha/c$ measures the slackness of $\vp_k$ to a fixed point of $T_{\alpha,c}$ -- according to \Cref{lem:full-characterization-fixed-points}, we know that $\vp_k$ is exactly at some fixed point on the edge $\Delta_n^{(i,j)}$ whenever $\vp_k$ lies on this edge with $p_{i,k},p_{j,k}>0$ and $\mu(\vp_k)+\sigma(\vp_k)^\alpha/c = (\lambda_i + \lambda_j)/2$. We define}
\begin{equation}\label{eq:center}
 \new{\nu(\vp)=\mu(\vp)+\frac{\sigma(\vp)^\alpha}{c}.}
\end{equation}
\new{In terms of $\nu$, the numerator of the fraction in \eqref{eq:ratio} is $(\nu(\vp_k)-\lambda_j)^2$, and, since $E(\vp)=\mu(\vp)/c-\sigma(\vp)^{2-\alpha}/(2-\alpha)$, we have $E(\vp)=\nu(\vp)/c-\sigma(\vp)^\alpha/c^2-\sigma(\vp)^{2-\alpha}/(2-\alpha)$. So the ratios $p_{1,k+1}/p_{1,k}$ and $p_{n,k+1}/p_{n,k}$ in \eqref{eq:ratio}, and with them the decrease of KL in \eqref{eq:kl-diff-log}, depend on $\vp_k$ only through $\nu(\vp_k)$ and $\sigma(\vp_k)$, and so does $E(\vp_k)$. To reduce to the target edge, we compare $\vp_k$ with a weight $\vq_k\in\Delta_n^{(1,n)}$ with $\nu(\vq_k)=\nu(\vp_k)$. Since $\nu$ is the same for $\vp_k$ and $\vq_k$, we fix $\nu$ at $\nu(\vp_k)$ and write the decrease of KL and $E$ as functions of $\sigma$: with $v(\sigma)=\sigma^2+\sigma^{2\alpha}/c^2$,
\begin{equation}\label{eq:kl-two-moments}
\begin{aligned}
 D(\sigma)&=p_1^\star\log\biggl[\frac12\Bigl(1+\frac{(\lambda_1-\nu(\vp_k))^2}{v(\sigma)}\Bigr)\biggr]
 +p_n^\star\log\biggl[\frac12\Bigl(1+\frac{(\nu(\vp_k)-\lambda_n)^2}{v(\sigma)}\Bigr)\biggr],\\
 E(\sigma)&=\frac{\nu(\vp_k)}{c}-\frac{\sigma^\alpha}{c^2}-\frac{\sigma^{2-\alpha}}{2-\alpha}.
\end{aligned}
\end{equation}}\new{Plugging the equations of $p_{j,k+1}/p_{j,k}$, $j\in\{1,n\}$ presented in \eqref{eq:ratio} back into the equality of the $\mathrm{KL}(\vp^\star\|\vp_k)-\mathrm{KL}(\vp^\star\|\vp_{k+1})$ in \eqref{eq:kl-diff-log} and comparing with the definition of $D(\sigma)$, we know that $D(\sigma)$ is exactly the simplification of the KL difference:
\begin{align*}
    \mathrm{KL}(\vp^\star\|\vp_k)-\mathrm{KL}(\vp^\star\|\vp_{k+1}) = D(\sigma(\vp_k)).
\end{align*}}\new{Since $\nu(\vq_k)=\nu(\vp_k)$, the same computation for one step of \nameref{alg:lrrgd-1} from $\vq_k$ gives, if $\sigma(\vq_k)>0$,
\begin{equation}\label{eq:kl-decrease-q}
 \mathrm{KL}(\vp^\star\|\vq_k)-\mathrm{KL}(\vp^\star\|\vq_k^+)=D(\sigma(\vq_k)),
\end{equation}
where $\vq_k^+$ denotes the weights after this step.}

\new{We prove \Cref{prop:kl-descent} by showing that} \new{
\[
 D(\sigma(\vp_k))-D(\sigma(\vq_k))
 \ge\frac{E(\vp_k)-E(\vq_k)}{6B_{\alpha,c}},
 \qquad
 D(\sigma(\vq_k))\ge\frac{E(\vq_k)-E(\vp^\star)}{6B_{\alpha,c}}.
\]}Adding the two bounds gives the bound of \Cref{prop:kl-descent}. \new{The bound on $D(\sigma(\vq_k))$ follows from
\eqref{eq:kl-decrease-q} and \Cref{prop:endpoint-kl} applied to $\vq_k$.

\Cref{lem:path-to-edge} below shows that a weight $\vq_k\in\Delta_n^{(1,n)}$ with $\nu(\vq_k)=\nu(\vp_k)$ exists, and \Cref{lem:path-changes} proves the bound on $D(\sigma(\vp_k))-D(\sigma(\vq_k))$.}

\begin{lemma}[\new{A weight on the target edge with the same $\nu$}]\label{lem:path-to-edge}
Let $\vp_k\in\Delta_n$ with $\sigma(\vp_k)>0$. There is
$\vq_k\in\Delta_n^{(1,n)}$ with $\nu(\vq_k)=\nu(\vp_k)$ and $\sigma(\vq_k)\ge\sigma(\vp_k)$.
\end{lemma}

\begin{proof}
We look for
$\vq_k\in\Delta_n^{(1,n)}$ with $\nu(\vq_k)=\nu(\vp_k)$ and $\sigma(\vq_k)\ge\sigma(\vp_k)$. For
$\vq\in\Delta_n^{(1,n)}$, we have $\mu(\vq)=\lambda_n+(\lambda_1-\lambda_n)q_1$
and
$\sigma(\vq)^2=(\lambda_1-\lambda_n)^2q_1(1-q_1)=(\lambda_1-\mu(\vq))(\mu(\vq)-\lambda_n)$.
We consider two cases.

\new{Suppose first that $\alpha>0$ and $c<\infty$. We show that the weight $\bar\vq_k$ on the edge with the same mean as $\vp_k$ has $\nu(\bar\vq_k)\ge\nu(\vp_k)$ and that the vertex $\ve_n$ has $\nu(\ve_n)<\nu(\vp_k)$; then, by the intermediate value theorem, $\nu$ equals $\nu(\vp_k)$ at some weight on the edge between $\ve_n$ and $\bar\vq_k$.}
For $\bar\vq_k$, we have $\bar q_{1,k}=(\mu(\vp_k)-\lambda_n)/(\lambda_1-\lambda_n)$, which lies in $[0,1]$ as
$\lambda_n\le\mu(\vp_k)\le\lambda_1$. Since every $\lambda_i$ lies in $[\lambda_n,\lambda_1]$,
we have $(\lambda_1-\lambda_i)(\lambda_i-\lambda_n)\ge0$, that is,
$\lambda_i^2\le(\lambda_1+\lambda_n)\lambda_i-\lambda_1\lambda_n$, so, as in the proof of
\Cref{lem:gap-mean}, the variance of $\vp_k$ is at most that of $\bar\vq_k$:
\begin{equation}\label{eq:same-mean-variance}
 \sigma(\vp_k)^2=\sum_ip_{i,k}\lambda_i^2-\mu(\vp_k)^2
 \le(\lambda_1+\lambda_n)\mu(\vp_k)-\lambda_1\lambda_n-\mu(\vp_k)^2
 =(\lambda_1-\mu(\vp_k))(\mu(\vp_k)-\lambda_n)=\sigma(\bar\vq_k)^2 .
\end{equation}
\new{Hence $\nu(\bar\vq_k)\ge\nu(\vp_k)$, as $\mu(\bar\vq_k)=\mu(\vp_k)$ and $\sigma(\bar\vq_k)\ge\sigma(\vp_k)$.} At the vertex $\ve_n$, that is, at $q_1=0$, we have $\sigma(\ve_n)=0$, so
$\nu(\ve_n)=\lambda_n\le\mu(\vp_k)<\nu(\vp_k)$. Along the edge, $\nu(\vq)$ is a
continuous function of $q_1\in[0,1]$, so, by the intermediate value
theorem, some $\vq_k\in\Delta_n^{(1,n)}$ with $0<q_{1,k}\le\bar q_{1,k}$ has
$\nu(\vq_k)=\nu(\vp_k)$. Since $q_{1,k}\le\bar q_{1,k}$, we have
$\mu(\vq_k)=\lambda_n+(\lambda_1-\lambda_n)q_{1,k}\le\lambda_n+(\lambda_1-\lambda_n)\bar q_{1,k}=\mu(\vp_k)$,
so
\[
 \frac{\sigma(\vq_k)^\alpha}c=\nu(\vp_k)-\mu(\vq_k)\ge\nu(\vp_k)-\mu(\vp_k)
 =\frac{\sigma(\vp_k)^\alpha}c ,
\]
hence $\sigma(\vq_k)\ge\sigma(\vp_k)$.

\new{Suppose now that $\alpha=0$ or $c=\infty$. Then $\sigma^\alpha/c$ is the same for all
$\sigma>0$, and $\sigma(\bar\vq_k)\ge\sigma(\vp_k)>0$ by \eqref{eq:same-mean-variance}, so $\nu(\bar\vq_k)=\nu(\vp_k)$, as $\mu(\bar\vq_k)=\mu(\vp_k)$. We take $\vq_k=\bar\vq_k$.}
This completes the proof of \Cref{lem:path-to-edge}.
\end{proof}

\new{We now prove that
\[
 D(\sigma(\vp_k))-D(\sigma(\vq_k))\ge\frac{E(\vp_k)-E(\vq_k)}{6B_{\alpha,c}}.
\]
We compare $D'(\sigma)$ with $E'(\sigma)$ for $\sigma$ between $\sigma(\vp_k)$ and $\sigma(\vq_k)$, and then integrate; this is easy because $D'(\sigma)$ and $E'(\sigma)$ are both multiples of $v'(\sigma)$. \Cref{lem:path-changes} gives this bound with $h(\vq_k)/6$ in place of $1/(6B_{\alpha,c})$, which suffices since $h(\vq_k)\ge1/B_{\alpha,c}$, as shown in the proof of \Cref{prop:kl-descent}.}

\begin{lemma}[\new{Extra KL decrease from $\vp_k$ over $\vq_k$}]\label{lem:path-changes}
\new{Let $\vq_k$ be as in \Cref{lem:path-to-edge}. Then $E(\vq_k)\le E(\vp_k)$ and}
\begin{equation}\label{eq:path-comparison}
 \new{D(\sigma(\vp_k))-D(\sigma(\vq_k))\ge\frac{h(\vq_k)}6\bigl(E(\vp_k)-E(\vq_k)\bigr).}
\end{equation}
\end{lemma}

\begin{proof}
\new{We show that, for $\sigma(\vp_k)\le\sigma\le\sigma(\vq_k)$,
\begin{equation}\label{eq:derivative-comparison}
 E'(\sigma)<0\qquad\text{and}\qquad -D'(\sigma)\ge\frac{h(\vq_k)}6\,\bigl(-E'(\sigma)\bigr),
\end{equation}
and then integrate over $\sigma$ from $\sigma(\vp_k)$ to $\sigma(\vq_k)$.}
We first write $E'(\sigma)$ and $D'(\sigma)$ in terms of $v'(\sigma)=2\sigma+2\alpha\sigma^{2\alpha-1}/c^2$,
and then bound the ratio of $-D'(\sigma)$ to $-E'(\sigma)$ from below.

For $E(\sigma)=\nu(\vp_k)/c-\sigma^\alpha/c^2-\sigma^{2-\alpha}/(2-\alpha)$ in \eqref{eq:kl-two-moments},
\begin{equation}\label{eq:potential-fixed-center}
 E'(\sigma)=-\frac{\alpha\sigma^{\alpha-1}}{c^2}-\sigma^{1-\alpha}
 =-\frac{2\alpha\sigma^{2\alpha-1}/c^2+2\sigma}{2\sigma^\alpha}
 =-\frac{v'(\sigma)}{2\sigma^\alpha}.
\end{equation}
Since $v'(\sigma)>0$ for $\sigma>0$, we have $E'(\sigma)<0$.

For $D(\sigma)$, recall from \eqref{eq:kl-two-moments} that
\[
 D(\sigma)=p_1^\star\log\biggl[\frac12\Bigl(1+\frac{(\lambda_1-\nu(\vp_k))^2}{v(\sigma)}\Bigr)\biggr]
 +p_n^\star\log\biggl[\frac12\Bigl(1+\frac{(\nu(\vp_k)-\lambda_n)^2}{v(\sigma)}\Bigr)\biggr].
\]
The numerators $(\lambda_1-\nu(\vp_k))^2$ and $(\nu(\vp_k)-\lambda_n)^2$ are fixed, and
only the denominator $v(\sigma)$ changes. For a fixed number $a$, the chain rule gives
\[
 -\frac{\diff}{\diff\sigma}\log\Bigl(\frac12\Bigl(1+\frac{a^2}{v(\sigma)}\Bigr)\Bigr)
 =\frac{a^2v'(\sigma)/v(\sigma)^2}{1+a^2/v(\sigma)}
 =\frac{a^2}{v(\sigma)+a^2}\cdot\frac{v'(\sigma)}{v(\sigma)} .
\]
Taking $a=\lambda_1-\nu(\vp_k)$ and $a=\nu(\vp_k)-\lambda_n$ for the two
logarithms gives
\[
 -D'(\sigma)=b(\sigma)\,\frac{v'(\sigma)}{v(\sigma)},\qquad\text{where}\quad
 b(\sigma)=p_1^\star\frac{(\lambda_1-\nu(\vp_k))^2}{v(\sigma)+(\lambda_1-\nu(\vp_k))^2}
 +p_n^\star\frac{(\nu(\vp_k)-\lambda_n)^2}{v(\sigma)+(\nu(\vp_k)-\lambda_n)^2}.
\]
Inserting $v'(\sigma)=2\sigma^\alpha\bigl(-E'(\sigma)\bigr)$ from \eqref{eq:potential-fixed-center} gives
\begin{equation}\label{eq:kl-fixed-center}
 -D'(\sigma)=b(\sigma)\,\frac{2\sigma^\alpha}{v(\sigma)}\,\bigl(-E'(\sigma)\bigr)
 =b(\sigma)\,\frac2{\sigma^{2-\alpha}+\sigma^\alpha/c^2}\,\bigl(-E'(\sigma)\bigr).
\end{equation}

It remains to bound the two factors $b(\sigma)$ and $2/(\sigma^{2-\alpha}+\sigma^\alpha/c^2)$ in \eqref{eq:kl-fixed-center} from below for $\sigma(\vp_k)\le\sigma\le\sigma(\vq_k)$. \new{We show that, for such $\sigma$,
\[
 \frac2{\sigma^{2-\alpha}+\sigma^\alpha/c^2}\ge2h(\vq_k)
 \qquad\text{and}\qquad
 b(\sigma)\ge\frac1{12};
\]
then, as $-E'(\sigma)>0$, \eqref{eq:kl-fixed-center} gives
\[
 -D'(\sigma)\ge\frac1{12}\cdot2h(\vq_k)\bigl(-E'(\sigma)\bigr)=\frac{h(\vq_k)}6\bigl(-E'(\sigma)\bigr),
\]
which is \eqref{eq:derivative-comparison}.}

For the first bound, since $\sigma\le\sigma(\vq_k)$ and $0\le\alpha\le1$,
\[
 \frac2{\sigma^{2-\alpha}+\sigma^\alpha/c^2}
 \ge\frac2{\sigma(\vq_k)^{2-\alpha}+\sigma(\vq_k)^\alpha/c^2}=2h(\vq_k),
\]
where the equality is the formula for $h$ in \eqref{eq:ng-update}.
For the second bound, since $v(\sigma)$ increases in $\sigma$, $b(\sigma)$ decreases in $\sigma$, so $b(\sigma)\ge b(\sigma(\vq_k))$ for $\sigma\le\sigma(\vq_k)$, and it suffices to show
that
\begin{equation}\label{eq:endpoint-contribution}
 b(\sigma(\vq_k))
 =p_1^\star\frac{(\lambda_1-\nu(\vq_k))^2}{v(\sigma(\vq_k))+(\lambda_1-\nu(\vq_k))^2}
 +p_n^\star\frac{(\nu(\vq_k)-\lambda_n)^2}{v(\sigma(\vq_k))+(\nu(\vq_k)-\lambda_n)^2}
 \ge\frac1{12},
\end{equation}
where the equality uses $\nu(\vq_k)=\nu(\vp_k)$.

We consider two cases, according to whether $p_1^\star\ge1/4$.

Suppose first that $p_1^\star\ge1/4$. Then also $p_n^\star\ge1/4$, since $p_n^\star\ge p_1^\star$ by \Cref{lem:pendulum-motion-RRGD-target-plane}.
\new{We show that one of the two fractions in \eqref{eq:endpoint-contribution} is at least $1/2$; then the left side of \eqref{eq:endpoint-contribution} is at least $\frac12\min\{p_1^\star,p_n^\star\}\ge1/8$.
A fraction in \eqref{eq:endpoint-contribution} is at least $1/2$ exactly when its numerator is at least $v(\sigma(\vq_k))$. Let $\lambda$ be a random variable that takes the value $\lambda_1$ with probability $q_{1,k}$ and $\lambda_n$ with probability $q_{n,k}$; its mean is $\mu(\vq_k)$ and its variance is $\sigma(\vq_k)^2$. Subtracting the constant $\nu(\vq_k)$ from $\lambda$ does not change the variance, so
\[
 \sigma(\vq_k)^2
 =\mathbb{E}_{\vq_k}[(\lambda-\nu(\vq_k))^2]-\bigl(\mathbb{E}_{\vq_k}[\lambda-\nu(\vq_k)]\bigr)^2
 =\mathbb{E}_{\vq_k}[(\lambda-\nu(\vq_k))^2]-(\nu(\vq_k)-\mu(\vq_k))^2.
\]
Since $\nu(\vq_k)-\mu(\vq_k)=\sigma(\vq_k)^\alpha/c$ by the definition \eqref{eq:center} of $\nu$, this gives
\[
 q_{1,k}(\lambda_1-\nu(\vq_k))^2+q_{n,k}(\nu(\vq_k)-\lambda_n)^2
 =\mathbb{E}_{\vq_k}[(\lambda-\nu(\vq_k))^2]
 =\sigma(\vq_k)^2+\frac{\sigma(\vq_k)^{2\alpha}}{c^2}
 =v(\sigma(\vq_k)).
\]
So $v(\sigma(\vq_k))$ is a weighted average of the two numerators, and the larger numerator is at least $v(\sigma(\vq_k))$; its fraction is at least $1/2$.}

Suppose now that $p_1^\star<1/4$. \new{Then the term with $p_1^\star$ in \eqref{eq:endpoint-contribution} may be small, and we use only the term with $p_n^\star$. We show that
\[
 v(\sigma(\vq_k))<5(\nu(\vq_k)-\lambda_n)^2;
\]
then the fraction with $p_n^\star$ in \eqref{eq:endpoint-contribution} is at least $1/6$, and, as $p_n^\star=1-p_1^\star>3/4$, the left side of \eqref{eq:endpoint-contribution} is at least $p_n^\star/6>1/8$.}

Since $\sigma(\vq_k)^2=(\lambda_1-\mu(\vq_k))(\mu(\vq_k)-\lambda_n)$ and $\sigma(\vq_k)\ge\sigma(\vp_k)>0$, we have
$\lambda_n<\mu(\vq_k)<\lambda_1$ and $\sigma(\vq_k)\le(\lambda_1-\lambda_n)/2$. Hence, bounding both terms of $v(\sigma(\vq_k))$ by multiples of $\sigma(\vq_k)^{2\alpha}/c^2$, we get
\[
 v(\sigma(\vq_k))
 =\sigma(\vq_k)^2+\frac{\sigma(\vq_k)^{2\alpha}}{c^2}
 \overset{(i)}{\le}\Bigl(\frac{\lambda_1-\lambda_n}2\Bigr)^{2-2\alpha}\sigma(\vq_k)^{2\alpha}+\frac{\sigma(\vq_k)^{2\alpha}}{c^2}
 \overset{(ii)}{<}\frac{5\sigma(\vq_k)^{2\alpha}}{c^2}
 \overset{(iii)}{<}5(\nu(\vq_k)-\lambda_n)^2,
\]
where $(i)$ uses $\sigma(\vq_k)\le(\lambda_1-\lambda_n)/2$ and $\alpha\le1$, $(ii)$
uses $((\lambda_1-\lambda_n)/2)^{1-\alpha}<2/c$, and $(iii)$ uses
$\nu(\vq_k)-\lambda_n=(\mu(\vq_k)-\lambda_n)+\sigma(\vq_k)^\alpha/c>\sigma(\vq_k)^\alpha/c$, by the definition \eqref{eq:center} of $\nu$ and $\mu(\vq_k)>\lambda_n$. \new{The bound $((\lambda_1-\lambda_n)/2)^{1-\alpha}<2/c$ used in $(ii)$ follows from $p_n^\star-p_1^\star=1-2p_1^\star>1/2$:}
\[
 \frac1c\Bigl(\frac{\lambda_1-\lambda_n}2\Bigr)^\alpha
 \overset{(iv)}{\ge}\frac{\sigma(\vp^\star)^\alpha}c
 \overset{(v)}{=}\frac{(\lambda_1-\lambda_n)(p_n^\star-p_1^\star)}2
 >\frac12\cdot\frac{\lambda_1-\lambda_n}2 ,
\]
where $(iv)$ uses
$\sigma(\vp^\star)^2=(\lambda_1-\lambda_n)^2p_1^\star p_n^\star\le((\lambda_1-\lambda_n)/2)^2$,
and $(v)$ is the condition on $\vp^\star$ in \Cref{lem:pendulum-motion-RRGD-target-plane}; rearranging the outer two sides gives
$((\lambda_1-\lambda_n)/2)^{1-\alpha}<2/c$.

\new{Finally, integrating \eqref{eq:derivative-comparison} over $\sigma$ from $\sigma(\vp_k)$ to $\sigma(\vq_k)$ gives $E(\sigma(\vq_k))\le E(\sigma(\vp_k))$ and
\[
 D(\sigma(\vp_k))-D(\sigma(\vq_k))\ge\frac{h(\vq_k)}6\bigl(E(\sigma(\vp_k))-E(\sigma(\vq_k))\bigr).
\]
Since $\nu(\vq_k)=\nu(\vp_k)$, for $\vp\in\{\vp_k,\vq_k\}$ we have, by the formula for $E(\vp)$ in terms of $\nu(\vp)$ and the definition of $E(\sigma)$ in \eqref{eq:kl-two-moments},
\[
 E(\vp)=\frac{\nu(\vp_k)}{c}-\frac{\sigma(\vp)^\alpha}{c^2}-\frac{\sigma(\vp)^{2-\alpha}}{2-\alpha}=E(\sigma(\vp)),
\]
so the two bounds above are $E(\vq_k)\le E(\vp_k)$ and \eqref{eq:path-comparison}.}
This completes the proof of \Cref{lem:path-changes}.
\end{proof}

After obtaining \Cref{lem:path-to-edge,lem:path-changes}, we are ready to prove \Cref{prop:kl-descent}, which we restate below.
\KLdescent*
\begin{proof}[Proof of \Cref{prop:kl-descent}]
Let $\vq_k$ be as in \Cref{lem:path-to-edge}; since $\sigma(\vq_k)\ge\sigma(\vp_k)>0$, we have $0<q_{1,k}<1$. For $\vp\in\Delta_n^{(1,n)}$
with $0<p_1<1$, we have
$\sigma(\vp)^2=(\lambda_1-\lambda_n)^2p_1p_n\le((\lambda_1-\lambda_n)/2)^2$, so,
since $0\le\alpha\le1$, the stepsize $h(\vp)$ of \nameref{alg:lrrgd-1}, defined in
\eqref{eq:ng-update}, satisfies
\begin{equation}\label{eq:global-h-lower}
 h(\vp)=\frac{\sigma(\vp)^\alpha}{\sigma(\vp)^2+\sigma(\vp)^{2\alpha}/c^2}
 =\frac1{\sigma(\vp)^{2-\alpha}+\sigma(\vp)^\alpha/c^2}
 \ge\frac1{((\lambda_1-\lambda_n)/2)^{2-\alpha}+((\lambda_1-\lambda_n)/2)^\alpha/c^2}
 =\frac1{B_{\alpha,c}}.
\end{equation}

By \Cref{lem:path-changes},
\[
 D(\sigma(\vp_k))-D(\sigma(\vq_k))
 \ge\frac{h(\vq_k)}6\bigl(E(\vp_k)-E(\vq_k)\bigr)
 \ge\frac{E(\vp_k)-E(\vq_k)}{6B_{\alpha,c}},
\]
where the second inequality uses $h(\vq_k)\ge1/B_{\alpha,c}$ from
\eqref{eq:global-h-lower} and $E(\vp_k)\ge E(\vq_k)$ from \Cref{lem:path-changes}.

By \eqref{eq:kl-decrease-q}, \Cref{prop:endpoint-kl} applied to $\vq_k$ gives
\[
 D(\sigma(\vq_k))
 \ge\frac{\min\{h(\vq_k),h(\vp^\star)\}}6\bigl(E(\vq_k)-E(\vp^\star)\bigr)
 \ge\frac{E(\vq_k)-E(\vp^\star)}{6B_{\alpha,c}},
\]
where the second inequality uses $h(\vq_k),h(\vp^\star)\ge1/B_{\alpha,c}$ from
\eqref{eq:global-h-lower} and $E(\vq_k)\ge E(\vp^\star)$, as $\vp^\star$ minimizes
$E$ (\Cref{prop:potential-minimum}).
Adding the two bounds gives
$D(\sigma(\vp_k))\ge(E(\vp_k)-E(\vp^\star))/(6B_{\alpha,c})$,
which is \eqref{eq:global-kl-decrease}, since $D(\sigma(\vp_k))=\mathrm{KL}(\vp^\star\|\vp_k)-\mathrm{KL}(\vp^\star\|\vp_{k+1})$.
\end{proof}

\section*{Acknowledgments}

This work was supported in part by an AFOSR YIP award, under the contract number FA9550-24-1-0076 and by the NSF MFAI Award DMS-2502282. Any opinions, findings and conclusions or recommendations expressed in this material are those of the author(s) and do not necessarily reflect the views of the U.S.\ Department of Defense.

\bibliographystyle{plain}
\bibliography{references,spectral-methods}

\appendix
\section*{Appendix}
\section{RGD with stable constant stepsizes}
\label{app:stable}

For $\alpha=0$, RRGD is RGD with the constant stepsize $c$. By
\Cref{lem:pendulum-motion-RRGD-target-plane}, the pendulum motion exists for
$c>2/(\lambda_1-\lambda_n)$. This appendix considers the remaining constant
stepsizes $0<c\le2/(\lambda_1-\lambda_n)$, which we call \emph{stable constant
stepsizes}. We show that RGD with such a stepsize converges to a bottom
eigenvector whenever $\mP_n\vx_0\ne\vzero$: at a geometric rate for
$c<2/(\lambda_1-\lambda_n)$ (\Cref{thm:stable}), \new{and with
$\norm{(\mI-\mP_n)\vx_k}^2=O(1/k)$ at the critical stepsize
$c=2/(\lambda_1-\lambda_n)$ (\Cref{thm:critical-rgd})}. The convergence rate of
Xu and Li~\cite{xu2021tight} covers the stepsizes $c\le1/(\lambda_1-\lambda_n)$
with $c=\Theta(1/(\lambda_1-\lambda_n))$ (\Cref{tab:same-problem}).
\Cref{subsec:power} recalls that power
iteration on a shifted matrix $s\mI-\mA$ with $s\ge\lambda_1$ is RGD
(Fact~\ref{fact:power}) and shows that its stepsizes tend to a stable
constant stepsize.

\subsection{Convergence with a stable constant stepsize}
\label{subsec:stable-convergence}

\begin{theorem}[\new{RGD below the critical stepsize}]\label{thm:stable}
Let
\begin{equation}\label{eq:kappa-n}
 \kappa_n=\frac{\lambda_1-\lambda_n}{\lambda_{n-1}-\lambda_n} .
\end{equation}
Let $0<c<2/(\lambda_1-\lambda_n)$, and run RGD with the constant stepsize $c$ from a unit
vector $\vx_0$ with $\mP_n\vx_0\ne\vzero$ (this holds with probability
one for a uniformly random $\vx_0$). Then for every $k\ge0$,
\begin{equation}\label{eq:stable-rate}
 \norm{(\mI-\mP_n)\vx_k}^2
 \le\Bigl[1-\min\Bigl\{\frac{c(\lambda_1-\lambda_n)}{3\kappa_n},\,2-c(\lambda_1-\lambda_n)\Bigr\}\Bigr]^{2k}\,
    \frac{\norm{(\mI-\mP_n)\vx_0}^2}{\norm{\mP_n\vx_0}^2} .
\end{equation}
\end{theorem}

The number $\kappa_n$ is defined like $\kappa$ in \eqref{eq:kappa}, with
the gap $\lambda_{n-1}-\lambda_n$ in place of
$\min\{\lambda_1-\lambda_2,\lambda_{n-1}-\lambda_n\}$, so
$\kappa_n\le\kappa$.

\begin{proof}
\new{We bound how much one step shrinks the ratio $p_{i,k}/p_{n,k}$ for each
$i<n$, and then sum over $i<n$.}
Applying $\mP_i$ to the step of RGD and using
$\mP_i\vg(\vx_k)=(\lambda_i-\vx_k^\top\mA\vx_k)\mP_i\vx_k$, which follows
from the definition \eqref{eq:riemannian-gradient} of $\vg$, gives, for every $i$,
\[
 \mP_i\vx_{k+1}
 =\frac{1-c(\lambda_i-\vx_k^\top\mA\vx_k)}{\norm{\vx_k-c\,\vg(\vx_k)}}\,
  \mP_i\vx_k .
\]
For $i=n$, the numerator is $1+c(\vx_k^\top\mA\vx_k-\lambda_n)$, which is at
least one since $\vx_k^\top\mA\vx_k\ge\lambda_n$. So the bottom weight
$p_{n,k+1}=\norm{\mP_n\vx_{k+1}}^2$ is positive whenever $p_{n,k}$ is,
and since $p_{n,0}=\norm{\mP_n\vx_0}^2>0$, every $p_{n,k}$ is positive.
For every $i<n$, the common denominator cancels in the ratio of the
weights $p_{i,k+1}=\norm{\mP_i\vx_{k+1}}^2$ and $p_{n,k+1}$:
\begin{equation}\label{eq:stable-ratio}
 \frac{p_{i,k+1}}{p_{n,k+1}}
 =\Bigl(\frac{1-c(\lambda_i-\vx_k^\top\mA\vx_k)}
             {1+c(\vx_k^\top\mA\vx_k-\lambda_n)}\Bigr)^2\frac{p_{i,k}}{p_{n,k}}
 =\Bigl(1-\frac{c(\lambda_i-\lambda_n)}{1+c(\vx_k^\top\mA\vx_k-\lambda_n)}\Bigr)^2
  \frac{p_{i,k}}{p_{n,k}} .
\end{equation}
Every eigenvalue lies in $[\lambda_n,\lambda_1]$, so
$\lambda_n\le\vx_k^\top\mA\vx_k\le\lambda_1$, and hence
$1\le1+c(\vx_k^\top\mA\vx_k-\lambda_n)\le1+c(\lambda_1-\lambda_n)$. For $i<n$,
the definition \eqref{eq:kappa-n} of $\kappa_n$ gives
$(\lambda_1-\lambda_n)/\kappa_n=\lambda_{n-1}-\lambda_n\le\lambda_i-\lambda_n
\le\lambda_1-\lambda_n$. Therefore
\begin{equation}\label{eq:factor-bounds}
 1-c(\lambda_1-\lambda_n)
 \le1-\frac{c(\lambda_i-\lambda_n)}{1+c(\vx_k^\top\mA\vx_k-\lambda_n)}
 \le1-\frac{c(\lambda_1-\lambda_n)/\kappa_n}{1+c(\lambda_1-\lambda_n)}
 \le1-\frac{c(\lambda_1-\lambda_n)}{3\kappa_n} .
\end{equation}
The first inequality uses $\lambda_i-\lambda_n\le\lambda_1-\lambda_n$ and
$1+c(\vx_k^\top\mA\vx_k-\lambda_n)\ge1$, the second uses
$\lambda_i-\lambda_n\ge(\lambda_1-\lambda_n)/\kappa_n$ and
$1+c(\vx_k^\top\mA\vx_k-\lambda_n)\le1+c(\lambda_1-\lambda_n)$, and
the last uses $c(\lambda_1-\lambda_n)<2$. Hence the factor in
\eqref{eq:stable-ratio} satisfies
\[
 \Bigl|1-\frac{c(\lambda_i-\lambda_n)}{1+c(\vx_k^\top\mA\vx_k-\lambda_n)}\Bigr|
 \le\max\Bigl\{c(\lambda_1-\lambda_n)-1,\,1-\frac{c(\lambda_1-\lambda_n)}{3\kappa_n}\Bigr\}
 =1-\min\Bigl\{\frac{c(\lambda_1-\lambda_n)}{3\kappa_n},\,2-c(\lambda_1-\lambda_n)\Bigr\} .
\]
The weights sum to one, so
$\sum_{i<n}p_{i,k}=1-p_{n,k}=\norm{(\mI-\mP_n)\vx_k}^2$. Summing
\eqref{eq:stable-ratio} over $i<n$ therefore gives
\begin{equation}\label{eq:stable-step}
 \frac{1-p_{n,k+1}}{p_{n,k+1}}
 \le\Bigl[1-\min\Bigl\{\frac{c(\lambda_1-\lambda_n)}{3\kappa_n},\,2-c(\lambda_1-\lambda_n)\Bigr\}\Bigr]^2\,
    \frac{1-p_{n,k}}{p_{n,k}} .
\end{equation}
Applying \eqref{eq:stable-step} $k$ times and using that
$\norm{(\mI-\mP_n)\vx_k}^2=1-p_{n,k}\le(1-p_{n,k})/p_{n,k}$ and that
$(1-p_{n,0})/p_{n,0}=\norm{(\mI-\mP_n)\vx_0}^2/\norm{\mP_n\vx_0}^2$
gives \eqref{eq:stable-rate}.
\end{proof}

At the boundary $\alpha=0$ and $c=2/(\lambda_1-\lambda_n)$, the iterates
still converge to a bottom eigenvector whenever $\boldsymbol P_n\boldsymbol x_0
\ne 0$.

\begin{theorem}[RGD at the critical stepsize]\label{thm:critical-rgd}
Let $\alpha=0$ and $c=2/(\lambda_1-\lambda_n)$, and let
$\boldsymbol x_0\in\mathbb S^{d-1}$ satisfy $\boldsymbol P_n\boldsymbol x_0\ne 0$.
Then the iterates of $\mathrm{RRGD}_{0,c}$ converge to
$\boldsymbol P_n\boldsymbol x_0/\|\boldsymbol P_n\boldsymbol x_0\|$.
With $\kappa$ as in \eqref{eq:kappa}, for every $k\ge 0$,
\[
 \|(\boldsymbol I-\boldsymbol P_n)\boldsymbol x_k\|^2
 \le \frac{1}{p_{n,0}}\left[
 \frac{p_{1,0}}{1+8k p_{1,0}}+
 \left(1-\frac{2}{3\kappa}\right)^{2k}
 \sum_{i=2}^{n-1}p_{i,0}\right].
\]
\end{theorem}

\begin{proof}
Write $\delta_k=c(\mu(\boldsymbol p_k)-\lambda_n)\in[0,2]$.
Projecting the update onto each eigenspace gives
\[
 \boldsymbol P_i\boldsymbol x_{k+1}
 =\frac{1+\delta_k-c(\lambda_i-\lambda_n)}
 {\|\boldsymbol x_k-c\boldsymbol \vg(\boldsymbol x_k)\|}
 \boldsymbol P_i\boldsymbol x_k.
\]
Thus $\boldsymbol P_n\boldsymbol x_k$ keeps its initial direction and
$p_{n,k}>0$ for every $k$. As in~\eqref{eq:stable-ratio}, we obtain
\begin{equation}\label{eq:critical-weight-ratios}
 \frac{p_{i,k+1}}{p_{n,k+1}}
 =\left(1-\frac{c(\lambda_i-\lambda_n)}{1+\delta_k}\right)^2
 \frac{p_{i,k}}{p_{n,k}},\qquad i<n.
\end{equation}
Every ratio is nonincreasing since $0<c(\lambda_i-\lambda_n)\le 2$.
Summing over $i<n$ shows that $p_{n,k}\ge p_{n,0}$.
For $1<i<n$, we have $2/\kappa\le c(\lambda_i-\lambda_n)\le 2-2/\kappa$.
Since $1\le 1+\delta_k\le 3$, it follows that
\[
 \frac{p_{i,k}}{p_{n,k}}\le
 \left(1-\frac{2}{3\kappa}\right)^{2k}\frac{p_{i,0}}{p_{n,0}}.
\]

For $i=1$, the factor in~\eqref{eq:critical-weight-ratios} is
$((1-\delta_k)/(1+\delta_k))^2$. Whenever $p_{1,k+1}>0$, taking
reciprocals gives
\begin{equation}\label{eq:critical-increments}
 \frac{p_{n,k+1}}{p_{1,k+1}}-\frac{p_{n,k}}{p_{1,k}}
 =\frac{4\delta_k}{(1-\delta_k)^2}\frac{p_{n,k}}{p_{1,k}}
 \ge 8p_{n,0},
\end{equation}
where we used $|1-\delta_k|\le 1$ and
$\delta_k=c\sum_{i<n}(\lambda_i-\lambda_n)p_{i,k}\ge 2p_{1,k}$.

Fix $k\ge 0$ and first suppose that $p_{1,k}>0$. By
\eqref{eq:critical-weight-ratios}, once the top weight becomes zero,
it stays zero. Thus $p_{1,j}>0$ for every $0\le j\le k$, and we can
sum~\eqref{eq:critical-increments} over $j=0,\ldots,k-1$ to obtain
\[
 \frac{p_{n,k}}{p_{1,k}}-\frac{p_{n,0}}{p_{1,0}}
 =\sum_{j=0}^{k-1}\left(
 \frac{p_{n,j+1}}{p_{1,j+1}}-\frac{p_{n,j}}{p_{1,j}}\right)
 \ge 8k p_{n,0}.
\]
Adding $p_{n,0}/p_{1,0}$ to both sides gives
\[
 \frac{p_{n,k}}{p_{1,k}}
 \ge \frac{p_{n,0}}{p_{1,0}}+8k p_{n,0}
 =\frac{p_{n,0}(1+8k p_{1,0})}{p_{1,0}}.
\]
Since both sides are positive, taking reciprocals gives
\[
 \frac{p_{1,k}}{p_{n,k}}
 \le \frac{p_{1,0}}{p_{n,0}(1+8k p_{1,0})}.
\]
If $p_{1,k}=0$, this last inequality holds as well, since its left-hand
side is zero and its right-hand side is nonnegative.

We now bound the squared error. By orthogonality of the eigenspaces
and $0<p_{n,k}\le 1$,
\[
 \begin{aligned}
 \|(\boldsymbol I-\boldsymbol P_n)\boldsymbol x_k\|^2 &=1-p_{n,k}=\sum_{i=1}^{n-1}p_{i,k} =p_{n,k}\left(\frac{p_{1,k}}{p_{n,k}}
       +\sum_{i=2}^{n-1}\frac{p_{i,k}}{p_{n,k}}\right) \\
       &\le \frac{p_{1,k}}{p_{n,k}}
       +\sum_{i=2}^{n-1}\frac{p_{i,k}}{p_{n,k}}\\
 &\le \frac{1}{p_{n,0}}\left[
 \frac{p_{1,0}}{1+8k p_{1,0}}+
 \left(1-\frac{2}{3\kappa}\right)^{2k}
 \sum_{i=2}^{n-1}p_{i,0}\right],
 \end{aligned}
\]
where the last inequality uses the bounds for the top and intermediate
weights, respectively. Both terms in brackets tend to zero, so
$p_{n,k}\to 1$ and $(\boldsymbol I-\boldsymbol P_n)\boldsymbol x_k\to\boldsymbol 0$.
\end{proof}

\subsection{Power iteration as RGD}
\label{subsec:power}

Power iteration on a symmetric matrix $\mB$ repeats the step that maps a
unit vector $\vx$ with $\mB\vx\ne\vzero$ to
$\mB\vx/\norm{\mB\vx}$~\cite{parlett1998symmetric}. To compute a bottom
eigenvector of $\mA$, we apply it to $s\mI-\mA$ with a shift
$s\ge\lambda_1$. This matrix is positive semidefinite, and its largest
eigenvalue $s-\lambda_n$ has the bottom eigenspace of $\mA$ as its
eigenspace. For $s>\lambda_1$, where $s\mI-\mA$ is positive definite, Xu
and Li~\cite[Section~6]{xu2021tight} observe the following fact in the form
of gradient ascent toward a top eigenvector of $s\mI-\mA$.

\begin{fact}[Power iteration as RGD]\label{fact:power}
Let $s\ge\lambda_1$, and let $\vx$ be a unit vector
with $(s\mI-\mA)\vx\ne\vzero$. Then $s-\vx^\top\mA\vx>0$, and the step of
power iteration on $s\mI-\mA$ from $\vx$ is the step of RGD from $\vx$
with the stepsize $\eta=1/(s-\vx^\top\mA\vx)$.
\end{fact}

\begin{proof}
Since $s\mI-\mA$ is positive semidefinite and $(s\mI-\mA)\vx\ne\vzero$,
we have $s-\vx^\top\mA\vx=\vx^\top(s\mI-\mA)\vx>0$, so $\eta>0$. By the
definition \eqref{eq:riemannian-gradient} of $\vg(\vx)$ and
$1/\eta=s-\vx^\top\mA\vx$,
\[
 \vx-\eta\,\vg(\vx)
 =\vx-\eta\bigl(\mA\vx-(\vx^\top\mA\vx)\vx\bigr)
 =\eta\Bigl(\Bigl(\vx^\top\mA\vx+\frac1\eta\Bigr)\mI-\mA\Bigr)\vx
 =\eta\,(s\mI-\mA)\,\vx .
\]
The step of RGD scales $\vx-\eta\,\vg(\vx)$ to unit length, and the step
of power iteration scales $(s\mI-\mA)\vx$ to unit length. Since $\eta>0$,
the two unit vectors are the same.
\end{proof}

So power iteration on $s\mI-\mA$ is RGD with the stepsizes
$\eta_k=1/(s-\vx_k^\top\mA\vx_k)$, which change with $k$. As $\vx_k$
approaches a bottom eigenvector,
\[
 \eta_k=\frac1{s-\vx_k^\top\mA\vx_k}\to\frac1{s-\lambda_n}
 \le\frac1{\lambda_1-\lambda_n},
\]
where the inequality uses $s\ge\lambda_1$. So the stepsizes converge to a
stepsize in the lower half $(0,1/(\lambda_1-\lambda_n)]$ of the range
$(0,2/(\lambda_1-\lambda_n)]$ of stable constant stepsizes.

\section{Asymptotic convergence of RRGD}
\label{app:rrgd-asymptotic}

\subsection{Proof of \Cref{prop:rrgd-global}}
\label{app:rrgd-global}

We prove \Cref{prop:rrgd-global} after two lemmas. The proof
has two parts. First, for the weights $\vp_k=\vp(\vx_k)$ of the iterates, the
decrease of the potential makes the increments $\vp_{k+1}-\vp_k$ tend
to zero; since the weight map is continuous and has only finitely many
fixed points, the weights $\vp_k$ then converge to one of them. Second, this fixed point is
$\vp^\star$: at every spurious fixed point $\vq$ (a fixed point other than $\vp^\star$), for $l=1$ or for $l=n$,
the weight $q_l$ is zero, while near $\vq$ the weight $p_{l,k}$ grows
geometrically in $k$, so the weights $\vp_k$, which have $p_{1,k},p_{n,k}>0$, cannot converge to $\vq$. In other words, all fixed points $\vq \neq \vp^\star$ of $T_{\alpha, c}$ are \emph{repelling} for updates $\vp_{k+1} = T_{\alpha, c}(\vp_k)$ with $p_{1,k},p_{n,k}>0$.

Recall from \eqref{eq:weight-map-step} that, at weights $\vp$ with $\sigma(\vp)>0$, the
weight map satisfies $[T_{\alpha,c}(\vp)]_l=\rho_l(\vp)\,p_l$ for every $l$,
where
\begin{equation}\label{eq:weight-factor}
 \rho_l(\vp)=\frac{\bigl(\vlambda^\top\vp+\sigma(\vp)^\alpha/c-\lambda_l\bigr)^2}
      {\sigma(\vp)^2+\sigma(\vp)^{2\alpha}/c^2} .
\end{equation}
The weight $p_l$
grows in one step when $\rho_l(\vp)>1$.
By \Cref{lem:full-characterization-fixed-points}, the fixed points of the weight map are the vertices of $\Delta_n$ and the points $\vq^{(i,j)}$ satisfying \ref{eq:pair-fixed-point-weights}. \Cref{lem:fixed-point-factors} shows that near each spurious fixed point,
$\rho_1$ or $\rho_n$ is larger than one.

\begin{lemma}[$\rho_1$ or $\rho_n$ exceeds one near the spurious fixed points]\label{lem:fixed-point-factors}
Let $(\alpha,c)$ be parameters in the \ref{eq:quasi-nonstable-parameter-regime} regime, and let $\vq$ be a spurious fixed point. Then there are
$l\in\{1,n\}$ with $q_l=0$ and $\epsilon>0$ such that
$\rho_l(\vp)\ge1+\epsilon$ at all weights
$\vp$ with $\sigma(\vp)>0$ in a neighborhood of $\vq$.
\end{lemma}

\begin{proof}
We first compute $\rho_l$ at the fixed points $\vq^{(i,j)}$, where we take
$\lambda_i>\lambda_j$. \new{By \ref{eq:pair-fixed-point-weights}, which
$\vq^{(i,j)}$ satisfies by \Cref{lem:full-characterization-fixed-points},
$\vlambda^\top\vq^{(i,j)}+\sigma(\vq^{(i,j)})^\alpha/c=(\lambda_i+\lambda_j)/2$.
Since $\vq^{(i,j)}$ is a fixed point with $q_i>0$, $\rho_i(\vq^{(i,j)})=1$, that
is, by \eqref{eq:weight-factor},
\[
 \sigma(\vq^{(i,j)})^2+\frac{\sigma(\vq^{(i,j)})^{2\alpha}}{c^2}
 =\Bigl(\frac{\lambda_i+\lambda_j}{2}-\lambda_i\Bigr)^2
 =\Bigl(\frac{\lambda_i-\lambda_j}{2}\Bigr)^2 .
\]
So, by \eqref{eq:weight-factor}, for every $l$,}
\begin{equation}\label{eq:fixed-point-factor}
 \rho_l(\vq^{(i,j)})
 =\frac{\bigl((\lambda_i+\lambda_j)/2-\lambda_l\bigr)^2}
      {\bigl((\lambda_i-\lambda_j)/2\bigr)^2}
 =\Bigl(\frac{\lambda_i+\lambda_j-2\lambda_l}{\lambda_i-\lambda_j}\Bigr)^2 .
\end{equation}
Hence $\rho_l(\vq^{(i,j)})$ is larger than one exactly when
$|\lambda_l-(\lambda_i+\lambda_j)/2|>(\lambda_i-\lambda_j)/2$, that is,
when $\lambda_l$ lies outside the interval $[\lambda_j,\lambda_i]$.

Now let $\vq$ be a spurious fixed point. Suppose first that $\vq$ is not a
vertex. By \Cref{lem:full-characterization-fixed-points}, $\vq=\vq^{(i,j)}$
for some $i,j$ with $\lambda_i>\lambda_j$, and $\vp^\star$ is the only fixed point with
$p_1,p_n>0$, so $q_l=0$ for $l=1$ or for $l=n$. If $l=1$, then $i\ne1$,
so $\lambda_i<\lambda_1$ and $\lambda_1$ lies outside the interval
$[\lambda_j,\lambda_i]$. If $l=n$, then $j\ne n$, so $\lambda_j>\lambda_n$
and $\lambda_n$ lies outside this interval. In both cases $\rho_l(\vq)>1$ by
\eqref{eq:fixed-point-factor}. Since $\sigma(\vq)>0$, $\rho_l$ is continuous near $\vq$, so
$\rho_l(\vp)\ge1+\epsilon$ for $\vp$ near $\vq$, for some $\epsilon>0$.

Now suppose that $\vq$ is a vertex $\ve_i$. We take $l=n$ if $i\ne n$ and
$l=1$ if $i=n$; then $l\ne i$, so $q_l=0$. As $\vp\to\ve_i$, we have
$\vlambda^\top\vp\to\lambda_i$ and $\sigma(\vp)\to0$. If
$\alpha>0$, then $\sigma(\vp)^\alpha/c\to0$ as well, so in
\eqref{eq:weight-factor} the numerator tends to $(\lambda_i-\lambda_l)^2>0$ and
the denominator tends to zero; hence $\rho_l(\vp)\to\infty$. If $\alpha=0$,
then $\sigma(\vp)^\alpha/c=1/c$, so
\[
 \rho_l(\vp)\to\frac{(\lambda_i-\lambda_l+1/c)^2}{1/c^2}
 =\bigl(c(\lambda_i-\lambda_l)+1\bigr)^2 ,
\]
which is larger than one: for $i\ne n$, since $\lambda_l=\lambda_n<\lambda_i$;
for $i=n$, since it equals $\bigl(c(\lambda_1-\lambda_n)-1\bigr)^2$ and
$c(\lambda_1-\lambda_n)>2$ in the \ref{eq:quasi-nonstable-parameter-regime}
regime with $\alpha=0$. In both cases, $\rho_l(\vp)\ge1+\epsilon$ near
$\ve_i$ for some $\epsilon>0$.
\end{proof}

The proof of \Cref{prop:rrgd-global} also uses that the weight
map is continuous. The only difficulty is at the vertices. Since the
weight map leaves each vertex $\ve_i$ unchanged, continuity at $\ve_i$
means that $[T_{\alpha,c}(\vp)]_i=\rho_i(\vp)\,p_i$ tends to one as
$\vp\to\ve_i$. Here $p_i\to1$, but for $\alpha>0$ both the numerator and
the denominator of $\rho_i(\vp)$ tend to zero. The next lemma shows that,
for $\alpha<1$, the weight map still changes the weights only a little near a
vertex.

\begin{lemma}[Continuity of the weight map]\label{lem:continuity}
Let $(\alpha,c)$ be parameters in the \ref{eq:quasi-nonstable-parameter-regime} regime. For all weights $\vp$ with $\sigma(\vp)>0$,
\begin{equation}\label{eq:vertex-continuity}
 \norm{T_{\alpha,c}(\vp)-\vp}\le2c\,\sigma(\vp)^{1-\alpha}.
\end{equation}
Consequently, the weight map $T_{\alpha,c}$ is continuous on $\Delta_n$.
\end{lemma}

\begin{proof}
Let $\vx_k$ be a unit vector with weights $\vp_k=\vp$, and let $\vx_{k+1}$
be the next iterate, so that its weights are $\vp_{k+1}=T_{\alpha,c}(\vp)$ by \Cref{prop:weight-map}.
We prove \eqref{eq:vertex-continuity} by showing that
$\norm{\vx_{k+1}-\vx_k}\le c\,\sigma(\vp_k)^{1-\alpha}$ and
$\norm{\vp_{k+1}-\vp_k}\le2\norm{\vx_{k+1}-\vx_k}$. Continuity then
follows from \eqref{eq:vertex-continuity}.

Since $\vg(\vx_k)\perp\vx_k$ and $\vx_{k+1}$ is
$\vx_k-\eta_k\vg(\vx_k)$ scaled to unit length, $\vx_{k+1}$ makes
the angle $\arctan(\eta_k\norm{\vg(\vx_k)})$ with $\vx_k$. So
\[
 \norm{\vx_{k+1}-\vx_k}\overset{(i)}{\le}\arctan(\eta_k\norm{\vg(\vx_k)})
 \overset{(ii)}{\le}\eta_k\norm{\vg(\vx_k)}
 \overset{(iii)}{=}c\norm{\vg(\vx_k)}^{1-\alpha}\overset{(iv)}{=}c\,\sigma(\vp_k)^{1-\alpha},
\]
where $(i)$ holds because the distance between two unit vectors
is at most the angle between them, $(ii)$ because $\arctan t\le t$
for $t\ge0$, $(iii)$ uses $\eta_k=c\norm{\vg(\vx_k)}^{-\alpha}$,
and $(iv)$ uses $\norm{\vg(\vx_k)}=\sigma(\vp_k)$ from
\Cref{lem:mean-variance}.

Next, we show that $\norm{\vp_{k+1}-\vp_k}\le2\norm{\vx_{k+1}-\vx_k}$:
\begin{align*}
 \norm{\vp_{k+1}-\vp_k}^2
 &=\sum_i\bigl(\sqrt{p_{i,k+1}}-\sqrt{p_{i,k}}\bigr)^2
   \bigl(\sqrt{p_{i,k+1}}+\sqrt{p_{i,k}}\bigr)^2\\
 &\overset{(i)}{\le}4\sum_i\bigl(\sqrt{p_{i,k+1}}-\sqrt{p_{i,k}}\bigr)^2
  \overset{(ii)}{\le}4\norm{\vx_{k+1}-\vx_k}^2 ,
\end{align*}
where $(i)$ holds because
every weight is at most one, and $(ii)$ holds because, by the triangle
inequality, $\bigl|\sqrt{p_{i,k+1}}-\sqrt{p_{i,k}}\bigr|
=\bigl|\norm{\mP_i\vx_{k+1}}-\norm{\mP_i\vx_k}\bigr|
\le\norm{\mP_i(\vx_{k+1}-\vx_k)}$ for every $i$, and
$\sum_i\norm{\mP_i(\vx_{k+1}-\vx_k)}^2=\norm{\vx_{k+1}-\vx_k}^2$. Taking square roots and using the bound on
$\norm{\vx_{k+1}-\vx_k}$ gives \eqref{eq:vertex-continuity}.

It remains to show continuity. At weights $\vp$ with $\sigma(\vp)>0$, $\rho_l$ in
\eqref{eq:weight-factor} is continuous, and so is the weight map, whose coordinates are
$\rho_l(\vp)\,p_l$. As $\vp$ tends to a vertex $\ve_i$ with
$\vp\ne\ve_i$, $\sigma(\vp)\to0$, so by \eqref{eq:vertex-continuity} and
$\alpha<1$, $T_{\alpha,c}(\vp)-\vp$ tends to zero. Hence
$T_{\alpha,c}(\vp)\to\ve_i=T_{\alpha,c}(\ve_i)$, so the weight map is
continuous at $\ve_i$.
\end{proof}

\begin{proof}[Proof of \Cref{prop:rrgd-global}]
Let $\vp_k=\vp(\vx_k)$, so that $\vp_{k+1}=T_{\alpha,c}(\vp_k)$ by \Cref{prop:weight-map}. Since $p_{1,k}$ and $p_{n,k}$ are positive by assumption, $\sigma(\vp_k)>0$
for every $k$, so \Cref{prop:rrgd-descent} and
\Cref{lem:continuity} apply at every step. We first show that the increments $\vp_{k+1}-\vp_k$ tend to zero. The
decrease of the potential bounds the increments:
\begin{align*}
 E(\vp_k)-E(\vp_{k+1})
 &\overset{(i)}{\ge}\frac{2(1-\alpha)\,\sigma(\vp_k)^{2\alpha}\,h(\vp_k)^2}
          {c^2\max\{\sigma(\vp_k),\sigma(\vp_{k+1})\}^\alpha}
     \norm{\ngrad E(\vp_k)}_{\vp_k}^2\\
 &\overset{(ii)}{=}\frac{(1-\alpha)\,\sigma(\vp_k)^{2\alpha}}
          {2c^2\max\{\sigma(\vp_k),\sigma(\vp_{k+1})\}^\alpha}
     \norm{\vp_{k+1}-\vp_k}_{\vp_k}^2\\
 &\overset{(iii)}{\ge}\frac{(1-\alpha)\,\sigma(\vp_k)^{2\alpha}}{2c^2(\lambda_1-\lambda_n)^\alpha}\,
     \norm{\vp_{k+1}-\vp_k}_{\vp_k}^2
  \overset{(iv)}{\ge}\frac{(1-\alpha)\,\sigma(\vp_k)^{2\alpha}}{2c^2(\lambda_1-\lambda_n)^\alpha}
     \norm{\vp_{k+1}-\vp_k}^2 ,
\end{align*}
where $(i)$ is the bound \eqref{eq:rrgd-descent-gradient} of
\Cref{prop:rrgd-descent}, $(ii)$ uses
$\vp_{k+1}-\vp_k=-2h(\vp_k)\ngrad E(\vp_k)$ from
\Cref{prop:ng-update}, $(iii)$ uses
$\max\{\sigma(\vp_k),\sigma(\vp_{k+1})\}\le\lambda_1-\lambda_n$, since
$\sigma(\vp)^2=\sum_ip_i(\lambda_i-\vlambda^\top\vp)^2$ and both $\lambda_i$
and $\vlambda^\top\vp$ lie in $[\lambda_n,\lambda_1]$,
and $(iv)$ holds because
$\norm{\vw}_\vp^2=\sum_iw_i^2/p_i\ge\sum_iw_i^2=\norm{\vw}^2$ for every $\vw$, since every
weight is at most one.

The potential $E(\vp_k)$ decreases and is bounded below, so it converges,
and $E(\vp_k)-E(\vp_{k+1})$ tends to zero. Fix $\delta>0$. At the steps
with $\sigma(\vp_k)\ge\delta$, the lower bound on $E(\vp_k)-E(\vp_{k+1})$,
whose coefficient is positive since $\alpha<1$ and $c<\infty$, gives
\[
 \norm{\vp_{k+1}-\vp_k}^2
 \le\frac{2c^2(\lambda_1-\lambda_n)^\alpha}{(1-\alpha)\,\delta^{2\alpha}}
     \bigl(E(\vp_k)-E(\vp_{k+1})\bigr),
\]
so the increments at these steps tend to zero. At the steps with $\sigma(\vp_k)<\delta$,
$\norm{\vp_{k+1}-\vp_k}\le2c\,\delta^{1-\alpha}$ by
\eqref{eq:vertex-continuity}. Hence
$\norm{\vp_{k+1}-\vp_k}\le2c\,\delta^{1-\alpha}$ at all late steps. This
holds for every $\delta>0$, and $2c\,\delta^{1-\alpha}\to0$ as $\delta\to0$
because $\alpha<1$. So the increments $\vp_{k+1}-\vp_k$ tend to zero.

Next, every limit $\vq$ of a subsequence of $\{\vp_k\}_{k \geq 0}$ is a fixed point:
since the weight map is continuous by \Cref{lem:continuity},
$T_{\alpha,c}(\vq)-\vq$ is the limit of \new{$T_{\alpha,c}(\vp_k)-\vp_k=\vp_{k+1}-\vp_k$}
along the subsequence, and this limit is zero
since the step increments tend to zero. Since
the step increments tend to zero and $\Delta_n$ is compact, the set of limits of
subsequences of $\{\vp_k\}_{k \geq 0}$ is connected by a theorem of
Ostrowski~\cite[Theorem~26.1]{ostrowski1973solution}. This set consists of
fixed points, of which there are only finitely many by
\Cref{lem:full-characterization-fixed-points}, so it is a single point $\vq$, and
$\vp_k\to\vq$.

It remains to show that $\vq=\vp^\star$.
Suppose that $\vq\ne\vp^\star$, so that $\vq$ is a spurious
fixed point. By \Cref{lem:fixed-point-factors}, there are $l\in\{1,n\}$ and
$\epsilon>0$ such that $\rho_l(\vp)\ge1+\epsilon$ at all weights
$\vp$ near $\vq$ with $\sigma(\vp)>0$. For all large $k$, the weights
$\vp_k$ lie near $\vq$, and $\sigma(\vp_k)>0$. So
$p_{l,k+1}=\rho_l(\vp_k)\,p_{l,k}\ge(1+\epsilon)p_{l,k}$ at every late
step, and since $p_{l,k}>0$ by assumption, $p_{l,k}$ eventually
exceeds one, a contradiction. Hence $\vq=\vp^\star$. As $E$ is continuous,
$E(\vp_k)\to E(\vp^\star)$, that is, $\Phi(\vx_k)\to\Phi(\vx^\star_+)$, since $\Phi(\vx)=E(\vp(\vx))$ for every unit vector $\vx$ (\Cref{lem:mean-variance}) and $\vp(\vx^\star_+)=\vp^\star$. Since $\gamma>0$ and $\vg(\vx^\star_+)\ne\vzero$, some $\vx_K$ satisfies $\Phi(\vx_K)-\Phi(\vx^\star_+)\le\gamma\norm{\vg(\vx^\star_+)}^{2-\alpha}/256$, that is, lies in the local region \eqref{eq:local-region-sphere}.
\end{proof}

\subsection{Proof of \Cref{prop:random-start}}
\label{app:random-start}

To prove \Cref{prop:random-start}, we consider the map
\[
 \varphi_k(\vp_0)=\vlambda^\top T_{0,c}^k(\vp_0)+\frac1c-\lambda_1
\]
where $T_{0,c}^k$ is the $k$-fold composition of the weight map, so that
the weights $\vp_k=\vp(\vx_k)$ of the iterates satisfy $\vp_k=T_{0,c}^k(\vp_0)$ by \Cref{prop:weight-map}. \new{Since $\alpha=0$, \eqref{eq:top-deletion} is the equation $\vlambda^\top\vp_k+1/c=\lambda_1$, so it
holds at step $k$ exactly when $\varphi_k(\vp_0)=0$.} A function on an open subset of $\R^m$ is
\emph{real analytic} if near every point it is given by a convergent power
series; for example, a quotient of two polynomials is real analytic
whenever its denominator is nonzero. The proof of
\Cref{prop:random-start} shows that $\varphi_k$ is real
analytic and not identically zero on $\relint(\Delta_n)$. By the following
fact, its zero set there has Lebesgue measure zero, so a uniformly random
start avoids the zero sets of all $\varphi_k$ almost surely.

\begin{fact}[Zero sets of analytic functions~\cite{mityagin2020zero}]
\label{fact:mityagin}
The zero set of a real analytic function on a connected open subset of
$\R^m$ that is not identically zero has Lebesgue measure zero.
\end{fact}

\begin{proof}[Proof of \Cref{prop:random-start}]
Almost surely, $\vx_0$ has nonzero components in all eigenspaces, so
$\vp_0\in\relint(\Delta_n)$. We show that, almost surely,
\eqref{eq:top-deletion} fails at every step, and that this keeps $p_{1,k}$ and $p_{n,k}$ positive; then \Cref{prop:rrgd-global} gives
$\vp_k\to\vp^\star$ and an iterate $\vx_K$ in the local region \eqref{eq:local-region-sphere}.

We first show that $\varphi_k$ is real analytic on $\relint(\Delta_n)$.
Since $\alpha=0$, we have $\sigma(\vp)^\alpha/c=1/c$, so by
\eqref{eq:weight-factor},
\[
 \rho_l(\vp)=\frac{(\vlambda^\top\vp+1/c-\lambda_l)^2}{\sigma(\vp)^2+1/c^2} .
\]
Its numerator and $\sigma(\vp)^2=\sum_ip_i(\lambda_i-\vlambda^\top\vp)^2$
are polynomials in $\vp$, and its denominator is at least $1/c^2$. So
$\rho_l$ is a quotient of two polynomials with a nonzero denominator, and
hence real analytic. \new{At a vertex $\ve_i$, where $\sigma(\ve_i)=0$, the same formula gives
$\rho_i(\ve_i)=1$, so $[T_{0,c}(\vp)]_l=\rho_l(\vp)\,p_l$ holds on all of
$\Delta_n$, including the vertices.} The weight map, whose coordinates are
$\rho_l(\vp)\,p_l$, is therefore real analytic, and so is its $k$-fold
composition $T_{0,c}^k$ for every $k$. Hence the weights
$\vp_k=T_{0,c}^k(\vp_0)$ are real analytic functions of the initial
weights $\vp_0$ on $\relint(\Delta_n)$, which in the coordinates
$p_{1,0},\ldots,p_{n-1,0}$ is a connected open subset of $\R^{n-1}$, as
Fact~\ref{fact:mityagin} requires. So $\varphi_k$ is real analytic on
$\relint(\Delta_n)$.

Next, $\varphi_k$ is not identically zero on $\relint(\Delta_n)$. Since the
weight map is continuous by \Cref{lem:continuity}, $\varphi_k$ is
continuous on all of $\Delta_n$. By \Cref{lem:full-characterization-fixed-points},
$\vp^\star$ is a fixed point of the weight map, so
$T_{0,c}^k(\vp^\star)=\vp^\star$ for every $k$, and
$\vp^\star$ satisfies \ref{eq:pair-fixed-point-weights} with $i=1$ and
$j=n$, which for $\alpha=0$ is
$\vlambda^\top\vp^\star+1/c=(\lambda_1+\lambda_n)/2$. Hence
\[
 \varphi_k(\vp^\star)=\vlambda^\top\vp^\star+\frac1c-\lambda_1
 =-\frac{\lambda_1-\lambda_n}{2} .
\]
Since $\varphi_k$ is continuous, it is negative at all initial weights near
$\vp^\star$, including points of $\relint(\Delta_n)$.

By Fact~\ref{fact:mityagin}, the zero set of $\varphi_k$ on
$\relint(\Delta_n)$ therefore has measure zero, and so has the union of
these sets over all $k$. \new{The weights of $\vx_0$ have a density on the
simplex: writing $\vx_0=\vz/\norm{\vz}$ with $\vz$ a standard Gaussian
vector in $\R^d$, the squared lengths $\norm{\mP_i\vz}^2$ are independent
chi-squared random variables with $\operatorname{rank}(\mP_i)$ degrees of
freedom, so the weights $p_{i,0}=\norm{\mP_i\vz}^2/\norm{\vz}^2$ follow a
Dirichlet distribution with parameters $\operatorname{rank}(\mP_i)/2$. So
$\vp_0$} lies outside this union almost surely, that is, \eqref{eq:top-deletion}
fails at every step.

Finally, suppose that \eqref{eq:top-deletion} fails at every step; we show that $p_{1,k}$ and $p_{n,k}$ stay positive. If $p_{1,k},p_{n,k}>0$, then $\sigma(\vp_k)>0$, so the step multiplies each weight by the factor in \eqref{eq:weight-factor}: $p_{l,k+1}=\rho_l(\vp_k)\,p_{l,k}$. So, for $l=1$ and $l=n$, the weight $p_{l,k+1}$ is zero exactly when $\vlambda^\top\vp_k+1/c=\lambda_l$. For the bottom weight this never happens, since $\vlambda^\top\vp_k+1/c>\vlambda^\top\vp_k>\lambda_n$, as $p_{1,k}>0$; for the top weight it happens exactly when \eqref{eq:top-deletion} holds, which we have excluded. So $p_{1,k+1},p_{n,k+1}>0$. Since $\vp_0\in\relint(\Delta_n)$, by induction on $k$, $p_{1,k}$ and $p_{n,k}$ stay positive for every $k$. So, by \Cref{prop:rrgd-global}, $\vp_k\to\vp^\star$, and some iterate $\vx_K$ lies in the local region \eqref{eq:local-region-sphere}.
\end{proof}

For $0<\alpha<1$, we expect the same conclusion, but the proof of
\Cref{prop:random-start} does not carry over. \new{That proof uses that the weight map is real analytic on all of $\Delta_n$, including the vertices, which the iterates $\vp_k$ may reach even from $\vp_0\in\relint(\Delta_n)$. For $0<\alpha<1$, the factor $\rho_l(\vp)$ in \eqref{eq:weight-factor} contains $\sigma(\vp)^\alpha$, which is not differentiable at the vertices, where $\sigma(\vp)=0$.} Thus, the argument above no longer establishes that $\varphi_k$ is real analytic on all of $\relint(\Delta_n)$.

\end{document}